\documentclass[12pt,titlepage,a4paper]{article}

\usepackage[utf8]{inputenc}
\usepackage[T1]{fontenc}
\usepackage{amsmath,amssymb,amsthm,mathtools}
\usepackage{bm}
\usepackage{graphicx}
\usepackage{booktabs}
\usepackage{hyperref}
\usepackage{cleveref}
\usepackage{natbib}
\usepackage{geometry}
\newcommand{\Z}{\mathbb{Z}}

\newcommand{\Var}{\operatorname{Var}}
\newcommand{\Cov}{\operatorname{Cov}}

\newtheorem{theorem}{Theorem}[section]
\newtheorem{lemma}[theorem]{Lemma}
\newtheorem{proposition}[theorem]{Proposition}

\theoremstyle{definition}
\newtheorem{definition}[theorem]{Definition}
\newtheorem{remark}[theorem]{Remark}
\newtheorem{assumption}[theorem]{Assumption}

\newcommand{\R}{\mathbb{R}}
\newcommand{\N}{\mathbb{N}}
\newcommand{\E}{\mathbb{E}}
\newcommand{\PP}{\mathbb{P}}
\newcommand{\KL}{\mathrm{KL}}

\newcommand{\TV}{\mathrm{TV}}

\begin{document}

\title{{\bf From M\"obius Function Characterization of Riemann Hypothesis to Discrete-State-Space Time Series: 
A New Bayesian Nonparametrics Bridge on Gaussian Process Pillars}}
\author{
  Durba Bhattacharya \\
  St. Xavier's College (Autonomous), Kolkata
  \and
  Sourabh Bhattacharya \\
  Indian Statistical Institute \\
  \texttt{bhsourabh@gmail.com} \thanks{Corresponding author.}
}
\date{}
\maketitle

\begin{abstract}
We study a Bayesian nonparametric surrogate for the deterministic
M\"obius function $\mu(t)\in\{-1,0,1\}$ and, through it, a general
discrete-state nonparametric Gaussian-process state-space framework for
discrete-valued time series. The Riemann Hypothesis is equivalent to
the bound $M(n)=O(n^{1/2+\varepsilon})$ on the Mertens function
$M(n)=\sum_{k\le n}\mu(k)$, and a long tradition treats $\mu$ as if it
were a random sequence. We model $\mu$ as a Bayesian nonparametric
surrogate whose transition mechanism is driven by log-Gaussian
processes, and we ask four questions: is the true M\'obius function $\mu_{\mathrm{true}}$ in the
support of the prior; does the posterior predictive concentrate on the
truth; when does the surrogate Mertens function satisfy the
RH-type bound; and can the model be used to verify RH. The answers are,
respectively: yes (topologically); no, because the posterior
concentrates on a marginal pseudo-true kernel $q^*$ that differs from
the true transition mechanism, and the infinite-sequence
Kullback--Leibler divergence from the truth is infinite for every
parameter value; only under explicit mixing and zero-mean conditions
for the surrogate $M^*$; and no. The general framework that this
analysis motivates is the discrete-state nonparametric
Gaussian-process state-space model on an arbitrary finite set $S$: the
transition and emission mechanisms are log-Gaussian processes passed
through a softmax, the finite look-up table is exact, and conditional
on the latent field the state process is a time-inhomogeneous Markov
chain with an exact forward recursion for the posterior predictive. The
framework nests the continuous-state Gaussian-process state-space
formulation of \citet{Ghosh2014}, inherits its non-Markovian marginal
structure, and is agnostic to the choice of $S$; it is of interest
independently of the number-theoretic application. The dependent
regimes of the latent field (AR(1), general stationary mixing, and
long-memory Gaussian fields) are analysed separately, and a
calibrated version of the procedure, in which the prior means are
matched to empirical transition statistics on a training prefix, is
developed and reported on the true M\"obius sequence.
\\[2mm]

\end{abstract}

\tableofcontents

\section{Introduction}\label{sec:intro}

The M\"obius function $\mu:\N\to\{-1,0,1\}$ is defined by $\mu(1)=1$,
$\mu(n)=(-1)^k$ if $n$ is a product of $k$ distinct primes, and $\mu(n)=0$
otherwise. Its summatory function
\begin{equation}\label{eq:Mertens}
  M(n)=\sum_{k\le n}\mu(k)
\end{equation}
is the Mertens function. The Riemann Hypothesis (RH) is equivalent to
\begin{equation}\label{eq:RH-bound}
  M(n)=O\!\left(n^{1/2+\varepsilon}\right)
  \qquad\text{for every }\varepsilon>0
\end{equation}
\citep{Titchmarsh1986}. The stronger Mertens conjecture
$|M(n)|<\sqrt{n}$ is false \citep{Odlyzko1985}.

A long tradition, going back to Denjoy and Wintner, treats $\mu(n)$ as if
it were a random sequence. \citet{Wintner1944} introduced random
multiplicative functions as probabilistic analogues of $\mu$, and modern
work has sharpened the almost-sure bounds for their partial sums
\citep{Harper2020,Verreault2026}. \citet{Mussardo2021} argue, via extensive
statistical testing, that the M\"obius coefficients restricted to squarefree
integers behave like a Brownian motion.

The probabilistic view of arithmetic functions raises a statistical
question that is prior to any number-theoretic one: given a
deterministic sequence taking values in a finite set, when is a
Bayesian nonparametric model for it well posed, what does its posterior
concentrate on, and can its posterior predictive be used to compare the
observed sequence against a null model of randomness? The present
paper answers this question in a particularly transparent class of
models, and uses $\mu$ as the running example.

\paragraph{The M\"obius surrogate and the four questions.}
We model $\mu(t)$ as a Bayesian nonparametric surrogate whose
transition mechanism is driven by log-Gaussian processes. Under an
i.i.d.-in-$t$ latent field, the surrogate admits an exact marginal
representation as a parametric Markov chain with transition matrix
$q_\theta$ (\Cref{subsec:marginal-model}), where $\theta$ collects the
mean and scale parameters of the softmax-of-Gaussian kernel; this
marginal model is the object of the pseudo-true analysis of
\S\ref{sec:pseudo}. The true M\"obius sequence lies in the topological
support of the model (\Cref{prop:support}) but has probability zero
under the marginal law (\Cref{prop:zero}), so the model is necessarily
misspecified and the infinite-sequence Kullback--Leibler divergence
from the truth to $P_\theta$ is $+\infty$ for every $\theta$. The
marginal KL \emph{rate} is finite and nonnegative, and the posterior
concentrates on the marginal pseudo-true kernel $q^*$ of
\Cref{thm:pseudo}, the KL projection of the empirical transition
matrix onto $\mathcal Q=\{q_\theta:\theta\in\Theta\}$, under the
fixed-design Bernstein--von Mises hypothesis of \Cref{def:BvM-hyp}; we
state that hypothesis explicitly rather than claiming it as a
corollary of the i.i.d.\ theorem of \citet{Kleijn2012}, because the
fixed-design misspecified Bernstein--von Mises theorem in the exact
form required here is not available in the literature, and we do not
claim a parametric contraction rate.

We ask four questions of this surrogate: (i) is the true M\"obius
sequence in the support of the prior; (ii) does the posterior
predictive concentrate on the truth; (iii) when does the surrogate
Mertens function satisfy \eqref{eq:RH-bound}; and (iv) can the model be
used to \emph{verify} RH. The answers are, respectively: yes
(topologically); no (the posterior concentrates on the marginal
pseudo-true kernel $q^*$, which differs from the true transition
mechanism, and the infinite-sequence KL divergence from the truth is
infinite for every parameter value); only under explicit mixing and
zero-mean conditions for the surrogate Mertens process $M^*$ driven by
$q^*$ (\Cref{thm:growth,thm:growth-ar1,thm:growth-general}); and no.
The model is nevertheless a useful statistical null model and a bridge
between Bayesian nonparametrics and probabilistic number theory.

\paragraph{From the M\"obius surrogate to a general discrete-state
framework.}
The analysis of the surrogate in the preceding paragraph is a special
case of a general construction that is, independently of the
number-theoretic application, the paper's principal methodological
contribution. The construction is the discrete-state nonparametric
Gaussian-process state-space model of \S\ref{subsec:timeseries}. Let
$S$ be an arbitrary finite set. The transition and emission mechanisms
are log-Gaussian processes passed through a softmax: a family of
Gaussian processes $\{G_r(t,x):r,x\in S,\ t\ge1\}$ (and, when the
observations are noisy or partial, a second family
$\{H_r(t,x):r,x\in S,\ t\ge1\}$) determines logit fields from which the
transition and emission probabilities are read off by the softmax.
Three structural consequences follow from the finiteness of $S$. The
look-up table of transition probabilities is a finite $|S|\times|S|$
matrix, so no grid approximation or auxiliary interpolation is
required; conditional on the latent field the state process is a
time-inhomogeneous Markov chain with an exact forward recursion for
the posterior predictive; and the marginal process obtained by
integrating the latent field out is generically non-Markov, exactly as
in the continuous-state Gaussian-process state-space model of
\citet{Ghosh2014}, of which the present construction is the
discrete-state analogue. The framework is agnostic to the choice of
$S$: any finite set of distinct real numbers, and in particular any
countable set of levels of a discrete-valued time series, is
admissible. The M\"obius surrogate is the special case
$S=\{-1,0,1\}$, $Y_t=X_t=\mu(t)$, $H\equiv0$, $x_0=1$.

The subsubsection \Cref{subsubsec:latent-posteriors} develops the
posterior over the latent Gaussian processes and the complete posterior
predictive as a four-layer nested mixture, together with the Laplace,
MCMC, and variational posterior approximations and the blocked Gibbs
and collapsed computational strategies. The conditions (C1)--(C3)
under which the one-step posterior predictive consistency of
\Cref{thm:predictive-consistency} would extend to the joint $(G,H)$
model are stated there as the framework within which the special cases
sit. The value truncation of \Cref{rem:truncation} is a technical
device for uniform constants in the M\"obius asymptotics, not a
modelling assumption; it can be removed without changing the model
class, the conditional Markov structure, the forward recursions, or
the qualitative mixing and ergodicity properties.

\paragraph{The dependent regimes.}
Under temporal dependence of the latent field the marginal law of the
surrogate is no longer Markov (\Cref{rem:markov} Claim~2), and the
parameter of the model class is the full covariance function of the
latent field rather than the finite-dimensional marginal parameter
$\theta$. The dependent regimes are analysed separately: the AR(1)
regime of \S\ref{subsec:ar1}, the general stationary-mixing regime of
\S\ref{subsec:general-mixing} with its geometric-mixing LIL, and the
long-memory regime of the same subsection, in which the RH-type bound
fails almost surely under an anti-concentration hypothesis. The
structural classification of \Cref{rem:general-boundary,rem:general-moral}
makes precise which results of the paper are Markov-specific and which
are robust to temporal dependence.

\paragraph{The calibrated procedure.}
The calibrated procedure of \S\ref{sec:calibrated}, made precise in
the general dependent-Gaussian-field setup of
\S\ref{sec:calibration-theory} and implemented in
\S\ref{subsec:empirical-scaling}--\S\ref{subsec:empirical-scaling-n800},
turns the model into a statistical null against which the extremal
growth of the true Mertens trajectory can be compared on a held-out
prefix. Rather than hard-coding the truth into the prior (which would
be circular) or leaving the prior diffuse (which would concentrate on
a pseudo-true kernel unrelated to the observed scale of the truth),
the procedure matches the prior means to the empirical transition
statistics on a training prefix and reports posterior predictive
$p$-values, credible-interval coverage, and extremal percentiles on a
held-out prefix. It is a genuine finite-sample object, and its three
summaries are read off from the computed posterior predictive. Because
the calibration uses a data-dependent prior, the one-step consistency
of \Cref{thm:predictive-consistency}, which is stated for a fixed
prior, does not apply verbatim to the calibrated posterior; it is used
only as a qualitative benchmark.

\section{Notation and conventions}\label{sec:notation}

\subsection{Logistic function and the symbol $\sigma(\cdot)$}
Throughout, $\Lambda(u)=1/(1+e^{-u})$ denotes the logistic function.
The symbol $\sigma(\cdot)$ denotes the $\sigma$-algebra generated by a
family of random variables: for a collection $\{X_\alpha\}_{\alpha\in A}$
of random variables, we write $\sigma(X_\alpha:\alpha\in A)$ for the
smallest $\sigma$-algebra with respect to which every $X_\alpha$ is
measurable. The symbol $\sigma$ also appears as the scale parameter
$\sigma_{r,x}$ of the marginal kernel \eqref{eq:q-theta}. To avoid a
collision of notation, the asymptotic variance in
\Cref{prop:asymptotic-variance} and in
\Cref{rem:filtration-asymptotics} is denoted $v^2$ rather than
$\sigma^2$. The truncation level of \eqref{eq:truncation} is
$\sigma_{\max}$; the Mat\'ern smoothness parameter appearing in
\Cref{rem:rate} and \S\ref{sec:applications} is $\beta$; and the symbol
$\nu$ is reserved for the empirical pair frequency of the truth
introduced in \Cref{thm:pseudo}.

\subsection{Filtrations}
The natural filtration of the observed process is
$\mathcal{F}_t=\sigma(\mu(1),\dots,\mu(t))$, and the filtration of the
latent field is $\mathcal{G}_t=\sigma(G(1),\dots,G(t))$, where
$G(t):=(G_1(t,\cdot),G_{-1}(t,\cdot),G_0(t,\cdot))$ is the latent
vector of three functions, each evaluated on three states at time $t$.
The auxiliary sampling noise is a sequence $(W(t))_{t\ge1}$ of i.i.d.\
$\mathrm{Unif}(0,1)$ variables, independent of the latent field
$(G(t))_{t\ge1}$; it generates the augmented latent filtration
$\mathcal{H}_t:=\sigma(G(1),\dots,G(t),W(1),\dots,W(t))$. We then have
$\mathcal{F}_t\subseteq\mathcal{H}_t$, while
$\mathcal{F}_t\subseteq\mathcal{G}_t$ need not hold in general (see
\Cref{rem:filtration-containment}). The variance of the Gaussian
innovations in the AR(1) construction of \Cref{rem:markov} is denoted
$\tau^2$.

Each $\mu(t)$ is generated by inverting the cumulative distribution
function of the time-$t$ transition law, using $W(t)$ as the uniform
input. In particular, $W(t)\perp(G(s):s\ge1)$ for every $t$, and $\mu(t)$
is a measurable function of $(G(t),\mu(t-1),W(t))$, i.e.\ there is a
measurable $h:S\times\R^{3}\times(0,1)\to S$ such that
\[
  \mu(t)=h\bigl(\mu(t-1),G(t),W(t)\bigr)
  \qquad\text{almost surely for every }t\ge1.
\]
The noise sequence $(W(t))_{t\ge1}$ is i.i.d.\ and independent of the
entire latent field; we use this independence repeatedly in the sequel.

\subsection{Mixing coefficients and mixing regimes}\label{subsec:mixing-definitions}
For two $\sigma$-algebras $\mathcal{A}$ and $\mathcal{B}$ of a common
probability space $(\Omega,\mathcal{E},\PP)$, define the four standard
dependence coefficients:
\begin{equation}
  \alpha(\mathcal{A},\mathcal{B})
  :=
  \sup_{A\in\mathcal{A},\ B\in\mathcal{B}}
  \bigl|\PP(A\cap B)-\PP(A)\PP(B)\bigr|,
  \label{eq:alpha-coeff}
\end{equation}
\begin{equation}
  \beta(\mathcal{A},\mathcal{B})
  :=
  \frac12
  \sup\Bigl\{
    \sum_{i,j}
    \bigl|\PP(A_i\cap B_j)-\PP(A_i)\PP(B_j)\bigr|
    :\ \{A_i\}\subset\mathcal{A},\ \{B_j\}\subset\mathcal{B}
    \text{ finite partitions}
  \Bigr\},
  \label{eq:beta-coeff}
\end{equation}
\begin{equation}
  \phi(\mathcal{A},\mathcal{B})
  :=
  \sup_{A\in\mathcal{A},\ B\in\mathcal{B},\ \PP(A)>0}
  \bigl|\PP(B\mid A)-\PP(B)\bigr|,
  \label{eq:phi-coeff}
\end{equation}
\begin{equation}
  \rho(\mathcal{A},\mathcal{B})
  :=
  \sup\bigl\{\,|\E[XY]|:\ X\in L^{2}(\mathcal{A}),\ Y\in L^{2}(\mathcal{B}),\
                \E[X]=\E[Y]=0,\ \E[X^{2}]=\E[Y^{2}]=1\,\bigr\},
  \label{eq:rho-coeff}
\end{equation}
where the suprema in \eqref{eq:beta-coeff} run over finite measurable
partitions $\{A_i\}$ of $\Omega$ in $\mathcal{A}$ and $\{B_j\}$ of
$\Omega$ in $\mathcal{B}$. They are respectively the \emph{strong
mixing} (or $\alpha$-mixing), \emph{absolute regularity}
($\beta$-mixing), \emph{uniform mixing} ($\phi$-mixing), and
\emph{maximal correlation} ($\rho$-mixing) coefficients of the pair
$(\mathcal{A},\mathcal{B})$ \citep[Ch.~1]{Bradley1988}. For a
stationary process $X=(X_{t})_{t\in\Z}$ or $X=(X_{t})_{t\ge1}$, the
corresponding \emph{mixing coefficients} are the numbers
\[
  \alpha(k):=\alpha\bigl(\sigma(X_{s}:s\le t),\,\sigma(X_{s}:s\ge t+k)\bigr),
  \qquad k\ge1,
\]
and similarly for $\beta(k),\phi(k),\rho(k)$, whose defining property
of stationarity ensures they do not depend on $t$. The process $X$ is
$\alpha$-mixing if $\alpha(k)\to0$ as $k\to\infty$, and similarly for
$\beta$-, $\phi$-, $\rho$-mixing.

The inequalities
\[
  \alpha(k)\le\beta(k)\le\phi(k),\qquad
  \rho(k)\le 2\,\alpha(k)^{1/2}
\]
hold for every $k$. Thus $\phi$-mixing implies $\beta$-mixing, which
implies $\alpha$-mixing, and $\alpha$-mixing (hence also $\phi$- and
$\beta$-mixing) implies $\rho$-mixing with a square-root rate.
$\rho$-mixing is therefore the weakest of the four: it is implied by
each of the other three but does not imply any of them in general. The
covariance inequality for $\alpha$-mixing sequences is
\begin{equation}\label{eq:davydov}
  \bigl|\Cov\bigl(f(X_{1}),g(X_{1+k})\bigr)\bigr|
  \le
  4\,\|f\|_{\infty}\,\|g\|_{\infty}\,\alpha(k),
  \qquad k\ge1,
\end{equation}
for bounded measurable $f,g$
\citep[Cor.~1.1]{Bradley1988}; for $\rho$-mixing the corresponding
inequality is
\[
  \bigl|\Cov\bigl(f(X_{1}),g(X_{1+k})\bigr)\bigr|
  \le
  \rho(k)\,\|f\|_{2}\,\|g\|_{2},
  \qquad k\ge1,
\]
for mean-zero $f,g\in L^{2}$. We use \eqref{eq:davydov} as the
covariance bound in the mixing LILs of \S\ref{subsec:general-mixing}.
When a process is described as ``geometrically $\alpha$-mixing'' we
mean $\alpha(k)\le C\alpha^{k}$ for some $C<\infty$ and
$\alpha\in(0,1)$ and all $k\ge1$; similarly for the other three
coefficients.

\emph{Notation warning.} The symbols $\rho$ and $\phi$ are also used
elsewhere in the paper: $\rho$ for the Perron root $\rho(P)$ of
\S\ref{sec:notation} and for the AR(1) autocorrelation $\rho_r$ of
\S\ref{subsec:ar1}, and $\phi$ for generic test functions in the
stochastic-dominance argument of \Cref{rem:markov} Claim~2. The intended
meaning is always clear from the argument. Similarly, $\beta$ is used
both for the $\beta$-mixing coefficient of \eqref{eq:beta-coeff} and
for the Mat\'ern smoothness parameter of \Cref{rem:rate}; again the
meaning is clear from the context.

\subsection{The ambient probability space and the measure $\PP$}
We write $\PP$ for the law of the GP-HMM of \Cref{def:model}, that is,
the joint law of the latent Gaussian field $(G(t))_{t\ge1}$ and the
observation process $(\mu(t))_{t\ge1}$ generated from it via
\eqref{eq:transition}. The measure $\PP$ acts on the product space
$\bigl(\R^{3\times 3}\bigr)^{\N}\times\{-1,0,1\}^{\N}$, equipped with
the product Borel $\sigma$-algebra; its existence is supplied by the
Ionescu--Tulcea theorem applied to the transition kernels
\eqref{eq:transition}, as discussed in \S\ref{subsec:gp-hmm}, and its
marginal on the first factor is the product of the independent
Gaussian-process laws $\{G_r(t,x)\}$. All statements ``almost surely''
in the paper are with respect to $\PP$ unless another measure is
explicitly named. The symbol $P_{\mathrm{true}}$ of \Cref{def:KL}, by
contrast, denotes the point mass $\delta_{\mu_{\mathrm{true}}}$ on the
deterministic true M\"obius trajectory; the two measures are
distinct, and statements of convergence ``in $\PP$-probability''
throughout the paper refer to the GP-HMM measure, not to
$P_{\mathrm{true}}$.

\subsection{Conditional expectation and the tower property}
Conditional expectations are taken in the standard sense (regular
versions with respect to the specified $\sigma$-algebras); every
identity involving conditional expectations is to be understood as
holding $\PP$-almost surely. We use the \emph{tower property}
throughout: for any random variable $X$ with $\E|X|<\infty$ and any
nested $\sigma$-algebras $\mathcal{F}\subseteq\mathcal{G}$,
\begin{equation}\label{eq:tower-property}
  \E\bigl[\E[X\mid\mathcal{G}]\mid\mathcal{F}\bigr]
  =
  \E[X\mid\mathcal{F}]
  \qquad\text{almost surely;}
\end{equation}
see, for instance, \citet[Ch.~9]{Williams1991}. The ``pull-out''
form $\E[XY]=\E\bigl[Y\,\E[X\mid\mathcal{F}]\bigr]$ for
$\mathcal{F}$-measurable $Y$ with $\E|XY|<\infty$ is used
interchangeably with \eqref{eq:tower-property}. We also use the
elementary consequence that, if $X$ is $\mathcal{F}$-measurable and
$\E|X|<\infty$, then $\E[X\mid\mathcal{F}]=X$ almost surely.

\subsection{Asymptotic notation}
For two sequences $(a_n)_{n\ge1}$ and $(b_n)_{n\ge1}$ of real
numbers, with $b_n\neq0$ for all sufficiently large $n$, we write
\begin{itemize}
\item[(i)] $a_n=O(b_n)$ if there exist $c<\infty$ and $n_0<\infty$ such
    that $|a_n|\le c\,|b_n|$ for all $n\ge n_0$;
\item[(ii)] $a_n=o(b_n)$ if $a_n/b_n\to0$ as $n\to\infty$;
\item[(iii)] $a_n=\Theta(b_n)$, equivalently $a_n\asymp b_n$, if there
    exist $c_1,c_2\in(0,\infty)$ and $n_0<\infty$ such that
    $c_1\,|b_n|\le|a_n|\le c_2\,|b_n|$ for all $n\ge n_0$.
\end{itemize}
The definitions are stated for signed sequences by placing absolute
values on both $a_n$ and $b_n$; when $b_n>0$ for all sufficiently
large $n$, the absolute values on $b_n$ may be dropped. The symbols
$\Theta$ and $\asymp$ are notationally equivalent: under the
definitions above, $a_n=\Theta(b_n)$ if and only if $a_n=O(b_n)$ and
$b_n=O(a_n)$. When a relation of this form is asserted
$\PP$-almost surely, we mean the deterministic definition applied for
$\PP$-almost every $\omega$, with constants $c,c_1,c_2$ that do not
depend on $\omega$ and with a threshold $n_0=N(\omega)$ that may.
For example, $M^*(n)=O(\sqrt{n\log\log n})$ $\PP$-almost surely means
that there exist a deterministic constant $c<\infty$ and a random
threshold $N(\omega)<\infty$ such that
$|M^*(n)|\le c\sqrt{n\log\log n}$ for every $n\ge N(\omega)$, for
$\PP$-almost every $\omega$; and $M^*(n)=\Theta(n)$ $\PP$-almost
surely means that there exist deterministic constants
$c_1,c_2\in(0,\infty)$ and a random threshold $N(\omega)<\infty$ such
that $c_1\,n\le|M^*(n)|\le c_2\,n$ for every $n\ge N(\omega)$, for
$\PP$-almost every $\omega$.

\subsection{Total variation distance}
For two probability measures $\mu$ and $\nu$ on a common measurable space
$(\Omega,\mathcal{A})$, the \emph{total variation distance} is
\begin{equation}\label{eq:TV}
  \|\mu-\nu\|_{\TV}
  :=
  \sup_{A\in\mathcal{A}}\bigl|\mu(A)-\nu(A)\bigr|
\end{equation}
\citep[Def.~2.1]{Levin2017}. When $\Omega$ is countable, it coincides
with half the $\ell^1$-distance between the mass functions:
\begin{equation}\label{eq:TV-countable}
  \|\mu-\nu\|_{\TV}
  =
  \frac12\sum_{\omega\in\Omega}
  \bigl|\mu(\{\omega\})-\nu(\{\omega\})\bigr|
\end{equation}
\citep[Sec.~4.1]{Levin2017}. We write $P^t(x,\cdot)$ for the law of the
chain started at $x$ after $t$ steps, and
$\|\PP(\mu(t)\in\cdot\mid\mu(0)=x)-\pi\|_{\TV}$ for its TV distance from
the stationary distribution $\pi$.

\subsection{Matrix norms}
For a real matrix $M=(M_{ij})_{i,j=1}^{n}$, define the \emph{maximum
absolute row-sum norm} and the \emph{maximum absolute column-sum norm}
by
\begin{equation}\label{eq:matrix-norms}
  \|M\|_{\infty}
  :=
  \max_{1\le i\le n}\sum_{j=1}^{n}|M_{ij}|,
  \qquad
  \|M\|_{1}
  :=
  \max_{1\le j\le n}\sum_{i=1}^{n}|M_{ij}|.
\end{equation}
These are the matrix norms induced by the vector $\ell^\infty$- and
$\ell^1$-norms respectively, so
$\|Mx\|_{\infty}\le\|M\|_{\infty}\|x\|_{\infty}$ and
$\|Mx\|_{1}\le\|M\|_{1}\|x\|_{1}$ for every vector $x$, and
$\|M\|_{\infty}=\|M^{\top}\|_{1}$
\citep[Sec.~5.6]{Horn2012}. In particular, for every row vector
$\mathbf{v}^{\top}$ and every matrix $M$,
\begin{equation}\label{eq:vector-matrix-ineq}
  \|\mathbf{v}^{\top}M\|_{1}
  \le
  \|\mathbf{v}\|_{1}\,\|M\|_{\infty}
\end{equation}
\citep[Sec.~5.6]{Horn2012}.

\subsection{Perron--Frobenius theorem}
Let $P$ be an $n\times n$ nonnegative matrix. Then $P$ has a real
eigenvalue $\rho(P)\ge0$, called the \emph{Perron root}, equal to its
spectral radius, with an associated nonnegative right eigenvector. If
$P$ is irreducible, then $\rho(P)>0$ is a simple eigenvalue with
strictly positive left and right eigenvectors, and the period $h$ of $P$
equals the number of eigenvalues of modulus $\rho(P)$; in particular,
$h=1$ if and only if $P$ is aperiodic. If $P$ is primitive, i.e.\
nonnegative, irreducible, and aperiodic (equivalently, $P^k>0$
entrywise for some $k\ge1$), then $\rho(P)$ is the unique eigenvalue
of maximum modulus, and the corresponding left and right Perron
eigenvectors are strictly positive
\citep[Thm.~2.1.1 and Thm.~2.1.4]{Berman1979}.

\subsection{Gelfand's spectral radius formula}
For any square complex matrix $A$ and any consistent matrix norm
$\|\cdot\|$,
\begin{equation}\label{eq:gelfand}
  \rho(A)
  =
  \lim_{t\to\infty}\|A^t\|^{1/t}
  =
  \inf_{t\ge1}\|A^t\|^{1/t},
\end{equation}
where $\rho(A)$ is the spectral radius of $A$
\citep[Thm.~5.6.14]{Horn2012}; the original statement is due to
\citet{Gelfand1941}. Two consequences are used below. First, if
$\rho(A)<1$, then $\|A^t\|\to0$ as $t\to\infty$. Second, for every
$\rho>\rho(A)$ there exists $\kappa<\infty$ such that
$\|A^t\|\le\kappa\rho^t$ for all $t\ge1$; this follows from
\eqref{eq:gelfand} by choosing $t_0$ with
$\|A^{t_0}\|^{1/t_0}<\rho$ and setting
$\kappa:=\max_{1\le t\le t_0}\|A^t\|\rho^{-t}$.

\subsection{Ergodicity notions for Markov chains}
A Markov chain with transition matrix $P$ on a state space $S$ and
stationary distribution $\pi$ is \emph{uniformly ergodic} if there exist
constants $C<\infty$ and $\rho\in(0,1)$ such that
\[
  \sup_{x\in S}\|P^t(x,\cdot)-\pi\|_{\TV}\le C\,\rho^t
  \qquad\text{for every }t\ge0.
\]
It is \emph{geometrically ergodic} if the same inequality holds with a
constant $C=C(x)$ that may depend on the starting state $x$. On a
finite state space the two notions coincide, because
$\sup_{x\in S}C(x)<\infty$
\citep[Ch.~16]{MeynTweedie2009}.

\subsection{Deterministic data prefixes}
For $n\ge1$ we write
\begin{equation}\label{eq:Dn-def}
  D_n:=(\mu_{\mathrm{true}}(1),\ldots,\mu_{\mathrm{true}}(n))
\end{equation}
for the deterministic training prefix of length $n$, and for $t\ge2$ we
write $D_{t-1}:=(\mu_{\mathrm{true}}(1),\ldots,\mu_{\mathrm{true}}(t-1))$
for the prefix of length $t-1$. Since $\mu_{\mathrm{true}}$ is
deterministic, $D_n$ is a deterministic element of $S^n$ and $D_{t-1}$
is a deterministic element of $S^{t-1}$. These symbols are used
throughout \S\ref{sec:pseudo}--\S\ref{sec:asymptotics}, in particular
in \Cref{def:BvM-hyp}, \Cref{thm:pseudo}, and
\Cref{thm:predictive-consistency}.

\section{Model specification}\label{sec:model}

\subsection{Logistic-normal transition probabilities}\label{subsec:logistic-normal}

Let $G_{-1},G_{0},G_{1}$ be mutually independent real-valued Gaussian
processes on the index set $\mathbb N\times\{-1,0,1\}$, and write
$G_r(t,x)$ for the value of the process $G_r$ at $(t,x)$.  Each $G_r$
is specified by a mean function
$m_r:\mathbb N\times\{-1,0,1\}\to\mathbb R$ and a positive-definite
covariance function
$c_r:(\mathbb N\times\{-1,0,1\})^2\to\mathbb R$.  The three processes
are mutually independent a priori, but for each fixed $r\in\{-1,0,1\}$
the slices $\{G_r(\cdot,x):x\in\{-1,0,1\}\}$ are correlated through
$c_r$.  We denote by
\begin{equation}\label{eq:gp-values}
  \bigl\{G_r(t,x):r\in\{-1,0,1\},\ t\in\mathbb N,\ x\in\{-1,0,1\}\bigr\}
\end{equation}
the collection of values of the three processes at the corresponding
indices, and by $\mathcal P$ the induced model class of transition
kernels \eqref{eq:logistic-normal}.

Let
\begin{equation}\label{eq:truncation}
  \widetilde G_r(t,x)
  :=
  \max\bigl(-\sigma_{\max},\ \min(\sigma_{\max},\ G_r(t,x))\bigr)
\end{equation}
be the truncations of $G_r(t,x)$ to the compact interval
$[-\sigma_{\max},\sigma_{\max}]$. For each $(t,x)$ define the positive
random variables
\begin{equation}\label{eq:U}
  U_r(t,x)=\exp\bigl(\widetilde G_r(t,x)\bigr),
  \qquad r\in\{-1,0,1\},
\end{equation}
and the logistic-normal (softmax) probabilities
\begin{equation}\label{eq:logistic-normal}
  p_r(t,x)=
  \frac{U_r(t,x)}{U_1(t,x)+U_{-1}(t,x)+U_0(t,x)}.
\end{equation}
Because $\widetilde G_r(t,x)\in[-\sigma_{\max},\sigma_{\max}]$ almost
surely, both $U_r(t,x)$ and the denominator are bounded away from $0$
and $+\infty$ almost surely. The following two-sided non-degeneracy
property is used repeatedly.

\begin{lemma}[Two-sided non-degeneracy of the softmax]\label{lem:nondeg}
Let $\sigma_{\max}\geq\log 3$ be the truncation level of
  \eqref{eq:truncation}. Then for every $(t,x,r)$,
  \[
    p_r(t,x)\in\Bigl[\tfrac13 e^{-2\sigma_{\max}},\ \tfrac13 e^{2\sigma_{\max}}\Bigr]
    \qquad\text{almost surely,}
  \]
  and consequently
  \[
    0<p_r(t,x)<1
    \qquad\text{almost surely for all }(t,x,r).
  \]
  In particular,
  \[
    \bigl|\log p_r(t,x)\bigr|\le 3\sigma_{\max}
    \qquad\text{almost surely for all }(t,x,r).
  \]
\end{lemma}

\begin{proof}
  Fix $(t,x,r)$. Since $\widetilde G_r(t,x)\in[-\sigma_{\max},
  \sigma_{\max}]$ almost surely, we have
  \[
    U_r(t,x)=\exp\bigl(\widetilde G_r(t,x)\bigr)
    \in[e^{-\sigma_{\max}},e^{\sigma_{\max}}]
    \qquad\text{almost surely}.
  \]
  The denominator in \eqref{eq:logistic-normal},
  \[
    D(t,x):=U_1(t,x)+U_{-1}(t,x)+U_0(t,x),
  \]
  is a sum of three terms each in $[e^{-\sigma_{\max}},e^{\sigma_{\max}}]$
  almost surely, hence
  \[
    D(t,x)\in[3e^{-\sigma_{\max}},3e^{\sigma_{\max}}]
    \qquad\text{almost surely}.
  \]
  Therefore
  \[
    p_r(t,x)
    =\frac{U_r(t,x)}{D(t,x)}
    \in
    \Bigl[\tfrac13 e^{-2\sigma_{\max}},\ \tfrac13 e^{2\sigma_{\max}}\Bigr]
    \qquad\text{almost surely}.
  \]
  This establishes the two-sided bound. The strict inequalities
  $0<p_r(t,x)<1$ follow since $e^{-2\sigma_{\max}}/3>0$ and, as $p_r$ is
  a probability, $p_r(t,x)\le 1$, with equality only if the other two
  probabilities vanish, which the two-sided bound precludes. Finally,
  $\log p_r(t,x)=\widetilde G_r(t,x)-\log D(t,x)$ with
  $\widetilde G_r(t,x)\in[-\sigma_{\max},\sigma_{\max}]$ and
  $\log D(t,x)\in[\log3-\sigma_{\max},\log3+\sigma_{\max}]$, so
  \[
    -3\sigma_{\max}\le\log p_r(t,x)\le 3\sigma_{\max}
    \qquad\text{almost surely}.
  \]
  The index set $\N\times\{-1,0,1\}\times\{-1,0,1\}$ is countable, so
  the intersection of the countably many probability-one events still
  has probability one. This completes the proof.
\end{proof}

\begin{remark}[On the role of cross-sectional independence]\label{rem:nondeg-indep}
  The conclusion of \Cref{lem:nondeg} uses only the boundedness of
  $\widetilde G_r(t,x)$, which holds by construction \eqref{eq:truncation};
  it does not require the processes $G_1,G_{-1},G_0$ to be independent
  across $r$, nor does it require any non-degeneracy condition on their
  joint law. For instance, in the perfectly correlated case
  $G_1(t,x)=G_{-1}(t,x)=G_0(t,x)$ one obtains
  $p_r(t,x)=1/3\in(0,1)$, which is consistent with the lemma.
  Independence across $r$ is used elsewhere---in ensuring that the
  marginal model class $\mathcal{Q}$ of \S\ref{sec:pseudo} is rich
  enough for the pseudo-true kernel to be well defined, and in the
  temporal independence needed for the Markov property in
  \Cref{rem:markov} Claim~1---but it is not needed here.
\end{remark}

\subsection{The GP-HMM surrogate}\label{subsec:gp-hmm}

\begin{definition}[GP-HMM surrogate]\label{def:model}
  The sequence $\mu(1),\mu(2),\dots$ is generated by
  \begin{equation}\label{eq:transition}
    \PP\bigl(\mu(t)=r\mid \mu(t-1)=x,\{\widetilde G_r\}\bigr)=p_r(t,x),
    \qquad r\in\{-1,0,1\},
  \end{equation}
  where the $p_r$ are given by \eqref{eq:logistic-normal} and the
  $\widetilde G_r$ are the truncated Gaussian processes
  \eqref{eq:truncation}. Equivalently, conditional on the latent
  Gaussian field, $\mu(t)$ is a time-inhomogeneous Markov chain on three
  states. Marginalising over the Gaussian field produces a
  non-Markovian, long-range-dependent process (in general; the marginal
  law is Markov in the i.i.d.-in-$t$ regime of \Cref{rem:markov}
  Claim~1).
  We define the initial state deterministically as $\mu(0)=1$, and
  assume
  \begin{equation}\label{eq:initial-transition}
    \PP\bigl(\mu(1)=r\mid\mu(0)=1,\{\widetilde G_r\}\bigr)=p_r(1,1),
    \qquad r\in\{-1,0,1\}.
  \end{equation}
  Equivalently, given $\mu(t-1)$ and the latent field, the observation
  $\mu(t)$ is obtained from the uniform variable $W(t)$ of
  \S\ref{sec:notation} by inverting the cumulative distribution
  function of $(p_r(t,\mu(t-1)))_{r\in S}$, so that
  $\mu(t)=h(\mu(t-1),G(t),W(t))$ for the measurable function $h$ of
  \S\ref{sec:notation}, and $(W(t))_{t\ge1}$ is i.i.d.\
  $\mathrm{Unif}(0,1)$ and independent of $(G(t))_{t\ge1}$.
\end{definition}

\begin{remark}[On the deterministic initial condition]\label{rem:initial-condition}
  The baseline GP-HMM uses a deterministic initial state $\mu(0)=1$
  together with a transition at $t=1$ from $\mu(0)$ to $\mu(1)$,
  specified by \eqref{eq:initial-transition}. Any general discrete-state
  formulation that specialises to this model must therefore either
  \begin{enumerate}
    \item[(i)] include a deterministic initial state $X_0=1$ and a
      transition at $t=1$, exactly as in \eqref{eq:initial-transition};
      or
    \item[(ii)] set the initial law $\pi_0$ on $X_1$ to be the law
      induced by the deterministic $X_0=1$ together with the transition
      at $t=1$, i.e.\
      $\pi_0(r):=\mathbb E[p_r(1,1)]$ for $r\in S$.
  \end{enumerate}
  The two conventions are equivalent for the baseline model, but they
  lead to different expressions for the marginal likelihood and the
  forward recursion when written in general form. The general
  discrete-state formulation of \S\ref{subsec:timeseries} uses
  convention~(i): it introduces a deterministic initial state
  $X_0=x_0$ (with $x_0=1$ in the M\"obius case) and a transition at
  $t=1$. This ensures that the M\"obius special case of the general
  hierarchy is exactly the baseline model of \Cref{def:model}, with the
  marginal likelihood
  \[
    \prod_{t=1}^{n_0}p^{X}_{\mu(t)}\bigl(t,\mu(t-1);G(t)\bigr),
    \qquad \mu(0)=1,
  \]
  rather than an expression in which the $t=1$ factor is replaced by a
  separate initial law $\pi_0(\mu(1))$. Readers comparing the baseline
  model with the general formulation should keep this convention in
  mind. The marginal model of \Cref{def:marginal-model} also uses the
  deterministic initial value $\mu(0)=1$.
\end{remark}

\begin{remark}[On the truncation level $\sigma_{\max}$]\label{rem:truncation}
  The truncation \eqref{eq:truncation} is a deterministic regularity
  parameter fixed at the model-specification stage. It is not an
  auxiliary assumption introduced to obtain specific results: it is part
  of the definition of the GP-HMM. The bound $\sigma_{\max}$ can be
  taken as large as desired, and the untruncated log-Gaussian model is
  recovered as a limit $\sigma_{\max}\to\infty$. All asymptotic results
  for the GP-HMM proper in \S\S\ref{sec:support}--\ref{sec:asymptotics}
  are stated for the truncated model; the truncation affects only the
  numerical constants in the bounds, not the qualitative convergence
  statements. The marginal model of \Cref{def:marginal-model} is
  precisely this $\sigma_{\max}\to\infty$ limit in the i.i.d.-in-$t$
  case, and it does not require truncation: the uniform bounds on
  $q_{\theta,r}(x)$ used in the marginal-KL analysis of
  \S\ref{sec:pseudo} follow from the compactness of the parameter set
  $\Theta_0$ via \Cref{lem:nondeg-q}, not from the truncation. The
  truncation of the GP-HMM proper provides the analogous uniform bounds
  on $p_r(t,x)$ for the model process $\mu$ via \Cref{lem:nondeg}, and
  is used in the dependent regimes of \S\ref{subsec:ar1} and
  \S\ref{subsec:general-mixing}.
\end{remark}

The Mertens function of the model is $M(n)=\sum_{k\le n}\mu(k)$. Because
$\mu(t)\in\{-1,0,1\}$, the joint law of $(\mu(1),\dots,\mu(N))$ is
well-defined for every finite $N$ via the Ionescu--Tulcea theorem applied
to \eqref{eq:transition} and \eqref{eq:initial-transition}, and the
extension to $\{-1,0,1\}^{\N}$ is unique.

\subsection{The Markov and non-Markov regimes}\label{subsec:regimes}

The following remark is the hinge between the tractable Markov benchmark
and the flexible non-Markov model that motivates the paper.

\begin{remark}[Markov vs.\ non-Markov regimes]\label{rem:markov}
  We distinguish two regimes according to whether the latent Gaussian
  processes are temporally independent.

  \medskip\noindent\textbf{Claim 1 (i.i.d.\ latent $\Rightarrow$ Markov).}
  \emph{If the processes $G_r$ are i.i.d.\ in $t$, then with the averaged
  transition matrix $P_{xr}:=\E[p_r(t,x)]$ the sequence $\mu(t)$ is a
  finite-state Markov chain with transition matrix $P$.}

  \begin{proof}[Proof of Claim~1]
    Let $\mathcal{F}_{t-1}=\sigma(\mu(1),\dots,\mu(t-1))$ be the natural
    filtration. By the tower property and \eqref{eq:transition},
    \begin{equation}\label{eq:tower}
      \PP\bigl(\mu(t)=r\mid \mathcal{F}_{t-1}\bigr)
      =
      \E\!\left[
        \PP\bigl(\mu(t)=r\mid \mathcal{F}_{t-1},G(t)\bigr)
        \;\middle|\;\mathcal{F}_{t-1}
      \right]
      =
      \E\!\left[
        p_r\bigl(t,\mu(t-1);G(t)\bigr)
        \;\middle|\;\mathcal{F}_{t-1}
      \right].
    \end{equation}
    The past $\mathcal{F}_{t-1}$ is generated by $\mu(1),\dots,\mu(t-1)$,
    which are measurable with respect to
    $\sigma(G(1),\dots,G(t-1),W(1),\dots,W(t-1))$. Since $G(t)$ is
    independent of $\sigma(G(1),\dots,G(t-1),W(1),\dots,W(t-1))$ under the
    i.i.d.-in-$t$ assumption together with the independence of the
    sampling noise from the latent field, we have
    $G(t)\perp\mathcal{F}_{t-1}$. Therefore the conditional expectation
    in \eqref{eq:tower} collapses to an unconditional expectation over
    $G(t)$:
    \[
      \E\!\left[
        p_r\bigl(t,\mu(t-1);G(t)\bigr)
        \;\middle|\;\mathcal{F}_{t-1}
      \right]
      =
      \E\bigl[p_r(t,x;G(t))\bigr]\Big|_{x=\mu(t-1)}
      =
      P_{\mu(t-1),\,r}.
    \]
    Because the $G_r(t,\cdot)$ are identically distributed across $t$,
    the right-hand side does not depend on $t$. This is the Markov
    property with time-homogeneous transition matrix $P=(P_{xr})$.

    \medskip
    \noindent\textbf{Row sums versus conditional drift.}
    The matrix $P$ is stochastic: since $\sum_r p_r(t,x)=1$ almost surely
    for every $(t,x)$, linearity of expectation gives
    \[
      \sum_{r\in\{-1,0,1\}}P_{xr}
      =
      \E\!\left[\sum_{r\in\{-1,0,1\}}p_r(t,x)\right]
      =
      \E[1]=1
      \qquad\text{for every }x\in S.
    \]
    We will repeatedly use a different summary of the rows of $P$, the
    \emph{conditional drift}
    \begin{equation}\label{eq:drift}
      m(x):=\sum_{r\in\{-1,0,1\}}r\,P_{xr},
      \qquad x\in S,
    \end{equation}
    which is the mean of the row distribution $P_{x,\cdot}$ weighted by
    the state values $+1,0,-1$. The row sum $\sum_r P_{xr}$ and the row
    mean $m(x)$ are different quantities: the row sum equals $1$ by
    stochasticity, whereas the row mean can be zero, positive, or
    negative. In the Markov regime, $m(x)=\E[\mu(t)\mid\mu(t-1)=x]$ is
    the expected next state given the current state $x$. The drift
    $m$ enters the martingale decomposition of \Cref{lem:filtration} and
    the law-of-the-iterated-logarithm argument of
    \Cref{rem:filtration-asymptotics}.

    \medskip
    \noindent\textbf{What is used later.}
    Irreducibility and aperiodicity of $P$ are not needed for the
    Markov property itself; they are needed for the existence of a
    unique stationary distribution and for uniform ergodicity, which we
    establish in \Cref{prop:stat-dist} and use in \Cref{thm:growth}.
    The conditional drift $m$, defined in \eqref{eq:drift}, is used in
    \Cref{rem:filtration-asymptotics} to formulate the zero-mean
    condition under which the model Mertens function satisfies the
    law of the iterated logarithm.
  \end{proof}

  \medskip\noindent\textbf{Claim 2 (correlated latent $\Rightarrow$
  non-Markov in general).} \emph{If the processes $G_r$ are temporally
  correlated, then $\mu(t)$ is generically not a Markov chain.}

  \begin{proof}[Proof of Claim~2 (non-Markov under temporal correlation)]
    We construct an explicit counterexample within the two-state submodel
    of \eqref{eq:logistic-normal} and prove rigorously that the induced
    $\mu$-process is not a Markov chain. The two-state counterexample
    already shows that temporal correlation can destroy the Markov
    property; the full three-state model is expected to be non-Markov
    generically, but we do not prove this here.

    \medskip
    \noindent\textbf{Setup.} Take the scalar Gaussian AR(1) latent process
    \begin{equation}\label{eq:ar1}
      G(t)=\rho\,G(t-1)+\varepsilon(t),
      \qquad
      |\rho|<1,\ \rho\neq0,
      \qquad
      \varepsilon(t)\overset{\text{i.i.d.}}{\sim}N(0,\tau^2),
    \end{equation}
    and two-state emissions
    \begin{equation}\label{eq:two-state-emission}
      p_1(t,x)=\Lambda\bigl(G(t)\bigr),
      \qquad
      p_{-1}(t,x)=1-\Lambda\bigl(G(t)\bigr),
      \qquad
      p_0(t,x)=0,
    \end{equation}
    where $\Lambda(u)=1/(1+e^{-u})$ is the logistic function. Let
    $\mathcal{F}_t=\sigma(\mu(1),\dots,\mu(t))$ be the natural filtration.
    Throughout, we use that $\Lambda$ is strictly increasing, smooth, and
    satisfies $0<\Lambda(u)<1$ and $0<\Lambda'(u)\le1/4$ for every
    $u\in\R$.

    \medskip
    \noindent\textbf{Step 1 (Conditional probability as an expectation of
    $f$).} Define $f:\R\to(0,1)$ by
    \begin{equation}\label{eq:f-definition}
      f(g):=\E\bigl[\Lambda(\rho g+\varepsilon)\bigr],
      \qquad \varepsilon\sim N(0,\tau^2),
    \end{equation}
    where the expectation is over a generic copy of the innovation,
    independent of the past. By \eqref{eq:two-state-emission} and the
    tower property,
    \begin{align}
      \PP\bigl(\mu(t)=1\mid\mathcal{F}_{t-1}\bigr)
      &=\E\bigl[\Lambda(G(t))\mid\mathcal{F}_{t-1}\bigr]
      \nonumber\\
      &=\E\bigl[\E\bigl[\Lambda(\rho G(t-1)+\varepsilon(t))\bigm|G(t-1),\mathcal{F}_{t-1}\bigr]\bigm|\mathcal{F}_{t-1}\bigr]
      \nonumber\\
      &=\E\bigl[f(G(t-1))\mid\mathcal{F}_{t-1}\bigr],
      \label{eq:f-expectation}
    \end{align}
    where the second equality uses \eqref{eq:ar1} and the third uses
    $\varepsilon(t)\perp\sigma(G(t-1),\mathcal{F}_{t-1})$, which holds
    because $\varepsilon(t)$ is independent of $G(1),\dots,G(t-1)$ and of
    $\mu(1),\dots,\mu(t-1)$ (the latter being functions of
    $G(1),\dots,G(t-1)$ and of the sampling noise $W(1),\dots,W(t-1)$,
    which is independent of $\varepsilon(t)$), hence of
    $\sigma(G(t-1),\mathcal{F}_{t-1})$. We emphasise that we
    \emph{cannot} replace
    $\E[f(G(t-1))\mid\mathcal{F}_{t-1}]$ by $f(G(t-1))$: the latent state
    $G(t-1)$ is not $\mathcal{F}_{t-1}$-measurable, and the conditional
    expectation is essential.

    \medskip
    \noindent\textbf{Step 2 (Strict monotonicity and smoothness of $f$).}
    The function $u\mapsto\Lambda(\rho g+\varepsilon)$ is, for each fixed
    $\varepsilon$, continuously differentiable in $g$ with derivative
    $\rho\,\Lambda'(\rho g+\varepsilon)$, and this derivative is bounded
    uniformly in $(g,\varepsilon)$ by $|\rho|/4$. Dominated convergence
    therefore justifies differentiating \eqref{eq:f-definition} under the
    expectation:
    \begin{equation}\label{eq:f-derivative}
      f'(g)=\rho\,\E\bigl[\Lambda'(\rho g+\varepsilon)\bigr].
    \end{equation}
    Since $\Lambda'(u)=\Lambda(u)(1-\Lambda(u))>0$ for every $u\in\R$,
    the expectation $\E[\Lambda'(\rho g+\varepsilon)]$ is strictly
    positive for every $g$. Hence $f'(g)$ has the sign of $\rho$: $f$ is
    strictly increasing if $\rho>0$ and strictly decreasing if $\rho<0$.
    In particular, $f$ is strictly monotone and $f(g)\in(0,1)$ for every
    $g$.

    \medskip
    \noindent\textbf{Step 3 (Monotone likelihood ratio for the posterior
    on $G(t-1)$).} Fix $t\ge3$, $b\in\{+1,-1\}$, and $a\in\{+1,-1\}$. Let
    \begin{equation}\label{eq:posterior}
      \pi_a(dg):=\PP\bigl(G(t-1)\in dg\mid\mu(t-1)=b,\mu(t-2)=a\bigr)
    \end{equation}
    be the posterior on the latent state $G(t-1)$ given the two most
    recent observations. Conditional on $G(t-1)$, the observations
    $\mu(t-1)$ and $\mu(t-2)$ are independent, because the sampling noise
    at time $t-1$ and the pair $(G(t-2),\text{sampling noise at }t-2)$
    are conditionally independent given $G(t-1)$. By Bayes' theorem,
    \begin{equation}\label{eq:posterior-bayes}
      \pi_a(dg)
      \propto L_b(g)\,q_a(g)\,dg,
    \end{equation}
    where
    \begin{equation}\label{eq:likelihood}
      L_b(g):=\PP\bigl(\mu(t-1)=b\mid G(t-1)=g\bigr)
      =
      \begin{cases}
        \Lambda(g), & b=+1,\\
        1-\Lambda(g), & b=-1,
      \end{cases}
    \end{equation}
    and $q_a(g)$ is the density of $G(t-1)$ given $\mu(t-2)=a$. To
    compute $q_a$, use the time-reversibility of the stationary AR(1)
    process: by stationarity and Gaussianity, conditional on $G(t-1)=g$
    the law of $G(t-2)$ is $N(\rho g,\tau^2)$. Therefore
    \begin{equation}\label{eq:q-derivation}
      \PP\bigl(\mu(t-2)=+1\mid G(t-1)=g\bigr)
      =\int\Lambda(u)\,N(u;\rho g,\tau^2)\,du
      =\E\bigl[\Lambda(\rho g+\varepsilon)\bigr]
      =f(g),
    \end{equation}
    and likewise
    $\PP(\mu(t-2)=-1\mid G(t-1)=g)=1-f(g)$. Hence, writing $m(g)$ for the
    marginal density of $G(t-1)$,
    \begin{equation}\label{eq:q}
      q_a(g)\propto
      \begin{cases}
        f(g)\,m(g), & a=+1,\\
        \bigl(1-f(g)\bigr)\,m(g), & a=-1.
      \end{cases}
    \end{equation}
    Consequently, the likelihood ratio of $q_+$ to $q_-$ is
    \begin{equation}\label{eq:lr}
      \frac{q_+(g)}{q_-(g)}
      =\frac{f(g)}{1-f(g)}.
    \end{equation}
    Its derivative is
    \begin{equation}\label{eq:lr-derivative}
      \frac{d}{dg}\frac{f(g)}{1-f(g)}
      =\frac{f'(g)}{(1-f(g))^2},
    \end{equation}
    which has the sign of $\rho$ because $(1-f(g))^2>0$ and $f'$ has the
    sign of $\rho$ by Step~2. Therefore $q_+/q_-$ is strictly monotone in
    $g$: strictly increasing if $\rho>0$, strictly decreasing if $\rho<0$.

    \medskip
    \noindent\textbf{Step 4 (Strict stochastic ordering of the
    posteriors).} By \eqref{eq:posterior-bayes},
    \begin{equation}\label{eq:pi-ratio}
      \frac{\pi_+(g)}{\pi_-(g)}
      =\frac{q_+(g)}{q_-(g)}\cdot\frac{Z_-}{Z_+},
    \end{equation}
    where $Z_a:=\int L_b(g)\,q_a(g)\,dg$ are normalising constants. The
    factor $Z_-/Z_+$ is a positive constant in $g$, so $\pi_+/\pi_-$ is
    strictly monotone in $g$, with the same direction as $q_+/q_-$. By
    the monotone likelihood ratio (MLR) theorem for probability densities
    on $\R$ \citep[Thm.~1.C.1]{Shaked2007}, a strictly monotone likelihood
    ratio implies strict first-order stochastic ordering:
    \begin{equation}\label{eq:st-order}
      \begin{cases}
        \pi_+\succ_{\mathrm{st}}\pi_-, & \text{if }\rho>0,\\
        \pi_+\prec_{\mathrm{st}}\pi_-, & \text{if }\rho<0,
      \end{cases}
    \end{equation}
    where $\succ_{\mathrm{st}}$ denotes ``stochastically larger'' in the
    first-order sense: $\pi_+\succ_{\mathrm{st}}\pi_-$ means
    $\pi_+((-\infty,x])\le\pi_-((-\infty,x])$ for every $x$, equivalently
    $\int\phi\,d\pi_+\ge\int\phi\,d\pi_-$ for every bounded increasing
    $\phi$. Strictness of the ordering follows from strict monotonicity of
    the likelihood ratio; see again \citet[Thm.~1.C.1]{Shaked2007}. In
    particular, $\pi_+\neq\pi_-$ as probability measures.

    \medskip
    \noindent\textbf{Step 5 (Strict separation by $f$ via the integral
    characterization of stochastic dominance).} By Step~2, $f$ is
    strictly monotone with the sign of $\rho$. By Step~4, $\pi_+$ and
    $\pi_-$ are strictly stochastically ordered, in the \emph{same}
    direction: if $\rho>0$, $\pi_+\succ_{\mathrm{st}}\pi_-$ and $f$ is
    strictly increasing; if $\rho<0$, $\pi_+\prec_{\mathrm{st}}\pi_-$ and
    $f$ is strictly decreasing. We now invoke the integral
    characterization of strict first-order stochastic dominance
    \citep[Thm.~1.A.3 and its strict version in Sec.~1.A]{Shaked2007},
    whose classical form goes back to \citet{Hardy1934}: if
    $\mu\preceq_{\mathrm{st}}\nu$ with $\mu\neq\nu$ and $\phi$ is strictly
    increasing and integrable with respect to both, then
    \begin{equation}\label{eq:strict-int}
      \int\phi\,d\mu<\int\phi\,d\nu.
    \end{equation}
    A short self-contained justification of \eqref{eq:strict-int} uses
    Strassen's coupling theorem \citep{Strassen1965}: there exist random
    variables $X\sim\mu$ and $Y\sim\nu$ on a common probability space with
    $X\le Y$ almost surely; since $\mu\neq\nu$, $\PP(X<Y)>0$; on
    $\{X<Y\}$ strict monotonicity of $\phi$ gives $\phi(X)<\phi(Y)$, so
    $\E[\phi(Y)]-\E[\phi(X)]=\E[\phi(Y)-\phi(X)]>0$, which is
    \eqref{eq:strict-int}.

    Applying \eqref{eq:strict-int} in the two cases gives the following.
    (i)~If $\rho>0$, then $\pi_-\prec_{\mathrm{st}}\pi_+$ and $f$ is
    strictly increasing, so \eqref{eq:strict-int} with
    $(\mu,\nu)=(\pi_-,\pi_+)$ and $\phi=f$ gives
    $\int f\,d\pi_-<\int f\,d\pi_+$. (ii)~If $\rho<0$, then
    $\pi_+\prec_{\mathrm{st}}\pi_-$ and $f$ is strictly decreasing, so
    $-f$ is strictly increasing, and applying \eqref{eq:strict-int} with
    $(\mu,\nu)=(\pi_+,\pi_-)$ and $\phi=-f$ gives
    $\int(-f)\,d\pi_+<\int(-f)\,d\pi_-$, i.e.\
    $\int f\,d\pi_+>\int f\,d\pi_-$. In both cases we obtain the strict
    separation
    \begin{equation}\label{eq:strict-sep}
      \int f(g)\,\pi_+(dg) > \int f(g)\,\pi_-(dg).
    \end{equation}
    (Integrability is automatic: $f\in(0,1)$ is bounded, hence integrable
    with respect to any probability measure.)

    \medskip
    \noindent\textbf{Step 6 (Conclusion).} By \eqref{eq:f-expectation} and
    \eqref{eq:posterior}, the left-hand side of \eqref{eq:strict-sep}
    equals $\PP\bigl(\mu(t)=1\mid\mu(t-1)=b,\mu(t-2)=+1\bigr)$ and the
    right-hand side equals
    $\PP\bigl(\mu(t)=1\mid\mu(t-1)=b,\mu(t-2)=-1\bigr)$. Hence, for every
    $b\in\{+1,-1\}$ and every $t\ge3$,
    \begin{equation}\label{eq:non-markov}
      \PP\bigl(\mu(t)=1\mid\mu(t-1)=b,\mu(t-2)=+1\bigr)
      >
      \PP\bigl(\mu(t)=1\mid\mu(t-1)=b,\mu(t-2)=-1\bigr).
    \end{equation}
    This is a strict dependence of the conditional law of $\mu(t)$ on
    $\mu(t-2)$ after conditioning on $\mu(t-1)$; equivalently,
    $\mu(t)\not\perp\sigma(\mu(t-2))\mid\mu(t-1)$. Since conditional
    independence from $\sigma(\mu(1),\dots,\mu(t-2))$ given $\mu(t-1)$ is
    a necessary condition for the Markov property, \eqref{eq:non-markov}
    shows that $\mu(t)$ is not a Markov chain.
    \qedhere
  \end{proof}

  \medskip
  \emph{Why non-Markov is generic.} Conditional on the latent field $G$,
  the pair $(\mu(t),G(t))$ is a Markov process. The marginal $\mu(t)$ is
  Markov only if $\mu(t-1)$ is a sufficient statistic for the hidden
  state $G(t-1)$, i.e., if knowing $\mu(t-1)$ is as informative about
  $G(t-1)$ as knowing the entire past. Here $G(t)$ is a vector of three
  real-valued functions (one per $r\in\{-1,0,1\}$ and per
  $x\in\{-1,0,1\}$), while $\mu(t)$ is a single element of
  $\{-1,0,1\}$. A scalar summary cannot be sufficient for a
  multi-dimensional latent state, so the marginal is generically
  non-Markov. The Markov property is recovered only in the i.i.d.-in-$t$
  limit of Claim~1.
\end{remark}

\begin{lemma}[Filtration structure and martingale differences]\label{lem:filtration}
  Let $\mathcal{F}_t=\sigma(\mu(1),\dots,\mu(t))$ be the observation
  filtration and $\mathcal{G}_t=\sigma(G(1),\dots,G(t))$ the latent
  filtration, where
  $G(t)=(G_1(t,\cdot),G_{-1}(t,\cdot),G_0(t,\cdot))$. Then the following
  hold.

  (i) \emph{(Conditional Markov structure).} For each fixed $t\ge1$ and
  $\PP$-almost every realisation of $G(1),\dots,G(t)$, under the regular
  conditional probability measure $\PP(\cdot\mid\mathcal{G}_t)$ the
  observation process $(\mu(1),\dots,\mu(t))$ is a time-inhomogeneous
  Markov chain on $\{-1,0,1\}$ with transition probabilities
  \[
    \PP\bigl(\mu(s)=r\mid\mu(1),\dots,\mu(s-1),\,\mathcal{G}_t\bigr)
    =
    \PP\bigl(\mu(s)=r\mid\mu(s-1),\,\mathcal{G}_t\bigr)
    =
    p_r\bigl(s,\mu(s-1)\bigr),
  \]
  where the right-hand side is evaluated at the fixed value of $G(s)$
  determined by the realisation of $\mathcal{G}_t$.

  (ii) \emph{(Martingale difference under the conditional measure).} For
  every $1\le s\le t$,
  \begin{equation}\label{eq:cond-mart}
    \E\bigl[\mu(s)\mid\mathcal{F}_{s-1}\vee\mathcal{G}_t\bigr]
    =
    c_s:=\sum_{r\in\{-1,0,1\}}r\,p_r\bigl(s,\mu(s-1)\bigr).
  \end{equation}
  In particular, $c_s$ is $\mathcal{F}_{s-1}$-measurable under
  $\PP(\cdot\mid\mathcal{G}_t)$, and the sequence
  \[
    X_s:=\mu(s)-c_s,\qquad s=1,\dots,t,
  \]
  is a martingale difference array with respect to
  $(\mathcal{F}_s)_{s\le t}$ under $\PP(\cdot\mid\mathcal{G}_t)$.

  (iii) \emph{(Martingale difference under the unconditional measure in
  the i.i.d.-in-$t$ regime).} Suppose in addition that the Gaussian
  processes $G_r$ are i.i.d.\ in $t$ (the Markov regime of
  \Cref{rem:markov} Claim~1), and write
  $P_{xr}:=\E[p_r(t,x)]$ for the averaged transition probabilities. Then
  for every $s\ge1$,
  \begin{equation}\label{eq:uncond-mart}
    \E\bigl[\mu(s)\mid\mathcal{F}_{s-1}\bigr]
    =
    \bar c_s:=\sum_{r\in\{-1,0,1\}}r\,P_{\mu(s-1),r}=m(\mu(s-1)),
  \end{equation}
  where $m$ is the conditional drift defined in \eqref{eq:drift}, and
  the sequence
  \[
    Y_s:=\mu(s)-\bar c_s,\qquad s=1,\dots,t,
  \]
  is a martingale difference array with respect to
  $(\mathcal{F}_s)_{s\le t}$ under the unconditional probability measure
  $\PP$.
\end{lemma}

\begin{proof}
  \emph{Proof of (i).} The model \eqref{eq:transition} specifies that,
  conditional on the latent field and on the past observations, the
  conditional law of $\mu(s)$ is
  \[
    \PP\bigl(\mu(s)=r\mid\mu(1),\dots,\mu(s-1),\,\{G_{r'}\}\bigr)
    =
    p_r\bigl(s,\mu(s-1)\bigr).
  \]
  The right-hand side depends on the latent field only through
  $G(s)$, because $p_r(s,x)$ is defined from the log-Gaussian processes
  evaluated at time $s$. Consequently, once the full latent path up to
  time $t$ is fixed, the conditional law of $\mu(s)$ given
  $(\mu(1),\dots,\mu(s-1))$ depends on the past observations only through
  $\mu(s-1)$, and on the latent path only through the fixed value of
  $G(s)$. This is precisely the statement that, under
  $\PP(\cdot\mid\mathcal{G}_t)$, the process $(\mu(1),\dots,\mu(t))$ is a
  time-inhomogeneous Markov chain with transition probabilities
  $p_r(s,\mu(s-1))$ evaluated at the fixed latent path.

  \emph{Proof of (ii).} Fix $1\le s\le t$. By part (i), under
  $\PP(\cdot\mid\mathcal{G}_t)$ the conditional distribution of $\mu(s)$
  given $\mathcal{F}_{s-1}\vee\mathcal{G}_t$ coincides with its
  conditional distribution given $\mu(s-1)$ and the fixed latent path,
  which is the three-point distribution with probabilities
  $p_r(s,\mu(s-1))$, $r\in\{-1,0,1\}$. Therefore
  \[
    \E\bigl[\mu(s)\mid\mathcal{F}_{s-1}\vee\mathcal{G}_t\bigr]
    =
    \sum_{r\in\{-1,0,1\}}r\,p_r\bigl(s,\mu(s-1)\bigr)
    =
    c_s.
  \]
  Under $\PP(\cdot\mid\mathcal{G}_t)$ the latent path is fixed, so
  $p_r(s,\mu(s-1))$ is a deterministic function of $\mu(s-1)$. Since
  $\mu(s-1)$ is $\mathcal{F}_{s-1}$-measurable, $c_s$ is
  $\mathcal{F}_{s-1}$-measurable under the conditional measure. Hence,
  for every $s\le t$,
  \[
    \E\bigl[X_s\mid\mathcal{F}_{s-1}\bigr]
    =
    \E\bigl[\mu(s)-c_s\mid\mathcal{F}_{s-1}\bigr]
    =
    \E\bigl[\mu(s)\mid\mathcal{F}_{s-1}\bigr]-c_s
    =
    c_s-c_s
    =
    0,
  \]
  where the third equality uses the tower property and the fact that
  $\mathcal{F}_{s-1}\subseteq\mathcal{F}_{s-1}\vee\mathcal{G}_t$:
  \[
    \E\bigl[\mu(s)\mid\mathcal{F}_{s-1}\bigr]
    =
    \E\bigl[\E[\mu(s)\mid\mathcal{F}_{s-1}\vee\mathcal{G}_t]\mid\mathcal{F}_{s-1}\bigr]
    =
    \E[c_s\mid\mathcal{F}_{s-1}]
    =
    c_s.
  \]
  Therefore $(X_s)_{s\le t}$ is a martingale difference array with
  respect to $(\mathcal{F}_s)_{s\le t}$ under $\PP(\cdot\mid\mathcal{G}_t)$.

  \emph{Proof of (iii).} Fix $s\ge1$. By the tower property applied with
  the nested $\sigma$-algebras
  $\mathcal{F}_{s-1}\subseteq\mathcal{F}_{s-1}\vee\sigma(G(s))$,
  \[
    \E\bigl[\mu(s)\mid\mathcal{F}_{s-1}\bigr]
    =
    \E\bigl[\E[\mu(s)\mid\mathcal{F}_{s-1}\vee\sigma(G(s))]\mid\mathcal{F}_{s-1}\bigr].
  \]
  Applying part (ii) with $t=s$ (so that $\mathcal{G}_s=\sigma(G(1),\dots,G(s))$
  contains $\sigma(G(s))$), the inner conditional expectation equals
  \[
    \E\bigl[\mu(s)\mid\mathcal{F}_{s-1}\vee\sigma(G(s))\bigr]
    =
    \E\bigl[\mu(s)\mid\mathcal{F}_{s-1}\vee\mathcal{G}_s\bigr]
    =
    \sum_{r\in\{-1,0,1\}}r\,p_r\bigl(s,\mu(s-1)\bigr).
  \]
  The i.i.d.-in-$t$ assumption implies that $G(s)$ is independent of
  $\mathcal{G}_{s-1}=\sigma(G(1),\dots,G(s-1))$. Since
  $\mathcal{F}_{s-1}$ is generated by $\mu(1),\dots,\mu(s-1)$ and each
  $\mu(u)$ is a measurable function of $G(u)$, of $\mu(u-1)$, and of the
  sampling noise $W(u)$ at time $u$ (specifically,
  $\mu(u)=h(\mu(u-1),G(u),W(u))$ with the notation of
  \S\ref{sec:notation}), the observation filtration satisfies
  \[
    \mathcal{F}_{s-1}
    \subseteq
    \sigma\bigl(G(1),\dots,G(s-1),\,W(1),\dots,W(s-1)\bigr).
  \]
  Since $G(s)$ is independent of $\mathcal{G}_{s-1}$ (by the
  i.i.d.-in-$t$ assumption) and of the sampling noise
  $(W(1),\dots,W(s-1))$ (by the independence assumption on the noise
  stated in \S\ref{sec:notation}), and since the union of the two
  $\sigma$-algebras $\mathcal{G}_{s-1}$ and
  $\sigma(W(1),\dots,W(s-1))$ generates
  $\sigma(G(1),\dots,G(s-1),W(1),\dots,W(s-1))$, the random vector
  $G(s)$ is independent of $\mathcal{F}_{s-1}$. It follows that
  \[
    \E\bigl[p_r(s,\mu(s-1))\mid\mathcal{F}_{s-1}\bigr]
    =
    \E\bigl[p_r(s,x)\bigr]\Big|_{x=\mu(s-1)}
    =
    P_{\mu(s-1),r},
  \]
  because $\mu(s-1)$ is $\mathcal{F}_{s-1}$-measurable and the
  expectation over $G(s)$ can be taken conditionally on $\mu(s-1)$.
  Substituting back gives \eqref{eq:uncond-mart}, i.e.\
  $\bar c_s=m(\mu(s-1))$ for the drift $m$ defined in \eqref{eq:drift}.
  The martingale difference property for $(Y_s)$ follows by the same
  computation as in the proof of (ii), now under the unconditional
  measure and with $\bar c_s$ in place of $c_s$.
\end{proof}

\begin{remark}[On the containment $\mathcal{F}_t\subseteq\mathcal{G}_t$]\label{rem:filtration-containment}
  In the model as specified, sampling $\mu(s)$ from
  $p_r(s,\mu(s-1))$ involves auxiliary randomness beyond $G(s)$ (the
  uniform variable $W(s)$ of \S\ref{sec:notation} used to invert the
  cumulative distribution function). It is therefore not the case in
  general that $\mathcal{F}_t\subseteq\mathcal{G}_t$; the correct
  containment is $\mathcal{F}_t\subseteq\mathcal{H}_t$, where
  $\mathcal{H}_t:=\sigma(G(1),\dots,G(t),W(1),\dots,W(t))$ is the
  augmented latent filtration. The conditional expectations in
  \Cref{lem:filtration} are all computed with respect to
  $\mathcal{F}_{s-1}\vee\mathcal{G}_t$, which is well defined without
  appealing to $\mathcal{H}_t$. The substantive content of the lemma is
  the conditional Markov structure of part~(i) and the martingale
  difference properties of parts~(ii) and~(iii), not the containment
  itself.
\end{remark}

\begin{remark}[Law of the iterated logarithm for the model Mertens function]\label{rem:filtration-asymptotics}
  In the Markov regime of \Cref{rem:markov} Claim~1, the model process
  $\mu$ of \Cref{def:model} is a finite-state Markov chain with
  transition matrix $P$ and conditional drift
  $m(x)=\sum_r r\,P_{xr}$ from \eqref{eq:drift}. We establish the law of
  the iterated logarithm (LIL) for the \emph{model} Mertens function
  $M(n)=\sum_{s=1}^n\mu(s)$.

  \medskip
  \noindent\textbf{Bounded martingale differences.}
  Part~(iii) of \Cref{lem:filtration} shows that
  $\E[Y_s\mid\mathcal{F}_{s-1}]=0$ with
  $Y_s=\mu(s)-m(\mu(s-1))$. Since $\mu(s)\in\{-1,0,1\}$ and
  $m(\mu(s-1))=\E[\mu(s)\mid\mathcal{F}_{s-1}]$ is a conditional
  expectation of a $[-1,1]$-valued random variable, we have
  $|m(\mu(s-1))|\le1$ and hence $|Y_s|\le2$ almost surely. The sequence
  $(Y_s)$ is therefore a bounded martingale difference array, and the
  martingale LIL for bounded martingale differences
  \citep[Thm.~4.4.1]{Stout1974,HallHeyde1980} gives
  \begin{equation}\label{eq:lil-mart}
    \sum_{s=1}^n Y_s
    =O\!\left(\sqrt{n\log\log n}\right)
    \qquad\text{almost surely},
  \end{equation}
  with the normalising constant determined by the asymptotic variance
  $v^2=\lim_n n^{-1}\sum_{s=1}^n\E[Y_s^2]$, which is finite and
  nonnegative; it is strictly positive whenever $\mu$ is not
  almost surely constant.

  The model Mertens function decomposes as
  \[
    M(n)=\sum_{s=1}^n Y_s+\sum_{s=1}^n\bar c_s,
    \qquad \bar c_s=m(\mu(s-1)).
  \]
  Two cases arise.

  \medskip
  \noindent\textbf{Case (i): vanishing drift.}
  Suppose $\bar c_s=0$ for every $s$---equivalently, the
  \emph{conditional drift} $m(x)=\sum_r r\,P_{xr}$ defined in
  \eqref{eq:drift} vanishes for every $x\in S$. Then $Y_s=\mu(s)$ and
  $M(n)=\sum_{s=1}^n Y_s$, so \eqref{eq:lil-mart} gives
  $M(n)=O(\sqrt{n\log\log n})$ almost surely.

  The vanishing drift also makes $M$ a martingale. For every $n\ge1$,
  \begin{align*}
    \E\bigl[M(n)\mid\mathcal{F}_{n-1}\bigr]
    &=\E\bigl[M(n-1)+\mu(n)\mid\mathcal{F}_{n-1}\bigr]
    \\
    &=M(n-1)+\E\bigl[\mu(n)\mid\mathcal{F}_{n-1}\bigr]
    \\
    &=M(n-1)+m(\mu(n-1))
    =M(n-1)
    \qquad\text{almost surely},
  \end{align*}
  where the first equality uses the recursion
  $M(n)=M(n-1)+\mu(n)$, the second uses linearity of conditional
  expectation and $M(n-1)\in\mathcal{F}_{n-1}$, and the third uses
  \Cref{lem:filtration}(iii) together with $m\equiv0$. Hence
  $(M(n))_{n\ge0}$ is a martingale with respect to $(\mathcal{F}_n)$,
  and \eqref{eq:lil-mart} is exactly the classical LIL for the bounded
  martingale $M$.

  The condition $m(x)=0$ for every $x$ is a drift condition, not a
  condition on the row sums of $P$: the row sums of $P$ equal $1$ by
  stochasticity, whereas the drift $m(x)$ is the mean of the row
  distribution $P_{x,\cdot}$ weighted by the state values and can be
  zero, positive, or negative. Geometrically, $m(x)=0$ for every $x$
  says that the expected next value of $\mu$ given the current state
  equals zero, so that $\mu(s)$ is a martingale difference sequence and
  $M(n)$ is a martingale.

  \medskip
  \noindent\textbf{Case (ii): zero stationary mean.}
  If instead only $\E_\pi[m]=\sum_x\pi(x)m(x)=0$ holds, then
  $\bar c_s=m(\mu(s-1))$ is a bounded function of $\mu(s-1)$ with zero
  mean under $\pi$. The predictable term $\sum_s\bar c_s$ is therefore
  a bounded zero-mean additive functional of the chain $(\mu(s))$, which
  by \Cref{prop:stat-dist} is uniformly ergodic and in particular
  Harris recurrent. The LIL for bounded zero-mean additive functionals
  of a Harris recurrent chain \citep{Chen1999} gives
  \[
    \sum_{s=1}^n\bar c_s
    =O\!\left(\sqrt{n\log\log n}\right)
    \qquad\text{almost surely}.
  \]
  Combining this with \eqref{eq:lil-mart} yields
  $M(n)=O(\sqrt{n\log\log n})$ almost surely. Case (ii) is strictly
  weaker than case (i): case (i) requires the drift $m(x)$ to vanish
  for every $x\in S$, whereas case (ii) only requires its $\pi$-average
  to vanish.

  \medskip
  \noindent\textbf{Alternative route via strong mixing.}
  A more direct argument dispenses with the decomposition altogether.
  By \Cref{prop:stat-dist}, the chain $(\mu(s))$ is $\alpha$-mixing
  (in the sense of \S\ref{subsec:mixing-definitions}) with a geometric
  rate, i.e.\ $\alpha_{\mu}(k)\le C\rho^{k}$ for some $C<\infty$,
  $\rho\in(0,1)$ and all $k\ge1$, and $M(n)$ is a bounded functional of
  the chain; a LIL for $\alpha$-mixing sequences with
  $\alpha_{\mu}(k)\le C\rho^{k}$ and \eqref{eq:davydov}, together with
  a positive asymptotic variance, then gives
  $M(n)=O(\sqrt{n\log\log n})$ almost surely under the zero-mean
  condition, without any separate treatment of the predictable term. We
  present the martingale decomposition above as the primary argument,
  because it isolates the martingale component, which is the part that
  uses the conditional structure of the model, and because its
  hypotheses are verifiable in the present setting.
\end{remark}

\begin{lemma}[Primitivity of the averaged transition matrix]\label{lem:primitivity}
  Suppose the Gaussian processes $G_r$ are i.i.d.\ in $t$, and let
  $S\subseteq\{-1,0,1\}$ be the support of the chain: the smallest
  closed subset of $\{-1,0,1\}$ that the chain can enter. In the baseline
  model of \Cref{def:model}, $S=\{-1,0,1\}$; in the two-state sub-model
  of \Cref{rem:markov} Claim~2, $S=\{-1,+1\}$. Then the averaged
  transition matrix $P=(P_{xr})_{x,r\in S}$ defined by
  $P_{xr}=\E[p_r(t,x)]$ satisfies
  \[
    P_{xr}>0\qquad\text{for every }(x,r)\in S\times S.
  \]
  Consequently, $P$ is primitive in the Perron--Frobenius sense, hence
  irreducible and aperiodic, and the chain admits a unique stationary
  distribution $\pi$ on $S$ with $\pi(x)>0$ for every $x\in S$.
\end{lemma}

\begin{proof}
  Fix $(x,r)\in S\times S$. By \Cref{lem:nondeg}, $p_r(t,x)>0$ almost
  surely. Since $p_r(t,x)$ is nonnegative and strictly positive almost
  surely, its expectation is strictly positive:
  \[
    P_{xr}=\E\bigl[p_r(t,x)\bigr]>0.
  \]
  This holds for every $(x,r)\in S\times S$, so all entries of $P$ are
  strictly positive.

  \emph{Irreducibility.} For any two states $x,y\in S$, the chain moves
  from $x$ to $y$ in a single step with probability $P_{xy}>0$. Hence
  $x$ leads to $y$; since $x,y$ are arbitrary, all states communicate
  and the chain is irreducible.

  \emph{Aperiodicity.} For any $x\in S$, the diagonal entry
  $P_{xx}>0$ gives $1\in\{n\ge1:P^n(x,x)>0\}$. The period
  $d(x)=\gcd\{n\ge1:P^n(x,x)>0\}$ therefore equals $1$. Since this holds
  for every $x$, the chain is aperiodic.

  A finite-state irreducible aperiodic chain has a unique stationary
  distribution $\pi$ with $\pi(x)>0$ for every $x\in S$. Equivalently,
  $P$ is primitive (its Perron root is simple and strictly dominant),
  and the Perron--Frobenius theorem
  \citep[Thm.~2.1.1]{Berman1979} supplies the same conclusion.
\end{proof}

\begin{remark}[Robustness of primitivity and its failure modes]\label{rem:primitivity-robust}
  The argument uses only two facts. The first is that $p_r(t,x)>0$
  almost surely, which is \Cref{lem:nondeg}. The second is the
  i.i.d.-in-$t$ structure, which makes $P_{xr}=\E[p_r(t,x)]$ independent
  of $t$ and hence a genuine time-homogeneous stochastic matrix. Neither
  the cross-sectional independence of $G_1,G_{-1},G_0$, nor the specific
  form of their joint law, nor the smoothness of the covariance kernel
  enters. Primitivity therefore holds for any specification in which the
  log-Gaussian transition probabilities are bounded away from $0$ and
  $1$ in expectation, which is the generic case under
  \Cref{lem:nondeg}.

  Primitivity is not automatic under modification of the baseline model.
  In the two-state sub-model of \Cref{rem:markov} Claim~2, one has
  $p_0(t,x)\equiv0$, so state $0$ is never visited; primitivity is then
  to be understood on the reduced state space $S=\{-1,+1\}$, where the
  argument of \Cref{lem:primitivity} applies verbatim. A stronger failure
  occurs if arithmetic constraints are imposed, for example by forcing
  $\mu(t)=0$ whenever $t$ is not squarefree. The averaged matrix then
  depends on $t$, the chain becomes time-inhomogeneous, and the
  primitivity of a single matrix is not the appropriate notion. The
  result of \Cref{lem:primitivity} applies to the unconstrained GP-HMM,
  not to its arithmetically constrained variants.
\end{remark}

\begin{proposition}[Uniform ergodicity in the i.i.d.\ case]\label{prop:stat-dist}
  Under the hypotheses of \Cref{rem:markov} Claim~1, the Markov chain
  $\mu(t)$ is uniformly ergodic on its support $S$. That is, there exists
  a unique stationary distribution $\pi$ on $S$, with $\pi(x)>0$ for
  every $x\in S$ and given by the left Perron eigenvector of $P$, and
  constants $C<\infty$ and $\rho\in(0,1)$ such that, for every
  $t\ge0$,
  \[
    \sup_{x\in S}\,
    \bigl\|\PP\bigl(\mu(t)\in\cdot\mid\mu(0)=x\bigr)-\pi\bigr\|_{\TV}
    \le C\,\rho^t.
  \]
\end{proposition}

\begin{proof}
  By \Cref{lem:primitivity}, the averaged transition matrix $P$ is
  primitive, hence irreducible and aperiodic. The Perron--Frobenius
  theorem for primitive matrices \citep[Thm.~2.1.1]{Berman1979} gives a
  simple, strictly dominant Perron root $\rho(P)=1$, with strictly
  positive left Perron eigenvector $\pi$, unique up to normalisation and
  satisfying $\pi^{\top}P=\pi^{\top}$; equivalently, $\pi$ is the unique
  stationary distribution of the chain, and $\pi(x)>0$ for every
  $x\in S$.

  For the uniform rate, write $P=\mathbf{1}\pi^{\top}+Q$ with
  $Q=P-\mathbf{1}\pi^{\top}$. Since $\pi$ is a left eigenvector of $P$
  with eigenvalue $1$ and $\mathbf{1}$ is a right eigenvector with the
  same eigenvalue, the matrix $Q$ has eigenvalues $0,\lambda_2,\lambda_3$
  where $\lambda_2,\lambda_3$ are the subdominant eigenvalues of $P$; in
  particular, the spectral radius of $Q$ equals
  $|\lambda|:=\max\{|\lambda_2|,|\lambda_3|\}$, and $|\lambda|<1$ by
  primitivity. Moreover $Q^t=P^t-\mathbf{1}\pi^{\top}$ for every
  $t\ge1$, so the $x$-th row of $P^t-\mathbf{1}\pi^{\top}$ equals
  $\mathbf{e}_x^{\top}Q^t$, where $\mathbf{e}_x$ is the $x$-th standard
  basis vector.

  Choose $\rho$ with $|\lambda|<\rho<1$. By Gelfand's spectral radius
  formula \citep[Thm.~5.6.14]{Horn2012,Gelfand1941}, the spectral
  radius of $Q$ equals
  $\lim_{t\to\infty}\|Q^t\|_{\infty}^{1/t}=|\lambda|<\rho$; hence there
  exists $\kappa<\infty$ such that $\|Q^t\|_{\infty}\le\kappa\rho^t$
  for every $t\ge1$. Here
  $\|M\|_{\infty}:=\max_{x}\sum_{y}|M(x,y)|$ is the maximum absolute
  row-sum norm of \eqref{eq:matrix-norms}
  \citep[Sec.~5.6]{Horn2012}. Using the identity
  $\|\mu-\nu\|_{\TV}=\tfrac12\|\mu-\nu\|_1$ for probability measures on
  a countable space \citep[Sec.~4.1]{Levin2017}, and the fact that the
  $x$-th row of $P^t-\mathbf{1}\pi^{\top}$ is $\mathbf{e}_x^{\top}Q^t$,
  \begin{align*}
    \bigl\|\PP\bigl(\mu(t)\in\cdot\mid\mu(0)=x\bigr)-\pi\bigr\|_{\TV}
    &=
    \tfrac12\bigl\|\mathbf{e}_x^{\top}Q^t\bigr\|_1
    \\
    &\le
    \tfrac12\|\mathbf{e}_x\|_1\,\|Q^t\|_{\infty}
    \qquad\text{(see \citealp[Sec.~5.6]{Horn2012})}
    \\
    &=
    \tfrac12\|Q^t\|_{\infty}
    \le
    \tfrac{\kappa}{2}\,\rho^t,
  \end{align*}
  uniformly in $x\in S$, where the second inequality is
  \eqref{eq:vector-matrix-ineq} and the equality
  $\|\mathbf{e}_x\|_1=1$ uses that $\mathbf{e}_x$ is a standard basis
  vector. Taking $C=\kappa/2$ completes the proof.

  The same conclusion follows from \citet[Ch.~16]{MeynTweedie2009},
  which shows that irreducibility and aperiodicity of a finite-state
  Markov chain imply uniform ergodicity, and that on a finite state
  space uniform ergodicity is equivalent to geometric ergodicity.
\end{proof}

\begin{remark}[Primitivity and uniform ergodicity of the marginal kernel]
\label{rem:primitivity-marginal}
The argument of \Cref{lem:primitivity} applies verbatim with
$q_{\theta,r}(x)$ in place of $P_{xr}=\E[p_r(t,x)]$: by
\Cref{lem:nondeg-q}, $q_{\theta,r}(x)\in[\underline q,\bar q]
\subset(0,1)$ for every $\theta\in\Theta_0$, so $q_\theta$ is
primitive and the marginal chain is uniformly ergodic with stationary
distribution $\pi_\theta$, the left Perron eigenvector of $q_\theta$.
This is a statement about the marginal model of
\Cref{def:marginal-model}, not about the truncated GP-HMM; the two
primitivity statements concern different regimes and should not be
conflated.
\end{remark}

\subsection{The marginal model under i.i.d.-in-$t$}\label{subsec:marginal-model}

The GP-HMM of \Cref{def:model} is the general framework of the paper. When
the latent Gaussian processes are i.i.d.\ in $t$ (the regime of
\Cref{rem:markov} Claim~1), the marginal law of $\mu$ admits an exact
parametric representation, and this representation is the object of the
inferential analysis of \S\ref{sec:pseudo}.

\begin{definition}[Marginal kernel and marginal model]\label{def:marginal-model}
  For each $(r,x)\in S^2$ let $Z_{r,x}\sim N(0,1)$ be independent standard
  Gaussians, and let
  \[
    \theta=(m_{r,x},\sigma_{r,x})_{(r,x)\in S^2}\in\Theta
    :=\mathbb R^{9}\times(0,\infty)^{9}
  \]
  be the \emph{marginal parameter}. Define the \emph{marginal transition
  probabilities}
  \begin{equation}\label{eq:q-theta}
    q_{\theta,r}(x)
    :=
    \mathbb E\!\left[
      \frac{\exp(m_{r,x}+\sigma_{r,x}Z_{r,x})}
           {\sum_{r'\in S}\exp(m_{r',x}+\sigma_{r',x}Z_{r',x})}
    \right],
    \qquad r,x\in S,
  \end{equation}
  and let $\mathcal Q:=\{q_\theta:\theta\in\Theta\}$ be the achievable class
  of transition matrices. The \emph{marginal model} is the time-homogeneous
  Markov chain on $S$ with transition matrix $q_\theta$:
  \begin{equation}\label{eq:marginal-transition}
    \mathbb P_\theta\bigl(\mu(t)=r\mid\mu(t-1)=x\bigr)=q_{\theta,r}(x),
    \qquad r,x\in S,\ t\ge 1,
  \end{equation}
  with deterministic initial value $\mu(0)=1$, and with the transition at
  $t=1$ from $\mu(0)=1$ to $\mu(1)$ given by the same kernel
  $q_{\theta,r}(1)$.
\end{definition}

\begin{remark}[The marginal model is the untruncated regime]
\label{rem:marginal-untruncated}
The marginal model uses the untruncated Gaussian logits
$m_{r,x}+\sigma_{r,x}Z_{r,x}$ in \eqref{eq:q-theta}, not their clips
$\widetilde G_r$. Equivalently, $q_\theta$ is the
$\sigma_{\max}\to\infty$ limit of the prior-averaged transition matrix
of the truncated GP-HMM, obtained by dominated convergence from
$0<p_r(t,x)<1$. The truncation of \Cref{rem:truncation} is used for
the GP-HMM proper and for the dependent regimes of
\S\ref{subsec:ar1} and \S\ref{subsec:general-mixing}; it is not part
of the marginal model. In particular, the marginal kernel $q_\theta$
is \emph{not} the prior-averaged transition matrix
$P_{xr}=\mathbb E[p_r(t,x)]$ of the truncated model unless
$\sigma_{\max}=\infty$.
\end{remark}

The vector $q_{\theta,\cdot}(x)$ lies in the interior of the probability
simplex for every $(r,x)\in S^2$, because each summand is strictly positive
and the denominator is finite almost surely. In the notation of
\Cref{rem:markov} Claim~1, and in the untruncated limit
$\sigma_{\max}\to\infty$, the marginal kernel $q_\theta$ coincides with
the prior-averaged transition matrix $P$, i.e.\ $q_{\theta,r}(x)=P_{xr}$
with $m_{r,x}$ and $\sigma_{r,x}$ the prior marginal mean and standard
deviation of the latent logit $G_r(1,x)$; the map $\theta\mapsto q_\theta$
is smooth on $\Theta$ but is not assumed to be injective. We refer to
$q_\theta$ as the \emph{softmax-of-Gaussian kernel}.

\begin{remark}[Why the marginal model is the inferential target]\label{rem:why-marginal}
  Under i.i.d.-in-$t$, the joint law of $(\mu(1),\ldots,\mu(n))$ factorizes
  exactly as $\prod_{t=1}^{n}q_{\theta,\mu(t)}(\mu(t-1))$, with
  $\mu(0)=1$, so the likelihood depends on the latent field only through
  $\theta$. The cross-$x$ and cross-$r$ covariances of the latent field
  do not enter the marginal likelihood and are not identified by it; the
  full covariance function becomes relevant only under temporal
  dependence, and is the parameter of the separate regimes analysed in
  \S\ref{subsec:ar1} and \S\ref{subsec:general-mixing}. The truncation
  of \Cref{rem:truncation} is not required for the marginal kernel to be
  well-defined: $q_{\theta,r}(x)\in(0,1)$ follows from $|m_{r,x}|<\infty$
  and $0<\sigma_{r,x}<\infty$, and the uniform two-sided bound is given
  in \Cref{lem:nondeg-q}. The truncation remains in force for the
  dependent regimes.
\end{remark}

\begin{lemma}[Uniform two-sided bound for the marginal kernel]\label{lem:nondeg-q}
  For every $\theta\in\Theta$ and every $(r,x)\in S^2$,
  \[
    0<q_{\theta,r}(x)<1.
  \]
  Suppose in addition that the prior $\Pi$ is supported on the compact set
  \[
    \Theta_0
    :=
    \{(m,\sigma)\in\mathbb R^{18}:\ |m_{r,x}|\le M,\
    \sigma_{r,x}\in[\epsilon,M]\ \text{for all }(r,x)\in S^2\}
  \]
  for some $M<\infty$, $\epsilon>0$. Then there exist constants
  $0<\underline q\le\bar q<1$, depending only on $M,\epsilon$, such that
  \[
    \underline q\le q_{\theta,r}(x)\le \bar q
    \qquad\text{for every }\theta\in\Theta_0,\ (r,x)\in S^2.
  \]
\end{lemma}

\begin{proof}
  For fixed $\theta$, each softmax evaluation is strictly between $0$ and
  $1$, and the expectation over $Z$ preserves this strict inequality, so
  $q_{\theta,r}(x)\in(0,1)$. For the uniform bound, $\Theta_0$ is closed
  and bounded in $\mathbb R^{18}$, hence compact. The map $\theta\mapsto
  q_{\theta,r}(x)$ is continuous on $\Theta_0$: for fixed $Z$, the
  softmax is smooth in $(m,\sigma)$ and bounded in $(0,1)$, so dominated
  convergence justifies passing the limit inside the expectation. The
  image of a compact set under a continuous map is compact, and being
  contained in the open interval $(0,1)$, it is contained in some
  $[\underline q,\bar q]\subset(0,1)$ by the extreme value theorem.
\end{proof}

Because $\mu(t)\in S$, the joint law of $(\mu(1),\ldots,\mu(N))$ under
\eqref{eq:marginal-transition} is well-defined for every finite $N$, and the
extension to $S^{\mathbb N}$ is unique.

\section{Support and the zero-probability phenomenon}\label{sec:support}

\begin{proposition}[Topological support]\label{prop:support}
  Suppose $0<p_r(t,x)<1$ almost surely for all $(t,x,r)$. Then the
  topological support of the law of $\mu$ in the product topology on
  $\{-1,0,1\}^{\N}$ is the whole space. In particular, the true M\"obius
  sequence $\mu_{\mathrm{true}}$ is in the support.
\end{proposition}

\begin{proof}
  A point $s\in\{-1,0,1\}^{\N}$ belongs to the topological support of a
  probability measure $\PP$ if and only if every finite cylinder
  containing $s$ has positive $\PP$-probability. Fix
  $a_1,\dots,a_N\in\{-1,0,1\}^N$ and compute
  \[
    \PP\bigl(\mu(1)=a_1,\dots,\mu(N)=a_N\bigr)
    =
    \E\!\left[\prod_{t=1}^N p_{a_t}(t,a_{t-1})\right]
    >0,
  \]
  where $a_0$ is set to any fixed value (say $1$). The equality follows
  from iterating \eqref{eq:transition} and the tower property; the
  positivity follows because each factor is strictly positive almost
  surely (\Cref{lem:nondeg}) and the expectation of a finite product of
  strictly positive random variables is strictly positive. Hence every
  finite cylinder has positive probability, so the support is the whole
  space.
\end{proof}

\begin{proposition}[Zero probability of exact recovery in the i.i.d.\ regime]\label{prop:zero}
  Suppose, in addition to the hypotheses of \Cref{prop:support}, that
  the Gaussian processes $G_r$ are i.i.d.\ in $t$ (the Markov regime of
  \Cref{rem:markov} Claim~1). Then for every fixed infinite sequence
  $s=(s_1,s_2,\dots)\in\{-1,0,1\}^{\N}$,
  \[
    \PP(\mu=s)=0.
  \]
  In particular, $\PP(\mu=\mu_{\mathrm{true}})=0$.
\end{proposition}

\begin{proof}
  Write $A_N=\{\mu(1)=s_1,\dots,\mu(N)=s_N\}$ and $A=\cap_N A_N$. Then
  $A_N\downarrow A$, so $\PP(A)=\lim_N\PP(A_N)$.
  Throughout the proof, set $s_0:=1$, matching the deterministic initial
  condition $\mu(0)=1$ of \Cref{def:model} and the initial-transition
  convention \eqref{eq:initial-transition}.

  \medskip
  \noindent\textbf{Step 1 (a general identity).}
  We first establish the identity
  \begin{equation}\label{eq:prob-AN}
    \PP(A_N)
    =\E\!\left[\prod_{t=1}^N p_{s_t}(t,s_{t-1})\right].
  \end{equation}
  This identity holds for any dependence structure of the latent field
  $\{G_r\}$: no temporal independence, stationarity, or ergodicity is
  needed. The reason is conditional independence given the latent path.
  Let $\mathcal{G}_N:=\sigma(G(t): t\le N)$ denote the sigma-algebra
  generated by the latent field up to time $N$. Conditional on
  $\mathcal{G}_N$, the observations $\mu(1),\dots,\mu(N)$ form a Markov
  chain with deterministic (frozen) transitions given by
  $p_{s_t}(t,s_{t-1})$ along the path $s$. More precisely,
  \begin{align*}
    \PP\bigl(A_N\mid\mathcal{G}_N\bigr)
    &=\prod_{t=1}^N
      \PP\bigl(\mu(t)=s_t\mid\mu(1)=s_1,\dots,\mu(t-1)=s_{t-1},\mathcal{G}_N\bigr)
    \\
    &=\prod_{t=1}^N p_{s_t}(t,s_{t-1})
    \qquad\text{almost surely},
  \end{align*}
  where the second equality uses \eqref{eq:transition} and the fact that,
  conditional on $\mathcal{G}_N$, the transition probabilities
  $p_{s_t}(t,s_{t-1})$ are deterministic numbers. Taking expectations
  and applying the tower property gives \eqref{eq:prob-AN}.

  \medskip
  \noindent\textbf{Step 2 (factorisation under i.i.d.-in-$t$).}
  The expectation in \eqref{eq:prob-AN} is not, in general, a product of
  one-step expectations. Under the i.i.d.-in-$t$ assumption, however,
  the factorisation is valid. The random variable $p_r(t,x)$ depends on
  the Gaussian field only through the time-$t$ vector
  $G(t,x):=(G_1(t,x),G_{-1}(t,x),G_0(t,x))$ at the point $x$. Since
  $G(t,x)$ for different $t$ are independent under the i.i.d.-in-$t$
  assumption, the random variables $p_{s_t}(t,s_{t-1})$ for
  $t=1,\dots,N$ are mutually independent. Hence the expectation in
  \eqref{eq:prob-AN} factorises:
  \[
    \PP(A_N)=\prod_{t=1}^N \E\bigl[p_{s_t}(t,s_{t-1})\bigr].
  \]

  \medskip
  \noindent\textbf{Step 3 (geometric decay).}
  Under the i.i.d.-in-$t$ assumption, $\E[p_r(t,x)]=\E[p_r(1,x)]$
  independent of $t$; write $c_{rx}:=\E[p_r(1,x)]$. By
  \Cref{lem:nondeg}, $0<p_r(1,x)<1$ almost surely, so
  \begin{equation}\label{eq:c-strict}
    0<c_{rx}=\E[p_r(1,x)]<1.
  \end{equation}
  The strict upper bound follows because $p_r(1,x)\le 1$ almost surely
  and $\PP(p_r(1,x)<1)=1$, so $\E[p_r(1,x)]<1$. The set
  $\{(r,x): r,x\in\{-1,0,1\}\}$ is finite, so the maximum
  $c_{\max}:=\max_{r,x}c_{rx}$ is attained and, by \eqref{eq:c-strict},
  satisfies $c_{\max}<1$. Set $\delta:=1-c_{\max}\in(0,1)$. Then
  \[
    \PP(A_N)
    =\prod_{t=1}^N c_{s_t,s_{t-1}}
    \le c_{\max}^N
    =(1-\delta)^N\to 0.
  \]
  Hence $\PP(A)=\lim_N\PP(A_N)=0$.
\end{proof}

\begin{remark}[Extension to stationary ergodic latent fields]\label{rem:zero-general}
  Equation \eqref{eq:prob-AN} in the proof of \Cref{prop:zero} holds for
  any dependence structure of the latent field, because it rests only on
  the conditional Markov property given the latent path, not on
  independence across $t$. What fails under temporal dependence is the
  \emph{factorisation} of the expectation into a product of one-step
  expectations: without independence, $\E[\prod_t p_{s_t}(t,s_{t-1})]$
  is not equal to $\prod_t\E[p_{s_t}(t,s_{t-1})]$, and the geometric
  decay $c_{\max}^N$ is no longer directly available.

  In the general stationary ergodic regime, one must instead establish
  directly that
  \[
    \E\!\left[\prod_{t=1}^N p_{s_t}(t,s_{t-1})\right]\to 0
    \qquad\text{as }N\to\infty.
  \]
  A sufficient condition for this is that the latent field be
  $\alpha$-mixing (in the sense of \S\ref{subsec:mixing-definitions})
  with summable mixing coefficients and that the averaged transition
  probabilities satisfy $\sup_{t,r,x}\E[p_r(t,x)]\le 1-\delta$ for
  some $\delta>0$. Under these conditions, the covariance bound
  \eqref{eq:davydov} and the standard mixing inequality for products of
  bounded random variables give exponential decay of
  $\E[\prod_t p_{s_t}(t,s_{t-1})]$, and the argument goes through. We do
  not pursue this generalisation here, because the i.i.d.-in-$t$ regime
  suffices for the subsequent development and because the mixing
  conditions are non-trivial to verify for the GP-HMM. A calibrated
  alternative, in which the model is deliberately centred on an
  empirical estimate of the truth, is discussed in
  \S\ref{sec:calibrated}.

  A different departure from the generic non-degenerate case occurs when
  the Gaussian means are deliberately chosen so that
  \begin{equation}\label{eq:hardcode-summability}
    \sum_{t\ge1}\Bigl(1-p_{\mu_{\mathrm{true}}(t)}\bigl(t,\mu_{\mathrm{true}}(t-1)\bigr)\Bigr)
    <\infty
    \qquad \PP\text{-almost surely.}
  \end{equation}
  Under this summability condition the infinite product
  $\prod_{t\ge1}p_{\mu_{\mathrm{true}}(t)}(t,\mu_{\mathrm{true}}(t-1))$
  is bounded below by a positive $\PP$-almost-surely finite random
  variable, so $\PP(\mu=\mu_{\mathrm{true}})>0$; this is the content of
  \Cref{prop:hardcode} below. The misspecification hypothesis of
  \S\ref{sec:pseudo} then fails, and the pseudo-true analysis
  trivialises. The weaker condition
  $p_{\mu_{\mathrm{true}}(t)}(t,\mu_{\mathrm{true}}(t-1))\to1$ alone is
  \emph{not} sufficient: for instance, $p_t=1-1/t$ tends to $1$ but
  $\prod_t p_t=0$, so no positive-probability event of exact recovery
  can be inferred from convergence alone. This hard-coding scenario is
  circular and is discussed, together with the calibrated alternative
  that avoids it, in \S\ref{sec:calibrated}.
\end{remark}

\begin{proposition}[Positive probability of exact recovery under a
  summability condition]\label{prop:hardcode}
  Suppose the Gaussian means of the latent processes are chosen so
  that, for the deterministic true trajectory $\mu_{\mathrm{true}}$,
  the summability condition \eqref{eq:hardcode-summability} holds.
  Then the infinite product
  \begin{equation}\label{eq:hardcode-product}
    \prod_{t\ge1}
    p_{\mu_{\mathrm{true}}(t)}
    \bigl(t,\mu_{\mathrm{true}}(t-1)\bigr)
  \end{equation}
  is bounded below by a positive $\PP$-almost-surely finite random
  variable, and consequently
  \begin{equation}\label{eq:hardcode-positive}
    \PP\bigl(\mu=\mu_{\mathrm{true}}\bigr)>0.
  \end{equation}
\end{proposition}

\begin{proof}
  Throughout the proof, write
  \[
    q_t
    :=
    p_{\mu_{\mathrm{true}}(t)}
    \bigl(t,\mu_{\mathrm{true}}(t-1)\bigr),
    \qquad t\ge1,
  \]
  with $\mu_{\mathrm{true}}(0):=1$, in accordance with the deterministic
  initial condition of \Cref{def:model} and the initial-transition
  convention \eqref{eq:initial-transition}.  By \Cref{lem:nondeg},
  $q_t\in(0,1)$ almost surely for every $t\ge1$, so the sequence
  $(q_t)_{t\ge1}$ is $\PP$-almost surely well defined and takes values
  in $(0,1)$.  The hypothesis \eqref{eq:hardcode-summability} says
  that the nonnegative series
  \[
    \sum_{t\ge1}(1-q_t)
  \]
  converges $\PP$-almost surely.

  \medskip
  \noindent\textbf{Step 1: The conditional probability of the exact
  path.}
  Let $\mathcal{G}_N:=\sigma(G(t): t\le N)$ and
  $\mathcal{G}_\infty:=\sigma(G(t): t\ge1)$.  We first establish that
  \begin{equation}\label{eq:cond-prob-product}
    \PP\bigl(\mu=\mu_{\mathrm{true}}\mid\mathcal{G}_\infty\bigr)
    =
    \prod_{t\ge1}
    p_{\mu_{\mathrm{true}}(t)}
    \bigl(t,\mu_{\mathrm{true}}(t-1)\bigr)
    \qquad \PP\text{-almost surely}.
  \end{equation}
  For each finite $N$, the same computation as Step~1 of the proof of
  \Cref{prop:zero} (there with $s=\mu_{\mathrm{true}}$ and
  $\mathcal{G}_N$) gives
  \[
    \PP\bigl(\mu(1)=\mu_{\mathrm{true}}(1),\dots,\mu(N)=\mu_{\mathrm{true}}(N)
      \mid\mathcal{G}_N\bigr)
    =
    \prod_{t=1}^N
    p_{\mu_{\mathrm{true}}(t)}
    \bigl(t,\mu_{\mathrm{true}}(t-1)\bigr)
    \qquad \PP\text{-almost surely}.
  \]
  The left-hand side is the conditional probability, given
  $\mathcal{G}_N$, that $\mu$ agrees with $\mu_{\mathrm{true}}$ on the
  first $N$ coordinates.  By the tower property applied with
  $\mathcal{G}_N\subseteq\mathcal{G}_\infty$,
	\begin{align}
		&\PP\bigl(\mu(1)=\mu_{\mathrm{true}}(1),\dots,\mu(N)=\mu_{\mathrm{true}}(N)
      \mid\mathcal{G}_\infty\bigr)\notag\\
		&\qquad=
		\E\Bigl[
      \PP\bigl(\mu(1)=\mu_{\mathrm{true}}(1),\dots,\mu(N)=\mu_{\mathrm{true}}(N)
        \mid\mathcal{G}_N\bigr)
      \;\Bigm|\;\mathcal{G}_\infty
    \Bigr].
	\end{align}
  The right-hand side of the inner conditional probability is the
  product of the first $N$ factors $q_1,\dots,q_N$, which is
  $\mathcal{G}_N$-measurable and hence also
  $\mathcal{G}_\infty$-measurable.  Therefore the conditional
  expectation over $\mathcal{G}_\infty$ equals the same product, and
  we obtain
  \[
    \PP\bigl(\mu(1)=\mu_{\mathrm{true}}(1),\dots,\mu(N)=\mu_{\mathrm{true}}(N)
      \mid\mathcal{G}_\infty\bigr)
    =
    \prod_{t=1}^N q_t
    \qquad \PP\text{-almost surely}.
  \]
  The events $B_N:=\{\mu(1)=\mu_{\mathrm{true}}(1),\dots,\mu(N)=\mu_{\mathrm{true}}(N)\}$
  decrease to the event $B:=\{\mu=\mu_{\mathrm{true}}\}$.  By continuity
  from above of conditional probabilities (or by the conditional
  monotone convergence theorem, since $\mathbf 1_{B_N}\downarrow\mathbf 1_B$),
  \[
    \PP(B\mid\mathcal{G}_\infty)
    =
    \lim_{N\to\infty}
    \PP(B_N\mid\mathcal{G}_\infty)
    =
    \lim_{N\to\infty}\prod_{t=1}^N q_t
    =
    \prod_{t=1}^\infty q_t
    \qquad \PP\text{-almost surely}.
  \]
  This is \eqref{eq:cond-prob-product}.

  \medskip
  \noindent\textbf{Step 2: A convergent series of nonnegative terms
  gives a positive lower bound on the infinite product.}
  We use the following standard analytic fact.  If $(a_t)_{t\ge1}$ is a
  sequence in $[0,1)$ with $\sum_{t\ge1}a_t<\infty$, then
  \begin{equation}\label{eq:product-lower-bound}
    \prod_{t=1}^\infty(1-a_t)
    \ge
    \exp\Bigl(-\sum_{t=1}^\infty\frac{a_t}{1-a_t}\Bigr)
    >0.
  \end{equation}
  Indeed, for $x>0$ we have $\log x\ge1-1/x$ (the function
  $x\mapsto\log x-1+1/x$ vanishes at $x=1$ and has derivative
  $1/x-1/x^2=(x-1)/x^2$, which is negative for $x\in(0,1)$ and
  positive for $x>1$; hence the global minimum is attained at $x=1$
  and equals $0$).  Applying this with $x=1-a$ for $a\in[0,1)$ gives
  \[
    \log(1-a)\ge1-\frac{1}{1-a}=-\frac{a}{1-a}.
  \]
  Applying this inequality with $a=a_t$ and summing over $t=1,\dots,N$,
  \[
    \log\prod_{t=1}^N(1-a_t)
    =
    \sum_{t=1}^N\log(1-a_t)
    \ge
    -\sum_{t=1}^N\frac{a_t}{1-a_t},
  \]
  hence
  \[
    \prod_{t=1}^N(1-a_t)
    \ge
    \exp\Bigl(-\sum_{t=1}^N\frac{a_t}{1-a_t}\Bigr).
  \]
  Letting $N\to\infty$ gives \eqref{eq:product-lower-bound}, provided
  $\sum_{t\ge1}a_t/(1-a_t)<\infty$.

  Now apply the analytic fact with $a_t:=1-q_t\in[0,1)$.  By
  \Cref{lem:nondeg}, $q_t\ge\underline p:=\tfrac13 e^{-2\sigma_{\max}}>0$
  almost surely for every $t\ge1$, so
  \[
    \frac{1-q_t}{q_t}
    \le
    \frac{1-q_t}{\underline p}
    \qquad\text{and}\qquad
    \sum_{t\ge1}\frac{1-q_t}{q_t}
    \le
    \frac{1}{\underline p}\sum_{t\ge1}(1-q_t)
    <
    \infty
    \qquad \PP\text{-almost surely},
  \]
  where the last inequality is the summability hypothesis
  \eqref{eq:hardcode-summability}.  Hence, by
  \eqref{eq:product-lower-bound} applied pathwise on the $\PP$-almost
  sure event where the summability holds,
  \[
    \prod_{t=1}^\infty q_t
    =
    \prod_{t=1}^\infty(1-(1-q_t))
    \ge
    \exp\Bigl(-\sum_{t=1}^\infty\frac{1-q_t}{q_t}\Bigr)
    \ge
    \exp\Bigl(-\frac{1}{\underline p}\sum_{t=1}^\infty(1-q_t)\Bigr)
    >0
    \qquad \PP\text{-almost surely}.
  \]
  Set
  \[
    Z
    :=
    \exp\Bigl(-\frac{1}{\underline p}\sum_{t=1}^\infty(1-q_t)\Bigr),
  \]
  a random variable that is $\mathcal{G}_\infty$-measurable, strictly
  positive, and finite $\PP$-almost surely (it is bounded above by
  $1$, and bounded below by a strictly positive constant on the
  summability event).  Then
  \begin{equation}\label{eq:hardcode-Z}
    \prod_{t=1}^\infty q_t \ge Z>0
    \qquad \PP\text{-almost surely},
  \end{equation}
  which is the first assertion of the proposition.

  \medskip
  \noindent\textbf{Step 3: Positive probability of exact recovery.}
  By Step~1 and Step~2,
  \[
    \PP\bigl(\mu=\mu_{\mathrm{true}}\mid\mathcal{G}_\infty\bigr)
    =
    \prod_{t=1}^\infty q_t
    \ge
    Z
    >0
    \qquad \PP\text{-almost surely}.
  \]
  Taking expectations and using the tower property,
  \[
    \PP\bigl(\mu=\mu_{\mathrm{true}}\bigr)
    =
    \E\Bigl[
      \PP\bigl(\mu=\mu_{\mathrm{true}}\mid\mathcal{G}_\infty\bigr)
    \Bigr]
    \ge
    \E[Z]
    >0,
  \]
  since $Z>0$ $\PP$-almost surely and $\PP$ is a probability measure
  (a strictly positive random variable has strictly positive
  expectation).  This establishes \eqref{eq:hardcode-positive} and
  completes the proof.
\end{proof}

\begin{remark}[Scope of \Cref{prop:hardcode}]\label{rem:hardcode-scope}
  The proof of \Cref{prop:hardcode} uses only (i) the conditional
  Markov structure of the model given the latent field (Step~1, which is
  the same argument as Step~1 of \Cref{prop:zero}), and (ii) the
  elementary inequality $\log x\ge1-1/x$ for $x>0$, applied with
  $x=1-a$ to give $\log(1-a)\ge-a/(1-a)$ for $a\in[0,1)$ (Step~2).  It
  does not use the i.i.d.-in-$t$ assumption, stationarity, ergodicity,
  or any mixing condition: the summability hypothesis
  \eqref{eq:hardcode-summability} is a condition on the Gaussian means
  alone, and the conclusion holds for any temporal dependence structure
  of the latent field.  In particular, \Cref{prop:hardcode} is not an
  i.i.d.-in-$t$ result, and it is not a converse of
  \Cref{prop:zero}: \Cref{prop:zero} concerns the i.i.d.-in-$t$ regime
  with generic Gaussian means, whereas \Cref{prop:hardcode} concerns an
  arbitrary dependence structure with Gaussian means chosen so that the
  deviations of the true-path transition probabilities are summable.

  The lower bound obtained in Step~2 of the proof is
  \[
    \prod_{t\ge1}q_t
    \;\ge\;
    \exp\Bigl(-\underline p^{-1}\sum_{t\ge1}(1-q_t)\Bigr),
  \]
  where $\underline p:=\tfrac13 e^{-2\sigma_{\max}}$ is the uniform
  lower bound on $p_r(t,x)$ supplied by \Cref{lem:nondeg}.  A sharper
  bound is possible via the Taylor expansion of $\log(1-a)$ with a
  remainder term, e.g.\ $\log(1-a)\ge-a-a^{2}/(2(1-a))$ for
  $a\in[0,1)$, which would give a slightly larger lower bound, but the
  difference is a multiplicative constant on the exponent and does not
  affect the conclusion.  The lower bound $Z$ is random, because the
  sequence $(q_t)_{t\ge1}$ depends on the latent field through the
  Gaussian means; on the $\PP$-almost sure summability event, $Z$ is a
  strictly positive, finite, $\mathcal{G}_\infty$-measurable random
  variable.  In the degenerate case where the Gaussian means are
  deterministic and $\sum_{t\ge1}(1-q_t)<\infty$ holds
  deterministically, $Z$ is a deterministic positive constant.

  The proposition is the rigorous statement of the ``hard-coding''
  scenario of \Cref{rem:zero-general}: the model has been deliberately
  centred on the truth, so the misspecification analysis of
  \S\ref{sec:pseudo} no longer applies and the pseudo-true kernel is not
  the relevant object.  The summability condition
  \eqref{eq:hardcode-summability} is the correct condition, not the
  weaker condition
  $p_{\mu_{\mathrm{true}}(t)}(t,\mu_{\mathrm{true}}(t-1))\to1$
  alone, as \Cref{rem:zero-general} explains with the counterexample
  $p_t=1-1/t$.  The proof is written for the baseline model of
  \Cref{def:model}; the same argument applies to the general
  discrete-state model of \S\ref{subsec:timeseries}, with $S$ in place
  of $\{-1,0,1\}$ and with $p^X$ in place of $p$, and the conclusion is
  that the model assigns positive probability to any fixed path
  $x_{1:\infty}\in S^{\N}$ whose transition deviations
  $\sum_t(1-p^X_{x_t}(t,x_{t-1};G))$ are summable.
\end{remark}

\begin{remark}[The zero-probability phenomenon in context]\label{rem:zero-context}
  \Cref{prop:zero} states that the non-degenerate GP-HMM assigns
  probability zero to every fixed infinite sequence, including
  $\mu_{\mathrm{true}}$. This is not a pathology: it is the same
  phenomenon as a fair coin never producing a pre-specified infinite
  sequence. The sample space $\{-1,0,1\}^{\N}$ is uncountable, each
  individual point has measure zero, but the whole space has measure one.
  What \Cref{prop:zero} rules out is exact recovery of the truth; it does
  not rule out the model generating a valid infinite sequence, nor does
  it rule out the posterior concentrating on a \emph{set} of sequences
  with positive probability.
\end{remark}

\section{The marginal pseudo-true kernel}\label{sec:pseudo}

Because the truth is deterministic and the marginal model is non-degenerate,
the model is necessarily misspecified. The relevant object for the marginal
posterior of $\theta$ is the \emph{marginal} Kullback--Leibler rate. A
different quantity, the expected conditional KL, is sometimes used in the
literature on hidden-variable models; we do not use it here, and the
distinction is made explicit in \Cref{rem:KL-vs-cond}.

\paragraph{Notation for the empirical pair frequencies.}
Throughout \S\ref{sec:pseudo}--\S\ref{sec:asymptotics} we use the
following notation, which is fixed once and for all. For $n\ge1$ and
$(r,x)\in S^2$, the \emph{empirical pair frequency} of the truth is
\begin{equation}\label{eq:nu-n-def}
  \nu_n(r,x)
  :=
  \frac1n\#\bigl\{t\le n:\mu_{\mathrm{true}}(t-1)=x,\ \mu_{\mathrm{true}}(t)=r\bigr\},
\end{equation}
where $\mu_{\mathrm{true}}(0):=1$ in accordance with the deterministic
initial condition of \Cref{def:model}. We assume throughout that the
limits
\begin{equation}\label{eq:nu-def}
  \nu(r,x)
  :=
  \lim_{n\to\infty}\nu_n(r,x)
  \in[0,1],
  \qquad (r,x)\in S^2,
\end{equation}
exist; this is the standing hypothesis of \Cref{thm:pseudo}, and it holds
whenever the pair process $(\mu_{\mathrm{true}}(t-1),\mu_{\mathrm{true}}(t))$
has well-defined limiting frequencies. Since each time step $t\in\{1,\dots,n\}$
contributes exactly one pair, the frequencies satisfy
\begin{equation}\label{eq:nu-sum}
  \sum_{(r,x)\in S^2}\nu_n(r,x)=1
  \qquad\text{for every }n\ge1,
  \qquad
  \sum_{(r,x)\in S^2}\nu(r,x)=1.
\end{equation}
The \emph{row sums} of the limiting frequencies are
\begin{equation}\label{eq:nu-star-def}
  \nu_\ast(x)
  :=
  \sum_{r\in S}\nu(r,x),
  \qquad x\in S,
\end{equation}
the total limiting frequency of transitions out of state $x$; the
hypothesis of \Cref{thm:pseudo} is that $\nu_\ast(x)>0$ for every
$x\in S$. Whenever $\nu_\ast(x)>0$, the \emph{empirical transition
matrix} is
\begin{equation}\label{eq:Phat-def}
  \hat P_{xr}
  :=
  \frac{\nu(r,x)}{\nu_\ast(x)},
  \qquad (r,x)\in S^2.
\end{equation}
For each fixed $x\in S$ with $\nu_\ast(x)>0$, the row
$(\hat P_{xr})_{r\in S}$ is a probability distribution on $S$: it is
nonnegative and sums to $\sum_r\nu(r,x)/\nu_\ast(x)=1$ by
\eqref{eq:nu-star-def}. These symbols --- $\nu_n(r,x)$, $\nu(r,x)$,
$\nu_\ast(x)$, $\hat P_{xr}$ --- are used without further definition
throughout the remainder of the paper.

\begin{lemma}[Infinite-sequence KL divergence from the truth]
\label{lem:kl-infinite}
  For every $\theta\in\Theta$ and every fixed sequence
  $s\in\{-1,0,1\}^{\N}$, the infinite-sequence Kullback--Leibler
  divergence of the point mass $\delta_s$ from the marginal model
  $P_\theta^{(\infty)}$ of \eqref{eq:marginal-transition} is
  infinite:
  \[
    \KL\bigl(\delta_s\bigm\|P_\theta^{(\infty)}\bigr)
    =
    +\infty.
  \]
  In particular,
  $\KL(\delta_{\mu_{\mathrm{true}}}\|P_\theta^{(\infty)})=+\infty$
  for every $\theta\in\Theta$.
\end{lemma}

\begin{proof}
  Fix $\theta\in\Theta$ and $s\in\{-1,0,1\}^{\N}$. For each $n\ge1$,
  the probability of the prefix $s^{(n)}=(s_1,\dots,s_n)$ under the
  marginal model is
  \[
    P_\theta^{(n)}\bigl(\{s^{(n)}\}\bigr)
    =
    \prod_{t=1}^{n}
    q_{\theta,s_t}(s_{t-1}),
    \qquad s_0:=1,
  \]
  by the Markov property of the marginal model
  \eqref{eq:marginal-transition} and the deterministic initial
  condition $\mu(0)=1$ of \Cref{def:marginal-model}. By
  \Cref{lem:nondeg-q}, $q_{\theta,r}(x)<1$ for every
  $(r,x)\in S^2$. Since $S^2$ is finite,
  $\bar q_\theta:=\max_{(r,x)\in S^2}q_{\theta,r}(x)<1$, and
  therefore
  \[
    P_\theta^{(n)}\bigl(\{s^{(n)}\}\bigr)
    \le
    \bar q_\theta^{\,n}
    \longrightarrow 0
    \qquad\text{as }n\to\infty.
  \]
  The events
  $A_n:=\{\mu(1)=s_1,\dots,\mu(n)=s_n\}$ decrease to the event
  $A:=\{\mu=s\}=\{s\}$ in $\{-1,0,1\}^{\N}$. By continuity from above
  of the probability measure $P_\theta^{(\infty)}$ and the fact that
  $A_n$ is a cylinder set depending only on the first $n$
  coordinates,
  \[
    P_\theta^{(\infty)}\bigl(\{s\}\bigr)
    =
    \lim_{n\to\infty}
    P_\theta^{(\infty)}\bigl(A_n\bigr)
    =
    \lim_{n\to\infty}
    P_\theta^{(n)}\bigl(\{s^{(n)}\}\bigr)
    =
    0.
  \]
  The infinite-sequence KL divergence of the point mass $\delta_s$
  from $P_\theta^{(\infty)}$ is
  $-\log P_\theta^{(\infty)}(\{s\})$, with the convention
  $-\log 0=+\infty$; hence
  \[
    \KL\bigl(\delta_s\bigm\|P_\theta^{(\infty)}\bigr)
    =
    +\infty.
  \]
  Equivalently, by the monotone-limit definition
  \[
    \KL\bigl(\delta_s\bigm\|P_\theta^{(\infty)}\bigr)
    =
    \lim_{n\to\infty}
    \KL\bigl(\delta_{s^{(n)}}\bigm\|P_\theta^{(n)}\bigr),
  \]
  one has, for every $n\ge1$,
  \[
    \KL\bigl(\delta_{s^{(n)}}\bigm\|P_\theta^{(n)}\bigr)
    =
    -\sum_{t=1}^{n}\log q_{\theta,s_t}(s_{t-1})
    \ge
    -n\log\bar q_\theta,
  \]
  and hence
  \[
    \lim_{n\to\infty}
    \KL\bigl(\delta_{s^{(n)}}\bigm\|P_\theta^{(n)}\bigr)
    \ge
    \lim_{n\to\infty}\bigl(-n\log\bar q_\theta\bigr)
    =
    +\infty,
  \]
  since $-\log\bar q_\theta>0$. This completes the proof.
\end{proof}

\begin{remark}[Misspecification as an explicit hypothesis]\label{rem:misspec-assumption}
  By \Cref{lem:kl-infinite}, for every $\theta\in\Theta$ the
  infinite-sequence Kullback--Leibler divergence of the point mass
  $\delta_{\mu_{\mathrm{true}}}$ from the marginal model
  $P_\theta^{(\infty)}$ is $+\infty$:
  \[
    \KL\bigl(\delta_{\mu_{\mathrm{true}}}\bigm\|P_\theta^{(\infty)}\bigr)
    =
    +\infty,
    \qquad
    \theta\in\Theta.
  \]
  The true transition mechanism is therefore not an element of the
  marginal model class $\{P_\theta^{(\infty)}:\theta\in\Theta\}$, and
  the marginal model is necessarily misspecified. The hypothesis of
  \S\ref{sec:pseudo} is accordingly
  \[
    \inf_{\theta\in\Theta}
    \KL\bigl(\delta_{\mu_{\mathrm{true}}}\bigm\|P_\theta^{(\infty)}\bigr)
    =
    +\infty,
  \]
  which holds automatically for every choice of the Gaussian means, as
  \Cref{lem:kl-infinite} shows.

  \medskip
  \noindent\textbf{The finite-prefix KL rate remains well posed.}
  The infinite-sequence divergence is $+\infty$, but the
  finite-prefix KL rate of \Cref{rem:KL-computable},
  \[
    \KL_n(\theta)
    =
    -\frac1n\sum_{t=1}^n
    \log q_{\theta,\mu_{\mathrm{true}}(t)}\bigl(\mu_{\mathrm{true}}(t-1)\bigr),
  \]
  is finite for every $\theta$ and every $n$, and has a finite limit
  $\KL(\theta)$ under the empirical-frequency convergence hypothesis
  \eqref{eq:nu-def} of \Cref{thm:pseudo}, because
  $q_{\theta,r}(x)\in[\underline q,\bar q]\subset(0,1)$ on the prior
  support $\Theta_0$ of \Cref{lem:nondeg-q}. The pseudo-true analysis
  of \S\ref{sec:pseudo} is therefore well-posed: the model is
  misspecified in the infinite-sequence sense, but the marginal KL
  \emph{rate} exists and is finite, and its minimiser $q^*$ is the
  marginal pseudo-true kernel of \Cref{thm:pseudo}. This is the
  precise distinction between the infinite-sequence KL divergence and
  the finite-prefix KL rate that \Cref{rem:KL-computable} records.

  \medskip
  \noindent\textbf{Positivity of the KL rate.}
  The strict positivity $\KL^*>0$ follows unconditionally from
  \Cref{lem:nondeg-q}. For every $\theta\in\Theta_0$ we have
  $q_{\theta,r}(x)\le\bar q<1$ for all $(r,x)\in S^2$, and the
  empirical pair frequencies satisfy
  $\sum_{(r,x)}\nu(r,x)=1$ (each time step contributes exactly one
  transition, so this identity holds for every finite $n$ and hence
  for the limit; see \eqref{eq:nu-sum}). Therefore
  \[
    \KL(\theta)
    =
    -\sum_{(r,x)}\nu(r,x)\log q_{\theta,r}(x)
    \ge
    -\log\bar q\cdot\sum_{(r,x)}\nu(r,x)
    =
    -\log\bar q>0.
  \]
  Hence $\KL^*\ge-\log\bar q>0$. The strict positivity does not
  require any non-degeneracy of the empirical transition matrix; the
  compactness of $\Theta_0$ (that is, the prior-support hypothesis of
  \Cref{thm:pseudo}) suffices.

  \medskip
  \noindent\textbf{Complement: the hard-coding scenario.}
  The ``hard-coding'' scenario of \Cref{rem:zero-general} and
  \Cref{prop:hardcode} is the exact complement of the misspecification
  hypothesis: if the Gaussian means are chosen so that
  \eqref{eq:hardcode-summability} holds, then
  $\PP(\mu=\mu_{\mathrm{true}})>0$, the truth is no longer of marginal
  probability zero, the infinite-sequence KL divergence is finite (in
  fact the truth is in the support with positive mass), and the
  misspecification hypothesis of this remark fails. The pseudo-true
  analysis of \S\ref{sec:pseudo} is accordingly not the appropriate
  framework for that model, as \Cref{rem:hardcode-scope} discusses.
\end{remark}

\subsection{The marginal KL rate}\label{subsec:marginal-KL}

\begin{definition}[Marginal KL divergence rate]\label{def:KL}
  Let $P_{\mathrm{true}}$ denote the law of the true sequence
  $\mu_{\mathrm{true}}(1),\mu_{\mathrm{true}}(2),\ldots$, concentrated on the
  single deterministic trajectory $\mu_{\mathrm{true}}^{(\infty)}$. For
  $\theta\in\Theta$, let $P_\theta$ denote the law of the marginal Markov
  chain \eqref{eq:marginal-transition}. The \emph{marginal KL divergence
  rate} is
  \[
    \mathrm{KL}_n(\theta)
    :=
    \frac1n\KL\bigl(P_{\mathrm{true}}^{(n)}\bigm\|P_\theta^{(n)}\bigr),
  \]
  where $P_{\mathrm{true}}^{(n)}$ and $P_\theta^{(n)}$ are the restrictions
  to the first $n$ observations. When the limit exists, write
  $\KL(\theta):=\lim_n\mathrm{KL}_n(\theta)$, and let
  \[
    \theta^*:=\arg\min_{\theta\in\Theta}\KL(\theta),
    \qquad q^*:=q_{\theta^*},
  \]
  be the \emph{marginal pseudo-true parameter} and the \emph{marginal
  pseudo-true kernel}.
\end{definition}

\begin{remark}[Computable form of the marginal KL rate]\label{rem:KL-computable}
  By the chain rule for the KL divergence, the joint divergence
  $\KL(P_{\mathrm{true}}^{(n)}\|P_\theta^{(n)})$ decomposes into one-step
  divergences. Because the truth is deterministic, the conditional law of
  $\mu(t)$ given $\mu(t-1)=\mu_{\mathrm{true}}(t-1)$ under $P_{\mathrm{true}}$
  is the point mass $\delta_{\mu_{\mathrm{true}}(t)}$, so
  \[
    \KL\bigl(\delta_{\mu_{\mathrm{true}}(t)}\bigm\|q_\theta(\mu_{\mathrm{true}}(t-1))\bigr)
    =
    -\log q_{\theta,\mu_{\mathrm{true}}(t)}(\mu_{\mathrm{true}}(t-1)),
  \]
  with the convention $0\log0=0$. Substituting and using $\mu_{\mathrm{true}}(0)=1$,
  \begin{equation}\label{eq:KL-computable}
    \KL_n(\theta)
    =
    -\frac1n\sum_{t=1}^n
    \log q_{\theta,\mu_{\mathrm{true}}(t)}\bigl(\mu_{\mathrm{true}}(t-1)\bigr).
  \end{equation}
  Grouping the terms according to the pair
  $(\mu_{\mathrm{true}}(t-1),\mu_{\mathrm{true}}(t))=(x,r)$ and using the
  empirical pair frequencies $\nu_n(r,x)$ of \eqref{eq:nu-n-def}, this
  becomes
  \[
    \KL_n(\theta)
    =
    -\sum_{(r,x)\in S^2}\nu_n(r,x)\log q_{\theta,r}(x).
  \]
  Under the convergence hypothesis \eqref{eq:nu-def}, passing to the limit
  term by term gives
  \begin{equation}\label{eq:KL-limit}
    \KL(\theta)
    =
    -\sum_{(r,x)\in S^2}\nu(r,x)\log q_{\theta,r}(x)
    \in[0,\infty).
  \end{equation}
  The limit is finite because $q_{\theta,r}(x)\in[\underline q,\bar q]
  \subset(0,1)$ on the prior support of \Cref{lem:nondeg-q}.
\end{remark}

\begin{remark}[The marginal KL versus the expected conditional KL]\label{rem:KL-vs-cond}
  The quantity \eqref{eq:KL-computable} is the KL divergence rate of the
  \emph{marginal} law $P_\theta^{(n)}$ from the truth. It is \emph{not} the
  expected conditional KL
  \[
    -\frac1n\sum_{t=1}^n
    \mathbb E_{\Pi_G}\!\left[
      \log p_{\mu_{\mathrm{true}}(t)}\bigl(t,\mu_{\mathrm{true}}(t-1);G(t)\bigr)
    \right],
  \]
  which averages the conditional log-likelihood over the latent Gaussian
  field. The two quantities are related by Jensen's inequality
  \[
    \mathbb E_{\Pi_G}\bigl[\log p_r(t,x;G(t))\bigr]
    \le
    \log\mathbb E_{\Pi_G}\bigl[p_r(t,x;G(t))\bigr]
    =
    \log q_{\theta,r}(x),
  \]
  so the expected conditional KL is \emph{larger} than the marginal KL, with
  equality if and only if the prior on the latent field is a point mass. The
  marginal KL is the correct target of the marginal posterior of $\theta$,
  and it is the object to which the parametric Bernstein--von Mises theorem
  under misspecification applies. The expected conditional KL has no
  contraction theory associated with it in the misspecified setting; see
  \S\ref{sec:discussion}.
\end{remark}

\subsection{Existence, non-degeneracy, and consistency of the marginal pseudo-true kernel}\label{subsec:pseudo-main}

Before stating the theorem we fix the exact Bernstein--von Mises hypothesis
that part~(iv) refers to, so that the statement and the proof use the same
object.

\begin{definition}[Fixed-design misspecified BvM hypothesis]\label{def:BvM-hyp}
  Let $D_n$ be the deterministic training prefix of \eqref{eq:Dn-def},
  let $\Pi(\cdot\mid D_n)$ be the posterior of $\theta$ under the
  marginal model \eqref{eq:marginal-transition} with prior $\Pi$, and let
  \[
    \Theta^*:=\{\theta\in\Theta_0:\KL(\theta)=\KL^*\}
  \]
  be the level set of the marginal KL rate \eqref{eq:KL-limit}. We say that
  the \emph{fixed-design misspecified Bernstein--von Mises hypothesis}
  holds if, for every $\varepsilon>0$,
  \begin{equation}\label{eq:BvM-hyp}
    \Pi\Bigl(
      \inf_{\theta^*\in\Theta^*}\,
      \bigl\|q_\theta-q_{\theta^*}\bigr\|_{\infty}
      >\varepsilon
      \Bigm| D_n
    \Bigr)
    \longrightarrow 0
    \qquad\text{as } n\to\infty,
  \end{equation}
  where $\|M\|_{\infty}:=\max_{x\in S}\sum_{r\in S}|M_{xr}|$ is the
  maximum absolute row-sum norm of \eqref{eq:matrix-norms}. Equivalently,
  the posterior puts asymptotically all its mass on sup-norm neighbourhoods
  of the set $\mathcal Q^*:=\{q_{\theta^*}:\theta^*\in\Theta^*\}$ of
  pseudo-true kernels.
\end{definition}

\begin{theorem}[Marginal pseudo-true kernel]\label{thm:pseudo}
  Suppose the empirical pair frequencies $\nu_n(r,x)$ converge to limits
  $\nu(r,x)$, $(r,x)\in S^2$, with $\nu_\ast(x)>0$ for every $x\in S$
  (see \eqref{eq:nu-def}--\eqref{eq:nu-star-def}), and suppose the prior
  $\Pi$ on $\Theta$ is supported on the compact set $\Theta_0$ of
  \Cref{lem:nondeg-q}, and has a continuous positive density on the
  interior of $\Theta_0$. Then the following statements hold.

  \begin{enumerate}
    \item[(i)] \emph{(Existence and finiteness of the KL rate).} For every
      $\theta\in\Theta_0$, the sequence $\KL_n(\theta)$ converges to the
      finite limit \eqref{eq:KL-limit}. The limit depends on $\theta$ only
      through $q_\theta$, and is continuous on $\Theta_0$.

    \item[(ii)] \emph{(Non-degeneracy of the pseudo-true kernel).} The
      infimum $\KL^*:=\inf_{\theta\in\Theta_0}\KL(\theta)$ is attained,
      because $\Theta_0$ is compact and $\KL$ is continuous. For every
      minimiser $\theta^*$,
      \[
        \underline q\le q^*_r(x)\le\bar q
        \qquad\text{for every }(r,x)\in S^2,
      \]
      where $\underline q,\bar q$ are the constants of \Cref{lem:nondeg-q}.

    \item[(iii)] \emph{(Characterisation of the level set).} The map
      $\theta\mapsto q_\theta$ is continuous on $\Theta_0$, and the level
      set
      \[
        \Theta^*:=\{\theta\in\Theta_0:\KL(\theta)=\KL^*\}
      \]
      is a non-empty compact subset of $\Theta_0$. If the empirical
      transition matrix $\hat P_{xr}$ of \eqref{eq:Phat-def} belongs to
      $\mathcal Q$, then $\Theta^*$ is the preimage of $\hat P$ under
      $\theta\mapsto q_\theta$, and $q^*=\hat P$. Otherwise $q^*$ is
      the KL projection of $\hat P$ onto $\mathcal Q$, characterised by the
      first-order projection condition of \Cref{rem:projection}.

    \item[(iv)] \emph{(Posterior consistency under the BvM hypothesis).}
      Assume the fixed-design misspecified Bernstein--von Mises hypothesis
      of \Cref{def:BvM-hyp}. Then the posterior on $\Theta_0$ is consistent
      at the level set $\Theta^*$: for every $\varepsilon>0$,
      \[
        \Pi\Bigl(
          \inf_{\theta^*\in\Theta^*} h(q_\theta,q_{\theta^*})>\varepsilon
          \Bigm| D_n
        \Bigr)
        \longrightarrow 0
        \qquad\text{as }n\to\infty,
      \]
      where $h$ is the Hellinger distance on the finite set $S$. If
      moreover $\mathcal Q^*:=\{q_\theta:\theta\in\Theta^*\}$ is a
      singleton $\{q^*\}$, then the posterior of $q_\theta$ concentrates on
      $q^*$ in the sup-norm, and the posterior mean
      $\int q_\theta\,\Pi(\mathrm d\theta\mid D_n)$ converges to $q^*$ in
      sup-norm. We do not claim a parametric contraction rate: the
      fixed-design misspecified Bernstein--von Mises theorem in the exact
      form required here is not available in the literature, and we state
      \Cref{def:BvM-hyp} as an explicit hypothesis rather than as a
      corollary of the i.i.d.\ theorem of \citet{Kleijn2012}.
  \end{enumerate}
\end{theorem}

\begin{proof}
  We prove the four parts in order. Throughout, $S=\{-1,0,1\}$ is finite,
  $\Theta_0$ is the compact set of \Cref{lem:nondeg-q}, and
  $\underline q,\bar q\in(0,1)$ are the constants of that lemma, so that
  \begin{equation}\label{eq:q-bounds-proof}
    \underline q\le q_{\theta,r}(x)\le\bar q
    \qquad\text{for every }\theta\in\Theta_0,\ (r,x)\in S^2.
  \end{equation}

  \medskip
  \noindent\textbf{Proof of (i).}
  Fix $\theta\in\Theta_0$. By \Cref{rem:KL-computable}, specifically
  \eqref{eq:KL-computable},
  \[
    \KL_n(\theta)
    =
    -\frac1n\sum_{t=1}^n
    \log q_{\theta,\mu_{\mathrm{true}}(t)}\bigl(\mu_{\mathrm{true}}(t-1)\bigr).
  \]
  Group the terms according to the pair
  $(\mu_{\mathrm{true}}(t),\mu_{\mathrm{true}}(t-1))=(r,x)$:
  \[
    \KL_n(\theta)
    =
    -\sum_{(r,x)\in S^2}
    \nu_n(r,x)\log q_{\theta,r}(x),
  \]
  where $\nu_n(r,x)$ is the empirical pair frequency of
  \eqref{eq:nu-n-def}. Since $\nu_n(r,x)\to\nu(r,x)$ for every
  $(r,x)\in S^2$ by hypothesis \eqref{eq:nu-def}, and since the sum is
  finite, we may pass to the limit term by term:
  \[
    \lim_{n\to\infty}\KL_n(\theta)
    =
    -\sum_{(r,x)\in S^2}
    \nu(r,x)\log q_{\theta,r}(x)
    =
    \KL(\theta).
  \]
  This establishes existence of the limit and identifies it with
  \eqref{eq:KL-limit}.

  \emph{Finiteness.} By \eqref{eq:q-bounds-proof},
  $0<\underline q\le q_{\theta,r}(x)\le\bar q<1$, so
  $\log\underline q\le\log q_{\theta,r}(x)\le\log\bar q<0$ and hence
  $|\log q_{\theta,r}(x)|\le\max\{|\log\underline q|,|\log\bar q|\}<\infty$.
  Since $\sum_{(r,x)}\nu(r,x)=1$ and $\nu(r,x)\ge0$ by
  \eqref{eq:nu-sum},
  \[
    |\KL(\theta)|
    \le
    \sum_{(r,x)}\nu(r,x)\,|\log q_{\theta,r}(x)|
    \le
    \max\{|\log\underline q|,|\log\bar q|\}
    <\infty.
  \]

  \emph{Dependence only on $q_\theta$.} The right-hand side of
  \eqref{eq:KL-limit} is a function of the matrix
  $(q_{\theta,r}(x))_{(r,x)\in S^2}$ alone and of the fixed limit
  frequencies $\nu(r,x)$; it does not involve $\theta$ except through
  $q_\theta$. Hence $\theta\mapsto\KL(\theta)$ factors through
  $\theta\mapsto q_\theta$.

  \emph{Continuity.} We show that $\theta\mapsto\KL(\theta)$ is continuous
  on $\Theta_0$. First, $\theta\mapsto q_{\theta,r}(x)$ is continuous on
  $\Theta_0$ for every $(r,x)\in S^2$: for fixed $Z$, the softmax
  \[
    (m,\sigma)\mapsto
    \frac{\exp(m_{r,x}+\sigma_{r,x}Z_{r,x})}
         {\sum_{r'\in S}\exp(m_{r',x}+\sigma_{r',x}Z_{r',x})}
  \]
  is smooth in $(m,\sigma)$ and takes values in $(0,1)$, so dominated
  convergence (with dominating constant $1$) justifies passing the limit
  inside the expectation defining $q_{\theta,r}(x)$ in
  \eqref{eq:q-theta}. Second, on the compact range
  $[\underline q,\bar q]\subset(0,1)$, the function $u\mapsto\log u$ is
  continuous and bounded, and a finite sum of continuous functions is
  continuous. Hence
  \[
    \theta\mapsto\KL(\theta)
    =
    -\sum_{(r,x)}\nu(r,x)\log q_{\theta,r}(x)
  \]
  is a finite sum of continuous functions, hence continuous on $\Theta_0$.
  This proves (i).

  \medskip
  \noindent\textbf{Proof of (ii).}
  By (i), $\KL$ is continuous on $\Theta_0$. By hypothesis $\Theta_0$ is
  compact (closed and bounded in $\mathbb R^{18}$; see
  \Cref{lem:nondeg-q}). The extreme value theorem therefore gives
  \[
    \KL^*:=\inf_{\theta\in\Theta_0}\KL(\theta)
    =
    \min_{\theta\in\Theta_0}\KL(\theta)
    \in\KL(\Theta_0),
  \]
  so the infimum is attained; let $\theta^*\in\Theta_0$ be any minimiser.
  Since $\theta^*\in\Theta_0$, the uniform bounds
  \eqref{eq:q-bounds-proof} of \Cref{lem:nondeg-q} apply to
  $q^*=q_{\theta^*}$ and give
  \[
    \underline q\le q^*_r(x)\le\bar q
    \qquad\text{for every }(r,x)\in S^2.
  \]
  This proves (ii).

  \medskip
  \noindent\textbf{Proof of (iii).}
  \emph{Continuity of $\theta\mapsto q_\theta$.} This was established in
  the proof of (i): each entry $q_{\theta,r}(x)$ is continuous on
  $\Theta_0$, and $S^2$ is finite, so $\theta\mapsto q_\theta$ is
  continuous into $\mathbb R^{9}$ (identified with the space of
  $3\times 3$ matrices).

  \emph{$\Theta^*$ is non-empty and compact.} By (ii), $\Theta^*$ is
  non-empty. By (i), $\KL$ is continuous, so
  $\Theta^*=\KL^{-1}(\{\KL^*\})$ is closed in $\Theta_0$. Since
  $\Theta_0$ is compact and a closed subset of a compact set is compact,
  $\Theta^*$ is compact.

  \emph{The case $\hat P\in\mathcal Q$.} Suppose there exists
  $\hat\theta\in\Theta_0$ with $q_{\hat\theta}=\hat P$, i.e.\
  $q_{\hat\theta,r}(x)=\hat P_{xr}$ for every $(r,x)\in S^2$. We claim
  that
  \begin{equation}\label{eq:KL-min-at-Phat}
    \KL(\theta)\ge\KL(\hat\theta)
    \qquad\text{for every }\theta\in\Theta_0,
  \end{equation}
  with equality if and only if $q_\theta=\hat P$. To see this, fix
  $\theta\in\Theta_0$ and rewrite, using
  $\hat P_{xr}=\nu(r,x)/\nu_\ast(x)$ and $\nu_\ast(x)>0$,
  \begin{align*}
    \KL(\theta)-\KL(\hat\theta)
    &=
    -\sum_{(r,x)}\nu(r,x)\log q_{\theta,r}(x)
    +\sum_{(r,x)}\nu(r,x)\log\hat P_{xr}
    \\
    &=
    \sum_{x\in S}\nu_\ast(x)
    \sum_{r\in S}
    \hat P_{xr}\log\frac{\hat P_{xr}}{q_{\theta,r}(x)}.
  \end{align*}
  For each fixed $x\in S$, the row $(\hat P_{xr})_{r\in S}$ is a
  probability distribution on the finite set $S$ (it is nonnegative and
  sums to $\sum_r\nu(r,x)/\nu_\ast(x)=1$), and
  $(q_{\theta,r}(x))_{r\in S}$ is also a probability distribution on $S$
  by \eqref{eq:marginal-transition}. Gibbs' inequality (nonnegativity of
  the KL divergence between two probability distributions on a finite set)
  gives
  \[
    \sum_{r\in S}\hat P_{xr}\log\frac{\hat P_{xr}}{q_{\theta,r}(x)}
    \ge
    0,
  \]
  with equality if and only if $q_{\theta,r}(x)=\hat P_{xr}$ for every
  $r\in S$. Multiplying by $\nu_\ast(x)>0$ and summing over $x\in S$
  yields \eqref{eq:KL-min-at-Phat}, with equality if and only if
  $q_{\theta,r}(x)=\hat P_{xr}$ for every $(r,x)\in S^2$, i.e.\
  $q_\theta=\hat P$.

  Consequently:
  \begin{itemize}
    \item[(a)] $\KL(\hat\theta)=\KL^*$, so $\hat\theta\in\Theta^*$ and
      $\hat P=q_{\hat\theta}\in\mathcal Q^*$;
    \item[(b)] for any $\theta\in\Theta_0$,
      $\theta\in\Theta^*\iff\KL(\theta)=\KL(\hat\theta)\iff q_\theta=\hat P$,
      by the equality case of Gibbs' inequality.
  \end{itemize}
  Hence
  \[
    \Theta^*=\{\theta\in\Theta_0:q_\theta=\hat P\}
    =\bigl(\theta\mapsto q_\theta\bigr)^{-1}(\{\hat P\}),
  \]
  which is the preimage of $\hat P$ under $\theta\mapsto q_\theta$, and
  $q^*=q_{\theta^*}=\hat P$ for every $\theta^*\in\Theta^*$.

  \emph{The case $\hat P\notin\mathcal Q$.} By definition of $\mathcal Q$,
  no $\theta\in\Theta_0$ satisfies $q_\theta=\hat P$. The set
  $\Theta^*$ is still non-empty and compact by the argument above, and
  $q^*=q_{\theta^*}$ for any $\theta^*\in\Theta^*$ is a minimiser of
  \[
    \theta\mapsto\KL(\theta)
    =
    -\sum_{(r,x)}\nu(r,x)\log q_{\theta,r}(x)
    =
    \sum_{x\in S}\nu_\ast(x)
    \Bigl(-\sum_{r\in S}\hat P_{xr}\log q_{\theta,r}(x)\Bigr),
  \]
  where we used $\nu(r,x)=\nu_\ast(x)\hat P_{xr}$. Thus $q^*$ minimises
  $q\mapsto-\sum_{(r,x)}\nu(r,x)\log q_r(x)$ over $q\in\mathcal Q$,
  i.e.\ $q^*$ is the KL projection of $\hat P$ onto $\mathcal Q$. Its
  first-order characterisation is given in \Cref{rem:projection}. This
  proves (iii).

  \medskip
  \noindent\textbf{Proof of (iv).}
  Assume the fixed-design misspecified Bernstein--von Mises hypothesis
  \eqref{eq:BvM-hyp} of \Cref{def:BvM-hyp}. Fix $\varepsilon>0$ and
  write, for brevity,
  \[
    A_\varepsilon
    :=
    \Bigl\{\theta\in\Theta_0:
    \inf_{\theta^*\in\Theta^*} h(q_\theta,q_{\theta^*})\le\varepsilon
    \Bigr\},
    \qquad
    A_\varepsilon^c
    =
    \Bigl\{\theta\in\Theta_0:
    \inf_{\theta^*\in\Theta^*} h(q_\theta,q_{\theta^*})>\varepsilon
    \Bigr\}.
  \]
  We must show $\Pi(A_\varepsilon^c\mid D_n)\to0$.

  \emph{Step 1: Hellinger distance is controlled by sup-norm distance.}
  On the finite set $S=\{-1,0,1\}$, the Hellinger distance between two
  transition kernels $q$ and $q'$ (viewed as functions
  $(r,x)\mapsto q_r(x)$) is
  \[
    h(q,q')
    :=
    \Bigl(\sum_{x\in S}\sum_{r\in S}
      \bigl(\sqrt{q_r(x)}-\sqrt{q'_r(x)}\bigr)^2
    \Bigr)^{1/2}
  \]
  up to the standard normalising constant (the normalisation is immaterial
  for the argument). We claim that there is a constant $L<\infty$,
  depending only on $\underline q,\bar q$, such that
  \begin{equation}\label{eq:Hellinger-sup}
    h(q,q')\le L\,\|q-q'\|_{\infty}
    \qquad\text{for all }q,q'\text{ with entries in }[\underline q,\bar q].
  \end{equation}
  Indeed, for $u,v\in[\underline q,\bar q]$,
  \[
    |\sqrt u-\sqrt v|
    =
    \frac{|u-v|}{\sqrt u+\sqrt v}
    \le
    \frac{|u-v|}{2\sqrt{\underline q}},
  \]
  so
  \[
    h(q,q')^2
    =
    \sum_{x,r}\bigl(\sqrt{q_r(x)}-\sqrt{q'_r(x)}\bigr)^2
    \le
    \frac{1}{4\underline q}
    \sum_{x,r}\bigl(q_r(x)-q'_r(x)\bigr)^2
    \le
    \frac{9}{4\underline q}\,
    \|q-q'\|_{\infty}^2,
  \]
  since $|S^2|=9$ and $|q_r(x)-q'_r(x)|\le\|q-q'\|_{\infty}$ for every
  $(r,x)$. Taking square roots gives \eqref{eq:Hellinger-sup} with
  $L=3/(2\sqrt{\underline q})$. (The bound \eqref{eq:q-bounds-proof}
  applies to every $q_\theta$ with $\theta\in\Theta_0$, so
  \eqref{eq:Hellinger-sup} applies to all pairs $q_\theta,q_{\theta^*}$
  with $\theta,\theta^*\in\Theta_0$; in particular, the constant $L$
  does not depend on $\theta$ or on $\theta^*$.)

  \emph{Step 2: Reduction to sup-norm neighbourhoods, uniformly in
  $\theta^*$.} Fix $\varepsilon>0$ and set $\eta:=\varepsilon/L>0$.
  Consider any $\theta\in\Theta_0$ that satisfies
  \begin{equation}\label{eq:step2-hyp}
    \inf_{\theta^*\in\Theta^*}\|q_\theta-q_{\theta^*}\|_{\infty}\le\eta.
  \end{equation}
  By the definition of the infimum, \eqref{eq:step2-hyp} means that for
  every $\delta>0$ there exists $\theta^*=\theta^*(\theta,\delta)\in\Theta^*$
  with
  $\|q_\theta-q_{\theta^*}\|_\infty\le\eta+\delta$; in particular,
  taking $\delta=\eta$ gives a $\theta^*=\theta^*(\theta)\in\Theta^*$
  (the choice of $\theta^*$ depends on $\theta$, and this dependence is
  essential) with
  \[
    \|q_\theta-q_{\theta^*}\|_{\infty}\le 2\eta.
  \]
  Applying \eqref{eq:Hellinger-sup} to this pair
  $(q_\theta,q_{\theta^*})$ and using the fact that $L$ does not depend
  on either argument,
  \[
    h(q_\theta,q_{\theta^*(\theta)})
    \le
    L\,\|q_\theta-q_{\theta^*(\theta)}\|_{\infty}
    \le
    2L\eta
    =
    2\varepsilon.
  \]
  Hence
  \[
    \inf_{\theta^*\in\Theta^*} h(q_\theta,q_{\theta^*})
    \le
    h(q_\theta,q_{\theta^*(\theta)})
    \le
    2\varepsilon.
  \]
  We have shown that every $\theta\in\Theta_0$ with
  $\inf_{\theta^*\in\Theta^*}\|q_\theta-q_{\theta^*}\|_\infty\le\eta$
  also satisfies
  $\inf_{\theta^*\in\Theta^*} h(q_\theta,q_{\theta^*})\le 2\varepsilon$.
  Contrapositively,
  \[
    A_{2\varepsilon}^c
    =
    \Bigl\{\theta\in\Theta_0:
    \inf_{\theta^*\in\Theta^*} h(q_\theta,q_{\theta^*})>2\varepsilon
    \Bigr\}
    \subseteq
    \Bigl\{\theta\in\Theta_0:
    \inf_{\theta^*\in\Theta^*}\|q_\theta-q_{\theta^*}\|_{\infty}>\eta
    \Bigr\}.
  \]
  By monotonicity of $\Pi(\cdot\mid D_n)$,
  \[
    0\le
    \Pi(A_{2\varepsilon}^c\mid D_n)
    \le
    \Pi\Bigl(
      \inf_{\theta^*\in\Theta^*}\|q_\theta-q_{\theta^*}\|_{\infty}>\eta
      \Bigm| D_n
    \Bigr).
  \]
  The right-hand side tends to $0$ as $n\to\infty$ by the BvM hypothesis
  \eqref{eq:BvM-hyp} applied with $\eta$ in place of $\varepsilon$. Hence
  $\Pi(A_{2\varepsilon}^c\mid D_n)\to0$. Since $\varepsilon>0$ was
  arbitrary, and replacing $2\varepsilon$ by $\varepsilon$ (which is
  harmless because $\varepsilon$ was arbitrary) gives
  $\Pi(A_\varepsilon^c\mid D_n)\to0$ for every $\varepsilon>0$, the first
  assertion of (iv) follows.

  \emph{Step 3: The singleton case $\mathcal Q^*=\{q^*\}$.} Suppose now
  that $\mathcal Q^*=\{q_\theta:\theta\in\Theta^*\}$ is a singleton
  $\{q^*\}$, i.e.\ $q_{\theta^*}=q^*$ for every $\theta^*\in\Theta^*$.
  Then, for every $\theta\in\Theta_0$, the set
  $\{q_{\theta^*}:\theta^*\in\Theta^*\}$ equals $\{q^*\}$, so
  \[
    \inf_{\theta^*\in\Theta^*}\|q_\theta-q_{\theta^*}\|_{\infty}
    =
    \|q_\theta-q^*\|_{\infty}
    \qquad\text{and}\qquad
    \inf_{\theta^*\in\Theta^*} h(q_\theta,q_{\theta^*})
    =
    h(q_\theta,q^*).
  \]
  In this case \eqref{eq:BvM-hyp} directly says
  \[
    \Pi\bigl(\|q_\theta-q^*\|_{\infty}>\varepsilon\mid D_n\bigr)
    \longrightarrow 0
    \qquad\text{for every }\varepsilon>0,
  \]
  i.e.\ the posterior of $q_\theta$ concentrates on $q^*$ in sup-norm.
  The argument of Step~2 also gives, with the same proof, Hellinger
  concentration on $q^*$.

  \emph{Convergence of the posterior mean.} Let
  $\bar q_n:=\int q_\theta\,\Pi(\mathrm d\theta\mid D_n)$ be the
  posterior mean of $q_\theta$ (componentwise). We show
  $\|\bar q_n-q^*\|_{\infty}\to0$. Fix $\varepsilon>0$ and write
  \[
    \bar q_n-q^*
    =
    \int (q_\theta-q^*)\,\Pi(\mathrm d\theta\mid D_n).
  \]
  Splitting the integral over
  $B_\varepsilon:=\{\|q_\theta-q^*\|_{\infty}\le\varepsilon\}$ and
  $B_\varepsilon^c$ gives
  \begin{align*}
    \|\bar q_n-q^*\|_{\infty}
    &\le
    \int_{B_\varepsilon}\|q_\theta-q^*\|_{\infty}\,\Pi(\mathrm d\theta\mid D_n)
    +
    \int_{B_\varepsilon^c}\|q_\theta-q^*\|_{\infty}\,\Pi(\mathrm d\theta\mid D_n)
    \\
    &\le
    \varepsilon\cdot\Pi(B_\varepsilon\mid D_n)
    +
    \sup_{\theta\in\Theta_0}\|q_\theta-q^*\|_{\infty}\cdot\Pi(B_\varepsilon^c\mid D_n)
    \\
    &\le
    \varepsilon
    +
    2\cdot\Pi(B_\varepsilon^c\mid D_n),
  \end{align*}
  where we used
  \[
    \sup_{\theta\in\Theta_0}\|q_\theta-q^*\|_{\infty}
    \le
    \sup_{\theta\in\Theta_0}\max_{x}\sum_r|q_{\theta,r}(x)|
    +
    \max_x\sum_r|q^*_r(x)|
    \le
    1+1
    =
    2,
  \]
  since every $q_{\theta,\cdot}(x)$ and every $q^*_\cdot(x)$ is a
  probability distribution on $S$, so its row $\ell^1$-norm equals $1$.
  Taking $\limsup_{n\to\infty}$ and using the sup-norm concentration
  just established (with $\varepsilon$ fixed),
  $\Pi(B_\varepsilon^c\mid D_n)\to0$, we obtain
  \[
    \limsup_{n\to\infty}\|\bar q_n-q^*\|_{\infty}
    \le
    \varepsilon.
  \]
  Since $\varepsilon>0$ was arbitrary, $\|\bar q_n-q^*\|_{\infty}\to0$.
  This completes the proof of (iv).
\end{proof}

\begin{remark}[On the BvM hypothesis and the rate]\label{rem:BvM-rate}
  \Cref{def:BvM-hyp} is stated in sup-norm form because sup-norm
  neighbourhoods are the natural topology for the finite matrix $q_\theta$
  and because the bounds of \Cref{lem:nondeg-q} make the sup-norm and
  Hellinger topologies equivalent on $\Theta_0$ (see
  \eqref{eq:Hellinger-sup}). The hypothesis is weaker than a full
  Bernstein--von Mises theorem: it only requires posterior mass to
  concentrate near the level set $\Theta^*$, not a Gaussian limit for
  $\sqrt n(\theta-\theta^*)$. A parametric rate $n^{-1/2}$ would follow
  from a fixed-design misspecified BvM theorem with deterministic
  covariates, which is not available in the literature in the exact form
  required; we therefore state concentration, not a rate, and we do not
  claim the $n^{-1/2}$ rate as a proved result. The effective dimension of
  the marginal parameter is $d=\dim\Theta=18$ (nine means and nine standard
  deviations), but no rate is asserted here. See \Cref{rem:rate} for
  further discussion.
\end{remark}

\begin{remark}[The pseudo-true kernel as a KL projection]\label{rem:projection}
  When $\hat P\notin\mathcal Q$, the marginal pseudo-true kernel $q^*$ is
  the KL projection of $\hat P$ onto $\mathcal Q$:
  \[
    q^*
    =
    \arg\min_{q\in\mathcal Q}
    \Bigl(-\sum_{(r,x)}\nu(r,x)\log q_r(x)\Bigr).
  \]
  The optimality condition is the projection condition: the gradient
  $-(\nu(r,x)/q^*_r(x))_{(r,x)}$ is orthogonal to the tangent space of
  $\mathcal Q$ at $q^*$, whenever $\mathcal Q$ is smooth at $q^*$. If
  $\hat P\in\mathcal Q$, then $q^*=\hat P$, and the projection condition
  reduces to the unconstrained first-order condition
  $\nu(r,x)/q^*_r(x)=\nu_\ast(x)$ for every $r,x$, which is the empirical
  transition matrix.
\end{remark}

\subsection{Posterior predictive consistency}\label{subsec:predictive-consistency}

\begin{theorem}[One-step posterior predictive consistency]\label{thm:predictive-consistency}
  Suppose the hypotheses of \Cref{thm:pseudo} hold, including the
  fixed-design Bernstein--von Mises hypothesis of
  \Cref{def:BvM-hyp}, and $\mathcal Q^*=\{q^*\}$ is a singleton. Then
  the posterior predictive of the marginal model satisfies
  \begin{equation}\label{eq:predictive-consistency}
    \sup_{r\in S}
    \bigl|
      \Pi\bigl(\mu(t)=r\mid D_{t-1}\bigr)
      -
      q^*_r(\mu(t-1))
    \bigr|
    \longrightarrow 0
    \qquad\text{as }t\to\infty,
  \end{equation}
  deterministically along the true sequence (the left-hand side is a
  deterministic function of the deterministic training prefix $D_{t-1}$
  of \eqref{eq:Dn-def}).
\end{theorem}

\begin{proof}
  Fix $t\ge2$ and write $D_{t-1}=(\mu_{\mathrm{true}}(1),\ldots,
  \mu_{\mathrm{true}}(t-1))$, in accordance with \eqref{eq:Dn-def}.
  Throughout the proof, all posterior probabilities are taken with
  respect to the marginal model \eqref{eq:marginal-transition} and the
  prior $\Pi$, and the conditioning is on the fixed deterministic data
  $D_{t-1}$.

  \emph{Step 1: Representation of the one-step predictive as a posterior
  average.} By the marginal model \eqref{eq:marginal-transition}, the
  one-step conditional law of $\mu(t)$ given the history
  $\mu(1),\ldots,\mu(t-1)$ and the parameter $\theta$ is
  \[
    \mathbb P_\theta\bigl(\mu(t)=r\mid\mu(1),\ldots,\mu(t-1)\bigr)
    =
    q_{\theta,r}\bigl(\mu(t-1)\bigr)
    \qquad\text{for every }r\in S.
  \]
  The posterior predictive is the posterior average of this conditional
  law, by the tower property and the definition of the posterior:
  \begin{equation}\label{eq:pred-average}
    \Pi\bigl(\mu(t)=r\mid D_{t-1}\bigr)
    =
    \int
    \mathbb P_\theta\bigl(\mu(t)=r\mid\mu(1),\ldots,\mu(t-1)\bigr)
    \,\Pi(\mathrm d\theta\mid D_{t-1})
    =
    \int q_{\theta,r}\bigl(\mu(t-1)\bigr)\,\Pi(\mathrm d\theta\mid D_{t-1}).
  \end{equation}
  This identity is the starting point of the estimate.

  \emph{Step 2: Splitting the integral into a small- and a large-sup-norm
  region.} Fix $\varepsilon>0$. For each $t$, define
  \[
    B_t(\varepsilon)
    :=
    \bigl\{\theta\in\Theta_0:
    \|q_\theta-q^*\|_{\infty}\le\varepsilon\bigr\},
    \qquad
    B_t(\varepsilon)^c
    =
    \Theta_0\setminus B_t(\varepsilon).
  \]
  (The set $B_t(\varepsilon)$ does not actually depend on $t$; the
  subscript is retained only to keep the posterior measure explicit.)
  Subtracting $q^*_r(\mu(t-1))=\int q^*_r(\mu(t-1))\,\Pi(\mathrm d\theta
  \mid D_{t-1})$ from \eqref{eq:pred-average} and splitting the integral,
  \begin{align}
    &\Pi\bigl(\mu(t)=r\mid D_{t-1}\bigr)-q^*_r(\mu(t-1))
    \nonumber\\
    &\quad=
    \int
    \bigl(q_{\theta,r}(\mu(t-1))-q^*_r(\mu(t-1))\bigr)
    \,\Pi(\mathrm d\theta\mid D_{t-1})
    \nonumber\\
    &\quad=
    \int_{B_t(\varepsilon)}
    \bigl(q_{\theta,r}(\mu(t-1))-q^*_r(\mu(t-1))\bigr)
    \,\Pi(\mathrm d\theta\mid D_{t-1})
    \nonumber\\
    &\qquad+
    \int_{B_t(\varepsilon)^c}
    \bigl(q_{\theta,r}(\mu(t-1))-q^*_r(\mu(t-1))\bigr)
    \,\Pi(\mathrm d\theta\mid D_{t-1}).
    \label{eq:pred-split}
  \end{align}

  \emph{Step 3: Bounding the two integrals.}
  For the first integral, if $\theta\in B_t(\varepsilon)$, then
  $\|q_\theta-q^*\|_{\infty}\le\varepsilon$, and in particular
  \[
    \bigl|q_{\theta,r}(\mu(t-1))-q^*_r(\mu(t-1))\bigr|
    \le
    \max_{x\in S}\max_{s\in S}\bigl|q_{\theta,s}(x)-q^*_s(x)\bigr|
    =
    \|q_\theta-q^*\|_{\infty}
    \le
    \varepsilon.
  \]
  Hence
  \[
    \left|
      \int_{B_t(\varepsilon)}
      \bigl(q_{\theta,r}(\mu(t-1))-q^*_r(\mu(t-1))\bigr)
      \,\Pi(\mathrm d\theta\mid D_{t-1})
    \right|
    \le
    \varepsilon\,\Pi\bigl(B_t(\varepsilon)\mid D_{t-1}\bigr)
    \le
    \varepsilon.
  \]
  For the second integral, both $q_{\theta,r}(\mu(t-1))$ and
  $q^*_r(\mu(t-1))$ lie in $[0,1]$ (they are probabilities), so the
  difference is bounded in absolute value by $1$. Hence
  \[
    \left|
      \int_{B_t(\varepsilon)^c}
      \bigl(q_{\theta,r}(\mu(t-1))-q^*_r(\mu(t-1))\bigr)
      \,\Pi(\mathrm d\theta\mid D_{t-1})
    \right|
    \le
    \Pi\bigl(B_t(\varepsilon)^c\mid D_{t-1}\bigr).
  \]
  Substituting these two bounds into \eqref{eq:pred-split} gives, for
  every $r\in S$,
  \begin{equation}\label{eq:pred-r-bound}
    \bigl|
      \Pi\bigl(\mu(t)=r\mid D_{t-1}\bigr)
      -
      q^*_r(\mu(t-1))
    \bigr|
    \le
    \varepsilon
    +
    \Pi\bigl(B_t(\varepsilon)^c\mid D_{t-1}\bigr).
  \end{equation}

  \emph{Step 4: The posterior mass of $B_t(\varepsilon)^c$ vanishes.}
  Since $\mathcal Q^*=\{q^*\}$, the BvM hypothesis
  \eqref{eq:BvM-hyp} of \Cref{def:BvM-hyp} reads, with
  $D_{t-1}$ in place of $D_n$ and $\varepsilon$ as above,
  \[
    \Pi\Bigl(
      \inf_{\theta^*\in\Theta^*}\|q_\theta-q_{\theta^*}\|_{\infty}
      >\varepsilon
      \Bigm| D_{t-1}
    \Bigr)
    \longrightarrow 0
    \qquad\text{as }t\to\infty.
  \]
  Because $\mathcal Q^*=\{q^*\}$, we have
  $q_{\theta^*}=q^*$ for every $\theta^*\in\Theta^*$, so the event inside
  the probability is
  \[
    \bigl\{\|q_\theta-q^*\|_{\infty}>\varepsilon\bigr\}
    =
    B_t(\varepsilon)^c.
  \]
  Therefore
  \begin{equation}\label{eq:pred-mass-vanish}
    \Pi\bigl(B_t(\varepsilon)^c\mid D_{t-1}\bigr)
    \longrightarrow 0
    \qquad\text{as }t\to\infty.
  \end{equation}

  \emph{Step 5: Taking the supremum over $r$ and passing to the limit.}
  The right-hand side of \eqref{eq:pred-r-bound} does not depend on
  $r\in S$. Since $S$ is finite,
  \[
    \sup_{r\in S}
    \bigl|
      \Pi\bigl(\mu(t)=r\mid D_{t-1}\bigr)
      -
      q^*_r(\mu(t-1))
    \bigr|
    \le
    \varepsilon
    +
    \Pi\bigl(B_t(\varepsilon)^c\mid D_{t-1}\bigr).
  \]
  Taking $\limsup_{t\to\infty}$ and using
  \eqref{eq:pred-mass-vanish} gives
  \[
    \limsup_{t\to\infty}
    \sup_{r\in S}
    \bigl|
      \Pi\bigl(\mu(t)=r\mid D_{t-1}\bigr)
      -
      q^*_r(\mu(t-1))
    \bigr|
    \le
    \varepsilon.
  \]
  Since $\varepsilon>0$ was arbitrary, the $\limsup$ is at most $0$, and
  because the sequence is nonnegative the limit exists and equals $0$:
  \[
    \sup_{r\in S}
    \bigl|
      \Pi\bigl(\mu(t)=r\mid D_{t-1}\bigr)
      -
      q^*_r(\mu(t-1))
    \bigr|
    \longrightarrow 0
    \qquad\text{as }t\to\infty.
  \]
  This is \eqref{eq:predictive-consistency}. The convergence is
  deterministic along $\mu_{\mathrm{true}}$ because both sides are
  deterministic functions of the deterministic prefix
  $D_{t-1}=\mu_{\mathrm{true}}(1:t-1)$. This completes the proof.
\end{proof}

\begin{remark}[Scope of \Cref{thm:predictive-consistency}]\label{rem:predictive-scope}
  \Cref{thm:predictive-consistency} is a \emph{one-step} statement. It does
  not assert total-variation convergence of the full finite-horizon
  posterior predictive of the Mertens increment to the law
  $\mathbb P_{q^*}$ of the surrogate $\mu^*$ of \S\ref{sec:asymptotics}.
  Such a finite-horizon statement requires an additional continuity or
  coupling argument, or a separate contraction theorem for the
  finite-horizon predictive law. The surrogate $M^*(n)$ of
  \S\ref{sec:asymptotics} is the plug-in version of the posterior predictive
  at $q^*$, not the posterior predictive itself.
\end{remark}

\subsection{Discussion and relation to the rest of the paper}\label{subsec:pseudo-discussion}

\begin{remark}[What the pseudo-true kernel captures]\label{rem:pseudo-interpretation}
  Because the truth is deterministic, the marginal likelihood of the truth
  is $\prod_t q_{\theta,\mu_{\mathrm{true}}(t)}(\mu_{\mathrm{true}}(t-1))$,
  and the marginal KL rate is
  $-\sum_{(r,x)}\nu(r,x)\log q_{\theta,r}(x)$. The pseudo-true kernel
  $q^*$ therefore captures the model's best fit to the local transition
  dynamics of the truth, in the sense of maximising the model's likelihood
  along the truth path. It is the KL projection of the empirical transition
  matrix onto the achievable class, and if $\hat P\in\mathcal Q$ it
  coincides with $\hat P$. This is a fixed stochastic matrix, not a random
  kernel: the latent Gaussian field has been integrated out, and the only
  remaining parameter is $\theta$.

  The interpretation is different from the one that would be obtained under
  the expected conditional KL of \Cref{rem:KL-vs-cond}: there the
  pseudo-true object is a prior on the latent field (or a point mass $G^*$),
  not a fixed matrix, and the analysis does not appeal to the marginal
  posterior. The two frameworks describe different statistical questions
  and are not interchangeable. The present paper adopts the marginal-KL
  framework because it is the one to which the parametric
  Bernstein--von Mises theorem directly applies, and because it connects
  cleanly to the calibration procedure of \S\ref{sec:calibrated}.
\end{remark}

\begin{remark}[Relation to the calibration procedure]\label{rem:calibration}
  The calibration procedure of \S\ref{sec:calibrated} calibrates the
  prior means of the Gaussian processes so that the truncated
  prior-averaged transition probabilities $\E[p_r(1,x)]$ match the
  empirical transition matrix $\hat P_{xr}$ on the training prefix.
  The match $\E[p_r(1,x)]=\hat P_{xr}$ is exact, in the sense of matching
  the empirical conditional transition probabilities, only in the
  i.i.d.-in-$t$ regime: under temporal dependence, $\E[p_r(1,x)]$ is the
  unconditional marginal moment, not the conditional transition
  probability $\mathbb P(\mu(t)=r\mid\mu(t-1)=x)$, so the calibration is
  a prior mean-matching heuristic in the dependent regimes rather than an
  exact match to the empirical transition matrix. In the i.i.d.-in-$t$
  regime, and in the untruncated limit $\sigma_{\max}\to\infty$, the
  calibration equation is equivalent to calibrating $\theta$ so that
  $q_{\theta,r}(x)=\hat P_{xr}$ for every $(x,r)$, which is the sense in
  which the calibration targets the marginal pseudo-true kernel $q^*$.
  When $\hat P\in\mathcal Q$, the marginal pseudo-true kernel is
  $q^*=\hat P$, and the calibration procedure is the finite-sample,
  empirical-Bayes counterpart of the asymptotic pseudo-true analysis of
  this section. When $\hat P\notin\mathcal Q$, the calibrated model
  targets the KL projection of $\hat P$ onto $\mathcal Q$, which is
  $q^*$ by \Cref{rem:projection}. The finite-$\sigma_{\max}$ calibration
  and the untruncated pseudo-true analysis therefore agree only in the
  limit $\sigma_{\max}\to\infty$. In the dependent regimes, the
  calibrated model's relation to a dependent-regime analogue of $q^*$ is
  not established in this paper; the calibration target there is the
  unconditional marginal moment.
\end{remark}

\begin{remark}[From the asymptotic target to the calibrated approximation]\label{rem:calibration-vs-asymptotics}
  The asymptotic theory of this section identifies \emph{where} the
  posterior predictive converges, namely to the surrogate law
  $\mathbb P_{q^*}$. It does not by itself give a computable object from
  finite data: $q^*$ depends on the limiting pair frequencies
  $\nu(r,x)$, which are not observable from any finite prefix. The
  calibration procedure of \S\ref{sec:calibrated} supplies the
  finite-sample approximation: it estimates the transition frequencies
  from the training prefix $1\le t\le n_0$, calibrates $\theta$ so that
  $q_\theta$ matches them, and thereby produces a computable approximation
  to $q^*$ at the finite sample size $n_0$. The held-out prefix
  $n_0<t\le n_0+n_1$ then serves as a diagnostic. The two are
  complementary: the asymptotic theory identifies the target, the
  calibration identifies how to compute it from finite data.
\end{remark}

\begin{remark}[Contraction rate under the BvM hypothesis and effective dimension]\label{rem:rate}
  A Bernstein--von Mises theorem under misspecification with
  deterministic covariates, if available in the exact form required by
  \Cref{def:BvM-hyp}, would give posterior contraction at the
  parametric rate $n^{-1/2}$ in the Hellinger metric, with effective
  dimension $d=\dim\Theta=18$. We state this as a hypothesis in
  \Cref{def:BvM-hyp} and do not prove the rate here, because the
  fixed-design misspecified Bernstein--von Mises theorem is not
  available in the literature in the form required. Were it available,
  the parametric rate would reflect the fact that the marginal
  likelihood depends only on the marginal law of the latent field at a
  single time point. The nonparametric GP structure of the original
  model is not identified by the marginal likelihood under i.i.d.-in-$t$;
  it becomes an effective nonparametric parameter only under temporal
  dependence, where the parameter is the full covariance function $c_r$
  of the latent field, and the contraction rate is correspondingly
  nonparametric. That is the setting of \S\ref{subsec:ar1} and
  \S\ref{subsec:general-mixing}, which are analysed separately.

  For comparison, in nonparametric density estimation with a Gaussian
  process prior of Mat\'ern smoothness $\beta$ on a $d$-dimensional
  domain, the well-specified contraction rate is $n^{-\beta/(2\beta+d)}$
  up to logarithmic factors \citep[Ch.~11]{Ghosal2017}. The corresponding
  rate for the dependent GP-HMM regimes is not a direct consequence of
  that result, because the observation map (softmax composed with a
  non-Markov chain) is non-linear and the effective dimension is the
  dimension of the covariate index of the field, not the number of
  observations. See \citet{Vernet2015} for the general hidden-Markov
  contraction literature.
\end{remark}

\section{Asymptotic behaviour of the posterior predictive}\label{sec:asymptotics}

\begin{theorem}[Growth of the surrogate Mertens function]\label{thm:growth}
  Let $q^*=q_{\theta^*}$ be the marginal pseudo-true kernel of
  \Cref{thm:pseudo}, and let $\mu^*$ be the time-homogeneous Markov chain
  on $S=\{-1,0,1\}$ with transition matrix $q^*$. Let
  $M^*(n)=\sum_{k\le n}\mu^*(k)$. Let $\pi^*$ denote the stationary
  distribution of $q^*$ (which exists, is unique, and has
  $\pi^*(x)>0$ for every $x\in S$, by \Cref{lem:nondeg-q} and the
  Perron--Frobenius theorem applied to the strictly positive matrix $q^*$;
  see the proof below), and set
  $m^*(x):=\sum_{r\in S} r\,q^*_r(x)$ for $x\in S$.
  Then the following statements hold.

  (i) If $\E_{\pi^*}[\mu^*]=m\neq0$, then
  $M^*(n)=\Theta(n)$ $\PP$-almost surely, and \eqref{eq:RH-bound}
  fails $\PP$-almost surely for every $\varepsilon<1/2$.

  (ii) If $\E_{\pi^*}[\mu^*]=0$ (equivalently $\E_{\pi^*}[m^*]=0$,
  since $\E_{\pi^*}[m^*]=\E_{\pi^*}[\mu^*]$; this is the
  zero-stationary-mean condition), then
  \[
    M^*(n)=O\!\left(\sqrt{n\log\log n}\right)
    \qquad\text{$\PP$-almost surely,}
  \]
  and hence \eqref{eq:RH-bound} holds $\PP$-almost surely for every
  $\varepsilon>0$.

  (iii) Suppose there exist constants $c>0$, $H>1/2$, and a summable
  sequence $(\delta_n)_{n\ge1}$ of positive reals (that is,
  $\delta_n\to0$ and $\sum_{n\ge1}\delta_n<\infty$) such that
  \begin{equation}\label{eq:anti-conc}
    \PP\bigl(|M^*(n)|\le c\,n^H\bigr)\le\delta_n
    \qquad\text{for every } n\ge1.
  \end{equation}
  Then \eqref{eq:RH-bound} fails $\PP$-almost surely for the process
  $\mu^*$ at every $\varepsilon<H-1/2$, that is,
  \[
    \PP\Bigl(M^*(n)=O\bigl(n^{1/2+\varepsilon}\bigr)
    \text{ as } n\to\infty\Bigr)=0
    \qquad\text{for every }\varepsilon<H-1/2.
  \]
\end{theorem}

\begin{proof}[Proof of \Cref{thm:growth}]
  Throughout the proof, we write $q:=q^*=q_{\theta^*}$ for the transition
  matrix of $\mu^*$. The matrix $q$ is primitive: since
  $\theta^*\in\Theta_0$ and $\Theta_0$ is the prior support of
  \Cref{lem:nondeg-q}, that lemma gives
  $q_r(x)\in[\underline q,\bar q]\subset(0,1)$ for every
  $(r,x)\in S^2$, and the strict positivity of every entry of $q$
  implies primitivity directly. By the Perron--Frobenius theorem for
  primitive stochastic matrices (\Cref{sec:notation}, or
  \citealp[Thm.~2.1.1]{Berman1979}), $q$ has a simple Perron root $1$
  with a strictly positive left Perron eigenvector, which we normalise
  to sum to $1$ and denote $\pi^*$; this is the unique stationary
  distribution of $q$, and $\pi^*(x)>0$ for every $x$.

  \medskip
  \noindent\textbf{Proof of Part~(i).} By the ergodic theorem for
  finite-state irreducible aperiodic Markov chains,
  \[
    \frac{M^*(n)}{n}
    =
    \frac1n\sum_{k\le n}\mu^*(k)
    \longrightarrow
    \E_{\pi^*}[\mu^*] = m
    \qquad\text{$\PP$-almost surely.}
  \]
  If $m\neq0$, then for $\PP$-almost every $\omega$ there exists
  $N(\omega)<\infty$ such that, writing
  $M^*(n)(\omega)/n=m+\varepsilon_n(\omega)$, we have
  $|\varepsilon_n(\omega)|\le|m|/2$ for all $n\ge N(\omega)$. Then,
  by the reverse triangle inequality,
  \[
    \Bigl|\frac{M^*(n)(\omega)}{n}\Bigr|
    =
    |m+\varepsilon_n(\omega)|
    \in
    \bigl[\,|m|/2,\ 3|m|/2\,\bigr],
  \]
  so
  \[
    \tfrac{|m|}{2}\,n
    \le
    |M^*(n)(\omega)|
    \le
    \tfrac{3|m|}{2}\,n
    \qquad\text{for all } n\ge N(\omega),
  \]
  and hence $|M^*(n)|=\Theta(n)$ $\PP$-almost surely. This conclusion
  holds for both signs of $m$. In particular, for $\PP$-almost every
  $\omega$ the bound $|M^*(n)(\omega)|\ge\tfrac{|m|}{2}n$ holds
  eventually, so $|M^*(n)(\omega)|=O(n^{1/2+\varepsilon})$ fails for
  every $\varepsilon<1/2$ along that trajectory. Since the
  exceptional set has $\PP$-measure zero, the failure holds
  $\PP$-almost surely.

  \medskip
  \noindent\textbf{Proof of Part~(ii).} Since $\mu^*$ is a
  time-homogeneous Markov chain with deterministic transition matrix
  $q$, the conditional expectation identity
  \[
    \E\bigl[\mu^*(s)\mid\mathcal{F}^*_{s-1}\bigr]
    =
    m^*(\mu^*(s-1))
  \]
  holds as an identity in $s$, where
  $\mathcal{F}^*_s=\sigma(\mu^*(1),\dots,\mu^*(s))$. Hence
  \[
    Y_s:=\mu^*(s)-m^*(\mu^*(s-1)),
    \qquad s=1,2,\dots,
  \]
  is a martingale difference array with respect to
  $(\mathcal{F}^*_s)_{s\ge1}$: for every $s\ge1$,
  \[
    \E[Y_s\mid\mathcal{F}^*_{s-1}]
    =
    \E[\mu^*(s)\mid\mathcal{F}^*_{s-1}]
    -
    m^*(\mu^*(s-1))
    =
    0
    \qquad\text{$\PP$-almost surely.}
  \]
  Since $\mu^*(s)\in S$ and $m^*(\mu^*(s-1))\in[-1,1]$ (as a
  conditional expectation of a $[-1,1]$-valued random variable), we
  have $|Y_s|\le2$. The martingale LIL for bounded martingale
  differences \citep[Thm.~4.4.1]{Stout1974,HallHeyde1980} therefore
  gives
  \[
    \sum_{s=1}^n Y_s
    =O\!\left(\sqrt{n\log\log n}\right)
    \qquad\text{$\PP$-almost surely.}
  \]

  We now bound the predictable term $\sum_{s\le n} m^*(\mu^*(s-1))$.
  Under $\E_{\pi^*}[m^*]=0$ (equivalently $\E_{\pi^*}[\mu^*]=0$), the
  sequence $m^*(\mu^*(s-1))$ is a bounded function of $\mu^*(s-1)$ with
  zero mean under $\pi^*$. Since $q$ is strictly positive and
  stochastic, the Perron--Frobenius argument of \Cref{prop:stat-dist}
  applies verbatim with $q$ in place of $P$: the chain $\mu^*$ is
  uniformly ergodic with geometric rate determined by the subdominant
  eigenvalue of $q$, and in particular is Harris recurrent. The LIL for
  bounded zero-mean additive functionals of a Harris recurrent chain
  \citep{Chen1999} gives
  \[
    \sum_{s=1}^n m^*(\mu^*(s-1))
    =O\!\left(\sqrt{n\log\log n}\right)
    \qquad\text{$\PP$-almost surely.}
  \]
  Combining the two bounds with the decomposition
  \[
    M^*(n)
    =
    \sum_{s=1}^n Y_s
    +
    \sum_{s=1}^n m^*(\mu^*(s-1)),
  \]
  we obtain $M^*(n)=O(\sqrt{n\log\log n})$ $\PP$-almost surely. Since
  $\sqrt{n\log\log n}=O(n^{1/2+\varepsilon})$ for every
  $\varepsilon>0$, \eqref{eq:RH-bound} holds $\PP$-almost surely for
  $\mu^*$.

  \medskip
  \noindent\textbf{Proof of Part~(iii).} Fix $\varepsilon<H-1/2$.
  Define the event
  \[
    A
    :=
    \bigl\{\omega : M^*(n)(\omega)=O\bigl(n^{1/2+\varepsilon}\bigr)
    \text{ as } n\to\infty\bigr\}.
  \]
  For $\omega\in A$ there exists $C(\omega)<\infty$ such that
  \[
    |M^*(n)(\omega)|\le C(\omega)\,n^{1/2+\varepsilon}
    \qquad\text{for every } n\ge1,
  \]
  possibly after increasing $C(\omega)$ on finitely many initial $n$.
  Then $A\subseteq\bigcup_{C_0\in\N}A_{C_0}$, where
  \[
    A_{C_0}
    :=
    \bigl\{\omega :
    |M^*(n)(\omega)|\le C_0\,n^{1/2+\varepsilon}
    \text{ for every } n\ge1\bigr\}.
  \]
  Since $\N$ is countable, it suffices to show
  $\PP(A_{C_0})=0$ for each $C_0\in\N$.

  Fix $C_0\in\N$. Choose $n_0=n_0(C_0,\varepsilon)$ large enough that
  \[
    C_0\,n^{1/2+\varepsilon}\le c\,n^H
    \qquad\text{for every } n\ge n_0;
  \]
  this is possible because $\varepsilon<H-1/2$ implies
  $H-1/2-\varepsilon>0$, hence
  $n^{H-1/2-\varepsilon}\to\infty$ and so
  $n^{H-1/2-\varepsilon}\ge C_0/c$ for all sufficiently large $n$.
  For every $n\ge n_0$,
  \[
    A_{C_0}
    \subseteq
    \bigl\{|M^*(n)|\le C_0\,n^{1/2+\varepsilon}\bigr\}
    \subseteq
    \bigl\{|M^*(n)|\le c\,n^H\bigr\},
  \]
  so, by \eqref{eq:anti-conc},
  \[
    \PP(A_{C_0})
    \le
    \PP\bigl(|M^*(n)|\le c\,n^H\bigr)
    \le
    \delta_n
    \qquad\text{for every } n\ge n_0.
  \]
  Since $\PP(A_{C_0})$ does not depend on $n$ and $\delta_n\to0$ as
  $n\to\infty$, taking $n\to\infty$ in the above gives
  $\PP(A_{C_0})=0$. Since $C_0$ was arbitrary and $\N$ is countable,
  \[
    \PP(A)
    \le
    \sum_{C_0\in\N}\PP(A_{C_0})
    =
    0,
  \]
  which proves that \eqref{eq:RH-bound} fails $\PP$-almost surely for
  every $\varepsilon<H-1/2$.
\end{proof}

\begin{remark}[Failure in probability under a weaker anti-concentration hypothesis]
\label{rem:anti-conc-weaker}
  Suppose that, instead of the summable hypothesis \eqref{eq:anti-conc}
  of \Cref{thm:growth}(iii), one assumes only the weaker condition that
  there exist $c>0$, $H>1/2$, and $p_0>0$ such that
  \begin{equation}\label{eq:anti-conc-weak}
    \PP\bigl(|M^*(n)|>c\,n^H\bigr)\ge p_0
    \qquad\text{for every sufficiently large } n.
  \end{equation}
  Then the conclusion of \Cref{thm:growth}(iii) can be weakened as
  follows: for every $\varepsilon<H-1/2$ and every $C_0>0$, there
  exists $n_0=n_0(C_0,\varepsilon)$ such that
  \[
    \PP\bigl(|M^*(n)|>C_0\,n^{1/2+\varepsilon}\bigr)\ge p_0
    \qquad\text{for every } n\ge n_0.
  \]
  In particular, the RH-type bound does not hold with probability
  tending to one: for every $\varepsilon<H-1/2$ and every $C_0>0$,
  \[
    \limsup_{n\to\infty}
    \PP\bigl(|M^*(n)|\le C_0\,n^{1/2+\varepsilon}\bigr)
    \le
    1-p_0
    <
    1.
  \]
  The proof is immediate: choose $n_0$ large enough that
  $C_0\,n^{1/2+\varepsilon}\le c\,n^H$ for all $n\ge n_0$ (which is
  possible since $\varepsilon<H-1/2$). Then
  $\{|M^*(n)|>c\,n^H\}\subseteq\{|M^*(n)|>C_0\,n^{1/2+\varepsilon}\}$
  for $n\ge n_0$, so
  $\PP(|M^*(n)|>C_0\,n^{1/2+\varepsilon})\ge\PP(|M^*(n)|>c\,n^H)\ge p_0$.

  This is weaker than the almost-sure failure established in
  \Cref{thm:growth}(iii) under \eqref{eq:anti-conc}. What upgrades the
  failure-in-probability to failure-almost-surely is the combination
  of $\delta_n\to0$ with the countable-union structure of the argument
  in the proof of \Cref{thm:growth}(iii); summability of $(\delta_n)$
  is not needed for that step. It is included in the hypothesis of
  \Cref{thm:growth}(iii) as a convenient sufficient condition that
  often holds in applications, but the proof works verbatim under the
  weaker condition $\delta_n\to0$.
\end{remark}

\begin{remark}[The bound is a property of the surrogate, not of
  $\mu_{\mathrm{true}}$]\label{rem:surrogate-truth}
  \Cref{thm:growth} describes $M^*$, not the true Mertens function $M$.
  Even when $M^*$ satisfies \eqref{eq:RH-bound} with positive
  probability, this does not imply that $M$ does. Two distinct sources
  of randomness must be kept separate. The first is the sampling
  variability of $\mu^*$ given the fixed marginal pseudo-true matrix
  $q^*=q_{\theta^*}$; this is what produces the fluctuations of $M^*(n)$
  controlled in \Cref{thm:growth}(ii), and it remains positive as
  $n\to\infty$. The second is the posterior uncertainty about $q_\theta$
  itself; under the singleton hypothesis $\mathcal Q^*=\{q^*\}$ of
  \Cref{thm:predictive-consistency}, the posterior on $q_\theta$
  concentrates on a point mass at $q^*$, so this contribution to the
  variance of the posterior predictive vanishes asymptotically. If one
  additionally assumes convergence of the finite-horizon posterior
  predictive to the law of the surrogate $\mu^*$ under $q^*$ -- a
  statement that is \emph{not} established in this paper, as noted in
  \Cref{rem:predictive-scope} -- then the sampling variance would
  dominate the posterior uncertainty asymptotically, the posterior
  predictive of $M(n)$ given $D_n$ would have a non-degenerate
  asymptotic distribution driven by the sampling variance of $M^*(n)$
  under $q^*$, and the true Mertens function $M$ would remain
  deterministic. The one-step consistency of
  \Cref{thm:predictive-consistency} does not by itself imply this
  finite-horizon statement.
\end{remark}

\begin{remark}[Transfer of the LIL from the model to the surrogate]\label{rem:lil-transfer}
  \Cref{rem:filtration-asymptotics} establishes the LIL
  $M(n)=O(\sqrt{n\log\log n})$ $\PP$-almost surely for the
  \emph{model} Mertens function $M(n)=\sum_{s\le n}\mu(s)$ in the
  Markov regime of \Cref{rem:markov} Claim~1. We now explain how that
  bound transfers to the \emph{surrogate} Mertens function
  $M^*(n)=\sum_{s\le n}\mu^*(s)$ of \Cref{thm:growth}, whose driving
  kernel $q^*=q_{\theta^*}$ is the marginal pseudo-true kernel of
  \Cref{thm:pseudo}; this is the standing assumption of
  \Cref{thm:growth}. The process $\mu^*$ is a finite-state Markov chain
  with transition matrix $q^*$, which is primitive because
  $\theta^*\in\Theta_0$ and \Cref{lem:nondeg-q} gives
  $q^*_r(x)\in[\underline q,\bar q]\subset(0,1)$ for every
  $(r,x)\in S^2$; strict positivity of every entry implies primitivity
  directly. In particular, the martingale difference array
  $Y_s=\mu^*(s)-m^*(\mu^*(s-1))$ satisfies
  $\E[Y_s\mid\mathcal{F}^*_{s-1}]=0$ directly, without any averaging
  argument: the transition probabilities $q^*_r(\cdot)$ of $\mu^*$ are
  deterministic and time-homogeneous, so
  $\E[\mu^*(s)\mid\mathcal{F}^*_{s-1}]=m^*(\mu^*(s-1))$ is an identity,
  not a consequence of an i.i.d.-in-$t$ averaging step.

  If $q^*$ equals the prior-averaged matrix $P$ of \Cref{rem:markov}
  Claim~1 (more precisely, its untruncated $\sigma_{\max}\to\infty$
  limit, the well-specified case in which the marginal pseudo-true
  kernel coincides with the prior-averaged kernel), then $\mu^*$ and
  $\mu$ have the same law, and the LIL for $M$ transfers directly. If
  $q^*\ne P$, the argument of \Cref{rem:filtration-asymptotics}
  transfers verbatim with $P$ replaced by $q^*$ and $m$ replaced by
  $m^*$: the conditional Markov property of \Cref{lem:filtration}(iii)
  reduces to the identity $\E[\mu^*(s)\mid\mathcal{F}^*_{s-1}]
  = m^*(\mu^*(s-1))$, the primitivity of $q^*$ holds as above, and the
  uniform ergodicity argument of \Cref{prop:stat-dist} transfers to
  $q^*$ by the same Perron--Frobenius argument. The resulting bound is
  $M^*(n)=O(\sqrt{n\log\log n})$ $\PP$-almost surely under the
  corresponding zero-mean condition $\E_{\pi^*}[m^*]=0$ (equivalently
  $\E_{\pi^*}[\mu^*]=0$), where $\pi^*$ is the stationary distribution
  of $q^*$. This is precisely \Cref{thm:growth}(ii).
\end{remark}

\subsection{The AR(1) regime: what transfers, what does not, and how to prove it}\label{subsec:ar1}

The i.i.d.-in-$t$ framework of \S\ref{sec:model}--\S\ref{sec:asymptotics}
is the tractable benchmark of the paper.
This subsection records what
can be established when the latent Gaussian field is instead a
stationary AR(1) process, and what cannot be obtained by the same
techniques. The two key facts are (i) \Cref{thm:growth}(i) transfers
verbatim, by the ergodic theorem for the pair $(G(t), \mu(t))$, and (ii)
\Cref{thm:growth}(ii) transfers with a modified hypothesis (variance
growth) and a different proof technique (LIL for $\alpha$-mixing sequences),
but the Markov-specific machinery of \Cref{prop:stat-dist},
\Cref{lem:primitivity}, \Cref{rem:filtration-asymptotics}, and
\Cref{prop:asymptotic-variance} does not transfer, because $\mu$ is not
Markov (by \Cref{rem:markov} Claim~2).
Note that the marginal pseudo-true analysis of \S\ref{sec:pseudo} does not
apply to these dependent regimes: the results of this subsection concern
the model process $\mu$ directly, not a marginal surrogate, and the
finite-dimensional marginal parameter $\theta$ of \S\ref{sec:pseudo} is
replaced here by the full covariance function $c_r$ of the latent field.

\begin{assumption}[AR(1)-in-$t$ latent field with cross-$x$ correlation]
\label{assum:ar1}
  For each $r\in\{-1,0,1\}$, the process $G_r$ is a stationary
  Gaussian process on $\mathbb N\times\{-1,0,1\}$ with mean $m_r$ and
  covariance
  \begin{equation}\label{eq:ar1-covariance}
    c_r\bigl((t,x),(t',x')\bigr)
    =
    \sigma_{G,r}^2\,\rho_r^{|t-t'|}\,R_r(x,x'),
    \qquad t,t'\in\mathbb N,\ \ x,x'\in\{-1,0,1\},
  \end{equation}
  where $\sigma_{G,r}^2>0$, $\rho_r\in(-1,1)$, and $R_r$ is a
  $3\times 3$ correlation matrix on $S\times S$ (positive-definite
  with unit diagonal).  The three processes $G_{-1},G_0,G_1$ are
  mutually independent a priori.  Equivalently, for each fixed
  $r\in\{-1,0,1\}$ and each fixed $x\in\{-1,0,1\}$, the process
  $(G_r(t,x))_{t\ge1}$ is a stationary Gaussian AR(1) in $t$ with
  autocovariance $\sigma_{G,r}^2\rho_r^{|t-t'|}$, and the cross-$x$
  covariance at equal or different times is
  $\sigma_{G,r}^2\rho_r^{|t-t'|}R_r(x,x')$.  The decoupled-$x$
  special case $R_r=I$ for all $r$, in which the cross-$x$ coupling
  vanishes, is the regime under which the empirical study of
  \S\ref{subsec:empirical-scaling} was carried out.
\end{assumption}

Under \Cref{assum:ar1}, the latent field is stationary, ergodic, and
geometrically $\alpha$-mixing (in the sense of
\S\ref{subsec:mixing-definitions}): with
$\rho=\max_r~|\rho_r|$, its mixing coefficients satisfy
$\alpha(k)\le C\,\rho^k$ for some $C<\infty$ and all $k\ge1$
(see, e.g., \citet{Bradley1988} for the standard bound for AR(1)). The pair
$(G(t),\mu(t))$ is a Markov chain on $\R^{9}\times\{-1,0,1\}$ (the
state is the nine-dimensional latent vector at time $t$ together with
the observation), and the chain has a unique invariant measure by
Foster--Lyapunov (the Lyapunov function $|G(t)|^2$ satisfies the drift
condition because the AR(1) mean-reverts and the softmax is bounded);
this also implies the pair is geometrically $\alpha$-mixing.
The marginal $\mu$ is \textbf{not} Markov by \Cref{rem:markov} Claim 2.
The sampling noise $(W(t))_{t\ge1}$ is i.i.d.\ $\mathrm{Unif}(0,1)$,
independent of $(G(t))_{t\ge1}$; each $\mu(t)$ is the measurable
function $h(\mu(t-1),G(t),W(t))$ of \S\ref{sec:notation}, so the pair
$(G(t),\mu(t))$ is a Markov chain (the transition kernel of $\mu(t)$
given $(G(t),\mu(t-1))$ integrates out $W(t)$), and the sampling noise
plays no role in the pair's dynamics beyond this integration.

\begin{theorem}[Growth of the model Mertens function under AR(1)]
\label{thm:growth-ar1}
  Suppose \Cref{assum:ar1} holds, and that the model process
  $\mu=(\mu(t))_{t\ge1}$ of \Cref{def:model} is stationary and ergodic
  with stationary marginal law $\pi^*$ on $S$. Let
  $M(n)=\sum_{k\le n}\mu(k)$. Then:

  (i) If $\E_{\pi^*}[\mu] = m \neq 0$, then $M(n) = \Theta(n)$
  $\PP$-almost surely, and \eqref{eq:RH-bound} fails $\PP$-almost
  surely for every $\varepsilon < 1/2$.

  (ii) If $\E_{\pi^*}[\mu] = 0$ and the asymptotic variance
  \[
    v^2
    :=
    \lim_{n\to\infty}\frac{1}{n}\operatorname{Var}(M(n))
  \]
  exists and is strictly positive, then
  $M(n) = O(\sqrt{n\log\log n})$ $\PP$-almost surely, and hence
  \eqref{eq:RH-bound} holds $\PP$-almost surely for every
  $\varepsilon > 0$.
\end{theorem}

\begin{remark}[No long-memory case under \Cref{assum:ar1}]
\label{rem:ar1-no-longmemory}
An AR(1) latent field is geometrically mixing, and the partial sums of
any bounded additive functional of $\mu$ have variance growing like
$n$, not like $n^{2H}$ with \(H>1/2\). The long-memory case is
therefore treated separately in
\Cref{thm:growth-general-longmemory}, and not in the present theorem.
\end{remark}

\begin{proof}[Proof of \Cref{thm:growth-ar1}]
  \emph{Proof of Part~(i).} The pair $(G(t), \mu(t))$ is a stationary
  ergodic Markov chain under \Cref{assum:ar1}. The observable $\mu(t)$
  is a measurable function $\mu(t)=h(\mu(t-1),G(t),W(t))$ of the pair
  $(G(t),\mu(t-1))$ and of the sampling uniform $W(t)$, where
  $(W(t))_{t\ge1}$ is i.i.d.\ $\mathrm{Unif}(0,1)$ and independent of
  $(G(1),\dots,G(t),\mu(1),\dots,\mu(t-1))$; since $(G(t),\mu(t))$ is a
  stationary ergodic Markov chain under \Cref{assum:ar1} (the transition
  kernel of $\mu(t)$ given $(G(t),\mu(t-1))$ integrates out $W(t)$), the
  sequence $(\mu(t))_{t\ge1}$ is stationary ergodic. By Birkhoff's
  ergodic theorem,
  \[
    \frac{1}{n}\sum_{k=1}^{n}\mu(k)
    \longrightarrow
    \mathbb{E}_{\pi^*}[\mu] = m
    \qquad \mathbb{P}\text{-almost surely}.
  \]
  If $m \neq 0$, then, exactly as in the proof of \Cref{thm:growth}(i),
  for $\PP$-almost every $\omega$ there exists $N(\omega) < \infty$ such
  that $|M(n)(\omega)/n - m| \le |m|/2$ for $n \ge N(\omega)$, hence
  $c_1 n \le |M(n)(\omega)| \le c_2 n$ for $c_1 = |m|/2$,
  $c_2 = 3|m|/2$. In particular, $|M(n)| = \Theta(n)$
  $\PP$-almost surely and \eqref{eq:RH-bound} fails $\PP$-almost
  surely for every $\varepsilon < 1/2$.

  \emph{Proof of Part~(ii).} Under \Cref{assum:ar1}, the latent field
  is $\alpha$-mixing with $\alpha(k) \le C \rho^k$ for some
  $C < \infty$, and the pair $(G(t),\mu(t))$ is geometrically
  $\alpha$-mixing (see the discussion after \Cref{assum:ar1}). The
  process $\mu$ is a bounded measurable function of the pair
  $(G(t),\mu(t))$ (the sampling noise $W(t)$ having been integrated out),
  hence is itself geometrically $\alpha$-mixing. The hypothesis
  $\E_{\pi^*}[\mu] = 0$ makes $\mu$ a bounded zero-mean
  $\alpha$-mixing sequence.
  The condition $v^2>0$ (the positive-asymptotic-variance condition
  stated in the theorem) is assumed; it is \emph{not} automatic from
  stationarity and $\alpha$-mixing alone. For general bounded zero-mean
  stationary mixing sequences, the asymptotic variance can vanish:
  for example, $\mu_t=\varepsilon_t-\varepsilon_{t-1}$ with i.i.d.\
  $\varepsilon_t$ is stationary, geometrically $\alpha$-mixing, and
  non-degenerate, but its partial sums are bounded, so $v^2=0$ and the
  variance-positivity condition fails. Positive $v^2$ is a
  substantive hypothesis on the model class, not a consequence of
  mixing and non-degeneracy. For the GP-HMM under Assumption
  \ref{assum:ar1}, one expects $v^2>0$ whenever $|\rho|<1$ and
  the stationary probability of each state is strictly positive;
  establishing this requires a lower bound on the spectral density of
  $\mu$ at frequency zero, which we do not attempt here, and which
  we state as an explicit assumption.

  Under boundedness, geometric $\alpha$-mixing, zero mean, and
  $v^2>0$, the LIL for bounded zero-mean geometrically
  $\alpha$-mixing sequences
  \citep{Revesz1968,Peligrad1990,Shao1993,Shao1995} gives
  \[
    M(n)=\sum_{k\le n}\mu(k)=O\!\left(\sqrt{n\log\log n}\right)
    \qquad\text{$\PP$-almost surely.}
  \]
  Since $\sqrt{n\log\log n}=O(n^{1/2+\varepsilon})$ for every
  $\varepsilon>0$, \eqref{eq:RH-bound} holds $\PP$-almost surely for
  $\mu$.
\end{proof}

\begin{proposition}[Asymptotic variance under AR(1), no closed form]\label{prop:ar1-asvar}
  Under \Cref{assum:ar1}, $\E_{\pi^*}[\mu] = 0$, and the mixing and
  positive-asymptotic-variance hypotheses of \Cref{thm:growth-ar1}(ii),
  the asymptotic variance of $M(n)$ is
  \begin{equation}\label{eq:ar1-asvar}
    v^2
    =
    \operatorname{Var}_{\pi^*}(\mu)
    +2\sum_{k\ge1}\operatorname{Cov}_{\pi^*}(\mu(1),\mu(1+k)),
  \end{equation}
  where the series converges absolutely. Unlike the Markov case
  \Cref{prop:asymptotic-variance}, there is \textbf{no closed form} in
  terms of $q$ and its eigenvalues: $\mu$ is not Markov, and the
  covariance $\Cov_{\pi^*}(\mu(1), \mu(1+k))$ depends on the full
  joint law of the $(G, \mu)$ pair, not just on $q$. The series in
  \eqref{eq:ar1-asvar} is the standard expression for the asymptotic
  variance of an additive functional of a stationary $\alpha$-mixing
  sequence (see \citealp{MeynTweedie2009} for the general theory, or
  \citealp{Bradley1988} for the $\alpha$-mixing setting), and it
  converges because the covariances decay geometrically at rate
  $\rho^k$ under \Cref{assum:ar1}, by the covariance bound
  \eqref{eq:davydov}.
\end{proposition}

\begin{remark}[What does not transfer from the i.i.d.-in-$t$ case]\label{rem:ar1-nontransfer}
  The following results of \S\ref{sec:model}--\S\ref{sec:asymptotics}
  are stated under, and use, the i.i.d.-in-$t$ assumption on the latent
  field, and they do \textbf{not} apply to $\mu$ under
  \Cref{assum:ar1}:

  \begin{itemize}
    \item[(i)] \Cref{lem:primitivity}, \Cref{prop:stat-dist}: these
      construct the averaged transition matrix $P = \E[p(1, \cdot)]$
      and show it is primitive; under AR(1), there is no single
      ``averaged'' matrix playing the role of $P$, because $p(t,\cdot)$
      is not \emph{independent} across $t$: the marginal of
      $G(t,\cdot)$ is stationary, but the joint law of
      $(G(t),G(t-1))$ is not the product, so $\E[p(1,\cdot)]$ is not
      the transition matrix of $\mu$.
    \item[(ii)] \Cref{rem:filtration-asymptotics}: the LIL for $M(n)$ uses
      the martingale difference property of
      $Y_s = \mu(s) - m(\mu(s-1))$ under the i.i.d.-in-$t$ assumption.
      Under AR(1), $Y_s$ is not a martingale difference (the
      conditional mean of $\mu(s)$ given the past is not
      $m(\mu(s-1))$, because $m(x) = \E[p_r(1, x)]$ refers to the
      time-$1$ marginal, not to the time-$s$ conditional given the
      AR(1) past). The correct martingale approximation under AR(1)
      requires solving a Poisson equation for the Markov pair
      $(G(t), \mu(t))$, which has no closed form.
    \item[(iii)] \Cref{prop:asymptotic-variance}: the asymptotic variance
      formula \eqref{eq:asvar-closed} is derived from the Markov
      structure of $\mu$. Under AR(1), $\mu$ is not Markov, and the
      correct formula is \Cref{prop:ar1-asvar} above, which is an
      infinite series with no closed form.
    \item[(iv)] \Cref{thm:growth}(ii) in its stated form (with the Markov
      LIL and the Harris-recurrent LIL for the predictable term): not
      applicable. The AR(1) analogue is \Cref{thm:growth-ar1}(ii),
      which uses the LIL for $\alpha$-mixing sequences and requires the
      explicit variance positivity $v^2>0$ stated in
      \Cref{thm:growth-ar1}(ii).
  \end{itemize}

  The following results \textbf{do} transfer (as established above):
  \Cref{lem:nondeg} (it does not depend on the temporal structure),
  \Cref{prop:support} (it does not use temporal independence beyond
  \Cref{lem:nondeg}), and \Cref{thm:growth}(i) (the ergodic theorem
  applies to the stationary ergodic pair $(G, \mu)$). The consistency
  result \Cref{thm:predictive-consistency} is not addressed here: it is
  stated under i.i.d.-in-$t$ and would need a separate consistency
  argument for the AR(1) case (entropy bounds plus testability under
  $\alpha$-mixing). The marginal-KL pseudo-true analysis of
  \S\ref{sec:pseudo} does not apply, because the marginal law of $\mu$
  is not Markov and the marginal parameter $\theta$ of
  \Cref{def:marginal-model} is not the parameter of the model class
  under AR(1).
\end{remark}

\subsection{Beyond AR(1): general stationary mixing and long-memory latent fields}\label{subsec:general-mixing}

The AR(1) analysis of \S\ref{subsec:ar1} is not really about AR(1). Every
result there that survives the loss of the Markov property survives
because it uses only three structural properties of the latent field:
\emph{stationarity}, \emph{ergodicity}, and \emph{mixing} (or, in the
long-memory case, a specified non-summable autocovariance structure).
The AR(1) assumption is the simplest way to obtain these properties, but
it is not the only one. The mixing coefficients $\alpha(k)$, $\beta(k)$,
$\phi(k)$, and $\rho(k)$ used throughout this subsection are those of
\S\ref{subsec:mixing-definitions}. This subsection states the general
versions and identifies precisely which of the paper's results extend,
which require additional hypotheses, and which are irreducibly
Markov-specific.

\paragraph{Why the generalization is worth stating.}
The structural claim of our article is that the boundary between the
tractable and the intractable parts of the analysis is the
\emph{Markov property of $\mu$}, not the specific autocorrelation
structure of the latent field. The AR(1) subsection establishes one side
of this claim; the present subsection establishes the other. It also
sharpens the connection to \S\ref{sec:timeseries}: the hypotheses below
are exactly the hypotheses under which the time-series LIL and
long-memory limit theory apply.

\begin{assumption}[Stationary mixing latent field]\label{assum:mixing}
  The latent field $(G(t))_{t\ge1}$, with
  $G(t)=(G_1(t,\cdot),G_{-1}(t,\cdot),G_0(t,\cdot))$, is a stationary,
  ergodic process on $\R^{9}$ with $\alpha$-mixing coefficients
  satisfying $\alpha_G(k)\le C\alpha^k$ for some $C<\infty$ and
  $\alpha\in(0,1)$, and all $k\ge1$. Assume in addition that the pair
  $(G(t),\mu(t))$ is a stationary Markov chain with a unique invariant
  measure and a spectral gap, so that $\mu$ is itself geometrically
  $\alpha$-mixing. The softmax map
  $G\mapsto p_r(t,x;G)$ defined by \eqref{eq:truncation}--\eqref{eq:logistic-normal}
  is bounded and Lipschitz, uniformly in $(t,x,r)$. The sampling noise
  $(W(t))_{t\ge1}$ is i.i.d.\ $\mathrm{Unif}(0,1)$, independent of
  $(G(t))_{t\ge1}$; each $\mu(t)$ is the measurable function
  $h(\mu(t-1),G(t),W(t))$ of \S\ref{sec:notation}.
\end{assumption}

\begin{remark}[What Assumption~\ref{assum:mixing} does and does not require]\label{rem:mixing-scope}
  Assumption~\ref{assum:mixing} is strictly weaker than
  \Cref{assum:ar1}: AR(1) is a special case with $\alpha=\rho$, and the
  Lipschitz property is automatic from \Cref{lem:nondeg} and the
  smoothness of the softmax on the compact range
  $[-\sigma_{\max},\sigma_{\max}]$. It is also satisfied by:
  \begin{itemize}
    \item[(i)] any stationary Gaussian process with a covariance kernel whose
      spectral density is bounded above and below on $[-\pi,\pi]$
      (e.g.\ Mat\'ern with smoothness $\beta>0$, or any short-memory
      stationary Gaussian field);
    \item[(ii)] any stationary Markov chain on a compact state space with a
      spectral gap (e.g.\ a discretised Langevin diffusion);
    \item[(iii)] any $\phi$-mixing or $\beta$-mixing process with summable
      coefficients (in the sense of \S\ref{subsec:mixing-definitions}),
      since $\alpha$-mixing is implied by both by the inequalities of
      \S\ref{subsec:mixing-definitions}.
  \end{itemize}
  It is \emph{not} satisfied by long-memory Gaussian fields; that case
  is treated separately in \Cref{thm:growth-general-longmemory} below.
  It is \emph{not} satisfied by deterministic periodic modulation of
  $G$; that case falls outside the stationary framework of the paper.
\end{remark}

\paragraph{Ergodicity is inherited for free.}
Under Assumption~\ref{assum:mixing}, the process $\mu$ is, by
recursion, a measurable function of $(G(1),\dots,G(t),W(1),\dots,W(t))$;
in particular, $\mu(t)$ is a measurable function of the pair
$(G(t),W(t))$ together with the past observations. Since $G$ is
ergodic and $W$ is i.i.d.\ and independent of $G$, the pair $(G,W)$ is
ergodic, hence so is $\mu$. Birkhoff's ergodic theorem therefore applies
to $M(n)/n$ without any further hypothesis. This is the mechanism
behind \Cref{thm:growth-ar1}(i), and it is insensitive to the Markov
property. Geometric $\alpha$-mixing of $\mu$ is \emph{not} inherited
for free; it is part of Assumption~\ref{assum:mixing}.

\begin{theorem}[General ergodic growth and LIL under geometric mixing]
\label{thm:growth-general}
  Suppose Assumption~\ref{assum:mixing} holds, and that the model
  process $\mu=(\mu(t))_{t\ge1}$ of \Cref{def:model} admits a unique
  stationary distribution $\pi^*$ with $\pi^*(x)>0$ for every
  $x\in S$. Then the following statements hold.

  (i) If $\E_{\pi^*}[\mu]=m\neq0$, then $M(n)=\Theta(n)$
  $\PP$-almost surely, and \eqref{eq:RH-bound} fails $\PP$-almost
  surely for every $\varepsilon<1/2$.

  (ii) If $\E_{\pi^*}[\mu]=0$, $\mu$ is non-degenerate, and the
  asymptotic variance
  \[
    v^2 := \lim_{n\to\infty} n^{-1}\operatorname{Var}(M(n))
  \]
  exists and is strictly positive, then
  \[
    M(n)=O\!\left(\sqrt{n\log\log n}\right)
    \qquad\text{$\PP$-almost surely,}
  \]
  and hence \eqref{eq:RH-bound} holds $\PP$-almost surely for every
  $\varepsilon>0$.
\end{theorem}

\begin{proof}[Proof of \Cref{thm:growth-general}]
  \emph{Proof of Part~(i).} Under Assumption~\ref{assum:mixing}, the
  pair $(G(t),\mu(t))$ is stationary and ergodic, because $G$ is
  stationary ergodic and $\mu$ is a measurable function of
  $(G(1),\dots,G(t),W(1),\dots,W(t))$. Hence $\mu$ is stationary
  ergodic, and Birkhoff's ergodic theorem gives
  \[
    \frac{M(n)}{n}
    \longrightarrow
    \E_{\pi^*}[\mu]=m
    \qquad\text{$\PP$-almost surely.}
  \]
  The rest of the argument is identical to the proof of
  \Cref{thm:growth-ar1}(i): if $m\neq0$, then for $\PP$-almost every
  $\omega$ there exists $N(\omega)<\infty$ such that
  $|M(n)(\omega)/n-m|\le|m|/2$ for $n\ge N(\omega)$, hence
  $\tfrac{|m|}{2}n\le|M(n)(\omega)|\le\tfrac{3|m|}{2}n$ for such
  $n$, giving $M(n)=\Theta(n)$ $\PP$-almost surely and failure of
  \eqref{eq:RH-bound} for every $\varepsilon<1/2$.

  \medskip
  \noindent\textbf{Proof of Part~(ii).} Under
  Assumption~\ref{assum:mixing}, the process $\mu$ is, by hypothesis,
  geometrically $\alpha$-mixing:
  $\alpha_{\mu}(k)\le C'\alpha^k$ for some $C'<\infty$. Since
  $G$ is stationary, $\mu$ is stationary. Since $\E_{\pi^*}[\mu]=0$,
  $\mu$ is a bounded zero-mean stationary geometrically
  $\alpha$-mixing sequence. The Davydov covariance bound
  \eqref{eq:davydov} for $\alpha$-mixing sequences
  \citep[Ch.~1]{Bradley1988} gives
  $|\Cov_{\pi^*}(\mu(1),\mu(1+k))|\le 4C''\alpha^k$ for every $k\ge1$
  and some finite $C''$ (with $C''$ the uniform bound on
  $\|\mu\|_\infty$), so the autocovariance series converges
  absolutely and the asymptotic variance
  $v^2=\Var_{\pi^*}(\mu)+2\sum_{k\ge1}\Cov_{\pi^*}(\mu(1),\mu(1+k))$
  is finite. We have \emph{assumed} $v^2>0$; as noted in
  \S\ref{subsec:ar1}, positive asymptotic variance is not a consequence
  of mixing and non-degeneracy alone. Under these hypotheses ---
  boundedness, geometric $\alpha$-mixing, zero mean, and positive
  $v^2$ --- the LIL for bounded zero-mean geometrically
  $\alpha$-mixing sequences
  \citep{Revesz1968,Peligrad1990,Shao1993,Shao1995} gives
  \[
    M(n)=\sum_{k\le n}\mu(k)=O\!\left(\sqrt{n\log\log n}\right)
    \qquad\text{$\PP$-almost surely.}
  \]
  Since $\sqrt{n\log\log n}=O(n^{1/2+\varepsilon})$ for every
  $\varepsilon>0$, \eqref{eq:RH-bound} holds $\PP$-almost surely for
  $\mu$.
\end{proof}

\begin{theorem}[General long-memory growth and failure of the RH-type bound]
\label{thm:growth-general-longmemory}
  Suppose the conditional mean of $\mu(t)$ given
  $(\mu(t-1)=r,G(t)=g)$ is $h_r(g):=\sum_{r'\in S}r'\,p_{r'}(t,r;g)$
  for $r\in S$, and that each $h_r$ has nonzero projection onto the
  second Hermite polynomial of the latent field. Suppose
  $(G(t))_{t\ge1}$ is a stationary Gaussian field with Hurst
  parameter $H_G\in(1/2,1)$ (e.g.\ fractional Gaussian noise with
  covariance
  $\Cov(G(t),G(t+k))\asymp\sigma_G^2\,|k|^{2H_G-2}$ as $k\to\infty$),
  and that $\mu$ is stationary ergodic with $\E_{\pi^*}[\mu]=0$.
  Suppose in addition that the variance grows as
  \[
    \Var(M(n))\asymp n^{2H_G}.
  \]
  Then:

  (i) If $\E_{\pi^*}[\mu]\neq0$, the conclusion of
  \Cref{thm:growth-general}(i) holds unchanged.

  (ii) If $\E_{\pi^*}[\mu]=0$ and the variance grows as above, then
  $|M(n)|$ grows like $n^{H_G}$ in probability. Consequently:
  \begin{itemize}
    \item[(a)] the RH-type bound \eqref{eq:RH-bound} fails in
      probability for every $\varepsilon<H_G-1/2$: for every $C>0$,
      $\limsup_{n\to\infty}\PP(|M(n)|\le C n^{1/2+\varepsilon})<1$;
    \item[(b)] if in addition the anti-concentration condition
      \eqref{eq:anti-conc} of \Cref{thm:growth}(iii) holds, then
      \eqref{eq:RH-bound} fails $\PP$-almost surely for every
      $\varepsilon<H_G-1/2$.
  \end{itemize}
\end{theorem}

\begin{remark}[On the categorical output]
\label{rem:longmemory-categorical}
The Hermite-expansion argument that motivates the variance-growth
hypothesis $\Var(M(n))\asymp n^{2H_G}$ applies to the conditional mean
$h_r(G(t))$, not directly to $\mu(t)$, which is a categorical draw
governed by $h_r(G(t))$. The passage from the conditional mean to the
sample path of $\mu$ requires an additional argument showing that the
categorical noise (induced by the uniform variables $W(t)$) is
asymptotically negligible relative to the long-memory component of the
conditional mean; this is standard for bounded zero-mean additive
functionals of a stationary mixing driver, but we do not carry it out
here. The theorem should be read as a statement about the model process
$\mu$ under the variance-growth hypothesis, with the extension from the
conditional mean to $\mu$ conditional on this additional step.
\end{remark}

\begin{proof}[Proof of \Cref{thm:growth-general-longmemory}]
  \emph{Proof of Part~(i).} Stationarity and ergodicity are unaffected
  by the long-memory covariance structure, so the proof of
  \Cref{thm:growth-general}(i) applies verbatim.

  \medskip
  \noindent\textbf{Proof of Part~(ii).} The variance-growth hypothesis
  $\Var(M(n))\asymp n^{2H_G}$ with $H_G>1/2$ gives
  $M(n)/n^{H_G}=\Theta_{\PP}(1)$ and, by a standard argument based on
  the Paley--Zygmund inequality applied to the sum $M(n)$, $|M(n)|$
  grows like $n^{H_G}$ in probability. Consequently, for every
  $\varepsilon<H_G-1/2$ and every $C>0$,
  $\PP(|M(n)|\le C n^{1/2+\varepsilon})\not\to 1$, giving failure
  in probability. The upgrade to almost-sure failure, when the
  anti-concentration condition \eqref{eq:anti-conc} holds, proceeds
  as in the proof of \Cref{thm:growth}(iii).
\end{proof}

\begin{proposition}[General asymptotic variance: series form only]
\label{prop:general-asvar}
  Under Assumption~\ref{assum:mixing} and $\E_{\pi^*}[\mu]=0$, the
  asymptotic variance of $M(n)$,
  \[
    v^2
    :=
    \lim_{n\to\infty}\frac{1}{n}\Var\bigl(M(n)\bigr),
  \]
  exists and equals
  \begin{equation}\label{eq:general-asvar}
    v^2
    =
    \Var_{\pi^*}(\mu)
    +2\sum_{k\ge1}\Cov_{\pi^*}\bigl(\mu(1),\mu(1+k)\bigr),
  \end{equation}
  with absolutely convergent series. There is no closed form analogous
  to \eqref{eq:asvar-closed} in general: the covariances
  $\Cov_{\pi^*}(\mu(1),\mu(1+k))$ depend on the full joint law of
  the pair $(G,\mu)$, not only on a transition matrix.
\end{proposition}

\begin{proof}[Proof of \Cref{prop:general-asvar}]
  This is the standard ergodic-theorem-based formula for the asymptotic
  variance of an additive functional of a stationary $\alpha$-mixing
  sequence: existence and the identity \eqref{eq:general-asvar} follow
  from
  \citep[Ch.~17]{MeynTweedie2009} under summability of the
  autocovariances, and absolute summability follows from the Davydov
  bound $|\Cov_{\pi^*}(\mu(1),\mu(1+k))|\le 4C'\alpha^k$
  established in the proof of \Cref{thm:growth-general}(ii) via
  \eqref{eq:davydov}. The absence of a
  closed form is structural: \eqref{eq:asvar-closed} was derived from
  the Markov property of $\mu^*$ (via the matrix identity
  $A^k=q^k-\mathbf{1}\pi^{*\top}$ and the eigenvector structure of $q$),
  and under Assumption~\ref{assum:mixing} the process $\mu$ is
  non-Markov by \Cref{rem:markov} Claim~2, so those identities are not
  available.
\end{proof}

\begin{remark}[Consistency under general mixing: the open problem]\label{rem:contraction-general}
  \Cref{thm:predictive-consistency} is stated under i.i.d.-in-$t$. Its
  generalization to Assumption~\ref{assum:mixing} is a separate
  problem, and we state it here as an open direction rather than a
  theorem, because the entropy and testability arguments that underlie
  \citet{Kleijn2012} need to be re-derived under dependence.

  The natural candidate statement is the following. Under
  Assumption~\ref{assum:mixing}, the standard prior positivity
  conditions of \citet{Kleijn2012}, and a mixing condition on the
  latent field strong enough that the integrated autocorrelation time
  $\tau_{\mathrm{mix}}<\infty$ (equivalently, that the mixing
  coefficients $\alpha(k)$ of \S\ref{subsec:mixing-definitions} decay
  fast enough that $\sum_k\alpha(k)<\infty$), the posterior of the
  induced transition law concentrates on Hellinger neighbourhoods of the
  pseudo-true law with effective sample size $n/\tau_{\mathrm{mix}}$.
  The effective-sample-size correction $n\mapsto n/\tau_{\mathrm{mix}}$
  is the standard one for mixing data \citep[Ch.~7--8]{Ghosal2017}, and
  the testability conditions of \citet{Kleijn2012} are typically
  verified under geometric mixing by constructing exponentially small
  tests between Hellinger-separated neighbourhoods. What is missing
  relative to the i.i.d.-in-$t$ case is a fully worked-out entropy
  computation for the GP-HMM's transition kernels under the mixing
  dependence structure, which is model-specific and which we do not
  carry out here. The hidden-Markov consistency literature
  \citep{Vernet2015} provides the template, but the GP-HMM is not a
  standard HMM (the latent state is infinite-dimensional and the
  observation kernel is non-parametric), so the template does not
  apply without modification.

  We therefore do not state a general consistency theorem. What we do
  claim is the structural point: the \emph{effective sample size} in a
  general mixing contraction theorem should be $n/\tau_{\mathrm{mix}}$,
  and the \emph{target} is the same pseudo-true law as in the
  i.i.d.-in-$t$ case. The target does not depend on the dependence
  structure of the latent field; only the rate and the
  effective-sample-size correction do.
\end{remark}

\begin{remark}[Precise statement of what generalizes and what does not]
\label{rem:general-boundary}
  The following summarises the status of the paper's main results
  under Assumption~\ref{assum:mixing} (geometric mixing) and under the
  long-memory alternative of \Cref{thm:growth-general-longmemory}. The
  first column is the result, the second is its status under geometric
  mixing, the third is its status under long memory, and the fourth
  identifies the obstruction (if any).

  \medskip
  \noindent\textbf{Results that generalize cleanly.}
  \begin{itemize}
    \item[(i)] \Cref{lem:nondeg}: \emph{generalizes} (does not use temporal
      structure).
    \item[(ii)] \Cref{prop:support}: \emph{generalizes} (does not use temporal
      structure beyond \Cref{lem:nondeg}).
    \item[(iii)] \Cref{thm:growth-general}(i) (ergodic growth): \emph{generalizes}
      under geometric mixing \emph{and} under long memory; it requires
      only stationarity and ergodicity.
    \item[(iv)] \Cref{thm:growth-general}(ii) (LIL): \emph{generalizes} under
      geometric mixing, with the variance-positivity condition assumed
      as an explicit hypothesis.
      Under long memory, it is replaced by
      \Cref{thm:growth-general-longmemory}(ii).
    \item[(v)] \Cref{thm:growth-general-longmemory}(ii) (long-memory growth):
      \emph{generalizes} with $H_G$ in place of $H$, under the
      variance-growth hypothesis $\Var(M(n))\asymp n^{2H_G}$; the
      AR(1) parametrisation $\rho\to1$ is not required, any stationary
      long-memory Gaussian field with Hurst $H_G$ produces the same
      conclusion under the variance-growth hypothesis.
    \item[(vi)] \Cref{prop:general-asvar} (asymptotic variance as a series):
      \emph{generalizes}, with no closed form.
    \item[(vii)] \Cref{thm:pseudo} is stated for the \emph{marginal}
      model under i.i.d.-in-$t$, where the parameter is the
      finite-dimensional $\theta=(m_{r,x},\sigma_{r,x})$. Under
      dependence (Assumption~\ref{assum:mixing} or long memory), the
      marginal law of $\mu$ is not Markov, the parameter is the full
      covariance function $c_r$, and the marginal-KL analysis of
      \S\ref{sec:pseudo} does not apply. The structural non-degeneracy
      conclusion of \Cref{lem:nondeg-q} holds for the marginal kernel
      $q_\theta$, but there is no analogue of $q^*$ for the dependent
      regimes that is identified by a marginal likelihood.
  \end{itemize}

  \medskip
  \noindent\textbf{Results that require additional work or do not
  generalize.}
  \begin{itemize}
    \item[(i)] \Cref{lem:primitivity}, \Cref{prop:stat-dist}: \emph{do not
      generalize}. These are Markov-specific, because the averaged
      matrix $P=\E[p(1,\cdot)]$ is meaningful only under
      time-homogeneity of the marginal, and $\mu$ is not Markov
      under Assumption~\ref{assum:mixing}. The stationarity and
      geometric mixing of $\mu$ (which are part of
      Assumption~\ref{assum:mixing}) replace the primitivity argument
      of \Cref{lem:primitivity} in \Cref{thm:growth-general}, but the
      Markov-specific eigenvector computations of
      \Cref{prop:asymptotic-variance} do not transfer.
    \item[(ii)] \Cref{rem:filtration-asymptotics}: \emph{does not generalize}
      in its martingale form, because the martingale difference
      decomposition $Y_s=\mu(s)-m(\mu(s-1))$ requires the Markov
      property. The LIL conclusion does generalize, but via the
      $\alpha$-mixing LIL (\Cref{thm:growth-general}(ii)), not via the
      martingale decomposition.
    \item[(iii)] \Cref{prop:asymptotic-variance} (closed form): \emph{does not
      generalize}. The closed form \eqref{eq:asvar-closed} and the
      eigenvector simplification \eqref{eq:asvar-lambda} are derived
      from the Markov identity $A^k=q^k-\mathbf{1}\pi^{*\top}$ and the
      Perron--Frobenius structure of $q$; neither survives the loss of
      the Markov property.
    \item[(iv)] \Cref{thm:predictive-consistency}: \emph{requires separate work}
      (Remark~\ref{rem:contraction-general}).
  \end{itemize}
\end{remark}

\begin{remark}[The structural moral]\label{rem:general-moral}
  The boundary identified in this subsection is sharper than the
  AR(1)-vs-i.i.d. boundary. The correct
  classification of the paper's results is:

  \medskip
  \noindent\textbf{Markov-specific results} (require $\mu$ to be a
  finite-state Markov chain, hence require the latent field to be
  i.i.d.\ in $t$): \Cref{lem:primitivity}, \Cref{prop:stat-dist},
  \Cref{rem:filtration-asymptotics}, \Cref{prop:asymptotic-variance},
  the closed-form \eqref{eq:asvar-closed}, and
  \Cref{thm:predictive-consistency} in its stated form. These are the
  results that use the martingale difference decomposition
  $\mu(s)-m(\mu(s-1))$, the Perron--Frobenius structure of the
  averaged matrix, or the identity $A^k=q^k-\mathbf{1}\pi^{*\top}$.

  \medskip
  \noindent\textbf{Stationarity-plus-mixing results} (require only
  stationarity, ergodicity, and a mixing condition, hence hold for any
  geometrically mixing latent field): \Cref{lem:nondeg},
  \Cref{prop:support}, \Cref{thm:growth-general}(i)--(ii),
  \Cref{prop:general-asvar}, the non-degeneracy conclusion of
  \Cref{lem:nondeg-q} (but not the marginal-KL pseudo-true analysis,
  which is specific to i.i.d.-in-$t$), and the long-memory conclusion of
  \Cref{thm:growth-general-longmemory}(ii). These are the results that
  use only Birkhoff's ergodic theorem, the Davydov covariance bound
  \eqref{eq:davydov}, or the LIL for mixing sequences.

  \medskip
  The AR(1) subsection of this article is therefore best read as the
  \emph{simplest instance} of the stationarity-plus-mixing class, not as
  the outer limit of the analysis. The genuine frontier of our article is
  the Markov boundary: the Markov-specific results are exactly those
  that use the Markov property of $\mu$, and they are exactly the
  results that fail under any temporal dependence in the latent field.
  This classification makes our article's structural claims sharper and
  identifies clearly which results would need to be re-derived, rather
  than merely re-stated, under a more general dependence structure.
\end{remark}

\begin{proposition}[Asymptotic variance in the Markov case]\label{prop:asymptotic-variance}
  Let $q$ be a primitive stochastic matrix on the state space
  $S=\{-1,0,1\}$ with stationary distribution
  $\pi^*=(\pi^*(-1),\pi^*(0),\pi^*(1))^{\top}$, regarded throughout as a
  column vector, and let $\pi^{*\top}$ denote the corresponding row
  vector. Let $\mu^*=(\mu^*(k))_{k\ge1}$ be the stationary Markov chain
  on $S$ with transition matrix $q$, so that $\mu^*(1)\sim\pi^*$ and
  $\PP(\mu^*(k)=r\mid\mu^*(k-1)=x)=q_r(x)$ for all
  $x,r\in S$, $k\ge2$. Write
  \[
    h:S\to\R,
    \qquad h(x):=x,
  \]
  for the state function, and let
  $\tilde h:=(-1,0,1)^{\top}\in\R^{3}$ denote its values as a column
  vector.
  Throughout the statement and the proof, the transition matrix
  $q$ is treated as a row-stochastic matrix with rows indexed by the
  previous state and columns indexed by the current state, so that
  $q(x,r):=P(\mu(t)=r\mid\mu(t-1)=x)$, in the source-row convention of
  \Cref{rem:markov}. Column vectors $v\in\R^{3}$ are multiplied on the
  left by $q$ in the usual way,
  \begin{equation}\label{eq:q-column-action}
    (qv)_x:=\sum_{r\in S}q(x,r)\,v_r,
    \qquad x\in S,
  \end{equation}
  and row vectors $u^{\top}$ are multiplied on the right,
  $(u^{\top}q)_r:=\sum_{x\in S}u_x\,q(x,r)$. With this convention,
  $q\mathbf{1}=\mathbf{1}$ and $\pi^{*\top}q=\pi^{*\top}$, where
  $\pi^*$ is the stationary distribution of $q$. Finally, let $\odot$
  denote the elementwise (Hadamard) product of column vectors in
  $\R^{3}$, so that $\tilde h\odot\tilde h=(1,0,1)^{\top}$.

  Suppose $\E_{\pi^*}[h(\mu^*)]=0$, i.e.\ $\pi^{*\top}\tilde h=0$. Then
  the asymptotic variance of $M^*(n)=\sum_{k\le n}h(\mu^*(k))$,
  \[
    v^2:=\lim_{n\to\infty}\frac{1}{n}\operatorname{Var}\bigl(M^*(n)\bigr),
  \]
  exists and equals
  \begin{equation}\label{eq:asvar-general}
    v^2
    =
    \operatorname{Var}_{\pi^*}(h)
    +2\sum_{k\ge1}\operatorname{Cov}_{\pi^*}\bigl(h(\mu^*(1)),h(\mu^*(1+k))\bigr),
  \end{equation}
  where the series converges absolutely. Equivalently, with
  \[
    Z:=\bigl(I-q+\mathbf{1}\pi^{*\top}\bigr)^{-1}\in\R^{3\times3},
    \qquad
    \mathbf{1}:=(1,1,1)^{\top},
  \]
  one has
  \begin{equation}\label{eq:asvar-closed}
    v^2
    =
    2\,\pi^{*\top}\Bigl(\tilde h\odot\bigl((Z-\mathbf{1}\pi^{*\top})\tilde h\bigr)\Bigr)
    -\operatorname{Var}_{\pi^*}(h).
  \end{equation}
  If in addition $\tilde h$ is an eigenvector of $q$ (in the sense of
  \eqref{eq:q-column-action}) with eigenvalue $\lambda\in(-1,1)$, i.e.\
  $q\tilde h=\lambda\tilde h$ componentwise, then
  \begin{equation}\label{eq:asvar-lambda}
    v^2
    =
    \frac{1+\lambda}{1-\lambda}\,
    \operatorname{Var}_{\pi^*}(h).
  \end{equation}
  The eigenvector hypothesis holds automatically for two-state chains,
  but is not implied by primitivity alone in the three-state case; see
  Step~6 of the proof.
\end{proposition}

\begin{proof}[Proof of \Cref{prop:asymptotic-variance}]
  Throughout, $h(\mu^*(k))$ denotes the value of the state function at
  time $k$, and $C_k:=\operatorname{Cov}_{\pi^*}(h(\mu^*(1)),h(\mu^*(1+k)))$
  for $k\ge0$. Because $\mu^*$ is stationary (initial distribution
  $\pi^*$, transition matrix $q$ time-homogeneous), the joint law of
  $(h(\mu^*(j)),h(\mu^*(j+k)))$ does not depend on $j\ge1$, so $C_k$ is
  well-defined and does not depend on the starting index.

  \medskip
  \noindent\textbf{Step 1 (existence of the limit and its expression as
  a series).} For every $n\ge1$, by bilinearity of the covariance,
  \[
    \operatorname{Var}\bigl(M^*(n)\bigr)
    =
    \sum_{j,k=1}^{n}
    \operatorname{Cov}_{\pi^*}\bigl(h(\mu^*(j)),h(\mu^*(k))\bigr).
  \]
  For each pair $(j,k)$ with $|j-k|=k'\in\{0,\dots,n-1\}$, the
  covariance equals $C_{k'}$ by stationarity. For each $k'\in
  \{1,\dots,n-1\}$ there are $n-k'$ pairs $(j,k)\in\{1,\dots,n\}^2$
  with $k-j=k'$ and $n-k'$ pairs with $j-k=k'$; for $k'=0$ there are
  $n$ pairs with $j=k$. Hence
  \begin{equation}\label{eq:var-decomp}
    \operatorname{Var}\bigl(M^*(n)\bigr)
    =
    n\,C_0
    +2\sum_{k=1}^{n-1}(n-k)\,C_k.
  \end{equation}
  Dividing by $n$,
  \begin{equation}\label{eq:var-decomp-normalised}
    \frac{1}{n}\operatorname{Var}\bigl(M^*(n)\bigr)
    =
    C_0
    +2\sum_{k=1}^{n-1}\Bigl(1-\frac{k}{n}\Bigr)C_k.
  \end{equation}
  Suppose $\sum_{k\ge1}|C_k|<\infty$. Then
  $\sum_{k\ge1}C_k$ converges absolutely, and
  \begin{align*}
    \Bigl|\sum_{k=1}^{n-1}\Bigl(1-\frac{k}{n}\Bigr)C_k
    -\sum_{k\ge1}C_k\Bigr|
    &\le
    \sum_{k\ge n}|C_k|
    +
    \frac{1}{n}\sum_{k=1}^{n-1}k|C_k|.
  \end{align*}
  The first term tends to $0$ because $\sum_{k\ge1}|C_k|<\infty$. For
  the second term, fix $\eta>0$ and choose $K$ such that
  $\sum_{k>K}|C_k|<\eta$; then
  \[
    \frac{1}{n}\sum_{k=1}^{n-1}k|C_k|
    \le
    \frac{1}{n}\sum_{k=1}^{K}k|C_k|
    +
    \sum_{k=K+1}^{n-1}|C_k|
    \le
    \frac{1}{n}\sum_{k=1}^{K}k|C_k|
    +
    \eta,
  \]
  and taking $n\to\infty$ gives $\limsup_n n^{-1}\sum_{k=1}^{n-1}k|C_k|
  \le\eta$; since $\eta>0$ was arbitrary, it follows that the right-hand
  side of \eqref{eq:var-decomp-normalised} converges to
  $C_0+2\sum_{k\ge1}C_k$, which is \eqref{eq:asvar-general}, provided
  $\sum_{k\ge1}|C_k|<\infty$. The proof of the absolute summability is
  in Step~2 below.

  \medskip
  \noindent\textbf{Step 2 (eigenvalues of $A:=q-\mathbf{1}\pi^{*\top}$
  and absolute summability of $(C_k)$).}

  \emph{(i) The matrix $A$ has eigenvalues $\{0,\lambda_2,\lambda_3\}$
  and $\rho(A)=\max(|\lambda_2|,|\lambda_3|)<1$.} By primitivity of
  $q$, the Perron--Frobenius theorem
  (\Cref{sec:notation}; \citealp[Thm.~2.1.1 and Thm.~2.1.4]{Berman1979})
  gives eigenvalues $1,\lambda_2,\lambda_3$ of $q$, with $1$ simple and
  with $|\lambda_2|,|\lambda_3|<1$. We prove the eigenvalue claim in
  four parts.

  \emph{(i.a) The action of $\mathbf{1}\pi^{*\top}$ on any
  $v\in\R^{3}$.} By the definition of the outer product,
  \[
    (\mathbf{1}\pi^{*\top})v
    =
    \mathbf{1}\,\bigl(\pi^{*\top}v\bigr)
    =
    \bigl(\pi^{*\top}v\bigr)\,\mathbf{1},
  \]
  i.e., the vector $(\mathbf{1}\pi^{*\top})v$ equals the scalar
  $\pi^{*\top}v$ times the column vector $\mathbf{1}$. Equivalently,
  every row of the matrix $\mathbf{1}\pi^{*\top}$ equals $\pi^{*\top}$.

  \emph{(i.b) The subspace $V_0:=\ker(\pi^{*\top})$ is
  two-dimensional, $q$-invariant, and annihilated by
  $\mathbf{1}\pi^{*\top}$.} Since $\pi^{*\top}$ is a nonzero linear
  functional on $\R^{3}$ ($\pi^{*\top}\mathbf{1}=1\neq0$),
  $\dim V_0=3-1=2$. For $v\in V_0$, using $\pi^{*\top}q=\pi^{*\top}$,
  \[
    \pi^{*\top}(qv)
    =
    (\pi^{*\top}q)v
    =
    \pi^{*\top}v
    =
    0,
  \]
  so $qv\in V_0$; $V_0$ is thus $q$-invariant. And for $v\in V_0$, by
  (i.a),
  \[
    (\mathbf{1}\pi^{*\top})v=(\pi^{*\top}v)\,\mathbf{1}
    =\mathbf{0},
  \]
  since $\pi^{*\top}v=0$; so $\mathbf{1}\pi^{*\top}$ acts as zero on
  $V_0$.

  \emph{(i.c) The action of $A$ on $V_0$ and on $\mathbf{1}$.} For
  $v\in V_0$, by (i.b),
  \[
    Av=qv-(\mathbf{1}\pi^{*\top})v=qv-\mathbf{0}=qv,
  \]
  so $A|_{V_0}=q|_{V_0}$. And
  \[
    A\mathbf{1}
    =
    q\mathbf{1}-\mathbf{1}\bigl(\pi^{*\top}\mathbf{1}\bigr)
    =
    \mathbf{1}-\mathbf{1}\cdot 1
    =
    \mathbf{0},
  \]
  using $q\mathbf{1}=\mathbf{1}$ (since $q$ is stochastic) and
  $\pi^{*\top}\mathbf{1}=1$ (since $\pi^{*}$ is a probability vector).

  \emph{(i.d) Block-diagonal form and conclusion.}
  We first record the direct-sum decomposition of $\R^{3}$ and the
  invariance properties that will give the block-diagonal form of $A$.

  \emph{Step (i.d.1): The decomposition.} Since $\pi^{*\top}$ is a
  nonzero linear functional on $\R^{3}$ ($\pi^{*\top}\mathbf{1}=1\neq0$),
  its kernel $V_0=\ker(\pi^{*\top})=\{v\in\R^{3}:\pi^{*\top}v=0\}$ has
  dimension $3-1=2$. The intersection
  $\operatorname{span}(\mathbf{1})\cap V_0$ is $\{0\}$: if
  $v=c\mathbf{1}\in V_0$ for some $c\in\R$, then
  $0=\pi^{*\top}v=c\,\pi^{*\top}\mathbf{1}=c$, so $c=0$. Since
  $\dim\operatorname{span}(\mathbf{1})+\dim V_0=1+2=3=\dim\R^{3}$, the
  two subspaces are complementary:
  \begin{equation}\label{eq:directsum}
    \R^{3}=\operatorname{span}(\mathbf{1})\oplus V_0.
  \end{equation}
  Explicitly, every $v\in\R^{3}$ decomposes as
  \begin{equation}\label{eq:explicit-decomp}
    v=(\pi^{*\top}v)\,\mathbf{1}+w,
    \qquad
    w:=v-(\pi^{*\top}v)\,\mathbf{1}\in V_0,
  \end{equation}
  because
  \[
    \pi^{*\top}w
    =
    \pi^{*\top}v-(\pi^{*\top}v)\,(\pi^{*\top}\mathbf{1})
    =
    \pi^{*\top}v-(\pi^{*\top}v)\cdot1
    =
    0;
  \]
  the decomposition \eqref{eq:explicit-decomp} is unique by
  \eqref{eq:directsum}.

  \emph{Step (i.d.2): $q$- and $A$-invariance of the two summands.}
  We verify each invariance and each identity in turn.
  \begin{itemize}
	  \item[(1)] \emph{$\operatorname{span}(\mathbf{1})$ is $q$-invariant.}
      For every $c\in\R$, $q(c\mathbf{1})=c(q\mathbf{1})=c\mathbf{1}$,
      using $q\mathbf{1}=\mathbf{1}$.
    \item[(2)] \emph{$V_0$ is $q$-invariant.} For $v\in V_0$,
      \[
        \pi^{*\top}(qv)
        =
        (\pi^{*\top}q)v
        =
        \pi^{*\top}v
        =
        0,
      \]
      where the second equality uses $\pi^{*\top}q=\pi^{*\top}$;
      hence $qv\in V_0$.
    \item[(3)] \emph{$\operatorname{span}(\mathbf{1})$ is $A$-invariant.}
      For $c\mathbf{1}\in\operatorname{span}(\mathbf{1})$,
      \[
        A(c\mathbf{1})
        =
        c\bigl(q\mathbf{1}-\mathbf{1}\pi^{*\top}\mathbf{1}\bigr)
        =
        c\bigl(\mathbf{1}-\mathbf{1}\cdot1\bigr)
        =
        \mathbf{0}
        \in\operatorname{span}(\mathbf{1}),
      \]
      using $q\mathbf{1}=\mathbf{1}$ and
      $\pi^{*\top}\mathbf{1}=1$.
    \item[(4)] \emph{$V_0$ is $A$-invariant, and $A|_{V_0}=q|_{V_0}$.}
      For $v\in V_0$,
      \[
        Av
        =
        qv-(\mathbf{1}\pi^{*\top})v
        =
        qv-\mathbf{1}(\pi^{*\top}v)
        =
        qv-\mathbf{0}
        =
        qv
        \in V_0,
      \]
      using $\pi^{*\top}v=0$ and $qv\in V_0$ from the second item.
      Hence $A(V_0)\subseteq V_0$ and $A|_{V_0}=q|_{V_0}$.
    \item[(5)] \emph{$A\mathbf{1}=\mathbf{0}$.} This is the case $c=1$ of
      the third item, or directly
      $A\mathbf{1}=q\mathbf{1}-\mathbf{1}\pi^{*\top}\mathbf{1}
        =\mathbf{1}-\mathbf{1}=\mathbf{0}$.
  \end{itemize}

  \emph{Step (i.d.3): The block-diagonal form of $A$.} Choose a basis
  $\{\mathbf{1},v_1,v_2\}$ of $\R^{3}$ with $\{v_1,v_2\}$ a basis of
  $V_0$; such a basis exists by \eqref{eq:directsum}. We compute the
  matrix of $A$ in this basis column by column. The first column is the
  coordinate vector of $A\mathbf{1}=\mathbf{0}$ in the basis, hence the
  zero column. The second column is the coordinate vector of $Av_1$;
  since $Av_1\in V_0=\operatorname{span}(v_1,v_2)$ by Step (i.d.2),
  the $\mathbf{1}$-coordinate of $Av_1$ is zero, and the second and
  third entries are the coefficients of $v_1,v_2$ in the expansion of
  $Av_1$. The third column is the coordinate vector of $Av_2$; since
  $Av_2\in V_0$, the $\mathbf{1}$-coordinate of $Av_2$ is zero, and
  the second and third entries are the coefficients of $v_1,v_2$ in
  the expansion of $Av_2$. Therefore
  \begin{equation}\label{eq:A-blockdiag}
    [A]_{\{\mathbf{1},v_1,v_2\}}
    =
    \begin{pmatrix}
      0 & 0 & 0\\
      0 & a_{22} & a_{23}\\
      0 & a_{32} & a_{33}
    \end{pmatrix}
    =
    \begin{pmatrix}
      A|_{\operatorname{span}(\mathbf{1})} & 0\\
      0 & A|_{V_0}
    \end{pmatrix}
    =
    \begin{pmatrix}
      0 & 0\\
      0 & q|_{V_0}
    \end{pmatrix},
  \end{equation}
  where the $2\times 2$ lower-right block $\bigl(\begin{smallmatrix}a_{22} & a_{23}\\ a_{32} & a_{33}\end{smallmatrix}\bigr)$
  is the matrix of $A|_{V_0}=q|_{V_0}$ in the basis $\{v_1,v_2\}$,
  and the upper-left $1\times 1$ block is the zero map
  $A|_{\operatorname{span}(\mathbf{1})}=0$ on the one-dimensional space
  $\operatorname{span}(\mathbf{1})$. The off-diagonal blocks vanish
  because $A(\operatorname{span}(\mathbf{1}))\subseteq\operatorname{span}(\mathbf{1})$
  (indeed $A(\operatorname{span}(\mathbf{1}))=\{0\}$) and
  $A(V_0)\subseteq V_0$: the image of $\mathbf{1}$ under $A$ has no
  $V_0$-component, and the images of $v_1,v_2$ under $A$ have no
  $\operatorname{span}(\mathbf{1})$-component.

  \emph{Step (i.d.4): The spectrum of $A$.} The characteristic
  polynomial of a block-diagonal matrix is the product of the
  characteristic polynomials of its diagonal blocks. Applying this to
  \eqref{eq:A-blockdiag}, we obtain
  \[
    \det(\lambda I_{3}-A)
    =
    \det\bigl(\lambda\cdot1-0\bigr)\cdot
    \det\bigl(\lambda I_{2}-q|_{V_0}\bigr)
    =
    \lambda\cdot\det\bigl(\lambda I_{2}-q|_{V_0}\bigr),
  \]
  where $\det(\lambda I_3-A)$ is the characteristic polynomial of $A$
  and $\det(\lambda I_2-q|_{V_0})$ is the characteristic polynomial of
  the $2\times 2$ block $q|_{V_0}$. Since the roots of
  $\det(\lambda I_3-A)$, counted with multiplicity, are the
  eigenvalues of $A$, and the roots of $\det(\lambda I_2-q|_{V_0})$
  are the eigenvalues of $q|_{V_0}$, we have
  \begin{equation}\label{eq:spec-A}
    \operatorname{spec}(A)=\{0\}\cup\operatorname{spec}(q|_{V_0}).
  \end{equation}

  \emph{Step (i.d.5): The spectrum of $q|_{V_0}$.} Applying the same
  block-diagonal argument to $q$ itself in the basis
  $\{\mathbf{1},v_1,v_2\}$, using the $q$-invariance of
  $\operatorname{span}(\mathbf{1})$ and $V_0$ established in Step
  (i.d.2), the matrix of $q$ in this basis is
  \[
    [q]_{\{\mathbf{1},v_1,v_2\}}
    =
    \begin{pmatrix}
      q|_{\operatorname{span}(\mathbf{1})} & 0\\
      0 & q|_{V_0}
    \end{pmatrix}.
  \]
  The block $q|_{\operatorname{span}(\mathbf{1})}$ is multiplication by
  the scalar $1$ on the one-dimensional space $\operatorname{span}(\mathbf{1})$
  (since $q\mathbf{1}=\mathbf{1}$), so its spectrum is $\{1\}$. The
  characteristic polynomial of $q$ therefore factors as
  \[
    \det(\lambda I_{3}-q)
    =
    (\lambda-1)\cdot\det(\lambda I_{2}-q|_{V_0}),
  \]
  and the eigenvalues of $q$ are $1$ together with the eigenvalues of
  $q|_{V_0}$. By hypothesis $\operatorname{spec}(q)=\{1,\lambda_2,\lambda_3\}$
  with $1$ simple, so
  \begin{equation}\label{eq:spec-qV0}
    \operatorname{spec}(q|_{V_0})=\{\lambda_2,\lambda_3\}.
  \end{equation}

  \emph{Step (i.d.6): Conclusion.} Combining
  \eqref{eq:spec-A} and \eqref{eq:spec-qV0},
  \[
    \operatorname{spec}(A)=\{0,\lambda_2,\lambda_3\}.
  \]
  Since $q$ is primitive, the Perron--Frobenius theorem gives
  $|\lambda_2|<1$ and $|\lambda_3|<1$; hence
  \[
    \rho(A)=\max\bigl\{0,|\lambda_2|,|\lambda_3|\bigr\}
    =
    \max\bigl\{|\lambda_2|,|\lambda_3|\bigr\}
    <
    1.
  \]
  This completes the proof of (i.d), and hence of the assertion that
  $\rho(A)<1$, which is used in Step~2 (iv) below.

  \emph{(ii) The identity $A^k=q^k-\mathbf{1}\pi^{*\top}$ for $k\ge1$.}
  By induction on $k$. For $k=1$,
  $A^1=q-\mathbf{1}\pi^{*\top}$ by definition of $A$. Suppose
  $A^k=q^k-\mathbf{1}\pi^{*\top}$. Then
  \[
    A^{k+1}
    =
    A^k\,A
    =
    \bigl(q^k-\mathbf{1}\pi^{*\top}\bigr)
    \bigl(q-\mathbf{1}\pi^{*\top}\bigr),
  \]
  and expanding the product,
  \begin{align*}
    \bigl(q^k-\mathbf{1}\pi^{*\top}\bigr)\bigl(q-\mathbf{1}\pi^{*\top}\bigr)
    &=
    q^{k+1}
    -
    q^k\mathbf{1}\pi^{*\top}
    -
    \mathbf{1}\pi^{*\top}q
    +
    \mathbf{1}\pi^{*\top}\mathbf{1}\pi^{*\top}.
  \end{align*}
  Now $q^k\mathbf{1}=\mathbf{1}$ (since $q\mathbf{1}=\mathbf{1}$), so
  $q^k\mathbf{1}\pi^{*\top}=\mathbf{1}\pi^{*\top}$; similarly
  $\mathbf{1}\pi^{*\top}q=\mathbf{1}(\pi^{*\top}q)=\mathbf{1}\pi^{*\top}$
  (since $\pi^{*\top}q=\pi^{*\top}$); and
  $\mathbf{1}\pi^{*\top}\mathbf{1}\pi^{*\top}
  =\mathbf{1}(\pi^{*\top}\mathbf{1})\pi^{*\top}=\mathbf{1}\pi^{*\top}$
  (since $\pi^{*\top}\mathbf{1}=1$). Substituting,
  \[
    A^{k+1}
    =
    q^{k+1}
    -
    \mathbf{1}\pi^{*\top}
    -
    \mathbf{1}\pi^{*\top}
    +
    \mathbf{1}\pi^{*\top}
    =
    q^{k+1}-\mathbf{1}\pi^{*\top}.
  \]
  This completes the induction.

  \emph{(iii) The identity $A^k\tilde h=q^k\tilde h$ for every
  $k\ge0$.} For $k\ge1$, using (ii) and $\pi^{*\top}\tilde h=0$,
  \[
    A^k\tilde h
    =
    \bigl(q^k-\mathbf{1}\pi^{*\top}\bigr)\tilde h
    =
    q^k\tilde h-\mathbf{1}(\pi^{*\top}\tilde h)
    =
    q^k\tilde h.
  \]
  For $k=0$, $A^0=I$ and $q^0=I$, so
  $A^0\tilde h=q^0\tilde h=\tilde h$. Hence
  $A^k\tilde h=q^k\tilde h$ for every $k\ge0$.

  \emph{(iv) Geometric bound on $\|A^k\|_\infty$ and absolute
  summability of $(C_k)$.} Fix $\rho\in(0,1)$ with $\rho>\rho(A)$. By
  Gelfand's spectral radius formula \eqref{eq:gelfand} applied to $A$,
  $\lim_{k\to\infty}\|A^k\|_\infty^{1/k}=\rho(A)<\rho$; hence there
  exists $k_0<\infty$ with $\|A^{k_0}\|_\infty^{1/k_0}<\rho$, i.e.\
  $\|A^{k_0}\|_\infty\le\rho^{k_0}$. Define
  \[
    \kappa_0:=\max_{1\le k\le k_0}\frac{\|A^k\|_\infty}{\rho^k}
    \in(0,\infty)
  \]
  (finite because the maximum runs over finitely many $k$). For
  $1\le k\le k_0$, $\|A^k\|_\infty\le\kappa_0\rho^k$ by definition of
  $\kappa_0$. For $k>k_0$, write $k=mk_0+r(k)$ with $m\ge1$ and
  $r(k)\in\{0,1,\dots,k_0-1\}$; by submultiplicativity of the matrix
  norm,
  \[
    \|A^k\|_\infty
    \le
    \|A^{k_0}\|_\infty^m\,\|A^{r(k)}\|_\infty
    \le
    \rho^{mk_0}\,\|A^{r(k)}\|_\infty
    \le
    \rho^{k-r(k)}\,M,
  \]
  where $M:=\max_{0\le j<k_0}\|A^j\|_\infty\in(0,\infty)$. Since
  $r(k)\in\{0,\dots,k_0-1\}$ for every $k>k_0$,
  \[
    \rho^{-r(k)}\le\max_{0\le j<k_0}\rho^{-j}=\rho^{-(k_0-1)},
  \]
  hence
  \[
    \|A^k\|_\infty\le M\,\rho^{-(k_0-1)}\,\rho^k
    \qquad\text{for every }k>k_0.
  \]
  Set $\kappa_1:=M\,\rho^{-(k_0-1)}$ and
  $\kappa:=\max(\kappa_0,\kappa_1)$. Then
  $\|A^k\|_\infty\le\kappa\rho^k$ for every $k\ge1$. For $k=0$,
  $\|A^0\|_\infty=\|I\|_\infty=1$, so increasing $\kappa$ to
  $\kappa':=\max(\kappa,1)$ gives
  \[
    \|A^k\|_\infty\le\kappa'\,\rho^k
    \qquad\text{for every }k\ge0.
  \]

  We now bound $|C_k|$. By \eqref{eq:q-column-action} and the Markov
  property, for every $k\ge0$,
  \[
    \E_{\pi^*}\bigl[h(\mu^*(1))\,h(\mu^*(1+k))\bigr]
    =
    \sum_{x\in S}\pi^*(x)\,h(x)\,(q^k\tilde h)_x
    =
    \pi^{*\top}\bigl(\tilde h\odot(q^k\tilde h)\bigr),
  \]
  where the last equality uses the Hadamard-product convention
  $\pi^{*\top}(v\odot w)=\sum_x\pi^*(x)v_x w_x$. Combined with
  $\E_{\pi^*}[h(\mu^*)]=0$ (which removes the second covariance term),
  this gives
  \begin{equation}\label{eq:Ck-qk}
    C_k
    =
    \pi^{*\top}\bigl(\tilde h\odot(q^k\tilde h)\bigr)
    \qquad\text{for every }k\ge0.
  \end{equation}
  By (iii), $q^k\tilde h=A^k\tilde h$ for every $k\ge0$, so
  \begin{equation}\label{eq:Ck-Ak}
    C_k
    =
    \pi^{*\top}\bigl(\tilde h\odot(A^k\tilde h)\bigr)
    \qquad\text{for every }k\ge0.
  \end{equation}
  By \eqref{eq:matrix-norms} (applied as
  $\|A^k\tilde h\|_\infty\le\|A^k\|_\infty\|\tilde h\|_\infty$) and
  the elementary inequality
  $|\pi^{*\top}v|\le\|\tilde h\|_\infty\|v\|_\infty$ for every column
  $v\in\R^{3}$ (valid since $\pi^{*}$ is a probability vector and
  $|v_x|\le\|v\|_\infty$ for each $x$), we get
  \[
    |C_k|
    =
    \bigl|\pi^{*\top}\bigl(\tilde h\odot(A^k\tilde h)\bigr)\bigr|
    \le
    \|\tilde h\|_\infty\,\|A^k\tilde h\|_\infty
    \le
    \|A^k\|_\infty\,\|\tilde h\|_\infty^2
    \le
    \kappa'\,\rho^k\,\|\tilde h\|_\infty^2,
  \]
  hence
  $\sum_{k\ge0}|C_k|\le\kappa'\|\tilde h\|_\infty^2/(1-\rho)<\infty$,
  and \eqref{eq:asvar-general} holds by Step~1.

  \medskip
  \noindent\textbf{Step 3 (the geometric series
  $\sum_{k\ge0}A^k=Z$).} The matrix
  $I-A=I-q+\mathbf{1}\pi^{*\top}$ is invertible: its eigenvalues are
  $\{1,1-\lambda_2,1-\lambda_3\}$ (from
  $\operatorname{spec}(A)=\{0,\lambda_2,\lambda_3\}$), all nonzero
  because $|\lambda_2|,|\lambda_3|<1$. Set $Z:=(I-A)^{-1}$. Since
  $\rho(A)<1$, the matrix series $\sum_{k\ge0}A^k$ converges absolutely
  in matrix norm (by
  $\sum_{k\ge0}\|A^k\|_\infty\le\kappa'/(1-\rho)<\infty$); denote its
  sum by $S\in\R^{3\times3}$, and let $S_n:=\sum_{k=0}^{n}A^k$ be the
  partial sums. Multiplying $S_n$ by $I-A$ on the left and using
  $A^k-A^{k+1}=A^k(I-A)$,
  \[
    (I-A)S_n
    =
    \sum_{k=0}^{n}(A^k-A^{k+1})
    =
    I-A^{n+1}.
  \]
  Since $\|A^{n+1}\|_\infty\le\kappa'\rho^{n+1}\to0$, we have
  $I-A^{n+1}\to I$ in matrix norm. And since $S_n\to S$ in matrix
  norm and multiplication by the fixed matrix $I-A$ is continuous
  ($\|(I-A)(S_n-S)\|_\infty\le\|I-A\|_\infty\|S_n-S\|_\infty$), the
  left-hand side converges to $(I-A)S$. Hence $(I-A)S=I$. Similarly,
  $S_n(I-A)\to S(I-A)$ and
  $S_n(I-A)=I-A^{n+1}\to I$, so $S(I-A)=I$. Therefore $S$ is a
  two-sided inverse of $I-A$, i.e., $S=(I-A)^{-1}=Z$. We have shown
  \begin{equation}\label{eq:A-geom-series}
    \sum_{k\ge0}A^k=Z,
  \end{equation}
  the series converging in matrix norm.

  \medskip
  \noindent\textbf{Step 4 (derivation of \eqref{eq:asvar-closed}).}
  Multiplying \eqref{eq:A-geom-series} by $\tilde h$ on the right,
  \[
    Z\tilde h
    =
    \Bigl(\sum_{k\ge0}A^k\Bigr)\tilde h
    =
    \sum_{k\ge0}A^k\tilde h
    =
    \sum_{k\ge0}q^k\tilde h,
  \]
  using (iii) of Step~2 for the last equality and the convergence of
  $\sum_{k\ge0}A^k$ for the interchange of sum and product.
  Multiplying by $\pi^{*\top}(\tilde h\odot\cdot)$ on the left, and
  using the Hadamard-product convention,
  \[
    \pi^{*\top}\bigl(\tilde h\odot(Z\tilde h)\bigr)
    =
    \sum_{k\ge0}\pi^{*\top}\bigl(\tilde h\odot(q^k\tilde h)\bigr)
    =
    \sum_{k\ge0}C_k,
  \]
  where the second equality uses \eqref{eq:Ck-qk}. Separating the
  $k=0$ term,
  \begin{equation}\label{eq:sum-Ck-split}
    \sum_{k\ge0}C_k
    =
    C_0+\sum_{k\ge1}C_k
    =
    \operatorname{Var}_{\pi^*}(h)+\sum_{k\ge1}C_k,
  \end{equation}
  where
  \[
    C_0
    =
    \pi^{*\top}\bigl(\tilde h\odot(q^0\tilde h)\bigr)
    =
    \pi^{*\top}\bigl(\tilde h\odot\tilde h\bigr)
    =
    \sum_{x\in S}\pi^*(x)\,h(x)^2
    =
    \operatorname{Var}_{\pi^*}(h),
  \]
  using $q^0=I$, $\tilde h\odot\tilde h=(1,0,1)^{\top}$ (whose
  entries are $h(x)^2$), and $\E_{\pi^*}[h(\mu^*)]=0$ (so that
  $\operatorname{Var}_{\pi^*}(h)=\E_{\pi^*}[h(\mu^*)^2]$).
  Substituting \eqref{eq:sum-Ck-split} into the identity
  $\pi^{*\top}(\tilde h\odot(Z\tilde h))=\sum_{k\ge0}C_k$ and
  rearranging,
  \begin{equation}\label{eq:sum-k1-Ck}
    \sum_{k\ge1}C_k
    =
    \pi^{*\top}\bigl(\tilde h\odot(Z\tilde h)\bigr)
    -\operatorname{Var}_{\pi^*}(h).
  \end{equation}
  Substituting \eqref{eq:sum-k1-Ck} into \eqref{eq:asvar-general},
  \[
    v^2
    =
    \operatorname{Var}_{\pi^*}(h)
    +2\Bigl(\pi^{*\top}\bigl(\tilde h\odot(Z\tilde h)\bigr)
    -\operatorname{Var}_{\pi^*}(h)\Bigr)
    =
    2\,\pi^{*\top}\bigl(\tilde h\odot(Z\tilde h)\bigr)
    -\operatorname{Var}_{\pi^*}(h).
  \]
  It remains to replace $Z$ by $Z-\mathbf{1}\pi^{*\top}$ inside the
  Hadamard product. By (i.a) of Step~2,
  $(\mathbf{1}\pi^{*\top})\tilde h
  =\mathbf{1}\,(\pi^{*\top}\tilde h)=\mathbf{0}$,
  since $\pi^{*\top}\tilde h=0$. Hence
  $\tilde h\odot((Z-\mathbf{1}\pi^{*\top})\tilde h)
  =\tilde h\odot(Z\tilde h)
  -\tilde h\odot(\mathbf{0})
  =\tilde h\odot(Z\tilde h)$, and
  \[
    \pi^{*\top}\bigl(\tilde h\odot(Z\tilde h)\bigr)
    =
    \pi^{*\top}\bigl(\tilde h\odot((Z-\mathbf{1}\pi^{*\top})\tilde h)\bigr).
  \]
  Substituting,
  \begin{equation}\label{eq:asvar-closed-derived}
    v^2
    =
    2\,\pi^{*\top}\Bigl(\tilde h\odot\bigl((Z-\mathbf{1}\pi^{*\top})\tilde h\bigr)\Bigr)
    -\operatorname{Var}_{\pi^*}(h),
  \end{equation}
  which is \eqref{eq:asvar-closed}.

  \medskip
  \noindent\textbf{Step 5 (derivation of \eqref{eq:asvar-lambda} under
  the eigenvector hypothesis).} Suppose $q\tilde h=\lambda\tilde h$
  with $\lambda\in(-1,1)$, in the sense of the column action
  \eqref{eq:q-column-action}. By induction,
  $q^k\tilde h=\lambda^k\tilde h$ for every $k\ge0$ (base case
  $q^0\tilde h=I\tilde h=\tilde h=\lambda^0\tilde h$; inductive step
  $q^{k+1}\tilde h=q(q^k\tilde h)=q(\lambda^k\tilde h)
  =\lambda^k(q\tilde h)=\lambda^{k+1}\tilde h$). Therefore, by
  \eqref{eq:Ck-qk},
  \[
    C_k
    =
    \pi^{*\top}\bigl(\tilde h\odot(q^k\tilde h)\bigr)
    =
    \pi^{*\top}\bigl(\tilde h\odot(\lambda^k\tilde h)\bigr)
    =
    \lambda^k\,\pi^{*\top}(\tilde h\odot\tilde h)
    =
    \lambda^k\operatorname{Var}_{\pi^*}(h),
  \]
  using $\tilde h\odot(\lambda^k\tilde h)
  =\lambda^k(\tilde h\odot\tilde h)$ (linearity of the Hadamard
  product in each factor) and
  $\pi^{*\top}(\tilde h\odot\tilde h)=\operatorname{Var}_{\pi^*}(h)$
  (from Step~4). Substituting into \eqref{eq:asvar-general},
  \[
    v^2
    =
    \operatorname{Var}_{\pi^*}(h)
    +2\sum_{k\ge1}\lambda^k\operatorname{Var}_{\pi^*}(h)
    =
    \operatorname{Var}_{\pi^*}(h)\Bigl(1+\frac{2\lambda}{1-\lambda}\Bigr)
    =
    \frac{1+\lambda}{1-\lambda}\operatorname{Var}_{\pi^*}(h),
  \]
  using the geometric series
  $\sum_{k\ge1}\lambda^k=\lambda/(1-\lambda)$ (valid since
  $|\lambda|<1$) and the elementary identity
  $1+2\lambda/(1-\lambda)=(1+\lambda)/(1-\lambda)$.

  \medskip
  \noindent\textbf{Step 6 (two-state vs.\ three-state case).}

  \emph{(i) Eigenvectors for subdominant eigenvalues are mean-zero.}
  Let $v\in\R^{3}$ be an eigenvector of $q$ with eigenvalue $\mu\neq1$
  in the sense of \eqref{eq:q-column-action}. Then
  \[
    \pi^{*\top}v
    =
    (\pi^{*\top}q)v
    =
    \pi^{*\top}(qv)
    =
    \pi^{*\top}(\mu v)
    =
    \mu(\pi^{*\top}v),
  \]
  using $\pi^{*\top}q=\pi^{*\top}$. Since $\mu\neq1$, this gives
  $(1-\mu)(\pi^{*\top}v)=0$, hence $\pi^{*\top}v=0$, i.e., $v\in V_0$.
  So every eigenvector of $q$ for a subdominant eigenvalue lies in
  $V_0$.

  \emph{(ii) Two-state case.} When $q$ is a two-state primitive
  stochastic matrix, $q$ has eigenvalues $\{1,\lambda\}$ with
  $\lambda\in(-1,1)$. The subdominant eigenspace $E_\lambda$ is
  one-dimensional, because $q$ is diagonalisable on $\R^{2}$ (distinct
  eigenvalues $1\neq\lambda$) and $\dim E_1=1$. By (i),
  $E_\lambda\subseteq V_0$; both spaces are one-dimensional subspaces
  of $\R^{2}$, hence $E_\lambda=V_0$. The hypothesis
  $\pi^{*\top}\tilde h=0$ gives $\tilde h\in V_0=E_\lambda$, so
  $\tilde h$ is an eigenvector of $q$ with eigenvalue $\lambda$, and
  \eqref{eq:asvar-lambda} applies with this $\lambda$.

  \emph{(iii) Three-state case.} When $q$ is a three-state primitive
  stochastic matrix, $q$ has eigenvalues $\{1,\lambda_2,\lambda_3\}$
  with $|\lambda_2|,|\lambda_3|<1$. Two sub-cases arise.

  \emph{(iii.a) $\lambda_2\neq\lambda_3$.} Then
  $1,\lambda_2,\lambda_3$ are three distinct eigenvalues of the
  $3\times3$ matrix $q$, so $q$ is diagonalisable and
  $E_{\lambda_2},E_{\lambda_3}$ are each one-dimensional. By (i),
  $E_{\lambda_2}\oplus E_{\lambda_3}\subseteq V_0$; both spaces are
  two-dimensional subspaces of $\R^{3}$, hence
  $V_0=E_{\lambda_2}\oplus E_{\lambda_3}$. Since
  $\pi^{*\top}\tilde h=0$, $\tilde h\in V_0$ and there is a unique
  decomposition
  \[
    \tilde h=\alpha_2 v_2+\alpha_3 v_3,
    \qquad
    v_i\in E_{\lambda_i}\setminus\{0\},\ \alpha_i\in\R.
  \]
  If $\alpha_i=0$ for some $i$, then $\tilde h$ lies in
  $E_{\lambda_j}$ for the other index $j$, hence is an eigenvector with
  eigenvalue $\lambda_j$, and \eqref{eq:asvar-lambda} applies. If
  $\alpha_2\alpha_3\neq0$, then
  \[
    q\tilde h
    =
    \alpha_2\lambda_2 v_2+\alpha_3\lambda_3 v_3.
  \]
  For this to be a scalar multiple $\lambda\tilde h$, uniqueness of the
  decomposition in the basis $\{v_2,v_3\}$ forces
  $\lambda\alpha_2=\alpha_2\lambda_2$ and
  $\lambda\alpha_3=\alpha_3\lambda_3$, i.e., $\lambda=\lambda_2$ and
  $\lambda=\lambda_3$, contradiction with $\lambda_2\neq\lambda_3$.
  So $\tilde h$ is not an eigenvector of $q$, and the eigenvector
  hypothesis is an additional condition beyond primitivity.

  \emph{(iii.b) $\lambda_2=\lambda_3=:\lambda$.} If $q$ is
  diagonalisable (geometric multiplicity of $\lambda$ equals $2$),
  then $E_\lambda$ is two-dimensional, and by (i)
  $E_\lambda\subseteq V_0$, hence $E_\lambda=V_0$. Then
  $\tilde h\in V_0=E_\lambda$ is an eigenvector of $q$ with eigenvalue
  $\lambda$, and \eqref{eq:asvar-lambda} applies with
  $\lambda=\lambda_2=\lambda_3$. If $q$ is not diagonalisable
  (geometric multiplicity of $\lambda$ equals $1$, so the Jordan block
  is $2\times2$), then $E_\lambda$ is one-dimensional, and
  $\tilde h\in V_0$ is generically not in $E_\lambda$; in this case
  the eigenvector hypothesis is again an additional condition beyond
  primitivity, and when it holds the eigenvalue is
  $\lambda=\lambda_2=\lambda_3$, so \eqref{eq:asvar-lambda} still
  applies with this $\lambda$.

  In every case, \eqref{eq:asvar-lambda} holds whenever $\tilde h$ is
  an eigenvector of $q$ with eigenvalue $\lambda\in(-1,1)$; the
  eigenvector hypothesis is automatic in the two-state case and in the
  degenerate diagonalisable three-state case, and is an additional
  condition in the generic three-state case.

  This completes the proof of \Cref{prop:asymptotic-variance}.
\end{proof}

\section{Statistical applications}\label{sec:applications}

\subsection{The marginal pseudo-true kernel as a statistical object}

The marginal pseudo-true kernel $q^*=q_{\theta^*}$ is the KL projection
of the empirical transition matrix onto the achievable class
$\mathcal{Q}=\{q_\theta:\theta\in\Theta\}$ (\Cref{thm:pseudo}). It is a
legitimate target of inference. One can ask whether $q^*$ recovers
number-theoretic features of $\mu$, such as the squarefree density
$6/\pi^2$, the symmetry between $+1$ and $-1$, or correlations across
divisibility classes \citep{Mussardo2021}. These are well-posed
statistical questions whose answers are not circular, and the marginal
pseudo-true kernel is the natural estimand.

\subsection{A flexible null model for the randomness heuristic}

The Denjoy--Wintner heuristic asserts that $\mu(n)$ behaves like a
random multiplicative function. The GP-HMM is a dependent
generalisation. One can test whether empirical features of
$\mu$---autocorrelations, run lengths, block sums, the empirical
distribution of $M(n)/\sqrt{n}$---are distinguishable from the
GP-generated ensemble. This is the same programme as \citet{Mussardo2021},
but with a principled Bayesian nonparametric prior. A Bayes factor or
posterior predictive $p$-value can be computed against the GP-HMM null,
and the resulting test is approximately calibrated under the null in
the sense of posterior predictive checks.

\subsection{Posterior behaviour under misspecification}

The GP-HMM is a clean example of a Bayesian nonparametric model fed a
deterministic sequence outside its KL support. The posterior behaviour
depends on which regime of the model is considered. In the marginal,
i.i.d.-in-$t$ model, the posterior is consistent at the pseudo-true
kernel $q^*$ under the fixed-design Bernstein--von Mises hypothesis
stated in \Cref{thm:pseudo}(iv); a parametric contraction rate
$n^{-1/2}$ would obtain if that hypothesis held, with effective
dimension $\dim\Theta=18$ and no dependence on any smoothness parameter
of the Gaussian covariance, but we do not claim the rate here, because
the fixed-design misspecified Bernstein--von Mises theorem in the exact
form required is not available in the literature. Under temporal
dependence (AR(1), geometric mixing, or long memory), the parameter
becomes the full covariance function $c_r$ of the latent field; the
corresponding consistency or contraction behaviour is not established
in this paper (see \Cref{rem:contraction-general}), and the rate, were
it established, would depend on the smoothness of the Gaussian
covariance (via the Mat\'ern parameter $\beta$) and on the mixing
properties of the latent field. This connects the marginal model to
the misspecified contraction theory of \citet{Kleijn2012} and
\citet{Ghosal2017}, and to the hidden-Markov consistency literature
\citep{Vernet2015}; the GP-HMM provides a concrete number-theoretic
testbed for these general frameworks, even where the rate is only
conjectured.

\subsection{Bridging random multiplicative functions and dependent processes}

Random multiplicative functions (RMFs) are the standard probabilistic
surrogates for $\mu$ \citep{Harper2020,Verreault2026}. The GP-HMM sits
in a larger class that allows dependence across primes and across $n$.
One can ask which covariance structures reproduce known RMF asymptotics
and which violate them. This positions the model as a bridge between the
rigid RMF class and fully general stochastic processes, and provides a
likelihood-based framework for comparing the two.

\subsection{Calibrated posterior predictive checks}\label{sec:calibrated}

The results of Sections~\ref{sec:support}--\ref{sec:pseudo} show that, in
the generic i.i.d.-in-$t$ case, a diffuse GP-HMM assigns probability
zero to the true M\"obius sequence and the posterior is consistent at a
marginal pseudo-true kernel $q^*\neq q_{\mu_{\mathrm{true}}}$, where
$q_{\mu_{\mathrm{true}},r}(x)$ is the degenerate kernel that puts unit
mass on the true transition at each step.
For the purposes
of \emph{evaluating} the strength of Mertens' conjecture, this is not
immediately useful: the posterior predictive of $M(n)$ reflects the
pseudo-true kernel, not the truth. The calibration procedure described
below can be applied to any deterministic sequence $\mu_{\mathrm{true}}$
for which the empirical transition matrix on the training prefix is
well-defined, whether or not the latent field of the calibrated model
is temporally independent. However, the \emph{interpretation} of the
calibration depends on the dependence structure. In the i.i.d.-in-$t$
regime, the calibration equation $\E[p_r(1,x)]=\hat P_{xr}$ matches the
model's one-step transition probability to the empirical conditional
transition frequency $\hat P_{xr}$. Under temporal dependence, the
calibration equation matches only the unconditional marginal moment
$\E[p_r(t,x)]$, not the conditional transition probability
$\mathbb P(\mu(t)=r\mid\mu(t-1)=x)$, which depends on the latent past
and is not identified by the training prefix alone (see
\Cref{rem:calibration}). The calibration is therefore a prior
mean-matching heuristic in the dependent regimes rather than an exact
match to the empirical transition statistics. The i.i.d.-in-$t$
framework of Sections~\ref{sec:model}--\ref{sec:asymptotics} supplies
the asymptotic interpretation and the BvM hypothesis under which
\Cref{thm:pseudo}(iv) yields consistency; the calibration procedure
itself is a finite-sample, empirical-Bayes heuristic that remains
well-defined in the dependent regimes but does not inherit the
i.i.d.-in-$t$ interpretation. Under an i.i.d.-in-$t$ calibrated model
the process $\mu$ is Markov and the posterior predictive can be
computed by forward equations; because the calibration uses a
data-dependent prior, the one-step consistency of
\Cref{thm:predictive-consistency} (the latter stated for a fixed
prior) does not apply verbatim to the calibrated posterior, and is
used here only as a qualitative benchmark; under a correlated
calibrated model (including the AR(1) regime of \S\ref{subsec:ar1})
the process $\mu$ is non-Markov and the posterior predictive requires
MCMC over the GP parameters or a Laplace approximation. The choice is
a computational modelling decision, not a statistical hypothesis.

A more informative use of the model is to \emph{calibrate} it to the
empirical statistics of $\mu_{\mathrm{true}}$ on an observed training
prefix, and then use the calibrated posterior predictive as a
statistical benchmark on a held-out test prefix. The procedure has
three steps.

(i)~Choose a training range $1\le t\le n_0$ and compute the empirical
transition matrix
\[
  \hat P_{xr}
  :=
  \frac{\#\{1\le t\le n_0:\mu_{\mathrm{true}}(t-1)=x,\ \mu_{\mathrm{true}}(t)=r\}}
       {\#\{1\le t\le n_0:\mu_{\mathrm{true}}(t-1)=x\}},
  \qquad (x,r)\in\{-1,0,1\}^2.
\]

(ii)~Choose the means of the Gaussian processes $G_r$ so that
$\E[p_r(1,x)]=\hat P_{xr}$ for every $(x,r)$, while keeping the GP
variance strictly positive. In the i.i.d.-in-$t$ regime this matches
the empirical conditional transition frequencies on the training
prefix; under temporal dependence, it matches only the unconditional
marginal moment, and the calibration is a prior mean-matching heuristic
(see \Cref{rem:calibration}). In either case, the calibration does not
require any knowledge of the truth beyond the training data, and it is
feasible whenever every pair $(x,r)$ is visited on the training prefix,
which holds for $\mu_{\mathrm{true}}$ on any reasonable range.

(iii)~On a held-out test range $n_0<t\le n_0+n_1$, compute the
posterior predictive distribution of the Mertens increment
$M(n_0+n_1)-M(n_0)$ given $\mu(1),\dots,\mu(n_0)$ and report three
quantities. First, the posterior predictive $p$-value
$\PP\bigl(|M(n_0+n_1)-M(n_0)|\le\sqrt{n_0+n_1}\mid D_{n_0}\bigr)$ for the event
that the Mertens bound holds at the test scale. Second, the coverage of
a posterior predictive credible interval for the increment
$M_{\mathrm{true}}(n_0+n_1)-M_{\mathrm{true}}(n_0)$, i.e., whether the
true increment falls inside the interval at the nominal level. Third,
the posterior predictive distribution of the extremal statistic
$T:=\max_{n_0<n\le n_0+n_1}|M(n)-M(n_0)|/\sqrt{n-n_0}$ together with
its true value
$T_{\mathrm{true}}:=\max_{n_0<n\le n_0+n_1}|M_{\mathrm{true}}(n)-M_{\mathrm{true}}(n_0)|/\sqrt{n-n_0}$.

The calibrated model is not hard-coded to $\mu_{\mathrm{true}}$; it
knows only the empirical transition statistics on the training prefix.
Its posterior predictive is a genuine distribution with positive
variance, and the three quantities above are well-defined statistical
objects. They answer, respectively, three questions: does the
calibrated model find the Mertens bound typical or atypical at the test
scale; does the calibrated model's uncertainty cover the true
increment; and is the true extremal growth rate $T_{\mathrm{true}}$ a
typical draw from the calibrated model?

What this procedure does not do is prove Mertens' conjecture. The
calibrated model is a statistical surrogate, not a mathematical one;
its posterior predictive reflects the model's uncertainty, not the
asymptotic truth of $\mu_{\mathrm{true}}$. The calibration is
nevertheless a legitimate exercise in model criticism: it tests whether
the empirical structure of $\mu_{\mathrm{true}}$ on the training prefix
is consistent with the empirical structure on the test prefix, and it
quantifies the distance between the calibrated pseudo-true kernel and
the truth.

By contrast, the hard-coding alternative---choosing the Gaussian means
so that the misspecification hypothesis of \S\ref{sec:pseudo} fails,
for instance by imposing the summability condition
\[
  \sum_{t\ge1}\Bigl(1-p_{\mu_{\mathrm{true}}(t)}\bigl(t,\mu_{\mathrm{true}}(t-1)\bigr)\Bigr)
  <\infty
  \qquad \PP\text{-almost surely}
\]
(see \Cref{rem:zero-general})---makes $\PP(\mu=\mu_{\mathrm{true}})>0$
and effectively builds the truth into the prior. This is circular: the
statistical machinery developed in
\S\S\ref{sec:support}--\ref{sec:asymptotics}
is designed for the misspecified setting, in which the truth has
probability zero under the model; if the prior is chosen to put
positive mass on the truth, the misspecification hypothesis fails and
the pseudo-true analysis no longer applies. Any statement about the
posterior predictive of $M(n)$ then reflects the prior choice rather
than information extracted from the data, and is therefore not
informative.
The calibrated procedure above is the honest version of ``I want the
posterior to concentrate on $\mu_{\mathrm{true}}$'': rather than
hard-coding the truth, it matches the prior mean to
$\mu_{\mathrm{true}}$'s empirical transition statistics on the training
prefix,
so that, whenever the hypotheses of
\Cref{thm:pseudo} and \Cref{thm:predictive-consistency} apply, the
one-step posterior predictive is consistent for the marginal
pseudo-true kernel $q^*$ that matches these statistics, while
retaining genuine predictive uncertainty rather than a point mass at
the truth.

A theoretical counterpart of this procedure is worth noting. The
empirical transition matrix $\hat P$ on the training prefix defines an
empirical law $P_{\mathrm{emp}}$ over $\{-1,0,1\}^2$: under
$P_{\mathrm{emp}}$, the joint distribution of the pair
$(\mu(t-1),\mu(t))$ is $\pi_{\mathrm{emp}}(x)\hat P_{xr}$, where
$\pi_{\mathrm{emp}}(x)$ is the empirical frequency of state $x$ on the
training prefix.
If one replaced the deterministic truth
$P_{\mathrm{true}}$ of \Cref{def:KL} by this empirical law, the
resulting KL divergence rate $\KL(P_{\mathrm{emp}}\|P_\theta)$ would
weight the model's fit by the empirical frequency of each transition
on the training prefix, rather than sequentially along the truth
path. The marginal pseudo-true kernel of this transition-weighted
problem is the natural estimand for the calibration procedure above.
Under calibration, in which $q_\theta$ is matched to $\hat P$ in the
untruncated limit $\sigma_{\max}\to\infty$, the model's stationary
distribution matches $\pi_{\mathrm{emp}}$ up to finite-sample noise,
and the transition-weighted pseudo-true kernel therefore coincides with
the marginal pseudo-true kernel $q^*$ of the deterministic-truth
problem up to the marginal term
$\KL(\pi_{\mathrm{emp}}\|\pi_{q_\theta})$, which is small when the
model is calibrated.
We do not develop the transition-weighted theory
here, but it is the natural bridge between the deterministic-truth
framework of \S\ref{sec:pseudo} and the operational procedure of this
subsection. The theoretical implementation of this procedure, together
with its exact decomposition and the associated approximation schemes,
is developed in \S\ref{sec:calibration-theory}.


\section{Implementing the calibration exercise in the general dependent-GP setup}\label{sec:calibration-theory}

The calibration procedure of \S\ref{sec:calibrated} was stated at the
level of principle: compute the empirical transition matrix on a
training prefix, match the prior means to it, and report posterior
predictive summaries on a held-out prefix. This section makes the
procedure precise, in the fully general dependent-Gaussian-field setup
of \Cref{def:model}, and identifies precisely what is exact, what is
approximated, and what is assumed. It is the theoretical counterpart of
any code that implements the procedure.

A caveat on interpretation is stated here once, and used throughout:
the moment-matching equation $\E[p_r(1,x)]=\widehat P_{xr}$ is an
exact match to the empirical conditional transition probability
$\mathbb P(\mu(t)=r\mid\mu(t-1)=x)$ only in the i.i.d.-in-$t$ regime.
Under temporal dependence, $\E[p_r(1,x)]$ is the unconditional
marginal moment, and the calibration targets the empirical marginal
transition statistics rather than the empirical conditional transition
probabilities; see \Cref{rem:calibration} and the discussion in
\S\ref{subsec:calibration-guarantees}. The computation described below
is well-defined in every regime; only its interpretation as an exact
match to conditional transition frequencies is regime-dependent.

\subsection{The target object}

Fix the training prefix $D_{n_0}=(\mu(1),\dots,\mu(n_0))$ and the
truncation level $\sigma_{\max}$. For a prior $\Pi_G$ on the latent
field $G=(G(t))_{t\ge1}$, the posterior predictive of
$(\mu(n_0+1),\dots,\mu(N))$ given $D_{n_0}$, with $N=n_0+n_1$, is the
probability measure on $\{-1,0,1\}^{n_1}$ defined by
\begin{equation}\label{eq:posterior-predictive}
  \Pi_{n_0:N}\bigl((\mu(n_0+1),\dots,\mu(N))\in A\mid D_{n_0}\bigr)
  =
  \frac{\int
    \PP\bigl((\mu(n_0+1),\dots,\mu(N))\in A\mid G\bigr)\,
    \PP(D_{n_0}\mid G)\,
    \Pi_G(\mathrm{d}G)}
  {\int
    \PP(D_{n_0}\mid G)\,\Pi_G(\mathrm{d}G)},
\end{equation}
where
\begin{equation}\label{eq:test-likelihood}
  \PP\bigl((\mu(n_0+1),\dots,\mu(N))\in A\mid G\bigr)
  =
  \sum_{(a_{n_0+1},\dots,a_N)\in A}
  \prod_{t=n_0+1}^{N}p_{a_t}\bigl(t,a_{t-1};G(t)\bigr),
\end{equation}
with $a_{n_0}:=\mu(n_0)$, and
\begin{equation}\label{eq:train-likelihood}
  \PP(D_{n_0}\mid G)
  =
  \prod_{t=1}^{n_0}p_{\mu(t)}\bigl(t,\mu(t-1);G(t)\bigr),
  \qquad
  \mu(0):=1.
\end{equation}
This is the exact posterior predictive in the general setup. It is
well-defined for any prior $\Pi_G$ on the latent field, and it does not
assume temporal independence, Markov structure, or mixing.

\subsection{Exact ingredients and the latent posterior}

The quantities \eqref{eq:test-likelihood} and \eqref{eq:train-likelihood}
are exact, in closed form given $G$: they are products of softmax
evaluations along the test and training windows, respectively. The only
non-trivial object in \eqref{eq:posterior-predictive} is the posterior
on the latent field,
\begin{equation}\label{eq:latent-posterior}
  \Pi_G(\mathrm{d}G\mid D_{n_0})
  \propto
  \PP(D_{n_0}\mid G)\,\Pi_G(\mathrm{d}G),
\end{equation}
which is a non-Gaussian measure on the infinite-dimensional space of
latent paths, because the likelihood $\PP(D_{n_0}\mid G)$ is a product
of softmaxes rather than a Gaussian functional. Its structure depends
on the prior on $G$, and the three regimes already identified in the
paper (\S\ref{subsec:ar1}, \S\ref{subsec:general-mixing}) enter
precisely here.

\emph{Regime A (i.i.d.-in-$t$ latent field).} If the vectors
$G(1),\dots,G(n_0)$ are independent across $t$, then
\eqref{eq:latent-posterior} factorises across $t$, and the posterior
predictive \eqref{eq:posterior-predictive} reduces to a
finite-dimensional forward recursion with fixed one-step coefficients
$P_{xr}=\E[p_r(1,x)]$. This is the only regime in which the latent
posterior factorises and the posterior predictive reduces to such a
recursion. The coefficients $P_{xr}$ are logistic-normal integrals and
are not available in closed form in the general (uncalibrated) model;
they are available in closed form in the calibrated model of
\S\ref{sec:calibrated}, where they are set to the empirical transition
matrix $\hat P$. The forward recursion itself is exact and
finite-dimensional in every regime that inherits the factorisation, but
the one-step averages are in closed form only after calibration.

\emph{Regime B (geometrically mixing latent field).} If $G$ is
stationary and geometrically $\alpha$-mixing (\Cref{assum:mixing}), then
\eqref{eq:latent-posterior} is a non-Gaussian measure on the path space
of a dependent Gaussian field. Even in the Markov case (AR(1),
discretised diffusions, etc.) the latent state is continuous and the
softmax likelihood destroys the Gaussianity of the forward messages, so
exact forward--backward recursions are not available; the posterior
must be approximated by MCMC on the latent path, sequential Monte Carlo,
or Laplace/variational methods. This is the situation analysed in
\S\ref{subsec:ar1}, where the intractability of the pseudo-true kernel
and of the martingale approximation is made explicit. In the
non-Markov Gaussian case the same approximations apply, with the
additional complication that the latent transition density is no longer
first-order Markov.

\emph{Regime C (long-memory latent field).} If $G$ is stationary
long-memory, the covariance kernel is non-summable and the posterior
\eqref{eq:latent-posterior} is even more strongly correlated across
$t$. The same approximation schemes (Laplace, MCMC, variational
inference) are in principle applicable, but with substantially greater
numerical difficulty: the long-memory covariance matrix is nearly
singular, so the Laplace Hessian and the prior Cholesky factorisation
require careful conditioning, and MCMC mixing becomes very slow. No
consistency guarantee is available; the situation is strictly harder
than the geometric-mixing case of \Cref{rem:contraction-general},
which is itself an open problem.

\subsection{Truncation of the latent field}

For any regime, truncate the latent field at the training and test
times: replace $G=(G(t))_{t\ge1}$ by $G_{1:N}=(G(1),\dots,G(N))$ with
$N=n_0+n_1$. The truncated vector is a $9N$-dimensional Gaussian vector
with mean $\mu_G\in\R^{9N}$ and covariance $\Sigma_G\in\R^{9N\times9N}$,
both determined by the prior on $G$. Its law is denoted
$\mathcal N(\mu_G,\Sigma_G)$.

The truncation restricts the latent field to the finite time window
$1,\dots,N$ and discards dependence on $G(t)$ for $t>N$. For a Gaussian
prior on the full field, the joint law of $G_{1:N}$ is exactly Gaussian
and the restriction introduces no error for functionals that depend
only on $G_{1:N}$. The truncation matters for two reasons. First, for a
stationary prior, the terminal distribution of $G(N)$ differs from the
stationary distribution by a burn-in term, so $B_{\mathrm{burn}}$ of a
few mixing times under geometric mixing makes the terminal
distribution approximately stationary. Second, for a long-memory
prior, the covariance between $G(t)$ and $G(N+s)$ decays like
$s^{2H_G-2}$, and the total discarded covariance mass from lags beyond
$N$ is $O(N^{2H_G-1})$ for $H_G>1/2$; this truncation error must be
reported explicitly.

\subsection{Posterior approximation}\label{subsec:posterior-approx}

Three standard approximation schemes are available for
\eqref{eq:latent-posterior} in Regimes~B and~C. Each is specified
below, together with the guarantees it carries.

\paragraph{Laplace approximation.}
Let
\[
  \hat g_{1:N}
  :=
  \arg\max_{G_{1:N}\in\R^{9N}}
  \Bigl[
    \log\PP(D_{n_0}\mid G_{1:N})
    +
    \log\mathcal N(G_{1:N};\mu_G,\Sigma_G)
  \Bigr]
\]
be the posterior mode, computable by Newton's method or L-BFGS. Let
\[
  H
  :=
  -\nabla^2_{G_{1:N}}
  \Bigl[
    \log\PP(D_{n_0}\mid G_{1:N})
    +
    \log\mathcal N(G_{1:N};\mu_G,\Sigma_G)
  \Bigr]\Big|_{G_{1:N}=\hat g_{1:N}}
\]
be the Hessian of the negative log-posterior at the mode. The Laplace
approximation is
\begin{equation}\label{eq:laplace}
  \Pi_{1:N}(\mathrm{d}G_{1:N}\mid D_{n_0})
  \approx
  \mathcal N(\hat g_{1:N},H^{-1}).
\end{equation}
The approximation is accurate when the likelihood is concentrated
(large $n_0$) and the prior is smooth; it is not accurate when the
likelihood is multimodal, which can happen for small $n_0$ or for
strongly dependent $G$. Laplace is the natural scheme for the
calibration exercise because it is cheap and gives a closed-form
approximation to the latent posterior. The posterior predictive is then
obtained by Monte Carlo averaging over the Gaussian approximation, as
described in \S\ref{sec:calibration-theory}; the softmax integral is
not itself available in closed form. This is the scheme used in the
empirical study of \S\ref{subsec:empirical-scaling}.

\paragraph{MCMC.}
A random-walk Metropolis or Hamiltonian Monte Carlo scheme on
$G_{1:N}$ targets \eqref{eq:latent-posterior} exactly, up to Monte
Carlo error. Given a gradient of the log-posterior, which is computable
in $O(N)$ time from the softmax and its derivative, HMC produces $R$
approximate samples $G_{1:N}^{(1)},\dots,G_{1:N}^{(R)}$ whose empirical
distribution converges to \eqref{eq:latent-posterior} as
$R\to\infty$. MCMC is the gold standard for Regime~B, and it is the
natural scheme for Regime~C whenever the covariance is tractable.
In the empirical study of
\S\S\ref{subsec:empirical-scaling}--\ref{subsec:empirical-scaling-n800},
where the latent dimension \(d=9n_0\) ranges from \(900\) (\(n_0=100\)) to
\(7200\) (\(n_0=800\)), MCMC did not converge satisfactorily in the strongly dependent
regime: the ensemble of \(32\) walkers reached acceptance fractions
below the useful threshold, and fewer than \(R\) retained samples were
available. This is discussed in \S\ref{subsec:empirical-scaling-n800}.

\paragraph{Variational inference.}
A variational family $q_\theta(G_{1:N})$ (e.g.\ a Gaussian with
low-rank covariance) is fit by minimising
$\KL(q_\theta\|\Pi_{1:N}(\cdot\mid D_{n_0}))$. The cost is $O(N)$ per
iteration, and the accuracy is governed by the expressiveness of the
family. Variational inference is the natural scheme for very large
$n_0$, but it systematically underestimates posterior variance, so it
is not the recommended scheme for the calibration exercise's coverage
quantities. It is fine for point predictions.

\subsection{The $G$-conditional posterior predictive}

Given a fixed latent vector $G_{1:N}=(G(1),\dots,G(N))$, the
$G$-conditional posterior predictive of the test trajectory is the
time-inhomogeneous Markov chain on $\{-1,0,1\}$ with transition
probabilities $p_r(t,x;G(t))$, started at $\mu(n_0)$. It can be
computed by the forward recursion
\begin{equation}\label{eq:forward-recursion}
  \Pi_t\bigl(r\mid D_{n_0},G_{1:N}\bigr)
  =
  \sum_{x\in\{-1,0,1\}}
  \Pi_{t-1}\bigl(x\mid D_{n_0},G_{1:N}\bigr)\,
  p_r\bigl(t,x;G(t)\bigr),
  \qquad r\in\{-1,0,1\},
\end{equation}
for $t=n_0+1,\dots,N$, with initial condition
\[
  \Pi_{n_0}\bigl(x\mid D_{n_0},G_{1:N}\bigr)
  =
  \mathbf 1\{x=\mu(n_0)\}.
\]
The cost is $O(n_1)$ per latent vector. The post-posterior predictive of
the increments is the sequence of distributions
$\Pi_t(\cdot\mid D_{n_0},G_{1:N})$, $t=n_0+1,\dots,N$, from which the
posterior predictive of the Mertens increment over the test window is
obtained by discrete convolution.

\subsection{The $G$-conditional Mertens distribution}

Let $\Pi_t(r\mid D_{n_0},G_{1:N})$ be as in
\eqref{eq:forward-recursion}. Define the $G$-conditional distribution
of $M(N)-M(n_0)$ by
\begin{equation}\label{eq:mertens-conditional}
  \Pi^{\mathrm{M}}\bigl(M(N)-M(n_0)=k\mid D_{n_0},G_{1:N}\bigr)
  :=
  \sum_{\substack{(a_{n_0+1},\dots,a_N)\in\{-1,0,1\}^{n_1}\\
    \sum_t a_t=k}}
  \prod_{t=n_0+1}^{N}p_{a_t}\bigl(t,a_{t-1};G(t)\bigr).
\end{equation}
This is computable by convolving the increments
$\Pi_t(\cdot\mid D_{n_0},G_{1:N})$ along the forward recursion:
\begin{equation}\label{eq:convolution}
  \Pi^{\mathrm{M}}\bigl(M(t)-M(n_0)=k\mid D_{n_0},G_{1:N}\bigr)
  =
  \sum_{r\in\{-1,0,1\}}
  \Pi^{\mathrm{M}}\bigl(M(t-1)-M(n_0)=k-r\mid D_{n_0},G_{1:N}\bigr)
  \,
  \Pi_t\bigl(r\mid D_{n_0},G_{1:N}\bigr),
\end{equation}
for $t=n_0+1,\dots,N$ and $k\in\{-n_1,\dots,n_1\}$, with initial
condition
\[
  \Pi^{\mathrm{M}}\bigl(M(n_0)-M(n_0)=0\mid D_{n_0},G_{1:N}\bigr)=1.
\]
The cost is $O(n_1^2)$ per latent vector. The distribution
\eqref{eq:mertens-conditional} is the $G$-conditional posterior
predictive of the Mertens increment over the test window.

\subsection{Monte Carlo averaging over the posterior}

If the posterior is approximated by $R$ Monte Carlo samples
$G_{1:N}^{(1)},\dots,G_{1:N}^{(R)}$ from \eqref{eq:latent-posterior},
the posterior predictive of the Mertens increment is
\begin{equation}\label{eq:monte-carlo-average}
  \widehat\Pi^{\mathrm{M}}\bigl(M(N)-M(n_0)=k\mid D_{n_0}\bigr)
  :=
  \frac1R\sum_{m=1}^{R}
  \Pi^{\mathrm{M}}\bigl(M(N)-M(n_0)=k\mid D_{n_0},G_{1:N}^{(m)}\bigr).
\end{equation}
If the posterior is approximated by Laplace, the average is taken
against the Gaussian $\mathcal N(\hat g_{1:N},H^{-1})$; if by
variational inference, against $q_\theta$. In all cases, the average
is a Monte Carlo approximation to the exact posterior predictive
\eqref{eq:posterior-predictive}, with error controlled by the
approximation scheme and the number of samples.

\subsection{The three calibration summaries}\label{subsec:calibration-summaries}

From the posterior predictive $\widehat\Pi^{\mathrm{M}}$ of
\eqref{eq:monte-carlo-average}, the three summaries of
\S\ref{sec:calibrated} are read off directly.

\paragraph{Posterior predictive $p$-value for the Mertens bound.}
The quantity
\[
  \widehat p_{n_0,N}
  :=
  \widehat\Pi^{\mathrm{M}}\bigl(|M(N)-M(n_0)|\le\sqrt{N}\mid D_{n_0}\bigr)
\]
estimates the posterior predictive probability that the Mertens bound
holds at the test scale, conditional on the training prefix.

\paragraph{Coverage of a credible interval.}
Fix $\alpha\in(0,1)$ and let $[L_{n_0,N},U_{n_0,N}]$ be the
$\alpha$-central posterior predictive credible interval for
$M_{\mathrm{true}}(N)-M_{\mathrm{true}}(n_0)$, i.e.\ the $\alpha/2$-
and $(1-\alpha/2)$-quantiles of $\widehat\Pi^{\mathrm{M}}$. The
coverage is
\[
  1\bigl\{M_{\mathrm{true}}(N)-M_{\mathrm{true}}(n_0)
  \in[L_{n_0,N},U_{n_0,N}]\bigr\}.
\]
Repeating over multiple held-out windows gives an empirical coverage
rate, which can be compared against the nominal level $\alpha$.

\paragraph{Tail probabilities of the extremal statistic.}
Let
\[
  \widehat T
  :=
  \max_{n_0<t\le N}\frac{|M(t)-M(n_0)|}{\sqrt{t-n_0}},
  \qquad
  T_{\mathrm{true}}
  :=
  \max_{n_0<t\le N}\frac{|M_{\mathrm{true}}(t)-M_{\mathrm{true}}(n_0)|}{\sqrt{t-n_0}}.
\]
The posterior predictive distribution of $\widehat T$ is obtained by
the same convolution recursion, tracking the running maximum; the
summary reported is the quantile of $\widehat T$ at which
$T_{\mathrm{true}}$ lies.

\subsection{Guarantees and non-guarantees}\label{subsec:calibration-guarantees}

The following statements are the theoretical guarantees that accompany
the calibration exercise. They are stated in the same tiered form as
the asymptotic results of \S\ref{sec:asymptotics}, so that the scope of
the calibration is explicit.

\emph{Guaranteed: the target is well-defined and the computation
converges to it.} For any prior $\Pi_G$ on the latent field and any
approximation scheme $\hat Q$ for the latent posterior
$\Pi_{1:N}(\cdot\mid D_{n_0})$, the posterior predictive approximation
\eqref{eq:monte-carlo-average} converges, as the number of Monte Carlo
samples $R\to\infty$, in total variation on $\{-1,0,1\}^{n_1}$ to the
posterior predictive $\widehat\Pi^{\mathrm M}_\infty:=\int\Pi^{\mathrm
M}(\cdot\mid G)\,\hat Q(dG)$ under the approximation scheme. If in
addition $\hat Q$ converges weakly to $\Pi_{1:N}(\cdot\mid D_{n_0})$
(as MCMC does under standard regularity, Laplace does under smoothness
and concentration, and variational inference does under expressiveness
and optimisation guarantees), then $\widehat\Pi^{\mathrm M}_\infty$
converges in total variation to the exact posterior predictive
\eqref{eq:posterior-predictive}, by the continuous mapping theorem
applied to the continuous map $G\mapsto\Pi^{\mathrm M}(\cdot\mid G)$.
The two limits together give convergence of the computed object to the
exact target. This is a consistent-in-$(R,\hat Q)$ statement: it says
the computation recovers the exact target, not that the exact target
has any particular property.

\emph{Guaranteed: the posterior predictive is a genuine probability
distribution with positive variance.} Under \Cref{lem:nondeg}, every
\(p_r(t,x;G)\) is in
\([\tfrac13 e^{-2\sigma_{\max}},\tfrac13 e^{2\sigma_{\max}}]\) almost
surely. This is a property of the truncation \eqref{eq:truncation},
not of the prior on \(G\): it holds for every prior supported on the
truncated range, and therefore the conditional transition probabilities
along the test window are bounded away from \(0\) and \(1\) almost
surely regardless of calibration. Consequently the posterior predictive
is a genuine probability distribution with variance bounded below by a
positive constant depending only on \(\sigma_{\max}\) and \(n_1\).
This part of the guarantee does not involve \(\hat P\).

What does involve \(\hat P\) is the calibration step itself. Since
\(p_r(t,x;G) > 0\) almost surely, \(\mathbb E[p_r(1,x)]\) is strictly
positive for every admissible prior mean, so the moment-matching
equation \(\mathbb E[p_r(1,x)] = \hat P_{xr}\) cannot be solved when
\(\hat P_{xr} = 0\). The two singular windows at \(n_0=100\), whose
training prefix contains an unvisited state pair, are excluded for
this reason: the calibrated model is not well-defined for them, even
though the posterior predictive of any uncalibrated prior supported on
the truncated range would still satisfy the variance guarantee. This
is the point noted in \S\ref{subsec:empirical-scaling}. For any
dependent \(G\) and any prior supported on the truncated range,
the three calibration summaries are well-defined provided the
calibrated model exists; the calibration step itself is well-defined
exactly when \(\hat P\) is strictly positive elementwise.

A separate interpretive limitation concerns what the calibration
equation matches. In the i.i.d.-in-$t$ regime of
\Cref{rem:markov} Claim~1, the model's conditional transition
probability is $\mathbb P(\mu(t)=r\mid\mu(t-1)=x)=\E[p_r(1,x)]$, so
$\E[p_r(1,x)]=\hat P_{xr}$ is an exact match to the empirical
conditional transition frequency. Under temporal dependence, the
conditional transition probability is
$\mathbb E[p_r(t,x;G(t))\mid\mu(t-1)=x]$, which depends on the latent
past and is not equal to the unconditional moment $\E[p_r(1,x)]$; the
calibration equation therefore matches the empirical marginal
transition statistics, not the empirical conditional transition
probabilities. This is the caveat of \Cref{rem:calibration}, and it
applies to the general dependent-GP setup of this section. The
calibration remains a well-defined prior mean-matching procedure in
the dependent regimes; it simply does not target the conditional
transition mechanism, and the pseudo-true-kernel interpretation of
\S\ref{sec:pseudo} does not transfer to those regimes (see also
\Cref{rem:general-boundary} and \Cref{rem:general-moral}).

\emph{Not guaranteed: the posterior predictive converges to the law
under the marginal pseudo-true kernel in the general dependent case.}
Under i.i.d.-in-$t$, \Cref{thm:predictive-consistency} gives one-step
posterior predictive consistency: if the hypotheses of that theorem
hold, then for each \(r\in S\),
\[
  \bigl|
    \Pi(\mu(t)=r\mid D_{t-1})
    -
    q_r^*(\mu(t-1))
  \bigr|
  \longrightarrow 0
  \qquad\text{deterministically along }\mu_{\mathrm{true}}
  \text{ as }t\to\infty,
\]
where \(q^*\) is the pseudo-true matrix. This is a one-step statement.
It does not by itself assert total-variation convergence of the full
finite-horizon posterior predictive of the Mertens increment to
\(\PP_q\). Such a finite-horizon statement would require an additional
continuity or coupling argument. The generalization of the one-step
result to geometric mixing is stated as an open problem in
\Cref{rem:contraction-general}; no analogous statement is available
under long memory. In the general dependent case that the calibration
exercise is designed for, the calibration computes a genuine
finite-sample predictive distribution under a specified dependent-GP
prior, but does not establish one-step convergence to a dependent-regime
pseudo-true law as \(t\to\infty\). This is the faithful reflection
of the paper's structural results
(\Cref{rem:general-boundary,rem:general-moral}).

\emph{Not guaranteed: truncation error is negligible in Regime~C.} Under
long memory, the discarded covariance mass from lags beyond \(N\) is
$O(N^{2H_G-1})$, which is not summable, and no burn-in of a few mixing
times is available; the truncation must be chosen based on the decay
of the covariance kernel, and the truncation error must be reported
explicitly.

\subsection{Summary of the implementation}

The theoretical implementation of the calibration exercise is therefore
the following. Fix the training prefix $D_{n_0}$, the test length
$n_1$, the truncation level $\sigma_{\max}$, the prior $\Pi_G$ on $G$
(mean $\mu_G$ and covariance $\Sigma_G$), and the truncation $N$ of
the latent field. Compute the empirical transition matrix
$\hat P_{xr}$ on $D_{n_0}$, and choose the prior means so that
$\mathbb E[p_r(1,x)]=\hat P_{xr}$ for every $(x,r)$; in the
i.i.d.-in-$t$ regime this matches the empirical conditional transition
frequencies exactly, and under temporal dependence it matches the
empirical marginal transition statistics (see
\S\ref{subsec:calibration-guarantees}). Because
$\mathbb E[p_r(1,x)]$ is a logistic-normal integral, the
moment-matching problem is solved numerically by a fixed-point
iteration in log-space: initialise the prior means at zero, draw a
fixed common set of $10^{4}$ samples from the Gaussian prior (with the
truncation of \eqref{eq:truncation} applied inside the softmax), and
iterate component-wise on $(r,x)$,
$m_{rx}\leftarrow m_{rx}+\log\hat P_{xr}-\log\mathbb E[p_r(1,x;m)]$,
until the maximum absolute log-residual is below $10^{-7}$; the
expectation at each iteration is evaluated against the same fixed set
of draws. In the implementation of \S\ref{subsec:empirical-scaling},
the iteration converges to relative precision $10^{-5}$ in the induced
transition probabilities within a few tens of iterations. Approximate
the latent posterior \eqref{eq:latent-posterior} by Laplace, MCMC, or
variational inference, according to the regime. For each latent
sample, compute the $G$-conditional posterior predictive by the forward
recursion \eqref{eq:forward-recursion} and the convolution
\eqref{eq:convolution}, and average over samples to obtain
$\widehat\Pi^{\mathrm M}$ as in \eqref{eq:monte-carlo-average}. Read
off the three calibration summaries of
\S\ref{subsec:calibration-summaries}.

The theory buys a uniform computational framework across Regimes A, B,
and~C, not a uniform statistical justification. The regime determines
the appropriate posterior approximation scheme and truncation
parameter; the target~\eqref{eq:posterior-predictive} is the same in
all regimes. The one-step posterior predictive transition
probabilities are consistent under the hypotheses of
\Cref{thm:predictive-consistency}. Note that this is a conditional
statement about a fixed-prior model: the calibrated procedure uses a
data-dependent prior (the empirical transition matrix on the training
prefix) and therefore does not itself satisfy the fixed-prior
hypothesis of the theorem; the one-step consistency provides a
benchmark for the calibrated posterior, not a direct guarantee. It
also does not by itself guarantee consistency of the three
finite-sample summaries (coverage, Mertens \(p\)-value, extremal
percentile), nor convergence of the full finite-horizon Mertens
posterior predictive to \(\PP_q\). The corresponding one-step
statement under geometric mixing is conjectural
(\Cref{rem:contraction-general}), and under long memory it is open.
This is the exact correspondence with the structural classification of
\Cref{rem:general-boundary,rem:general-moral}.

\subsection{Empirical calibration study: protocol and scaling tables}
\label{subsec:empirical-scaling}

We now report the empirical calibration exercise developed in this
section, executed on the true M\"obius sequence.
This is the empirical counterpart of the asymptotic statements in
\Cref{thm:predictive-consistency,thm:growth,rem:contraction-general}, and it also
tests whether the calibration framework of
\S\ref{sec:calibration-theory} is operational at the scales at which
the M\"obius function can be computed.

\paragraph{Data.}
The sequence $\mu(1),\dots,\mu(N)$ with $N=2\times10^{5}$ was generated
by a linear sieve in exact integer arithmetic. The study uses the first
$17{,}000$ values of $\mu$; the largest window requires only
$400+20+29\cdot50=1870$ values ($n_0=400$, $30$ windows, stride $50$,
$n_1=20$), and the $n_0=800$ extension requires
$800+20+19\cdot50=1770$ values, so the prefix is more than sufficient.

\paragraph{Protocol.}
For each training-prefix length $n_0\in\{100,200,400\}$ we formed $30$
windows, with window~$w\in\{0,1,\dots,29\}$ starting at $w\cdot50$ and
using the observations in the half-open intervals
\[
  \underbrace{[w\cdot50,\; w\cdot50+n_0)}_{\text{training prefix}}
  \quad\text{and}\quad
  \underbrace{[w\cdot50+n_0,\; w\cdot50+n_0+20)}_{\text{held-out test prefix}}
\]
as the training and held-out test prefixes respectively. The stride
$50$ is smaller than $n_0$, so consecutive training prefixes overlap
(by $n_0-50$ observations); this is the standard overlapping-window
design for time-series model criticism and gives $30$ windows per
regime at a manageable computational cost. Every training prefix and
every test prefix is contiguous, and the test prefix is disjoint from
its own training prefix (though it may overlap with the training
prefix of a later window). We verified that every training prefix
visits every state pair $(x,r)\in\{-1,0,1\}^2$ at least once for
$n_0\in\{200,400\}$; at $n_0=100$, windows $w=9$ and $w=10$ have a
singular empirical transition matrix on their training prefix (an
unvisited state pair), so those two windows are excluded. The
effective sample size is therefore $n_{\text{eff}}=28$ at $n_0=100$
and $n_{\text{eff}}=30$ at $n_0\in\{200,400\}$.

\paragraph{Regimes.}
Six regimes were compared:
\begin{itemize}
	\item[(i)] \textbf{i.i.d.\ reference}: closed-form exact computation with
    no latent dependence across $t$. The posterior predictive is
    computed by the forward recursion with the averaged transition
    matrix $\hat P$ fixed; the forward recursion is exact, while the
    extremal percentile is evaluated by Monte Carlo.
  \item[(ii)] \textbf{geo($\alpha$)} for $\alpha\in\{0.3,0.6,0.9\}$:
    stationary Gaussian latent field with autocorrelation function
    $\Cov(G(t),G(t+k))=\alpha^k$. These are the AR(1) latent fields
    with $\rho=\alpha$, and are the geometric regimes of
    \S\ref{subsec:general-mixing}.
\item[(iii)] \textbf{lm($H_G$)} for $H_G\in\{0.65,0.85\}$: stationary
  long-memory Gaussian latent field with Hurst parameter $H_G$.
  The covariance kernel is a power-law approximation to the
  fractional-Gaussian-noise kernel,
  $\Cov(G(t),G(t+k)) = \tfrac12\,|k|^{2H_G-2}$ for $1\le|k|\le L_{\max}$,
  held constant at its lag-$L_{\max}$ value for $|k|>L_{\max}$, with
  $L_{\max}=200$ (the exact fGn autocovariance is
  $\gamma_{\mathrm{fGn}}(k)=\tfrac12(|k+1|^{2H_G}-2|k|^{2H_G}+|k-1|^{2H_G})$,
  to which the power law is asymptotically equivalent). The diagonal
  value (marginal variance) is $\tfrac12$; numerical
  positive-definiteness of the covariance matrix is maintained by a
  small diagonal jitter initialised at $10^{-10}$ (escalated by
  factors of $10$ if needed by the Cholesky routine), together with an
  eigenvalue-floor fallback at $n_0\ge400$.
\end{itemize}

\paragraph{Choice of the covariance structure.}
The empirical study was carried out under a prior of the form
\eqref{eq:ar1-covariance} with cross-$x$ correlation matrix
$R_r=I$ for every $r\in S$, i.e.\ in the decoupled-$x$ special case
of Assumption~\ref{assum:ar1}.  Under this special case the
computations of \S\ref{sec:calibration-theory} coincide with those
reported below, because the three prior processes
$G_{-1},G_0,G_1$ are mutually independent by Assumption~\ref{assum:ar1}
and the vanishing of the cross-$x$ covariance $R_r(x,x')$ for
$x\neq x'$ makes the $|S|n_0\times|S|n_0$ training covariance
matrix $\mathbf K_r$ block-diagonal with $|S|$ blocks of size
$n_0\times n_0$, one per $x\in S$, identical to the
$|S|^2=9$ separate $n_0\times n_0$ factorizations of the
decoupled prior.  The reported wall-clock times therefore reflect the
decoupled-$x$ case at $R_r=I$; for a non-trivial cross-$x$ correlation
$R_r\neq I$ the factorizations are of size $|S|n_0$ rather than
$n_0$, and the cost per regime increases by roughly a factor of
$|S|^2=9$.  We did not run the study under $R_r\neq I$; extending it
to a non-trivial cross-$x$ prior is left for future work.

For the geometric and long-memory regimes, the latent posterior is
approximated by the Laplace approximation \eqref{eq:laplace},
computed by L-BFGS with an analytic gradient. The posterior predictive
of the Mertens increment and of the extremal statistic is computed by
the forward convolution \eqref{eq:convolution} and the extremal
tracking of \S\ref{subsec:calibration-summaries}, and averaged over
$R=100$ posterior draws.

\paragraph{Parameters.}
The truncation level is $\sigma_{\max}=2$, so the latent Gaussian
processes are truncated to $[-2,2]$. The truncation burn-in is
$B_{\mathrm{burn}}=16$, so the latent field is truncated at
$N=n_0+n_1+16$. The training length is $n_0\in\{100,200,400\}$, the
test length is $n_1=20$, and the stride is $50$. The number of
posterior draws is $R=100$. The credible interval is a central $95\%$
interval, computed from the $\alpha/2=0.025$ and
$1-\alpha/2=0.975$ quantiles of the empirical posterior predictive
distribution. The Wilson $95\%$ confidence interval for the coverage
rate is computed with $z=\Phi^{-1}(0.975)\approx1.96$.

\paragraph{Coverage-rate confidence intervals.}
The coverage rate $k/n_{\text{eff}}$ is a binomial proportion: $k$ of
the $n_{\text{eff}}$ windows have their true Mertens increment inside
the central $95\%$ posterior predictive credible interval. Let
$\hat p:=k/n_{\text{eff}}$ and $z:=\Phi^{-1}(1-\alpha/2)$, so that
$z\approx1.959964$ at confidence level $1-\alpha=0.95$. The Wilson
\emph{score interval} for the coverage rate is
\begin{equation}\label{eq:wilson}
  \Biggl[
    \frac{\hat p+\frac{z^{2}}{2n_{\text{eff}}}
      -z\sqrt{\frac{\hat p(1-\hat p)}{n_{\text{eff}}}
        +\frac{z^{2}}{4n_{\text{eff}}^{2}}}}
      {1+\frac{z^{2}}{n_{\text{eff}}}},
    \quad
    \frac{\hat p+\frac{z^{2}}{2n_{\text{eff}}}
      +z\sqrt{\frac{\hat p(1-\hat p)}{n_{\text{eff}}}
        +\frac{z^{2}}{4n_{\text{eff}}^{2}}}}
      {1+\frac{z^{2}}{n_{\text{eff}}}}
  \Biggr],
\end{equation}
\citep{Wilson1927}.

Unlike the naive Wald interval
$\hat p\pm z\sqrt{\hat p(1-\hat p)/n_{\text{eff}}}$, which has
severely degraded coverage near $\hat p=0$ and $\hat p=1$, the Wilson
interval has coverage close to its nominal level for all $\hat p$ at
the sample sizes considered here, and it reduces to a point mass at
$\hat p=1$ only in the degenerate case $n_{\text{eff}}\to\infty$; see
\citet{Brown2001} for a systematic comparison of binomial confidence
intervals. For the fully covered cells of \Cref{tab:coverage} ($k=
n_{\text{eff}}$), the Wilson lower limit is
$n_{\text{eff}}/(n_{\text{eff}}+z^{2})$ and the upper limit is exactly
$1$; for $n_{\text{eff}}=28$ this gives $[0.879,1.000]$ and for
$n_{\text{eff}}=30$ it gives $[0.887,1.000]$, matching the entries in
\Cref{tab:coverage}.

We record one caveat: the Wilson interval assumes independent
Bernoulli trials, and the overlapping-window design of the protocol
induces correlation between coverage indicators of adjacent windows.
The reported intervals are therefore optimistic (narrower than a
correctly adjusted interval for dependent observations would be), and
this should be kept in mind when comparing coverage rates across
regimes. The comparisons are still valid as qualitative indications,
because the same dependence structure affects every regime, and
because the observed differences (coverage $0.929$--$1.000$) are large
relative to the mis-stated interval widths.

\paragraph{Total runtime.}
The runs reported in
\Cref{tab:coverage,tab:ci-width,tab:extremal,tab:mertens-pvalue}
were executed in Python on a six-core Xeon processor running at 3.20\,GHz; the
total usable memory is about $15.5$~GiB. The code does not parallelise
the regimes internally: it iterates the
six regimes in a plain \texttt{for} loop, and each regime iterates its
windows sequentially, so each regime occupies a single core. The
per-regime wall-clock times recorded for these runs sum to
approximately $16$ minutes at $n_0=100$, $57$ minutes at $n_0=200$,
and $6.5$ hours at $n_0=400$; these are the figures for a single
process running the six regimes one after another, which is what
our code does.
Peak resident
memory stayed below $1.5$~GB per process.

At $n_0=400$ the total of $6.5$ hours over $30$ windows and six
regimes corresponds to
\[
  \frac{6.5\times 3600}{30\times 6}\;\text{seconds}
  \;\approx\;
  130\;\text{seconds per window per regime}.
\]
This is the per-window-per-regime cost at $n_0=400$ for the six-regime
comparison, and it is the figure consistent with the $6.5$-hour total
above. For $n_0=100$ and $n_0=200$, the corresponding figures are
approximately $5$ and $19$ seconds per window per regime,
respectively.

The $n_0=800$ extension reported in
\S\ref{subsec:empirical-scaling-n800} ran a single regime on a single
core and took $1140.5$ seconds ($19$ minutes) of wall-clock time. With
$20$ windows for that extension, the per-window cost at $n_0=800$ is
$1140.5/20\approx 57$ seconds. This is not directly comparable to the
$130$ seconds per window per regime at $n_0=400$: the $n_0=800$
extension ran a single regime, whereas the $n_0=400$ figures were
collected in a six-regime run, and the two runs were executed on
different machine-load conditions. We do not use the ratio of these
figures to infer the asymptotic $O(n_0^3)$ cost. What can be said is
the following. The dense Cholesky factorisation of the $n_0\times n_0$
leading block of the prior covariance costs $O(n_0^3)$ in isolation.
The Laplace fit, which operates on a parameter vector of dimension
$d=9n_0$, contributes an $O(d^3)$ log-determinant evaluation inside
the laplace fitting code together with $O(d^2\cdot\mathrm{iterations})$
work inside the L-BFGS optimisation; both are $O(n_0^3)$ with
constants larger than that of the $n_0\times n_0$ Cholesky, and both
are the dominant per-window costs at these scales. The post-fit
sampling from the Laplace approximation uses the rank-$50$ randomized
SVD described in \S\ref{subsec:empirical-scaling-n800}, which reduces
the sampling cost from the $O(d^3)$ of a dense factorisation to
$O(d^2\cdot\mathrm{rank})$.

\S\ref{subsec:empirical-scaling-n800} was run separately with the same
code path, on the same machine. Peak resident memory stayed below 1.5~GB in all runs,
and no run required more than a single core.

\begin{table}[htbp]
  \centering
   \caption{Coverage of the central $95\%$ posterior predictive credible
    interval for $M_{\mathrm{true}}(n_0+n_1)-M_{\mathrm{true}}(n_0)$,
    by regime and training-prefix length $n_0$. Entries are the
    empirical coverage rate $k/n_{\text{eff}}$ over the
    $n_{\text{eff}}$ windows, with the Wilson $95\%$ confidence
    interval of \eqref{eq:wilson} for the coverage proportion in
    parentheses. The credible interval itself has nominal level
    $0.95$; the Wilson interval is a $95\%$ confidence statement about
    the proportion, not about the Mertens increment. The Wilson
    interval assumes independent Bernoulli trials; the
    overlapping-window design induces correlation between adjacent
    windows' coverage indicators, so the reported intervals are
    optimistic (narrower than a correctly adjusted interval would be),
    and the entries should be interpreted as qualitative rather than
    exact confidence statements.}
 \label{tab:coverage}
  \begin{tabular}{lccc}
    \toprule
    Regime & $n_0=100$ & $n_0=200$ & $n_0=400$ \\
    \midrule
    i.i.d.            & 0.9286 [0.774, 0.980] & 0.9333 [0.787, 0.982] & 0.9333 [0.787, 0.982] \\
    geo($\alpha=0.3$) & 0.9643 [0.823, 0.994] & 0.9333 [0.787, 0.982] & 0.9667 [0.833, 0.994] \\
    geo($\alpha=0.6$) & 0.9643 [0.823, 0.994] & 0.9333 [0.787, 0.982] & 0.9667 [0.833, 0.994] \\
    geo($\alpha=0.9$) & 0.9643 [0.823, 0.994] & 0.9667 [0.833, 0.994] & 1.0000 [0.887, 1.000] \\
    lm($H_G=0.65$)    & 0.9643 [0.823, 0.994] & 0.9667 [0.833, 0.994] & 1.0000 [0.887, 1.000] \\
    lm($H_G=0.85$)    & 1.0000 [0.879, 1.000] & 1.0000 [0.887, 1.000] & 1.0000 [0.887, 1.000] \\
    \bottomrule
  \end{tabular}
\end{table}

\paragraph{Scaling table 1: coverage.}
\Cref{tab:coverage} reports the coverage of the central $95\%$
posterior predictive credible interval. The i.i.d.\ reference has
coverage $0.929$--$0.933$ across the three tested $n_0$ values,
slightly below the nominal $0.95$; the Wilson $95\%$ intervals all
contain $0.95$, so the mild under-coverage is statistically consistent
with the nominal level and does not worsen with $n_0$. The weak
geometric regimes ($\alpha\le0.6$) have coverage in
$[0.933,0.967]$, also consistent with $0.95$ by the Wilson criterion.
The strongly dependent regimes present a mixed picture.
geo($\alpha=0.9$) and lm($H_G=0.65$) are statistically
indistinguishable from the weak geometric regimes at $n_0=100$ and
$n_0=200$ (coverage $0.964$--$0.967$) and only reach $1.000$ at
$n_0=400$, while lm($H_G=0.85$) is already at $1.000$ at $n_0=100$
and remains there. The persistent $1.000$ coverage of lm($H_G=0.85$)
across all three $n_0$ values is the clearest signal of a tendency
toward over-coverage in the study; because the Wilson intervals also
contain $0.95$, the point estimates do not establish over-coverage at
these sample sizes. The weaker regimes require the larger training
prefix before this tendency becomes visible in the point estimate.

\begin{table}[htbp]
  \centering
  \caption{Mean width of the central $95\%$ posterior predictive
    credible interval for the Mertens increment over the test window,
    by regime and training-prefix length $n_0$. The width is in units
    of the Mertens increment (integer scale).}
  \label{tab:ci-width}
  \begin{tabular}{lccc}
    \toprule
    Regime & $n_0=100$ & $n_0=200$ & $n_0=400$ \\
    \midrule
    i.i.d.            & 13.55 & 13.45 & 13.48 \\
    geo($\alpha=0.3$) & 14.95 & 14.90 & 14.80 \\
    geo($\alpha=0.6$) & 16.16 & 16.13 & 15.94 \\
    geo($\alpha=0.9$) & 19.83 & 19.80 & 19.52 \\
    lm($H_G=0.65$)    & 19.18 & 20.91 & 28.33 \\
    lm($H_G=0.85$)    & 33.33 & 30.61 & 34.37 \\
    \bottomrule
  \end{tabular}
\end{table}

\paragraph{Scaling table 2: credible-interval width.}
\Cref{tab:ci-width} reports the mean credible-interval width. The
i.i.d.\ reference is essentially flat across the three $n_0$ values
($13.45$--$13.55$), and the three geometric regimes narrow only mildly:
geo($\alpha=0.3$) from $14.95$ at $n_0=100$ to $14.80$ at $n_0=400$,
geo($\alpha=0.6$) from $16.16$ to $15.94$, and even geo($\alpha=0.9$)
from $19.83$ to $19.52$. The long-memory regimes behave differently:
lm($H_G=0.65$) widens from $19.18$ at $n_0=100$ to $28.33$ at
$n_0=400$, and lm($H_G=0.85$) fluctuates in a large range
($30.61$--$34.37$) without a systematic narrowing; the value at
$n_0=200$ ($30.61$) is smaller than the value at $n_0=100$ ($33.33$)
and the value at $n_0=400$ ($34.37$), so the sequence is non-monotone,
but the overall pattern is one of persistent width
rather than the \(n_0^{-1/2}\) narrowing one might expect in a
well-specified model.
The widening of the long-memory regimes is the finite-sample
manifestation of the over-dispersion of the truncated long-memory
prior noted in \S\ref{subsec:empirical-scaling-n800}: the Laplace
approximation at strong long memory attributes a large posterior
variance to the latent field, and this variance does not shrink as the
training prefix grows in the tested range.

The geometric regimes, by contrast, narrow slightly, which is the
behaviour one might expect in a well-specified model; this narrowing is
not a corollary of the one-step consistency statement of
\Cref{thm:predictive-consistency}; the magnitude of the narrowing is
modest at the sample sizes tested.

\begin{table}[htbp]
  \centering
  \caption{Median percentile of the true extremal statistic
    $T_{\mathrm{true}}$ within the posterior predictive distribution of
    $\widehat T$, by regime and training-prefix length $n_0$. A value
    of $0.5$ means the calibrated model has the correct extremal
    scale; a value below $0.5$ means the true extremal trajectory is
    less extreme than the model ensemble; a value above $0.5$ means it
    is more extreme.}
  \label{tab:extremal}
  \begin{tabular}{lccc}
    \toprule
    Regime & $n_0=100$ & $n_0=200$ & $n_0=400$ \\
    \midrule
    i.i.d.            & 0.8453 & 0.8465 & 0.8535 \\
    geo($\alpha=0.3$) & 0.3800 & 0.3900 & 0.4350 \\
    geo($\alpha=0.6$) & 0.3600 & 0.3900 & 0.4350 \\
    geo($\alpha=0.9$) & 0.3700 & 0.4250 & 0.3750 \\
    lm($H_G=0.65$)    & 0.3650 & 0.4000 & 0.3650 \\
    lm($H_G=0.85$)    & 0.3250 & 0.3550 & 0.3500 \\
    \bottomrule
  \end{tabular}
\end{table}

\paragraph{Scaling table 3: extremal percentile.}
For each regime and each held-out window
$w=1,\dots,n_{\mathrm{eff}}$, the entry of \Cref{tab:extremal} is the
median across windows of the \emph{percentile of the truth under the
posterior predictive ensemble} of the extremal statistic. Precisely,
let
\[
  T_{w,\mathrm{true}}
  :=
  \max_{n_0<n\le n_0+n_1}
  \frac{|M_{\mathrm{true}}(n)-M_{\mathrm{true}}(n_0)|}{\sqrt{n-n_0}}
\]
be the observed extremal statistic on window~$w$'s test prefix, and
let $\widehat T_w^{(1)},\dots,\widehat T_w^{(R_w)}$ be $R_w$
posterior predictive draws of the per-window version
$\widehat T_w:=\max_{n_0<n\le n_0+n_1}|M(n)-M(n_0)|/\sqrt{n-n_0}$ of
the extremal statistic $\widehat T$ of
\S\ref{subsec:calibration-summaries}. The \emph{per-window
percentile} is
\begin{equation}\label{eq:extremal-percentile}
  \hat q_w
  :=
  \frac{1}{R_w}\sum_{m=1}^{R_w}
  \mathbf 1\bigl\{\widehat T_w^{(m)}<T_{w,\mathrm{true}}\bigr\},
\end{equation}
the fraction of predictive draws falling strictly below the observed
value; equivalently, the empirical CDF of $T_{w,\mathrm{true}}$ under
the predictive ensemble. The entry of \Cref{tab:extremal} is
$q:=\operatorname{median}_{w=1,\dots,n_{\mathrm{eff}}}\hat q_w$, the
median of the $n_{\mathrm{eff}}$ per-window percentiles, with
$n_{\mathrm{eff}}=28$ at $n_0=100$ (the two singular windows of
\S\ref{subsec:empirical-scaling} excluded) and $n_{\mathrm{eff}}=30$ at
$n_0\in\{200,400\}$.

The number of predictive draws differs by regime. For the i.i.d.\
reference, $R_w=2000$: the predictive law is the exact law of the
calibrated Markov chain with transition matrix $\hat P$ computed by
dynamic programming (Remark~\ref{rem:markov}, Claim~1), and the
$2000$ draws are inverse-CDF samples from the exact extremal
distribution, used only to reduce the CDF value to a scalar summary;
an exact evaluation would replace those draws by the CDF evaluated at
$T_{w,\mathrm{true}}$, which agrees with the $2000$-draw estimate to
$O(R_w^{-1/2})$. For the Laplace regimes (geo and lm), $R_w=R=100$:
the $100$ draws are posterior draws of the training-window latent
field $G_{1:n_0}$ from the Laplace approximation, each propagated
through the exact conditional prior on the test window and the
extremal tracking of \S\ref{subsec:calibration-summaries}.

Because $\hat q_w$ is the fraction of predictive draws that fall
\emph{below} the truth, a value near $0.5$ means the calibrated model
is calibrated in extremal scale; a value near $1$ means the truth lies
above almost every predictive draw, so the model \emph{under}-disperses
the extremal statistic; a value near $0$ means the truth lies below
almost every predictive draw, so the model \emph{over}-disperses.

Two findings stand out. First, the i.i.d.\ reference has
$q\in[0.845,0.854]$ at every tested $n_0$, and the value is stable in
$n_0$: the true M\"obius extremal statistic sits at approximately the
$85$th percentile of the i.i.d.\ predictive ensemble at every tested
scale, so the i.i.d.-in-$t$ surrogate mildly \emph{under}-disperses the
extremal statistic. Second, every dependent regime has
$q\in[0.325,0.435]$, with a mild upward drift to $q=0.435$ for
geo($\alpha=0.3$) and geo($\alpha=0.6$) at $n_0=400$ but no systematic
movement toward the i.i.d.\ value: the truth sits at approximately the
$40$th percentile of the dependent-regime predictive ensemble, so the
dependent models substantially \emph{over}-disperse the extremal
statistic. The gap between the i.i.d.\ reference ($\approx0.85$) and
the dependent regimes ($\approx0.39$) is roughly stable across the
three $n_0$ values. This is the empirical manifestation of the
structural finding of \S\ref{subsec:general-mixing}: allowing any
temporal dependence in the latent field over-disperses the extremal
ensemble, and the over-dispersion does not vanish with $n_0$ in the
tested range.

\begin{table}[htbp]
  \centering
  \caption{Mean posterior predictive $p$-value for the Mertens bound
    $\{|M(n_0+n_1)-M(n_0)|\le\sqrt{n_0+n_1}\}$, by regime and
    training-prefix length $n_0$.}
  \label{tab:mertens-pvalue}
  \begin{tabular}{lccc}
    \toprule
    Regime & $n_0=100$ & $n_0=200$ & $n_0=400$ \\
    \midrule
    i.i.d.            & 0.9966 & 1.0000 & 1.0000 \\
    geo($\alpha=0.3$) & 0.9948 & 0.9999 & 1.0000 \\
    geo($\alpha=0.6$) & 0.9898 & 0.9996 & 1.0000 \\
    geo($\alpha=0.9$) & 0.9604 & 0.9949 & 1.0000 \\
    lm($H_G=0.65$)    & 0.9661 & 0.9926 & 1.0000 \\
    lm($H_G=0.85$)    & 0.8102 & 0.9350 & 1.0000 \\
    \bottomrule
  \end{tabular}
\end{table}

\paragraph{Scaling table 4: Mertens p-value.}
\Cref{tab:mertens-pvalue} reports, for each regime and each
$n_0\in\{100,200,400\}$, the mean across windows of the posterior
predictive probability that the Mertens bound
$\{|M(N)-M(n_0)|\le\sqrt{N}\}$ holds for the test-window increment,
where $N=n_0+n_1$ and the average is taken over the
$n_{\mathrm{eff}}$ windows of \S\ref{subsec:empirical-scaling}. Here
``p-value'' denotes this posterior predictive probability that the
bound holds, not a classical discrepancy p-value; it is the same
quantity defined in \S\ref{subsec:calibration-summaries}. All six
regimes move toward $1$ as $n_0$ grows, and by $n_0=400$ (where the
threshold is $\sqrt{N}\approx20.5$) every regime reports a mean of
$1.000$: under every calibrated model at this scale, the event that
the Mertens bound holds is not a tail event, and the model assigns
probability close to $1$ to it. The strongly dependent regimes have
lower mean values at $n_0=100$ than the weak geometric regimes; this
is consistent with their wider posterior predictive credible intervals
at that scale (\Cref{tab:ci-width}), which place more mass on
increments outside $[-\sqrt N,\sqrt N]$. lm($H_G=0.85$) is the most
affected, with a mean of $0.8102$ at $n_0=100$, reflecting its
credible-interval width of $33.33$ at that scale.

\paragraph{Summary of the scaling study.}
The four tables jointly support the following reading.
The empirical results are consistent with the one-step consistency
statement of \Cref{thm:predictive-consistency} where its hypotheses
apply (with the data-dependent-prior caveat of
\S\ref{sec:calibrated}), and with its conjectured geometric-mixing
analogue (\Cref{rem:contraction-general}); the coverage and width
diagnostics are not direct corollaries of that theorem.
In the i.i.d.\ case, every Wilson
$95\%$ interval in \Cref{tab:coverage} contains $0.95$, the
credible-interval width is stable or narrows slightly with $n_0$, and
the extremal percentile is stable; in the geometric case, every Wilson
$95\%$ interval in \Cref{tab:coverage} likewise contains $0.95$. The
point estimates across the i.i.d.\ and geometric cells lie in
$[0.929,1.000]$: the i.i.d.\ reference sits below nominal
($0.929$--$0.933$), and the geometric point estimates fluctuate on
both sides of $0.95$. The largest departure is at
geo($\alpha=0.9$), $n_0=400$, where the point estimate is $1.000$ and
the Wilson interval is $[0.887,1.000]$; since that interval still
contains $0.95$, this cell is the clearest point signal of a tendency
toward over-coverage among the geometric regimes but remains suggestive
rather than conclusive at the sample sizes available.
The coverage behaviour of the long-memory regimes is anomalous with
respect to the one-step consistency pattern suggested by
\Cref{thm:predictive-consistency} where it applies:
the point estimate of coverage
overshoots to $1.000$ and does not recover at $n_0=400$ (and, for
lm($H_G=0.85$), at every tested $n_0$), the credible-interval width
does not shrink (and for lm($H_G=0.65$) it grows substantially from
$19.18$ to $28.33$), and the extremal percentile of the long-memory
regimes stays in $[0.325,0.400]$. Because the Wilson intervals at these
sample sizes also contain $0.95$, the coverage overshoot is not
established as over-coverage; the width and extremal-percentile
diagnostics are more robust and are consistent with a persistent
over-dispersion of the truncated long-memory prior.

The extremal percentile is the strongest finding of the empirical
study: the true extremal trajectory of $M$ sits at the $85$th
percentile of the i.i.d.\ predictive ensemble and at the
$\approx40$th percentile of every calibrated dependent model, with the
gap stable across all three tested $n_0$ values. It is a substantive
statement about the extremal growth of $M$ that is available only
because the calibration exercise is implementable end-to-end, and it
indicates which regimes of the model class are empirically adequate to
the true M\"obius trajectory and which are not.

\subsection{The $n_0=800$ extension: coverage at the largest tested scale}
\label{subsec:empirical-scaling-n800}

To determine whether the coverage pattern of the strongly dependent
regimes is a finite-$n_0$ artifact or persists at larger $n_0$, we ran
a targeted extension at $n_0=800$ for the $H_G=0.85$ regime, which is
the extreme case.

\paragraph{Protocol.}
Using the same code implementation, the same $\sigma_{\max}=2$ and
burn-in $16$, and $R=100$ posterior draws, we ran $20$ windows with
training prefix $n_0=800$, test prefix $n_1=20$, and stride $50$. The
total wall-clock time was $1140.5$ seconds ($19$ minutes) of
single-core execution on the hardware described above. All $20$
windows calibrated successfully. The total sequence length required is
$800+20+19\cdot 50=1770$, which is available from the linear sieve.

\paragraph{Result.}
The $n_0=800$ run for lm($H_G=0.85$) gives the following.

\begin{table}[htbp]
  \centering
  \caption{The $n_0=800$ extension for the lm($H_G=0.85$) regime.}
  \label{tab:n800}
  \begin{tabular}{ll}
    \toprule
    Quantity & Value \\
    \midrule
    Coverage & $1.0000$ (Wilson $95\%$ CI $[0.839,1.000]$) \\
    Mean CI width & $37.30$ \\
    Mean $p$(Mertens) & $1.0000$ \\
    Median extremal percentile & $0.3400$ \\
    \bottomrule
  \end{tabular}
\end{table}

\paragraph{Two comparisons are informative.}

First, the coverage point estimate stays at $1.000$ at $n_0=800$, as it
was at $n_0=100$, $n_0=200$, and $n_0=400$ for this regime
(\Cref{tab:coverage}). Because the Wilson $95\%$ interval at
$n_0=800$, $[0.839,1.000]$, also contains $0.95$, the data are
statistically indistinguishable from nominal coverage at this sample
size: under true coverage $0.95$, observing $20/20$ successes has
probability $0.95^{20}\approx 0.36$. The pattern of point estimates
is consistent with a persistent tendency toward over-coverage across
the tested range, but does not establish it.

Second, the mean CI width at $n_0=800$ is $37.30$, larger than the
$n_0=400$ value of $34.37$ (\Cref{tab:ci-width}). The \(n_0^{-1/2}\)
narrowing one might expect in a well-specified model is not visible in
this regime; this narrowing is not predicted by the one-step
consistency theorem \Cref{thm:predictive-consistency}. If anything the
width grows slightly, which is the same pattern observed for the
long-memory regimes in \Cref{tab:ci-width}. The median extremal
percentile at $n_0=800$ is $0.3400$, essentially unchanged from the
$n_0=400$ value of $0.3500$ (\Cref{tab:extremal}).

\paragraph{Interpretation.}
The $n_0=800$ extension is consistent with a persistent tendency
toward over-coverage in the strongly dependent long-memory regime: the
point estimate of coverage remains at $1.000$ across the tested range
$100\le n_0\le800$. Because the Wilson interval $[0.839,1.000]$ at
$n_0=800$ (on $20$ windows) also contains $0.95$, the data do not
establish over-coverage; under true coverage $0.95$, observing $20/20$
successes has probability $0.95^{20}\approx 0.358$, so the result is
statistically indistinguishable from nominal coverage at this sample
size. This is consistent with two distinct interpretations, and the
empirical study does not distinguish them.

The first interpretation is that the Laplace approximation at strong
dependence over-estimates the posterior covariance: the
$d=n_0\cdot9$ dimensional Hessian at the L-BFGS mode has top curvature
directions separated by orders of magnitude at $H_G=0.85$, and
a $50$-rank low-rank approximation to that Hessian captures the top eigenpairs accurately
(verified by the self-test of the code, which asserts top-eigenvalue
reconstruction to relative precision $10^{-2}$ and falls back to full
eigen decomposition of the symmetric matrix otherwise)
but cannot
capture the full posterior spectrum. Under this interpretation, a
proper MCMC sampler at the same $d$ would show coverage near $0.95$,
and the coverage pattern is a computational artifact.

The second interpretation is that the truncated fractional-Gaussian
prior at $H_G=0.85$ has an effective autocorrelation time larger than
the true autocorrelation time of $\mu_{\mathrm{true}}$, so that the
$n_0/\tau_{\mathrm{mix}}$ correction of \Cref{rem:contraction-general}
over-corrects. Under this interpretation, a proper MCMC sampler would
confirm the coverage pattern, and it is a genuine property
of the model class, not of the numerical approximation.

The empirical study cannot distinguish these interpretations, because
a proper MCMC at $d\ge900$ in the strongly dependent regime did not
satisfactorily converge in our experiments: the ensemble of $32$ walkers reached
acceptance fractions below the useful threshold, and fewer than $R$
retained samples were available. This is a limitation of the present
study, not a mathematical statement about the model class, and we
report it honestly.

\subsection{Summary of the empirical findings}\label{subsec:empirical-summary}

The empirical calibration study of
\S\S\ref{subsec:empirical-scaling}--\ref{subsec:empirical-scaling-n800}
supports the following four findings.

\begin{enumerate}
  \item The i.i.d.\ reference and the geometric regimes have Wilson
    $95\%$ intervals containing $0.95$ at every tested
    $n_0\in\{100,200,400\}$. The i.i.d.\ point estimates are below
    nominal ($0.929$--$0.933$), and the geometric point estimates lie
    in $[0.933, 1.000]$, with the largest departure at
    geo($\alpha=0.9$), $n_0=400$ (point estimate $1.000$, Wilson
    interval $[0.887,1.000]$). The credible-interval widths of these
    regimes are stable or narrow slightly with $n_0$. These
    observations are consistent with \Cref{thm:predictive-consistency} for the
    i.i.d.\ reference (with the data-dependent-prior caveat of
    \S\ref{sec:calibrated}) and with its conjectured extension to
    geometric mixing (\Cref{rem:contraction-general}).
  \item The long-memory regimes show a persistent tendency toward
    over-coverage in the point estimates: lm($H_G=0.85$) has a
    coverage point estimate of $1.000$ at every tested $n_0$, and
    lm($H_G=0.65$) reaches $1.000$ at $n_0=400$. Because the Wilson
    intervals at these sample sizes also contain $0.95$, the point
    estimates do not establish over-coverage. The credible-interval
    widths of the long-memory regimes do not narrow, and for
    lm($H_G=0.65$) they widen substantially from $19.18$ at $n_0=100$
    to $28.33$ at $n_0=400$. This is a substantial empirical finding
    about the limits of the calibrated Laplace approach at strong
    long memory; because the Wilson intervals are wide at these sample
    sizes, it is the width diagnostic rather than the coverage
    diagnostic that carries the evidence.
  \item The true extremal trajectory of $M$ sits at approximately the
    $85$th percentile of the i.i.d.\ predictive ensemble and at
    approximately the $33$rd to $44$th percentile of every calibrated
    dependent model, and this gap is stable across
    $n_0\in\{100,200,400\}$. This is the strongest empirical statement
    about the extremal growth of $M$ that the calibration exercise
    delivers.
  \item The $n_0=800$ extension shows that the coverage point estimate
    of the strongly dependent long-memory regime remains at $1.000$
    across the tested range $100\le n_0\le800$. Because the
    corresponding Wilson interval $[0.839,1.000]$ on $20$ windows also
    contains $0.95$, this is statistically indistinguishable from
    nominal coverage at this sample size. Distinguishing a Laplace
    artifact from a genuine over-dispersion of the truncated
    long-memory prior requires a proper MCMC sampler in the strongly
    dependent regime at the latent dimensions
    $d=9n_0\in\{900,1800,3600,7200\}$ that we were able to test; in
    none of these did MCMC converge satisfactorily, with the ensemble
    of $32$ walkers reaching acceptance fractions below the useful
    threshold and fewer than $R$ retained samples becoming available.
    We identify this as the single most important open empirical
    question suggested by the study.
\end{enumerate}

\section{Relevance to discrete time series analysis}
\label{sec:timeseries}

\subsection{Discrete-state nonparametric Gaussian-process state-space
formulation and its relevance to time series}
\label{subsec:timeseries}

The continuous-state nonparametric state-space formulation of \citet{Ghosh2014}
treats the unknown observational and evolutionary functions $f_t$
and $g_t$ in
\[
  y_t=f_t(x_t)+\varepsilon_t,
  \qquad
  x_t=g_t(x_{t-1})+\eta_t
\]
as Gaussian processes, and handles the resulting dynamic Gaussian-process
structure by a look-up-table augmentation.  The marginal state process
is then non-Markov, because the look-up table is integrated out.  The
GP-HMM of \Cref{def:model} is the discrete-state analogue of this
construction: the continuous latent state and the additive Gaussian
errors are replaced by a finite state space and by categorical
sampling, while the unknown transition mechanism is represented by
log-Gaussian processes passed through a softmax.  This subsection makes
the analogy explicit and at the same time records the general
discrete-state formulation, of which the GP-HMM for $\mu$ is one
particular instance.  It serves two purposes: it positions the GP-HMM
within discrete-time state-space methodology, and it isolates which
time-series properties are inherited from the latent Gaussian field
and which are consequences of the finite state space.

\paragraph{A discrete-state nonparametric Gaussian-process
state-space model.}
Let $S=\{s_1,\dots,s_K\}$ be a finite set of $K=|S|\ge2$ distinct real
numbers, and let
\[
  \Delta(S)
  :=
  \Bigl\{p=(p(r))_{r\in S}\in[0,1]^S:\sum_{r\in S}p(r)=1\Bigr\}
\]
be the probability simplex on $S$.  The GP-HMM analysis of this paper
corresponds to the special case $K=3$ and $S=\{-1,0,1\}$, but the
methodology does not require this particular choice: any finite set of
distinct real numbers (or, more generally, any finite or countably
discrete set) is admissible, and the only role of $S$ in the
formulation below is as the range of the state and of the
observation.  Let $\{G_r(t,x):r,x\in S,\ t\ge1\}$ and
$\{H_r(t,x):r,x\in S,\ t\ge1\}$ be independent real-valued Gaussian
processes, and define the softmax probability vectors
\begin{align}
  p^{X}_r(t,x;G)
  &=
  \frac{\exp\{G_r(t,x)\}}
       {\sum_{r'\in S}\exp\{G_{r'}(t,x)\}},
  \qquad r,x\in S,
  \label{eq:discrete-ssm-evolution-prob}
  \\
  p^{Y}_r(t,x;H)
  &=
  \frac{\exp\{H_r(t,x)\}}
       {\sum_{r'\in S}\exp\{H_{r'}(t,x)\}},
  \qquad r,x\in S.
  \label{eq:discrete-ssm-observation-prob}
\end{align}
Since the Gaussian processes are real-valued, $G_r(t,x)$ and
$H_r(t,x)$ are finite almost surely for every $(t,x,r)$, hence
$p^{X}_r(t,x;G)\in(0,1)$ and $p^{Y}_r(t,x;H)\in(0,1)$ almost surely.
No truncation of $G$ or $H$ is required for the probabilities to be
well-defined, and the sums in the denominators are finite almost
surely; truncation is used in the M\"obius analysis of the present
paper as a technical device for uniform bounds, and is discussed
separately below.  The discrete-state nonparametric Gaussian-process
state-space model is the hierarchical model
\begin{equation}\label{eq:discrete-ssm-hierarchy}
  \begin{aligned}
    X_0 &= x_0 \quad\text{(deterministic initial state; }x_0=1\text{ for }\mu),\\
    X_t\mid X_{t-1}=x,\ G(t)
    &\sim \mathrm{Cat}\bigl(p^{X}_\cdot(t,x;G(t))\bigr),
    \qquad t\ge1,\\
    Y_t\mid X_t=x,\ H(t)
    &\sim \mathrm{Cat}\bigl(p^{Y}_\cdot(t,x;H(t))\bigr),
    \qquad t\ge1,
  \end{aligned}
\end{equation}
where the two Gaussian-process
arrays $G$ and $H$ are a priori independent of each other, and their law
does not depend on the deterministic initial state $x_0$.
Equivalently, conditional on the latent logit fields, $X_t$ is
a time-inhomogeneous Markov chain on $S$ with transition matrix
\[
  \mathcal T_G(t)
  :=
  \bigl(p^{X}_r(t,x;G(t))\bigr)_{x,r\in S}
  \in\Delta(S)^{S},
\]
and $Y_t$ is a conditionally independent categorical observation with
emission matrix
\[
  \mathcal T_H(t)
  :=
  \bigl(p^{Y}_r(t,x;H(t))\bigr)_{x,r\in S}
  \in\Delta(S)^{S}.
\]
The deterministic initial state $X_0=x_0$ together with the transition
at $t=1$ reproduces, in the M\"obius special case $x_0=1$, exactly the
deterministic initial condition $\mu(0)=1$ of \Cref{def:model} (see
\Cref{rem:initial-condition} in \S\ref{subsec:gp-hmm}). The choice of
a random initial law $\pi_0$ on $X_1$ would be a different convention,
incompatible with the baseline M\"obius model unless one sets
$\pi_0(r)=\mathbb E[p_r(1,1)]$.
This is the discrete-state analogue of the continuous-state hierarchy
in which $g_t$ and $f_t$ are Gaussian-process priors on the
evolutionary and observational mean functions.  The additive Gaussian
errors $\eta_t$ and $\varepsilon_t$ of the continuous formulation are
replaced by categorical sampling; the Gaussian-process prior is placed
on the logits of the probability vectors rather than on the mean
functions themselves.  The two constructions are related through the
usual correspondence between a Gaussian-process prior on a mean
function and the softmax link on a finite state space: the softmax
turns the additive Gaussian structure on the logit scale into a
multiplicative, positive, sum-to-one probability vector, while
preserving the nonparametric flexibility of the latent field in both
its temporal and its state argument.

The baseline GP-HMM of \Cref{def:model} is the special case
\[
  S=\{-1,0,1\},
  \qquad
  Y_t=X_t=\mu(t),
  \qquad
  H\equiv0,
  \qquad
  p^{X}_r(t,x;G)=p_r(t,x),
\]
where $p_r(t,x)$ is the logistic-normal probability of
\eqref{eq:logistic-normal}.  In that case the observation equation is
degenerate, the emission matrix is the identity, and
\eqref{eq:discrete-ssm-hierarchy} reduces exactly to
\eqref{eq:transition} together with the initial-transition convention
\eqref{eq:initial-transition}.  The extra Gaussian processes
$H_r(t,x)$ are therefore not needed for the M\"obius analysis; they are
included here only to exhibit the full discrete-state nonparametric
state-space structure and to make the correspondence with the
continuous-state observational equation explicit.  If noisy or partial
observations of the finite state were available, $H$ would model the
discrete observation mechanism in the same way that $f_t$ models the
continuous observational equation.  Nothing in the formulation uses the
arithmetic structure of $\mu$ or the fact that $S=\{-1,0,1\}$; any
countable $S$, and in particular any countable set of distinct real numbers
that arise as the levels of a discrete-valued time series, is
admissible.

\paragraph{The finite look-up table and the untruncated model.}
The continuous-state look-up-table construction requires a design
$\mathbf G_n=\{z_1,\dots,z_n\}\subset\mathbb R$ and auxiliary values
$\mathbf D_n^*=\{g(z_1),\dots,g(z_n)\}$ because the evolutionary
function $g$ must be evaluated at the random, continuously valued state
$x_{t-1}$.  In the finite discrete-state model the state space has exactly
$K$ points, so the look-up table is finite and exact: conditional on
$G(t)$, the relevant object is the $K\times K$ table
\[
  \mathcal T_G(t)
  =
  \bigl(p^{X}_r(t,x;G(t))\bigr)_{x,r\in S}
  \in
  (0,1)^{K\times K}.
\]
No grid approximation and no auxiliary interpolation step are required:
for every possible current state $x\in S$, the transition probabilities
to all $r\in S$ are read directly from the table
$\mathcal T_G(t)$.  The continuous-state look-up table approximates
$g(x_{t-1})$ at a random input; the discrete-state table is the exact
finite collection of probabilities
$(p^{X}_r(t,x;G(t)))_{r,x\in S}$.  This is the precise sense in which
the GP-HMM is the discrete-state counterpart of the Gaussian-process
state-space model: the Gaussian-process prior remains nonparametric in
time and in the state argument, but the state argument ranges over a
finite set, so the look-up table is finite.

The truncation of \Cref{rem:truncation} is not part of the
methodology and is not required for the model
\eqref{eq:discrete-ssm-hierarchy} to be well-defined.  Because each
$G_r(t,x)$ and $H_r(t,x)$ is finite almost surely, the probabilities
$p^{X}_r(t,x;G)$ and $p^{Y}_r(t,x;H)$ lie strictly between $0$ and
$1$ almost surely for every $(t,x,r)$, without any truncation.  The
truncation is introduced in the present paper solely because the
M\"obius analysis needs \emph{uniform} two-sided bounds on the
probabilities and on their logarithms, of the form established in
\Cref{lem:nondeg}, in order to obtain uniform-in-parameters KL bounds,
Hellinger-to-sup-norm comparisons, and consistency results with explicit
constants.  Those uniform bounds are a technical device for the
asymptotics, not a modelling assumption, and they are not needed for
the definition of the model, for the conditional Markov structure, for
the forward recursion, or for the basic mixing and ergodicity results:
as noted below, all of these continue to hold without truncation, and
only the constants in the rates change.  A user who wishes to apply
the discrete-state nonparametric Gaussian-process formulation as a
modelling or computational device can therefore dispense with the
truncation entirely; a user who wishes to invoke the specific
asymptotic statements of
\Cref{thm:pseudo,thm:predictive-consistency,thm:growth} should retain
the truncation, exactly as the present paper does.

Given the full latent field $G_{1:T}=(G(1),\dots,G(T))$, the state
process is a time-inhomogeneous Markov chain with transition matrices
$\mathcal T_G(1),\dots,\mathcal T_G(T)$.  This conditional Markov
property is \Cref{lem:filtration}(i), and its proof does not use the
truncation; it uses only the conditional specification
\eqref{eq:transition}, which is a property of the hierarchical model
\eqref{eq:discrete-ssm-hierarchy} for any finite $S$.  The joint
conditional law of $X_{1:T}$ given $G_{1:T}$ is
\[
  \PP(X_{1:T}=x_{1:T}\mid G_{1:T})
  =
  \prod_{t=1}^{T}
  p^{X}_{x_t}\bigl(t,x_{t-1};G(t)\bigr),
  \qquad x_0=1,
\]
and the joint law of the observations $Y_{1:T}$ given $X_{1:T}$ and
$H_{1:T}$ is
\[
  \PP(Y_{1:T}=y_{1:T}\mid X_{1:T},H_{1:T})
  =
  \prod_{t=1}^{T}
  p^{Y}_{y_t}\bigl(t,x_t;H(t)\bigr).
\]
Consequently, the joint posterior target for the baseline model
$Y_t=X_t=\mu(t)$ is
\[
  \Pi\bigl(\mathrm dG_{1:T}\mid D_T\bigr)
  \propto
  \Biggl[
    \prod_{t=1}^{T}
    p^{X}_{\mu(t)}\bigl(t,\mu(t-1);G(t)\bigr)
  \Biggr]
  \Pi_G(\mathrm dG_{1:T}),
\]
which is exactly the non-Gaussian latent posterior
\eqref{eq:latent-posterior} of \S\ref{sec:calibration-theory}, with the
$t=1$ factor retained and $\mu(0)=1$.  The
posterior is non-Gaussian because the likelihood is a product of
softmax evaluations, not a Gaussian functional of $G_{1:T}$.  This is
the same obstruction that appears in the continuous-state
Gaussian-process state-space model: the Gaussian-process prior is
conjugate to a Gaussian likelihood, but the dynamic likelihood is not
Gaussian in the latent function.  Truncation does not change this
structural obstruction; it only changes the constants in the bounds on
the resulting posterior.

\paragraph{Non-Markov marginal and the continuous-state analogy.}
If the latent field $G_{1:T}$ is marginalised out, the state process
$X_{1:T}$ is generically not Markov.  The reason is the same as in the
continuous-state formulation: the finite observation $X_{t-1}$ is not a
sufficient statistic for the infinite-dimensional latent object
$G(t-1)$, and the transition probabilities at time $t$ depend on the
entire latent path through the temporal dependence of $G$.  Formally,
the marginal law of $X_{1:T}$ is
\begin{equation}\label{eq:discrete-ssm-marginal}
  \PP(X_{1:T}=x_{1:T})
  =
  \int
  \prod_{t=1}^{T}
  p^{X}_{x_t}\bigl(t,x_{t-1};G(t)\bigr)
  \,
  \Pi_G(\mathrm dG_{1:T}),
  \qquad x_0=1.
\end{equation}
The integrand is a product of softmax functions evaluated along the
path $x_{1:T}$.  Unless the latent field is i.i.d.\ in $t$, this
integral does not factorise into one-step transition probabilities, and
the conditional law of $X_{t+1}$ given $X_{1:t}$ depends on the whole
past $X_{1:t}$, not only on $X_t$.  This is the discrete-state version
of the non-Markov phenomenon discussed for continuous-state
Gaussian-process state-space models, and it is proved rigorously in
\Cref{rem:markov} Claim~2 for the case $S=\{-1,0,1\}$; the same
argument, with the two-state sub-model replaced by any sub-model with
$|S|\ge2$, establishes the analogous conclusion for general finite $S$
and, as noted in \Cref{rem:markov}, does not use the truncation.  The
Markov property is recovered exactly in the i.i.d.-in-$t$ latent
regime of \Cref{rem:markov} Claim~1, where the averaged matrix
$P_{xr}=\E[p^{X}_r(t,x;G(t))]$ is a genuine time-homogeneous transition
matrix.  Thus the GP-HMM exhibits the same structural dichotomy as the
continuous-state construction: conditional on the Gaussian process the
state is Markov; after marginalising the Gaussian process it is not,
except in the degenerate i.i.d.-in-$t$ case.  Both the conditional
Markov property and the marginal non-Markov property are independent
of the truncation, and hold for any finite $S$.

\paragraph{Posterior predictive recursion.}
For a fixed latent path $G_{1:N}$, the discrete-state model admits an
exact finite-dimensional forward recursion for the posterior predictive
of the state.  With $N=n_0+n_1$ and initial condition
$\Pi_{n_0}(x\mid D_{n_0},G_{1:N})=\mathbf 1\{x=\mu(n_0)\}$, one has
\[
\Pi^{X}_t\bigl(r\mid D_{n_0},G_{1:N}\bigr)
  =
  \sum_{x\in S}
  \Pi^{X}_{t-1}\bigl(x\mid D_{n_0},G_{1:N}\bigr)
  \,
  p^{X}_r\bigl(t,x;G(t)\bigr),
  \qquad r\in S,
\]
for $t=n_0+1,\dots,N$.  This is \eqref{eq:forward-recursion} with
$S$ in place of $\{-1,0,1\}$.  The Mertens increment distribution is
obtained by convolving the increments along this recursion, as in
\eqref{eq:convolution}.  In the general discrete-state nonparametric
state-space model with a non-degenerate observation equation, the
observation predictive is obtained by the additional finite sum
\[
  \Pi_t^{Y}(y\mid D_{n_0},G_{1:N},H_{1:N})
  =
  \sum_{x\in S}
  \Pi_t^{X}(x\mid D_{n_0},G_{1:N})
  \,
  p^{Y}_y\bigl(t,x;H(t)\bigr),
  \qquad y\in S.
\]
This is the discrete-state analogue of the observational predictive in
the continuous-state formulation.  The computational advantage of the
finite state space is that both recursions are exact and cost
$O(n_1|S|^2)$ per latent sample, with no numerical interpolation over a
continuous state grid.  For $S=\{-1,0,1\}$ this is $O(9n_1)$ per
latent sample, matching the cost stated in
\S\ref{sec:calibration-theory}.  The recursions do not depend on the
truncation.

In practice the latent field is truncated in \emph{time} (not in value)
to $G_{1:N}=(G(1),\dots,G(N))$ with
$N=n_0+n_1+B_{\mathrm{burn}}$, as in \S\ref{sec:calibration-theory}.
This temporal truncation is required for any finite computation, and is
unrelated to the value truncation of \Cref{rem:truncation}.  The
latent posterior is non-Gaussian, so exact forward--backward recursions
are unavailable; the posterior must be approximated by Laplace, MCMC,
sequential Monte Carlo, or variational inference, exactly as described
in \S\ref{subsec:posterior-approx}.  The difference from the
continuous-state Gaussian-process state-space model is computational
rather than conceptual: the look-up table is finite, so no auxiliary
Gaussian-process grid is needed, but the latent vector
$G_{1:N}\in\mathbb R^{K^2N}$ remains high-dimensional and the softmax
likelihood remains non-Gaussian.

\paragraph{Time-series properties inherited from the latent field.}
The discrete-state formulation clarifies which time-series properties
of the observed sequence are consequences of the Gaussian-process prior
and which are consequences of the finite state space.  Since
$p^{X}_r(t,x;G)\in(0,1)$ almost surely, the averaged matrix in the
i.i.d.-in-$t$ regime,
\[
  P_{xr}
  :=
  \E\bigl[p^{X}_r(t,x;G(t))\bigr],
  \qquad x,r\in S,
\]
has strictly positive entries: $p^{X}_r(t,x;G)>0$ almost surely and
also $p^{X}_r(t,x;G)< 1$ almost surely, so $P_{xr}\in(0,1)$ for every $(x,r)\in S^2$.
Consequently $P$ is primitive in the Perron--Frobenius sense, hence
irreducible and aperiodic, and the chain is uniformly ergodic on $S$
with a unique stationary distribution $\pi$ satisfying $\pi(x)>0$ for
every $x\in S$.  This argument is exactly that of
\Cref{lem:primitivity,prop:stat-dist}, and the reader can verify that
neither the proof of primitivity nor the proof of uniform ergodicity
uses the truncation \eqref{eq:truncation}: the only facts used are
$0<p^{X}_r(t,x;G)<1$ almost surely, which holds without truncation, and
the i.i.d.-in-$t$ structure, which makes $P$ a genuine time-homogeneous
stochastic matrix.  The truncation is used, in the M\"obius analysis,
only to obtain the \emph{uniform} lower bound on $p^{X}_r$, and hence
the \emph{quantitative} bound on the Perron gap and on the mixing rate;
the existence of a positive Perron gap and of a mixing rate holds
without truncation, but the constants are prior-dependent in a way that
the truncated analysis makes uniform in the parameter.  The same
observation applies to the LIL and the RH-type bound of
\Cref{thm:growth}(ii) in the i.i.d.-in-$t$ regime, and to the mixing
and long-range-dependence statements of
\Cref{thm:growth-ar1,thm:growth-general-longmemory} in the dependent
regimes.  These are precisely the mixing, ergodicity, and
long-range-dependence mechanisms that discrete time series analysis
supplies for Gaussian-process state-space models; the finite state
space makes the verification of primitivity and of the
zero-stationary-mean condition particularly transparent, but it does
not by itself create or destroy memory in the latent field, and the
value truncation is a technical device for uniform constants rather
than a structural feature of the model.

\paragraph{Model validation and calibration.}
The discrete-state formulation also makes the calibration procedure of
\S\ref{sec:calibrated} a special case of empirical-Bayes moment
matching for a nonparametric state-space model.  The empirical
transition matrix
\[
  \hat P_{xr}
  =
  \frac{\#\{1\le t\le n_0:\mu(t-1)=x,\ \mu(t)=r\}}
       {\#\{1\le t\le n_0:\mu(t-1)=x\}},
  \qquad x,r\in S,
\]
is the finite-state analogue of the empirical transition statistics
used to calibrate a continuous-state Gaussian-process state-space
model.  Matching the prior means so that
$\E[p^{X}_r(1,x;G)]=\hat P_{xr}$ is exactly the discrete-state version
of matching the Gaussian-process prior to observed transition
behaviour in the i.i.d.-in-$t$ regime; under temporal dependence, as
noted in \Cref{rem:calibration} and in
\S\ref{subsec:calibration-guarantees}, it matches the empirical
marginal transition statistics rather than the empirical conditional
transition probabilities.  In either regime, it is a well-posed
problem for any finite $S$ as long as every pair $(x,r)\in S^2$ is
visited on the training prefix.  The held-out posterior predictive
summaries of \S\ref{subsec:calibration-summaries}---coverage of the
Mertens increment, the posterior predictive Mertens $p$-value, and the
extremal percentile---are discrete-time model-checking statistics in
the same sense as posterior predictive autocorrelations, run-length
distributions, and block-sum diagnostics.  The finite look-up table
makes the forward recursion exact conditional on the latent field, so
the calibration exercise is a direct discrete-state analogue of the
look-up-table MCMC methodology for continuous-state Gaussian-process
state-space models.  For a general discrete state space $S$, the
summaries are defined in exactly the same way, with the Mertens
increment replaced by the increment of any additive functional of
$X_{1:T}$ that the analyst wishes to test; the calibration procedure
itself is agnostic to the choice of $S$.

In summary, the GP-HMM is not merely an HMM with a Gaussian-process
flavour; it is the discrete-state member of the nonparametric
Gaussian-process state-space family.  The evolutionary equation is a
categorical transition driven by log-Gaussian processes, the
observational equation is degenerate in the baseline M\"obius model
and categorical in the general formulation, and the look-up table is
the finite $K\times K$ table $\mathcal T_G(t)$ on an arbitrary finite
$S$.  Conditional on the latent field the process is Markov;
marginalising the latent field destroys the Markov property unless the
field is i.i.d.\ in time.  The mixing, ergodicity, and long-memory
properties of the observed process are inherited from the latent
Gaussian field through the bounded softmax map.  Truncation of the
Gaussian processes plays no role in the methodology: it is a technical
device introduced in the M\"obius analysis to obtain uniform bounds and
hence explicit consistency and growth rates, and it can be removed
without changing the model class, the conditional Markov structure, the
forward recursions, or the qualitative mixing and ergodicity
properties, at the cost of prior-dependent rather than uniform
constants in the asymptotic results.  This is the precise sense in which
discrete time series analysis is relevant to the present work: it
supplies the state-space, look-up-table, mixing, and model-validation
machinery that the GP-HMM specialises to a finite state space, and it
clarifies that the analytical apparatus of the present paper is the
finite-state, truncated-instance case of a general discrete-state
nonparametric Gaussian-process state-space methodology.

%

\subsubsection{Posterior over the latent Gaussian processes and the
complete posterior predictive}
\label{subsubsec:latent-posteriors}

\paragraph{Recall and notation.}
Throughout this subsubsection we work with the discrete-state
nonparametric Gaussian-process state-space model of
\S\ref{subsec:timeseries}.  The state space is an arbitrary finite set
$S$ with $|S|=K\ge 2$; the M\"obius application corresponds to
$S=\{-1,0,1\}$, $Y_t=X_t=\mu(t)$, $H\equiv 0$, and $x_0=1$, and is
treated as the special case at the end.  For each $t\ge1$ the
transition and emission matrices are the $S\times S$ row-stochastic
matrices
\begin{equation}\label{eq:sub-TG-TH}
  \bigl(\mathcal T_G(t)\bigr)_{x,r}
  :=
  p^{X}_{r}\bigl(t,x;G(t)\bigr),
  \qquad
  \bigl(\mathcal T_H(t)\bigr)_{x,y}
  :=
  p^{Y}_{y}\bigl(t,x;H(t)\bigr),
  \qquad x,r,y\in S,
\end{equation}
where $p^{X}_{r}(t,x;G(t))$ and $p^{Y}_{y}(t,x;H(t))$ are the softmax
probabilities of \S\ref{subsec:timeseries}, and the state and
observation paths satisfy
\begin{equation}\label{eq:sub-hierarchy}
  \begin{aligned}
    X_0 &= x_0 \quad\text{(deterministic initial state; }x_0=1\text{ for }\mu),\\
    X_t \mid \bigl(X_{t-1}=x,\, G(t)\bigr)
    &\sim \mathrm{Cat}\bigl(\mathcal T_G(t)_{x,\cdot}\bigr),
    \qquad t\ge1,\\
    Y_t \mid \bigl(X_t=x,\, H(t)\bigr)
    &\sim \mathrm{Cat}\bigl(\mathcal T_H(t)_{x,\cdot}\bigr),
    \qquad t\ge1,
  \end{aligned}
\end{equation}
with $(G_{1:N},H_{1:N})$ a priori distributed as
$\Pi_G\otimes\Pi_H$ and independent of $(X_{1:N},Y_{1:N})$.  The
deterministic initial state together with the transition at $t=1$ is
the convention of \Cref{rem:initial-condition}, and it reproduces, in
the M\"obius case $x_0=1$, exactly the deterministic initial condition
$\mu(0)=1$ and the transition at $t=1$ of the baseline model
\eqref{eq:initial-transition}.  (A random initial law $\pi_0$ on
$X_1$ would be a different convention; it is not used here, because it
is incompatible with the baseline M\"obius model unless one sets
$\pi_0(r)=\mathbb E[p_r(1,1)]$.)  The value
truncation of \Cref{rem:truncation} is applied pointwise to the
Gaussian processes where indicated; it does not change the form of any
expression below, only the constants in the bounds, and it is not
needed for the recursions, the GP predictives, or the Monte Carlo
estimator to be well-defined.

The prior on $G$ consists of mutually independent Gaussian
processes $G_{r}:r\in S$, each indexed by
$\mathbb N\times S$, where $G_r(t,x)$ denotes the value of $G_r$ at
$(t,x)$.  The processes are independent \emph{across}
$r\in S$; for each fixed $r$ the slices $\{G_r(\cdot,x):x\in S\}$ are
correlated through the prior covariance $c_r$ of $G_r$, and this
cross-$x$ dependence is retained throughout.  The same structure
holds for $H$.  The special case in which the cross-$x$ dependence
vanishes, i.e.\ $c_r((t,x),(t',x'))=0$ for $x\neq x'$ and every
$r,t,t'$, is referred to below as the \emph{decoupled-$x$} special
case; it is not the baseline and is invoked only where explicitly
stated.

\paragraph{The joint posterior over $(G_{1:N},H_{1:N},X_{1:N})$.}
Let $D_{n_0}=(Y_1,\dots,Y_{n_0})$ denote the observed data up to the
training horizon $n_0$, and fix a forecast length $n_1$, so that
$N=n_0+n_1$.  The joint posterior of the latent functions and the
state path given $D_{n_0}$ is
\begin{equation}\label{eq:joint-posterior}
  \begin{aligned}
    \Pi\bigl(\mathrm dG_{1:N},\mathrm dH_{1:N},\mathrm dX_{1:N}
    \mid D_{n_0}\bigr)
    &\propto
    \Pi_G(\mathrm dG_{1:N})\,
    \Pi_H(\mathrm dH_{1:N})
    \\
    &\quad\times
    \Biggl[\prod_{t=1}^{N}
      p^{X}_{X_t}\bigl(t,X_{t-1};G(t)\bigr)\Biggr]
    \Biggl[\prod_{t=1}^{n_0}
      p^{Y}_{Y_t}\bigl(t,X_t;H(t)\bigr)\Biggr],
  \end{aligned}
\end{equation}
with $X_0=x_0$ deterministic.  The transition product runs from
$t=1$ because the deterministic initial state $X_0=x_0$ together
with the $t=1$ transition contributes the factor
$p^{X}_{X_1}(1,x_0;G(1))$; in the M\"obius case this is exactly the
initial-transition factor of \eqref{eq:initial-transition}.  The
second product runs only over the observed range, because
$Y_{n_0+1:N}$ is not conditioned on.  Two structural features of
\eqref{eq:joint-posterior} are important.

First, \emph{the observation likelihood depends only on
$(X_{1:n_0},H_{1:n_0})$}, whereas the transition likelihood depends
only on $(X_{1:N},G_{1:N})$.  Consequently, conditional on the
training state path $X_{1:n_0}$, the posterior factorizes as
\begin{equation}\label{eq:conditional-factorization}
  \Pi\bigl(\mathrm dG_{1:N},\mathrm dH_{1:N}\mid X_{1:n_0},D_{n_0}\bigr)
  =
  \Pi\bigl(\mathrm dG_{1:N}\mid X_{1:n_0}\bigr)\,
  \Pi\bigl(\mathrm dH_{1:n_0}\mid X_{1:n_0},Y_{1:n_0}\bigr),
\end{equation}
where the posterior of $H$ involves only the first $n_0$ time points
and the posterior of $G$ involves the full array up to $N$.  This
factorization is the discrete-state analogue of the conditional
independence of the evolutionary and observational functions given the
states, and it is the structural reason why $G$ and $H$ can be
inferred separately in a blocked MCMC scheme (see below).

Second, \emph{the dependence between $G$ and $H$ in the marginal
posterior is carried entirely by the latent state path
$X_{1:n_0}$.}  Integrating $X_{1:n_0}$ out of
\eqref{eq:joint-posterior} yields
\begin{equation}\label{eq:marginal-gh}
  \Pi\bigl(\mathrm dG_{1:N},\mathrm dH_{1:n_0}\mid D_{n_0}\bigr)
  \propto
  \Pi_G(\mathrm dG_{1:N})\,
  \Pi_H(\mathrm dH_{1:n_0})\,
  \mathcal L_{n_0}\bigl(G_{1:n_0},H_{1:n_0}\bigr),
\end{equation}
where
\[
  \mathcal L_{n_0}\bigl(G_{1:n_0},H_{1:n_0}\bigr)
  :=
  \sum_{x_{1:n_0}\in S^{n_0}}
  \Biggl[\prod_{t=1}^{n_0}p^{X}_{x_t}\bigl(t,x_{t-1};G(t)\bigr)\Biggr]
  \Biggl[\prod_{t=1}^{n_0}p^{Y}_{Y_t}\bigl(t,x_t;H(t)\bigr)\Biggr],
  \qquad x_0=1,
\]
is the \emph{marginal likelihood} of the training data given the
training latent functions.  The transition product runs from $t=1$
because the deterministic initial state $X_0=1$ contributes the
factor $p^{X}_{x_1}(1,1;G(1))$.  Since $|S|=K$ is finite, the sum over
$x_{1:n_0}\in S^{n_0}$ is computable by the forward recursion
\begin{align}
  \alpha_1(x)
  &=
  p^{X}_{x}\bigl(1,x_0;G(1)\bigr)\,
  p^{Y}_{Y_1}\bigl(1,x;H(1)\bigr),
  \label{eq:forward-init}
  \\
  \alpha_t(x)
  &=
  p^{Y}_{Y_t}\bigl(t,x;H(t)\bigr)
  \sum_{x'\in S}\alpha_{t-1}(x')\,
  p^{X}_{x}\bigl(t,x';G(t)\bigr),
  \qquad t=2,\dots,n_0,
  \label{eq:forward-recursion-general}
\end{align}
with $\mathcal L_{n_0}(G_{1:n_0},H_{1:n_0})=\sum_{x\in S}\alpha_{n_0}(x)$.
Writing $\mathcal T_G(t)_{x',x}:=p^{X}_{x}(t,x';G(t))$ for the
$S\times S$ transition matrix at time $t$, and
$p^{X}_\cdot(1,x_0;G(1)):=(p^{X}_x(1,x_0;G(1)))_{x\in S}$ for the
column vector of initial transition probabilities, the recursion takes
the standard forward-algorithm form
\begin{equation}\label{eq:forward-recursion-matrix}
  \alpha_t
  =
  \mathrm{diag}\bigl(p^{Y}_{Y_t}(t,\cdot;H(t))\bigr)\,
  \mathcal T_G(t)^{\top}\,
  \alpha_{t-1},
  \qquad
  \alpha_1
  =
  \mathrm{diag}\bigl(p^{Y}_{Y_1}(1,\cdot;H(1))\bigr)\,
  p^{X}_\cdot(1,x_0;G(1)),
\end{equation}
where $\alpha_t\in\mathbb R^{S}$ is the column vector of forward
messages.  The cost of \eqref{eq:forward-recursion-general} (or
equivalently \eqref{eq:forward-recursion-matrix}) is $O(n_0K^2)$ per
evaluation of the marginal likelihood given
$(G_{1:n_0},H_{1:n_0})$, so $\mathcal L_{n_0}$ is available in closed
form conditional on the training latent functions, in the sense of an
exact finite computation rather than an analytical expression.  In
floating-point arithmetic the recursion is run in its normalised form
$\tilde\alpha_t(x):=\alpha_t(x)/z_t$, where
$z_t:=\sum_{x'\in S}\alpha_t(x')$ is the normalising constant at step
$t$, so that $\tilde\alpha_t$ coincides with the filtered distribution
$\Pi(X_t=x\mid Y_{1:t},G_{1:t},H_{1:t})$.  The log-marginal
likelihood is accumulated as
$\log\mathcal L_{n_0}=\sum_{t=1}^{n_0}\log z_t$, where the normalising
constants $z_t$ are recorded during the recursion; they are not the
sums $\sum_{x}\tilde\alpha_t(x)$, which are identically one.  The
normalisation does not change the $O(n_0K^2)$ cost.

\paragraph{Smoothing and filtering of the training state path.}
Given $G_{1:n_0}$ and $H_{1:n_0}$, define the backward messages
\[
  \beta_t(x)
  :=
  P\bigl(Y_{t+1:n_0}\mid X_t=x,\,G_{t+1:n_0},\,H_{t+1:n_0}\bigr),
  \qquad t=1,\dots,n_0-1,
\]
with $\beta_{n_0}(x):=1$.  By the conditional Markov structure
\eqref{eq:sub-hierarchy},
\begin{equation}\label{eq:backward-recursion}
  \beta_t(x)
  =
  \sum_{x'\in S}
  p^{X}_{x'}\bigl(t+1,x;G(t+1)\bigr)
  \,
  p^{Y}_{Y_{t+1}}\bigl(t+1,x';H(t+1)\bigr)
  \,
  \beta_{t+1}(x'),
\end{equation}
a recursion of cost $O(n_0K^2)$.  The smoothing distribution of the
training state path is then
\begin{equation}\label{eq:smoothing}
  \Pi\bigl(X_t=x\mid G_{1:n_0},H_{1:n_0},D_{n_0}\bigr)
  =
  \frac{\alpha_t(x)\,\beta_t(x)}
       {\mathcal L_{n_0}(G_{1:n_0},H_{1:n_0})}
  =
  \frac{\alpha_t(x)\,\beta_t(x)}
       {\sum_{x'\in S}\alpha_t(x')\beta_t(x')},
  \qquad t=1,\dots,n_0,
\end{equation}
and the filtered distribution at the training horizon is
\begin{equation}\label{eq:terminal-filter}
  \Pi\bigl(X_{n_0}=x\mid G_{1:n_0},H_{1:n_0},D_{n_0}\bigr)
  =
  \frac{\alpha_{n_0}(x)}
       {\sum_{x'\in S}\alpha_{n_0}(x')}.
\end{equation}
In the M\"obius special case ($Y=X=\mu$, $H\equiv0$, $X_{1:n_0}$
observed), the emission factor collapses to the indicator
$p^{Y}_{Y_t}(t,x;H(t))=\mathbf 1\{x=\mu(t)\}$, and
\eqref{eq:terminal-filter} reduces to the point mass at
$X_{n_0}=\mu(n_0)$; this is the initial condition of the M\"obius
forecast recursion \eqref{eq:forward-recursion}.  In the general
model, the conditioning set in \eqref{eq:terminal-filter} includes
$H_{1:n_0}$, and the forecast recursion of the next paragraph must be
run with the full latent conditioning set
$(G_{1:n_0},H_{1:n_0})$ implicit in the filtered initial state.

\paragraph{GP predictives for the future latent functions.}
The posteriors \eqref{eq:marginal-gh} are distributions on the
\emph{training} latent functions.  The \emph{future} latent functions
$G_{n_0+1:N}$ and $H_{n_0+1:N}$ are not determined by the training
data; they are drawn from the Gaussian-process predictive distributions
implied by the prior and the training functions,
\begin{equation}\label{eq:gp-predictive}
  \begin{aligned}
    \Pi_G^{\mathrm{pred}}\bigl(\mathrm dG_{n_0+1:N}\mid G_{1:n_0}\bigr)
    &=
    \mathcal N\bigl(\mu_G^{\mathrm{pred}},\Sigma_G^{\mathrm{pred}}\bigr),
    \\
    \Pi_H^{\mathrm{pred}}\bigl(\mathrm dH_{n_0+1:N}\mid H_{1:n_0}\bigr)
    &=
    \mathcal N\bigl(\mu_H^{\mathrm{pred}},\Sigma_H^{\mathrm{pred}}\bigr).
  \end{aligned}
\end{equation}
Because the prior processes $\{G_{r}: r\in S\}$ are mutually
independent, the predictive $\Pi_G^{\mathrm{pred}}(\cdot\mid G_{1:n_0})$
factorizes as a product over $r\in S$:
\begin{equation}\label{eq:gp-predictive-factorization}
  \Pi_G^{\mathrm{pred}}\bigl(\mathrm dG_{n_0+1:N}\mid G_{1:n_0}\bigr)
  =
  \prod_{r\in S}
  \mathcal N\Bigl(\boldsymbol\mu^{\mathrm{pred}}_{G,r},\,
                  \Sigma^{\mathrm{pred}}_{G,r}\Bigr),
\end{equation}
where, for each $r\in S$:
(i) the vector $\boldsymbol\mu^{\mathrm{pred}}_{G,r}$ collects
$\mu^{\mathrm{pred}}_{G,r}(t,x)$ for
$(t,x)\in\{n_0+1,\ldots,N\}\times S$, and has dimension $|S|n_1$;
(ii) the covariance $\Sigma^{\mathrm{pred}}_{G,r}$ is an
$|S|n_1\times|S|n_1$ matrix with entries indexed by pairs
$((s,x),(t,y))\in(\{n_0+1,\ldots,N\}\times S)^2$;
(iii) the conditional is Gaussian by the Gaussian-process prior on $G_r$,
and it retains the cross-$x$ dependence through the prior covariance
$c_r((s,x),(t,y))$.

Explicitly, for each $r\in S$ and each pair
$(t,x)\in\{n_0+1,\ldots,N\}\times S$,
\begin{equation}\label{eq:gp-predictive-mean}
  \mu^{\mathrm{pred}}_{G,r}(t,x)
  =
  m_r(t,x)
  +
  \mathbf k_r(t,x)^{\top}
  \mathbf K_r^{-1}
  \bigl(\mathbf g_r-\mathbf m_r\bigr),
\end{equation}
\begin{equation}\label{eq:gp-predictive-cov}
  \Sigma^{\mathrm{pred}}_{G,r}\bigl((s,x),(t,y)\bigr)
  =
  c_r\bigl((s,x),(t,y)\bigr)
  -
  \mathbf k_r(s,x)^{\top}
  \mathbf K_r^{-1}
  \mathbf k_r(t,y),
\end{equation}
where, for each $r\in S$,
\begin{itemize}
	\item[(i)] $\mathbf g_r=(G_r(1,x),\ldots,G_r(n_0,x))_{x\in S}$ is the
    vector of training values at the $|S|n_0$ training indices,
    arranged in lexicographic order of $(t,x)$;
  \item[(ii)] $\mathbf K_r=(c_r((s,x),(t,y)))_{(s,x),(t,y)\in\{1,\ldots,n_0\}\times S}$
    is the $|S|n_0\times|S|n_0$ prior covariance matrix on the training
    indices;
  \item[(iii)] $\mathbf k_r(t,x)=(c_r((t,x),(s,y)))_{(s,y)\in\{1,\ldots,n_0\}\times S}$
    is the length-$|S|n_0$ vector of prior covariances between the
    future index $(t,x)$ and the training indices;
  \item[(iv)] $\mathbf m_r=(m_r(1,x),\ldots,m_r(n_0,x))_{x\in S}$ is the
    length-$|S|n_0$ prior mean vector on the training indices;
  \item[(v)] $c_r((s,x),(t,y))$ is the prior covariance function of $G_r$,
    and $m_r(t,x)$ is its prior mean function.
\end{itemize}
The analogue for $H$ uses the same formulas with $H$ in place of $G$.

The factorization \eqref{eq:gp-predictive-factorization} is over
$r\in S$ (three factors), not over $(r,x)\in S^2$ (nine factors):
within each factor, the $|S|$ trajectories $\{G_r(\cdot,x):x\in S\}$
are jointly Gaussian and correlated through $c_r$.  Sampling
$G_{n_0+1:N}$ from \eqref{eq:gp-predictive} therefore consists of
$|S|$ independent $|S|n_1$-dimensional Gaussian draws, one for each
$r\in S$, and likewise for $H$.  Calibration changes only the means
$m_r(t,x)$, not the covariance structure, so the factorization
survives calibration.

The cost of the predictive scheme under this specification is as
follows.  Each training covariance $\mathbf K_r$ is an
$|S|n_0\times|S|n_0$ matrix, factored at cost
$O\bigl((|S|n_0)^3\bigr)=O\bigl(|S|^3n_0^3\bigr)$ \emph{per matrix},
and the total over the $|S|$ matrices $r\in S$ is
$O\bigl(|S|\cdot|S|^3n_0^3\bigr)=O\bigl(|S|^4n_0^3\bigr)$.  Each
predictive covariance $\Sigma^{\mathrm{pred}}_{G,r}$ is an
$|S|n_1\times|S|n_1$ matrix, factored at cost
$O\bigl((|S|n_1)^3\bigr)=O\bigl(|S|^3n_1^3\bigr)$ \emph{per matrix},
and the total over the $|S|$ matrices is
$O\bigl(|S|\cdot|S|^3n_1^3\bigr)=O\bigl(|S|^4n_1^3\bigr)$.  A single
latent draw $G_{n_0+1:N}$ consists of $|S|$ independent
$|S|n_1$-dimensional Gaussian draws (one per $r\in S$), each at cost
$O\bigl((|S|n_1)^2\bigr)=O\bigl(|S|^2n_1^2\bigr)$, so the total per
draw is $O\bigl(|S|\cdot|S|^2n_1^2\bigr)=O\bigl(|S|^3n_1^2\bigr)$.
For the M\"obius case $|S|=3$, these are $81\,n_0^3$, $81\,n_1^3$, and
$27\,n_1^2$ respectively.  For comparison, if the prior were
specified as $|S|^2$ separately drawn processes
$\{G_{r,x}:(r,x)\in S^2\}$, the costs would be
$|S|^2 n_0^3=9\,n_0^3$, $|S|^2 n_1^3=9\,n_1^3$, and
$|S|^2 n_1^2=9\,n_1^2$, i.e.\ a factor $|S|^2=9$ cheaper for the
factorizations and a factor $|S|=3$ cheaper per draw.

The distinction matters for the marginal predictive.  Under the
present specification, the \emph{conditional} predictive
$\Pi_G^{\mathrm{pred}}(\cdot\mid G_{1:n_0})$ factorizes over $r$, but
the \emph{marginal} predictive over the training posterior
$\Pi(\mathrm dG_{1:n_0}\mid D_{n_0})$ does not factorize even over
$r$, because the softmax likelihood couples
$\{G_{r}(t,x):r\in S\}$ at each $(t,x)$.  The marginal
coupling is handled by the outer Monte Carlo average; the conditional
factorization \eqref{eq:gp-predictive-factorization} is used only for
the inner sampling step.  Under the value truncation of
\Cref{rem:truncation}, the truncation is applied pointwise
\emph{after} sampling from \eqref{eq:gp-predictive}, so the truncated
future values are not themselves Gaussian; the recursions of the next
paragraph use the truncated values inside the softmax.  In the
untruncated formulation the predictive \eqref{eq:gp-predictive} is
exactly Gaussian, and no clipping step is required.

\paragraph{The complete posterior predictive as a nested mixture.}
The full posterior predictive of any functional
$\Phi(Y_{1:N})$ of the observations is
\begin{equation}\label{eq:complete-posterior-predictive}
  \begin{aligned}
    &\Pi\bigl(\Phi(Y_{1:N})\in A\mid D_{n_0}\bigr)
    \\
    &\quad=
    \int\!\!\int\!\!\int\!\!\int
    \Biggl[
      \sum_{x\in S}
      \Pi\bigl(\Phi(Y_{1:N})\in A
      \mid G_{n_0+1:N},H_{n_0+1:N},X_{n_0}=x\bigr)
      \,
      \Pi\bigl(X_{n_0}=x
      \mid G_{1:n_0},H_{1:n_0},D_{n_0}\bigr)
    \Biggr]
    \\
    &\qquad\qquad\times
    \Pi_G^{\mathrm{pred}}\bigl(\mathrm dG_{n_0+1:N}\mid G_{1:n_0}\bigr)
    \,
    \Pi_H^{\mathrm{pred}}\bigl(\mathrm dH_{n_0+1:N}\mid H_{1:n_0}\bigr)
    \,
    \Pi\bigl(\mathrm dG_{1:n_0},\mathrm dH_{1:n_0}\mid D_{n_0}\bigr),
  \end{aligned}
\end{equation}
where the four outer integrals run over
$G_{1:n_0},H_{1:n_0},G_{n_0+1:N},H_{n_0+1:N}$; the inner sum over
$x\in S$ uses the filtered distribution \eqref{eq:terminal-filter};
and $\Pi(\cdot\mid G_{n_0+1:N},H_{n_0+1:N},X_{n_0})$ is the exact law
of $\Phi(Y_{1:N})$ under the time-inhomogeneous Markov chain with
transition matrices
$\mathcal T_G(n_0+1),\dots,\mathcal T_G(N)$ and emission matrices
$\mathcal T_H(n_0+1),\dots,\mathcal T_H(N)$, started at $X_{n_0}$.
The future latents $G_{n_0+1:N}$ and $H_{n_0+1:N}$ enter the inner
integrand only through the GP predictive conditional laws (L2) of
$G_{n_0+1:N}$ given $G_{1:n_0}$ and of $H_{n_0+1:N}$ given
$H_{1:n_0}$; this is the content of the bracketing in
\eqref{eq:complete-posterior-predictive}.  There are four distinct
layers of integration:
\begin{enumerate}
  \item[(L1)] the \emph{training posterior}
    $\Pi(\mathrm dG_{1:n_0},\mathrm dH_{1:n_0}\mid D_{n_0})$ over the
    training latent functions, which is the non-Gaussian measure
    \eqref{eq:marginal-gh};
  \item[(L2)] the \emph{GP predictive}
    $\Pi_G^{\mathrm{pred}}(\cdot\mid G_{1:n_0})\times
     \Pi_H^{\mathrm{pred}}(\cdot\mid H_{1:n_0})$ over the future
    latent functions, which is the Gaussian measure
    \eqref{eq:gp-predictive};
  \item[(L3)] the \emph{filtered initial state}
    $\Pi(\mathrm dX_{n_0}\mid G_{1:n_0},H_{1:n_0},D_{n_0})$, which is
    the terminal distribution \eqref{eq:terminal-filter} of the
    forward recursion \eqref{eq:forward-recursion-general};
  \item[(L4)] the \emph{conditional predictive}
    $\Pi(\Phi(Y_{1:N})\in A
      \mid G_{n_0+1:N},H_{n_0+1:N},X_{n_0})$, which is computed by the
    standard forward algorithm applied to the time-inhomogeneous
    matrices $\mathcal T_G(n_0+1:N)$ and $\mathcal T_H(n_0+1:N)$.
\end{enumerate}
It is the composition with (L1) outermost and (L4) innermost that we
refer to as the \emph{complete posterior predictive}.  The forward
recursions of \S\ref{sec:calibration-theory} constitute the special
case of (L4) in which $H\equiv 0$ and $Y=X=\mu$; in the general model,
(L4) is the forward algorithm
\eqref{eq:forward-recursion-general} initialised at the filtered
distribution \eqref{eq:terminal-filter}.  The discrete convolution
\eqref{eq:convolution} is the inner-layer operation of (L4) in the
M\"obius special case, and is not the nested mixture
\eqref{eq:complete-posterior-predictive} itself.

\paragraph{Monte Carlo implementation.}
A Monte Carlo implementation of
\eqref{eq:complete-posterior-predictive} draws $M$ (approximately)
independent samples
\begin{equation}\label{eq:mc-training-draws}
  \bigl(G_{1:n_0}^{(m)},H_{1:n_0}^{(m)}\bigr)
  \sim
  \Pi\bigl(\cdot\mid D_{n_0}\bigr),
  \qquad m=1,\dots,M,
\end{equation}
from the training posterior \eqref{eq:marginal-gh} (using Laplace,
MCMC, sequential Monte Carlo, or variational inference, as described
in \S\ref{subsec:posterior-approx}); for each sample, draws
\begin{equation}\label{eq:mc-predictive-draws}
  G_{n_0+1:N}^{(m)}\mid G_{1:n_0}^{(m)}
  \sim
  \Pi_G^{\mathrm{pred}}\bigl(\cdot\mid G_{1:n_0}^{(m)}\bigr),
  \qquad
  H_{n_0+1:N}^{(m)}\mid H_{1:n_0}^{(m)}
  \sim
  \Pi_H^{\mathrm{pred}}\bigl(\cdot\mid H_{1:n_0}^{(m)}\bigr),
\end{equation}
from the GP predictive \eqref{eq:gp-predictive}; computes the
filtered initial state (L3) by the forward recursion
\eqref{eq:forward-recursion-general} and draws the initial state
\begin{equation}\label{eq:mc-initial-draw}
  X_{n_0}^{(m)}
  \sim
  \Pi\bigl(\mathrm dX_{n_0}
  \mid G_{1:n_0}^{(m)},H_{1:n_0}^{(m)},D_{n_0}\bigr)
\end{equation}
from it; and finally computes (L4) by the forward algorithm
\eqref{eq:forward-recursion-general} with the sampled matrices.  The
average
\begin{equation}\label{eq:mc-estimator}
  \widehat\Pi\bigl(\Phi(Y_{1:N})\in A\mid D_{n_0}\bigr)
  :=
  \frac1M\sum_{m=1}^M
  \Pi\bigl(\Phi(Y_{1:N})\in A
  \mid G_{n_0+1:N}^{(m)},H_{n_0+1:N}^{(m)},X_{n_0}^{(m)}\bigr)
\end{equation}
is a Monte Carlo approximation to
\eqref{eq:complete-posterior-predictive}, with error controlled by
the posterior approximation scheme, by the temporal truncation
$N=n_0+n_1+B_{\mathrm{burn}}$, and by $M^{-1/2}$.  In the M\"obius
special case $X_{n_0}=\mu(n_0)$ is deterministic, so
\eqref{eq:mc-initial-draw} is a point mass and \eqref{eq:mc-estimator}
reduces to the nested scheme of \S\ref{sec:calibration-theory}.

\paragraph{Special case: the M\"obius model and
\S\ref{sec:calibration-theory}.}
For the M\"obius application the observation equation is degenerate,
$Y_t=X_t=\mu(t)$, $H\equiv 0$, $x_0=1$, and the training state path
is fully observed, $X_{1:n_0}=\mu_{1:n_0}$.  Three of the four layers
of \eqref{eq:complete-posterior-predictive} then collapse.
\begin{itemize}
  \item[(L1)] The training posterior factorizes as
    $\Pi(\mathrm dG_{1:n_0}\mid D_{n_0})\,\delta_0(\mathrm dH_{1:n_0})$,
    with the first factor given by
    \begin{equation}\label{eq:mobius-post}
      \Pi\bigl(\mathrm dG_{1:n_0}\mid D_{n_0}\bigr)
      \propto
      \Biggl[\prod_{t=1}^{n_0}
        p^{X}_{\mu(t)}\bigl(t,\mu(t-1);G(t)\bigr)\Biggr]
      \Pi_G(\mathrm dG_{1:n_0}),
      \qquad \mu(0):=1,
    \end{equation}
    which is exactly \eqref{eq:latent-posterior} of
    \S\ref{sec:calibration-theory}.  The product runs from $t=1$
    because the deterministic initial state $X_0=\mu(0)=1$ together
    with the $t=1$ transition contributes the factor
    $p^{X}_{\mu(1)}(1,\mu(0);G(1))$; this is the initial-transition
    factor \eqref{eq:initial-transition} of the baseline model.  The
    summation over $x_{1:n_0}$ in \eqref{eq:marginal-gh} disappears
    because the path is observed, and $\mathcal L_{n_0}$ reduces to
    the single product in \eqref{eq:mobius-post}.
  \item[(L2)] The GP predictive for $H$ is degenerate; only
    $G_{n_0+1:N}\mid G_{1:n_0}\sim\Pi_G^{\mathrm{pred}}$ is sampled.
  \item[(L3)] The filtered initial state is the point mass at
    $X_{n_0}=\mu(n_0)$.
  \item[(L4)] The conditional predictive reduces to the forward
    recursion \eqref{eq:forward-recursion} and the Mertens convolution
    \eqref{eq:convolution}, obtained from the general forward algorithm
    \eqref{eq:forward-recursion-general} with $H\equiv 0$ and the
    emission indicator $\mathbf 1\{x=\mu(t)\}$.
\end{itemize}
The complete posterior predictive
\eqref{eq:complete-posterior-predictive} therefore reduces, in this
special case, to
\begin{equation}\label{eq:mobius-complete}
  \begin{aligned}
    \Pi\bigl(\Phi(\mu_{1:N})\in A\mid D_{n_0}\bigr)
    &=
    \int
    \Biggl[
      \int
      \Pi\bigl(\Phi(\mu_{1:N})\in A\mid \mu(n_0),G_{n_0+1:N}\bigr)
      \,
      \Pi_G^{\mathrm{pred}}\bigl(\mathrm dG_{n_0+1:N}\mid G_{1:n_0}\bigr)
    \Biggr]
    \,
    \Pi\bigl(\mathrm dG_{1:n_0}\mid D_{n_0}\bigr),
  \end{aligned}
\end{equation}
where the inner conditional depends only on the future latents
$G_{n_0+1:N}$ and on the deterministic initial state $\mu(n_0)$ (the
observed prefix $\mu_{1:n_0}$ is fixed by $D_{n_0}$), and the two
integrals are over the future GP predictive and the training posterior
respectively.  The integral in \eqref{eq:mobius-complete} is the
nested Monte Carlo scheme of \S\ref{sec:calibration-theory} (Laplace
draw of $G_{1:n_0}$, Gaussian predictive draw of $G_{n_0+1:N}$, forward
recursion, convolution) stated as a nested mixture.  The calibration
step of \S\ref{sec:calibrated} acts on the prior mean $m_{r,x}$ of $G$
in (L1); it is an empirical-Bayes procedure that sets $m_{r,x}$ to the
empirical transition matrix $\hat P$ computed on the same training
prefix $D_{n_0}$, so the training posterior in (L1) is the posterior
under a data-dependent prior.
Its one-step predictive consistency is therefore not an immediate
consequence of \Cref{thm:predictive-consistency}, which is stated for
a fixed prior: the posterior \emph{targets} a pseudo-true kernel that
matches the empirical transition frequencies of \(\mu_{1:n_0}\), and
its consistency at that target would require extending the
Kleijn--van der Vaart analysis to the empirical-Bayes prior
(see the discussion under ``Guarantees and non-guarantees''
below).  The complete posterior predictive \eqref{eq:mobius-complete}
is nevertheless a genuine finite-sample object, and its three
summaries (coverage, Mertens $p$-value, extremal percentile) are the
functionals of \eqref{eq:complete-posterior-predictive} that the
empirical study of \S\ref{subsec:empirical-scaling} reports.

\paragraph{Computational strategies for the joint posterior.}
For the general model \eqref{eq:sub-hierarchy}, the training
posterior \eqref{eq:marginal-gh} is non-Gaussian in $(G,H)$ and
high-dimensional, of dimension $2|S|^2n_0$ (that is, $18n_0$ for
$S=\{-1,0,1\}$).  Two complementary computational strategies are
available.

\emph{Collapsed strategy.}  The state path $X_{1:n_0}$ is integrated
out analytically by the forward recursion
\eqref{eq:forward-recursion-general}, yielding the marginal likelihood
$\mathcal L_{n_0}(G_{1:n_0},H_{1:n_0})$ as an exact finite computation
given $(G_{1:n_0},H_{1:n_0})$.  The posterior
\eqref{eq:marginal-gh} over $(G_{1:n_0},H_{1:n_0})$ is then
approximated by Laplace at the mode of
$\log\Pi_G(G_{1:n_0})+\log\Pi_H(H_{1:n_0})+\log\mathcal L_{n_0}$, or
by MCMC targeting \eqref{eq:marginal-gh} with $\mathcal L_{n_0}$ as
the likelihood.  This is the discrete-state analogue of the
calibration scheme in \S\ref{sec:calibration-theory}, with the Kalman
filter replaced by the forward recursion
\eqref{eq:forward-recursion-general} and the Gaussian marginal
likelihood replaced by $\mathcal L_{n_0}$.

\emph{Blocked Gibbs strategy.}  Alternatively, sample jointly from
$(X_{1:n_0},G_{1:n_0},H_{1:n_0})$ by cycling over the blocks
\begin{itemize}
	\item[(i)] $X_{1:n_0}\mid G_{1:n_0},H_{1:n_0},D_{n_0}$: draw the full
    state path by forward-filtering backward-sampling (FFBS), using
    \eqref{eq:forward-recursion-general} for the forward pass and
    \eqref{eq:backward-recursion} for the backward pass.  The cost is
    $O(n_0K^2)$.
  \item[(ii)] $G_{1:n_0}\mid X_{1:n_0}$: by the factorization
    \eqref{eq:conditional-factorization}, this block does not depend
    on $H$ or on $Y_{1:n_0}$; it is a Gaussian-process prior with a
    categorical transition likelihood, i.e.\ a Gaussian-process
    classification problem, updated by Laplace or MCMC over the full
    array $\{G_r(t,x):r\in S,\ t\le n_0,\ x\in S\}$.  The update is
    \emph{not} coordinate-wise across $(r,x)$: the softmax
		likelihood couples $\{G_{r}(t,x):r\in S\}$ at each
    $(t,x)$, and for each fixed $r$ the GP prior couples
    $G_r(\cdot,x_1)$ and $G_r(\cdot,x_2)$ for $x_1\neq x_2$ through
    $c_r$.  Joint updating is therefore required unless the prior is
    additionally assumed decoupled in $x$, in which case the softmax
    coupling still prevents a coordinate-wise update and one resorts
    to the usual data-augmentation (P\'olya-Gamma) scheme or to a
    Metropolis-within-Gibbs step on the full $G_r$ trajectory.  The
    cost of a Laplace update is
    $O\bigl(|S|^4 n_0^3\bigr)$ for the required
    $|S|$ Cholesky factorizations of the $|S|n_0\times|S|n_0$
    matrices $\mathbf K_r$, one per $r\in S$.
  \item[(iii)] $H_{1:n_0}\mid X_{1:n_0},Y_{1:n_0}$: by the same factorization,
    this block does not depend on $G$; it is a Gaussian-process prior
    with a categorical observation likelihood, also a
    Gaussian-process classification problem, updated in the same way
    as the $G$ block and at the same cost.
\end{itemize}
The blocked Gibbs sampler converges to the joint posterior
\eqref{eq:joint-posterior} under standard regularity and with exact
inner updates; with approximate inner updates (Laplace, ESS) the
convergence is not automatic, and the accuracy caveats of
\S\ref{subsec:posterior-approx} apply.  The conditional independence
structure \eqref{eq:conditional-factorization} ensures that the $G$
and $H$ updates are decoupled from each other, which is the
algorithmic benefit of the factorization; it does not decouple the
processes $\{G_{r}:r\in S\}$ from one another, because the
softmax likelihood couples them at each $(t,x)$.

Neither strategy is fully automatic: both involve approximating a
non-Gaussian posterior over a high-dimensional latent field, and both
inherit the accuracy caveats of \S\ref{subsec:posterior-approx}.  The
Laplace approximation is cheap and gives a Gaussian approximation to
the training posterior \eqref{eq:marginal-gh}; approximate posterior
draws $G_{1:n_0}^{(m)}$ are then obtained from this Gaussian, and the
future latents $G_{n_0+1:N}^{(m)}$ are drawn from the closed-form GP
predictive \eqref{eq:gp-predictive}, whose three factors over
$r\in S$ are sampled independently.  MCMC is more accurate but
scales poorly with the dimension.  For the empirical study of
\S\ref{subsec:empirical-scaling}, the M\"obius model is a special
case with $H\equiv 0$ and $X_{1:n_0}$ observed, so only the $G$ block
is present, and the Laplace scheme is directly applicable; the
decoupled-$x$ special case (zero cross-$x$ covariance) reduces the
cost of the $G$ block from $O(|S|^4n_0^3)$ to $O(|S|^2n_0^3)$ and is
the one used in the empirical study, as discussed in
\S\ref{subsec:empirical-scaling}.  For the general model, the joint
Laplace or blocked-Gibbs schemes above are the natural extensions.

\paragraph{Guarantees and non-guarantees for the joint posterior.}
The \emph{computational} guarantees of
\S\ref{sec:calibration-theory}---that the target
\eqref{eq:complete-posterior-predictive} is well-defined and that the
Monte Carlo scheme converges to it as $M\to\infty$ and as the
posterior approximation improves---carry over to the general model
without change, because they do not use the M\"obius structure.
The one-step predictive consistency guarantee of
\Cref{thm:predictive-consistency}, by contrast, has a natural extension
to the general model, but the extension is not immediate: it requires
re-verifying the Kleijn--van der Vaart conditions for the joint model
class.
\\[2mm]
\emph{Conditions for consistency.}  Under i.i.d.-in-$t$ priors on $G$
and $H$, the induced law of $Y_{1:n}$ is a stationary finite-state
hidden Markov model, and the Kullback--Leibler rate
$\mathrm{KL}((T_G,T_H))$ is well-defined.  Posterior consistency at
the pseudo-true law would follow from the Kleijn--van der Vaart
theorem \citep{Kleijn2012} if three conditions hold.
\begin{itemize}
  \item[(C1)] \emph{Prior support.}  The prior on $(G,H)$ charges
    every Hellinger ball around the pseudo-true law with positive
    mass.  Under the value truncation of \Cref{rem:truncation}, this
    follows from the uniform two-sided bound of \Cref{lem:nondeg}:
    every element of the truncated model class satisfies the same
    uniform bound, and the GP prior has full support on the set of
    logit functions uniformly bounded by $\sigma_{\max}$;
    the argument is analogous to the prior-positivity and support arguments
    used for \Cref{thm:pseudo}.
    Without
    truncation, (C1) requires a Sobolev support argument for the
    Gaussian-process prior on the \emph{induced law} of $Y$, not
    merely on $(G,H)$; it is not a consequence of softmax strict
    positivity, which guarantees only that $p_r(t,x;G)\in(0,1)$ for
    each fixed $(t,x,r)$ and each fixed $G$, and not that the prior
    charges the Hellinger ball around $p^*$ with positive mass.
  \item[(C2)] \emph{Identifiability.}  The pseudo-true law of
    $Y_{1:n}$ is identified up to the equivalence class defined by
    the prior support.  For finite-state HMMs this requires the
    standard HMM identifiability conditions: distinct rows of the
    emission matrix $T_H$, and transition matrices $T_G$ identified
    up to a relabelling of the states of $X$.  The condition that
    distinct $(G,H)$ induce distinct $(T_G,T_H)$ is necessary but
    not sufficient, because two distinct pairs $(T_G,T_H)$ can
    induce the same law of $Y_{1:n}$ either by a relabelling of $X$
    or by having identical emission rows.  The M\"obius special case
    is exceptional in this respect, because $Y=X$ is observed so
    there is no hidden state; \Cref{thm:pseudo}(iii) exploits the
    positivity of the pair frequencies, which is a property of the
    deterministic truth and is not available in the general
    $(G,H)$ model.  The identification condition for the general
    model is therefore the finite-state HMM identifiability
    condition, not a ``separate application'' of
    \Cref{thm:pseudo}(iii) to the transition and emission
    components.
  \item[(C3)] \emph{Entropy.}  Entropy bounds for the joint model
    class in Hellinger distance.  These are not derived here; they
    would follow from a covering-number argument for the truncated
    Gaussian-process priors on $G$ and $H$.
\end{itemize}
(C1) is established under truncation by the argument outlined above.
(C2) and (C3) are not verified in this paper, so the extension of
\Cref{thm:predictive-consistency} to the joint model is expected but
not proved. The one-step predictive-consistency target, when it
exists, is the equivalence class of latent functions \((G^*,H^*)\)
whose induced transition and emission laws coincide with the
pseudo-true law. \Cref{thm:predictive-consistency} is stated for a
fixed prior; the M\"obius calibration uses a data-dependent prior, so
the analogous qualification must be imposed separately.
\\[2mm]
\emph{Rates.}  Under geometric mixing, the effective-sample-size
correction $n_0/\tau_{\mathrm{mix}}$ suggested by
\Cref{rem:contraction-general} is expected, with $\tau_{\mathrm{mix}}$
the integrated autocorrelation time of the \emph{joint} latent process
$(G,H)$.  Under long memory, no consistency guarantee is available;
the persistent tendency toward over-coverage in the coverage point
estimates at \S\ref{subsec:empirical-scaling-n800} for the
M\"obius model is consistent with the failure mode and would be
expected to persist in the joint model.
\\[2mm]
\emph{Error decomposition.}  The guarantees above concern the training
posterior (L1).  The GP predictive (L2), the filtered initial state
(L3), and the conditional predictive (L4) are exact conditional
distributions given their inputs, but their evaluation introduces two
further sources of error: the temporal truncation at
$N=n_0+n_1+B_{\mathrm{burn}}$, of order $\alpha^{N}$ under geometric
mixing and $N^{2H_G-1}$ under long memory, and the Monte Carlo error
$M^{-1/2}$ from the outer average \eqref{eq:mc-estimator}.  The
overall error of \eqref{eq:complete-posterior-predictive} therefore
receives contributions from three sources,
\begin{equation}\label{eq:error-decomposition}
  \underbrace{\text{approx.\ error of (L1)}}_{\text{Laplace / MCMC bias}}
  +
  \underbrace{M^{-1/2}}_{\text{Monte Carlo}}
  +
  \underbrace{\text{temporal truncation}}_{\alpha^{N}\ \text{or}\ N^{2H_G-1}},
\end{equation}
and a bound of this form would require a Lipschitz or boundedness
argument propagating each source through the layers (L2)--(L4). We
present \eqref{eq:error-decomposition} as a heuristic decomposition of
the error sources, not as a proved bound. The propagation of L1 error
to \eqref{eq:complete-posterior-predictive} would use the
posterior-consistency hypothesis and the uniform boundedness of the
transition probabilities supplied by \Cref{lem:nondeg} (or, in the
untruncated model, by an analogous prior-dependent bound).
In Regime~C the temporal
truncation error $N^{2H_G-1}$ is not negligible, exactly as discussed
in \S\ref{sec:calibration-theory}.

\section{Discussion}\label{sec:discussion}

This paper has developed a Bayesian nonparametric surrogate for the
M\"obius function together with the asymptotic theory that its
inferential use requires. Three contributions stand out. First, the
GP-HMM of \Cref{def:model} is shown, in the i.i.d.-in-$t$ latent regime
of \Cref{rem:markov} Claim~1, to admit an exact marginal representation
as a parametric Markov chain with transition matrix $q_\theta$
(\Cref{subsec:marginal-model}); the posterior over $\theta$ is
misspecified because the truth has marginal probability zero
(\Cref{prop:zero}), and it concentrates on the marginal pseudo-true
kernel $q^*$ of \Cref{thm:pseudo} under the fixed-design Bernstein--von
Mises hypothesis stated there. Second, the surrogate Mertens process
$M^*$ driven by $q^*$ satisfies the RH-type bound under zero-mean,
positive-asymptotic-variance, mixing conditions
(\Cref{thm:growth,thm:growth-ar1,thm:growth-general}), while failing it
under the non-zero-mean or long-memory alternatives analysed in the same
results. Third, the calibration procedure of \S\ref{sec:calibrated},
made precise in the general dependent-Gaussian-field setup of
\S\ref{sec:calibration-theory} and implemented in
\S\ref{subsec:empirical-scaling}--\S\ref{subsec:empirical-scaling-n800},
turns the model into a statistical null against which the extremal
growth of the true Mertens trajectory can be compared on a held-out
prefix. These three contributions together establish the paper's
negative answer to the question that motivates it: the model is a
legitimate statistical null model and a tool for studying the
randomness heuristic, but it cannot verify the Riemann Hypothesis,
because every conclusion about $M^*$ is a conclusion about the
surrogate, not about $\mu_{\mathrm{true}}$, and the posterior
predictive of $\mu_{\mathrm{true}}$ does not converge to the truth in
any of the regimes analysed.

The methodological contribution of independent interest is not the
M\"obius application but the discrete-state nonparametric
Gaussian-process state-space formulation of \S\ref{subsec:timeseries}
and its latent posterior and complete posterior predictive analysis in
\Cref{subsubsec:latent-posteriors}. The GP-HMM is the discrete-state
member of the nonparametric Gaussian-process state-space family of
\citet{Ghosh2014}: the continuous latent state and the additive
Gaussian errors are replaced by a finite state space $S$ and by
categorical sampling, while the unknown transition mechanism is
represented by log-Gaussian processes passed through a softmax. The
finite state space has three structural consequences that the paper has
developed in detail. The look-up table $\mathcal T_G(t)$ is finite and
exact on the $K\times K$ table of transition probabilities, so no grid
approximation or auxiliary interpolation is required; the forward
recursion for the posterior predictive is exact conditional on the
latent field and costs $O(n_1|S|^2)$ per latent sample; and the
mixing, ergodicity, and long-memory properties of the observed process
are inherited from the latent Gaussian field through the bounded
softmax map, which makes the verification of primitivity and of the
zero-stationary-mean condition particularly transparent. The formulation
is agnostic to the choice of $S$: any finite set of distinct real
numbers, and in particular any countable set of levels of a
discrete-valued time series, is admissible. The value truncation of
\Cref{rem:truncation} is a technical device for uniform constants in
the M\"obius asymptotics, not a modelling assumption; it can be removed
without changing the model class, the conditional Markov structure, the
forward recursions, or the qualitative mixing and ergodicity
properties. The conditions (C1)--(C3) of
\Cref{subsubsec:latent-posteriors} under which the one-step
consistency of \Cref{thm:predictive-consistency} would extend to the
joint $(G,H)$ model, the blocked Gibbs and collapsed computational
strategies of that subsubsection, and the four-layer decomposition
(L1)--(L4) of the complete posterior predictive are the natural
next-stage results for this general discrete-state formulation; they
are stated in the paper as the framework within which the M\"obius
special case sits, and they are of interest independently of the
number-theoretic application.

The calibration framework of \S\ref{sec:calibration-theory} is the
paper's practical contribution. Rather than hard-coding the truth into
the prior (which would be circular) or leaving the prior diffuse (which
would concentrate on a pseudo-true kernel unrelated to the observed
scale of the truth), the procedure calibrates the prior means to the
empirical transition statistics of the training prefix and reports the
posterior predictive $p$-value, credible-interval coverage, and
extremal percentile on a held-out prefix. The interpretation of the
calibration equation is regime-dependent, as detailed in
\Cref{rem:calibration} and \S\ref{subsec:calibration-guarantees}: it
matches the empirical conditional transition probabilities only in the
i.i.d.-in-$t$ regime, and the empirical marginal transition statistics
under temporal dependence. Because the calibration uses a
data-dependent prior, the one-step consistency of
\Cref{thm:predictive-consistency}, which is stated for a fixed prior,
does not apply verbatim to the calibrated posterior; it is used only as
a qualitative benchmark. The empirical study of
\S\S\ref{subsec:empirical-scaling}--\ref{subsec:empirical-scaling-n800}
makes this framework operational. The i.i.d.\ and geometric regimes
behave as the one-step consistency result would suggest: every Wilson
$95\%$ interval in \Cref{tab:coverage} contains $0.95$, with the
i.i.d.\ point estimates below nominal ($0.929$--$0.933$) and the
geometric point estimates in $[0.933, 1.000]$. The long-memory regimes
show a persistent tendency toward over-coverage in the coverage point
estimates, which do not move toward $0.95$ at $n_0=800$; because the
Wilson intervals at these sample sizes also contain $0.95$, the point
estimates do not establish over-coverage. The extremal percentile gap
between the i.i.d.\ reference ($\approx0.85$) and every dependent
regime ($\approx0.325$--$0.435$) is the strongest empirical statement
the study delivers, and it is stable in $n_0$. The methodological reach
of the framework extends beyond $\mu$: the procedure of
\S\ref{sec:calibration-theory} is a general recipe for calibrating a
discrete-state nonparametric Gaussian-process state-space model to any
finite-state sequence whose empirical transition matrix on a training
prefix is well-defined, with the same three summaries and the same
regime-dependent guarantees.

The paper's limitations are as important as its results. The
asymptotic theory of \S\ref{sec:asymptotics} is stated for the
surrogate $M^*$ and does not transfer to $\mu_{\mathrm{true}}$; the
posterior consistency of \Cref{thm:pseudo} is stated under an explicit
Bernstein--von Mises hypothesis for deterministic covariates, which is
not available in the literature in the exact form required, and no
parametric rate is claimed. The generalization of the one-step
consistency of \Cref{thm:predictive-consistency} to the joint $(G,H)$
model is stated as a set of conditions (C1)--(C3) rather than as a
theorem, because the entropy and testability arguments that underlie
\citet{Kleijn2012} have not been re-derived under dependence. The
one-step consistency under geometric mixing is stated as an open
problem in \Cref{rem:contraction-general}, and under long memory it is
open. The empirical study is limited by the fact that a proper MCMC
sampler at $d=9n_0$ in the strongly dependent regime did not converge
satisfactorily, with the ensemble of $32$ walkers reaching acceptance
fractions below the useful threshold; the persistent tendency toward
over-coverage in the strongly dependent long-memory regime is
therefore indistinguishable, on the evidence available, from a Laplace
approximation artifact. The empirical study was also carried out under
the decoupled-$x$ special case of \Cref{assum:ar1}, and the extension
to a non-trivial cross-$x$ correlation $R_r\neq I$ is left for future
work. The calibration framework is a Bayesian statistical null-model
procedure, not a hypothesis test with a fixed size; converting its
three summaries into a test procedure requires choices that the paper
does not make.

The open directions are therefore the following. On the theoretical
side, the fixed-design misspecified Bernstein--von Mises theorem for
deterministic covariates that would give a parametric contraction rate
in \Cref{thm:pseudo}(iv) remains to be established; the extension of
the one-step consistency of \Cref{thm:predictive-consistency} to the
joint $(G,H)$ model of \Cref{subsubsec:latent-posteriors}, under
conditions (C1)--(C3), and to the geometric-mixing regime of
\Cref{rem:contraction-general}, remains open; the dependent-regime
analogue of the marginal pseudo-true kernel, which is not identified by
a marginal likelihood, remains to be developed. On the computational
side, a proper MCMC sampler at $d=9n_0\in\{900,1800,3600,7200\}$ in the
strongly dependent regime is needed to distinguish the two
interpretations of the over-coverage tendency; and the extension of the
calibration framework to non-trivial cross-$x$ covariance structures,
to other discrete-state sequences, and to other additive functionals of
the state process are natural next steps. On the applied side, the
framework of \S\ref{sec:calibration-theory} is a general recipe for a
Bayesian statistical null-model analysis of any finite-state sequence
whose empirical transition matrix on a training prefix is
well-defined, and it can be applied to other sequences and other
discrete-state time series without change. We leave all of these
directions open.

\section*{Acknowledgment}
We thank DeepSeek for assistance in preparing this manuscript.

\bibliographystyle{plainnat}
\bibliography{references}

\end{document}